\documentclass[letterpaper,11pt]{article}
\usepackage[T1]{fontenc}
\usepackage{fullpage}

\usepackage{mathtools,amssymb,amsthm,thmtools,dsfont,fixdif}
\usepackage{enumitem}
\usepackage[linesnumbered,boxed,ruled,vlined]{algorithm2e}
\usepackage{microtype}
\usepackage{xcolor,tikz,caption}

\usepackage[numbers]{natbib}
\usepackage[pdfencoding=auto,pagebackref,colorlinks]{hyperref}
\usepackage[capitalize,noabbrev]{cleveref}

\newtheorem{theorem}{Theorem}[section]
\newtheorem{lemma}[theorem]{Lemma}
\newtheorem{proposition}[theorem]{Proposition}
\newtheorem{corollary}[theorem]{Corollary}
\newtheorem{question}[theorem]{Question}
\theoremstyle{definition}
\newtheorem{definition}[theorem]{Definition}
\theoremstyle{remark}
\newtheorem{remark}[theorem]{Remark}

\makeatletter
\@ifundefined{Hy@theorem@refstepcounter}{}{%
    \addtotheorempreheadhook{%
        \let\paper@savedcounter\cref@old@refstepcounter
        \let\paper@savednoarg\refstepcounter@noarg
        \let\cref@old@refstepcounter\Hy@theorem@refstepcounter
        \let\refstepcounter@noarg\Hy@theorem@refstepcounter}%
    \addtotheorempostheadhook{%
        \let\cref@old@refstepcounter\paper@savedcounter
        \let\refstepcounter@noarg\paper@savednoarg}%
}
\makeatother

\crefname{equation}{Eq.}{Eqs.}
\crefname{algorithm}{Algorithm}{Algorithms}
\crefname{question}{Question}{Questions}

\newcommand{\bbE}{\ensuremath{\mathbb{E}}}
\newcommand{\bbP}{\ensuremath{\mathbb{P}}}
\newcommand{\calB}{\ensuremath{\mathcal{B}}}
\newcommand{\calE}{\ensuremath{\mathcal{E}}}
\newcommand{\calM}{\ensuremath{\mathcal{M}}}
\newcommand{\calT}{\ensuremath{\mathcal{T}}}
\newcommand{\defeq}{\coloneqq}

\newcommand{\eps}{\varepsilon}
\DeclareMathOperator{\poly}{poly}

\newcommand{\Prb}{\bbP}
\newcommand{\ii}{\mathds{1}}

\DeclareMathOperator{\Bin}{Bin}
\DeclareMathOperator{\Poi}{Pois}
\DeclareMathOperator{\Var}{Var}
\DeclareMathOperator{\Cov}{Cov}
\DeclareMathOperator{\Law}{Law}
\DeclareMathOperator{\Sol}{Sol}
\newcommand{\satdiff}{\mathrm{d}}
\newcommand{\Wass}{\mathsf{W}}
\newcommand{\poiModel}{\mathrm{Poi}}
\newcommand{\planted}{\mathrm{pl}}
\newcommand{\prodLaw}{\mathrm{prod}}
\newcommand{\signs}{\mathrm{signs}}
\newcommand{\pairs}{\mathrm{pairs}}

\newcommand{\alphaBethe}{\alpha_{\mathrm{B}}}
\newcommand{\alphaUniq}{\alpha_{\mathrm{uniq}}}
\newcommand{\alphaClust}{\alpha_{\mathrm{clust}}}
\newcommand{\alphaCond}{\alpha_{\mathrm{cond}}}
\newcommand{\alphaSAT}{\alpha_{\mathrm{SAT}}}

\DeclareMathOperator{\parent}{parent}
\DeclareMathOperator{\children}{children}
\newcommand{\BP}{\mathsf{BP}}
\newcommand{\cM}{\calM}
\newcommand{\cT}{\calT}
\newcommand{\cB}{\calB}
\newcommand{\cE}{\calE}
\newcommand{\del}{\mathbin{\ominus}}
\newcommand{\su}{s_{\mathrm{loc}}}

\newcommand{\sym}{\mathbin{\triangle}}
\newcommand{\ann}{\mathrm{ann}}
\newcommand{\Bbig}{B^{\mathrm{big}}}
\newcommand{\Zbulk}{Z^{\mathrm{bulk}}}
\newcommand{\Zfields}{Z^{\mathrm{fields}}}
\newcommand{\sTan}{s_{\mathrm{tan}}}
\newcommand{\muUns}{\mu_{\mathrm{uns}}}
\newcommand{\nRem}{n_{\mathrm{rem}}}

\newcommand{\Moments}{\mathsf{Moments}}
\newcommand{\Count}{\mathsf{Count}}
\DeclareMathOperator{\Clip}{clip}
\DeclareMathOperator{\sgn}{sgn}
\newcommand{\Bint}{B_{\mathrm{int}}}

\DeclareMathOperator{\tr}{tr}
\DeclareMathOperator{\diag}{diag}
\newcommand{\transpose}{\mathsf{T}}
\newcommand{\op}{\mathrm{op}}
\newcommand{\Frob}{\mathrm{F}}

\newcommand{\verified}{\mathrm{verified}}
\newcommand{\distinct}{\mathrm{distinct}}
\newcommand{\mean}{\mathrm{mean}}

\numberwithin{equation}{section}
\allowdisplaybreaks[2]
\hypersetup{
    pdftitle={Condensation and Counting in Random k-SAT},
    pdfauthor={Kun He, Zhidan Li, Kuan Yang},
    bookmarksnumbered=true,
    bookmarksdepth=2,
    citecolor=green!42!black,
    linkcolor=blue!70!black,
    urlcolor=blue!70!black
}

\title{Condensation and Counting in Random $k$-SAT}
\author{
    Kun He\textsuperscript{1}
    \quad
    Zhidan Li\textsuperscript{2}
    \quad
    Kuan Yang\textsuperscript{2}
}
\date{}

\begin{document}

\hypersetup{pageanchor=false}
\maketitle

\begin{abstract}
    For every sufficiently large fixed $k$, we determine the condensation threshold $\alphaCond(k)$ of random $k$-SAT and give a deterministic polynomial-time algorithm for approximately counting solutions at every fixed clause density below it.

    We define condensation by the onset of a nonvanishing probability, averaged over the random formula, that two independent uniform solutions lie within Hamming distance $n/k^3$ of each other.
    We prove that $\alphaCond(k)$ coincides with the Bethe threshold $\alphaBethe(k)$, defined as the infimum of densities at which the normalized log count falls below the Bethe prediction by a positive constant with high probability.
    Both thresholds equal the unique crossing $x_\dagger(k)$ in $[(\log 2-k^{-2})2^k,(\log 2)2^k]$ of the tree predictions for the free entropy of the full formula and the local entropy of a Hamming ball around a uniform solution, yielding
    \[
        \alphaCond(k)=\alphaBethe(k)=x_\dagger(k)=2^k\log 2-\frac32\log 2+o_k(1).
    \]
    The thresholds for overlap deviation, averaged local weak convergence and two-point correlations also equal $x_\dagger(k)$.
    At every fixed density strictly between $x_\dagger(k)$ and the satisfiability threshold, the averaged close-pair probability and the mean squared deviation of the overlap from its tree prediction have positive liminf, and local convergence fails.
    The expected mean squared two-point covariance has positive limsup for Lebesgue almost every such density.

    Fix $0<\delta<\log 2-\frac12$ and take $k$ sufficiently large depending on $\delta$.
    At density $2^k\log 2-\frac32\log 2+\delta$, for every $0<\eta<1$ there is a finite $K=K(k,\delta,\eta)$ such that, for all sufficiently large $n$, with probability at least $1-\eta$ the formula is satisfiable and its $K$ largest Hamming clusters carry at least $1-\eta$ of the solution mass.

    For fixed $0\le\alpha<\alphaCond(k)$, let $F$ consist of $\lfloor\alpha n\rfloor$ independent random clauses on $n$ variables.
    Our algorithm takes $F$ and a precision index $\lceil\log_2(1/\eps)\rceil$ as input and runs in time $(n/\eps)^{O_{k,\alpha}(1)}$.
    With probability $1-O_{k,\alpha}(1/n)$ over $F$, the relative error is at most $\eps$ simultaneously for all clause prefixes of $F$ and all $0<\eps\le 1/2$.
    This extends polynomial-time approximate counting well beyond the reconstruction threshold, into a regime where no efficient algorithm is known for finding even a single solution.

    Both results rest on a recursion for joint spin moments.
    Below the entropy crossing, we bound the number of solution pairs with atypical overlap uniformly over all clause prefixes and all deletions of a small linear number of variables.
    Combined with cancellation over independent literal signs, this bound controls the error of a projected version of the recursion that estimates the fraction of solutions satisfying each successive clause.
    Between the crossing and the satisfiability threshold, if the averaged close-pair probability vanished along a subsequence, the same recursion would force local convergence to the marked tree along that subsequence, contradicting the free entropy upper bound.
\end{abstract}

\thispagestyle{empty}

\vfill
\begingroup
    \fontsize{8}{11}\selectfont
    \renewcommand{\ttdefault}{lmtt}
    \hypersetup{urlcolor=black}
    \setlength{\parindent}{0pt}
    \frenchspacing
    \microtypesetup{protrusion=false}
    \hrule width .4\textwidth
    \vspace{.35em}
    \textsuperscript{1}\,DEKE Lab, Renmin University of China, Beijing, China.
    Email: \href{mailto:hekun2023@ruc.edu.cn}{\texttt{hekun2023@ruc.edu.cn}}.
    \par
    \textsuperscript{2}\,School of Computer Science, Shanghai Jiao Tong University, Shanghai, China.
    Emails: \texttt{\{\href{mailto:yueEnTeRnAL@sjtu.edu.cn}{yueEnTeRnAL},\,\href{mailto:kuan.yang@sjtu.edu.cn}{kuan.yang}\}@sjtu.edu.cn}.
    \par
\endgroup

\clearpage
\hypersetup{pageanchor=true}
\pagenumbering{roman}
\section*{Preface: The Art of Replica Symmetry}

The story begins with a simple experiment.
Consider a uniformly random proper $q$-coloring of a graph.
By symmetry, every vertex receives each of the $q$ colors with equal probability.
Now suppose that a new edge is added between a pair of previously non-adjacent vertices.
If their colors are independent, a fraction $1-1/q$ of the current proper colorings survive.
However, even vertices arbitrarily far apart can exhibit strong correlations.
A simple example is a uniformly random proper two-coloring of a path, where the colors of its endpoints determine each other completely.
Thus, understanding how the number of solutions changes under a local modification requires a global picture of the solution space.

This observation lies at the heart of the study of \emph{replica symmetry}, a fundamental concept in statistical physics with profound implications for the algorithmic study of random structures.
It describes the asymptotic independence of typical variables under the \emph{Gibbs distribution}.
For sparse random structures, whose local neighborhoods are typically tree-like, this property provides a remarkable connection between local probabilistic descriptions and global thermodynamic quantities.

A complementary perspective comes from \emph{condensation}, which concerns how the Gibbs measure is distributed among clusters of solutions.
As individual clusters begin to carry a nonvanishing share of the Gibbs measure, two independent samples from it, called \emph{replicas}, have an appreciable chance of falling in the same cluster.
Indeed, a single cluster of mass $w$ contributes $w^2$ to this probability, regardless of how the remaining mass is distributed.
Remarkably, the emergence of clusters alone does not necessarily destroy replica symmetry.
Even when the solution space has fragmented into exponentially many well-separated clusters, typical variables may remain asymptotically independent.

One of the most striking predictions of statistical physics is that condensation and the breakdown of replica symmetry coincide in a broad class of random constraint satisfaction problems.
What makes this prediction particularly intriguing is that these two phenomena can be investigated through two seemingly different experiments.
The first examines the correlation between two variables in a single solution, while the second examines the similarity between two independent solutions of a single instance.
Somehow, these two experiments reveal the same phase transition.

Returning to the opening experiment, imagine constructing the entire graph by adding one edge at a time.
Start with the $q^n$ colorings of $n$ isolated vertices and, at each step, multiply the current count by the fraction of colorings that survive the new edge.
In random $k$-SAT, the same experiment begins with $2^n$ truth assignments and proceeds one clause at a time.
In both settings, the challenge is to estimate these fractions accurately enough to approximate the final count without enumerating the solutions.
This leads to the two questions that motivate the present work.
\begin{center}
\emph{
    How far can replica symmetry take us in this endeavor? \\
    And what happens when condensation sets in?
}
\end{center}

\clearpage
\tableofcontents
\clearpage

\pagenumbering{arabic}
\setcounter{page}{1}

\section{Introduction}\label{sec:main}

Random $k$-SAT is a canonical model for studying phase transitions in the geometry of solution spaces and their impact on algorithmic complexity.
A central prediction from statistical physics is that, shortly before the satisfiability threshold, the uniform measure on satisfying assignments undergoes a \emph{condensation} transition in which a bounded number of clusters absorb most of the solution mass.
We define condensation quantitatively by the onset of a nonvanishing probability that two independent uniform solutions lie close to each other in Hamming distance.
For every sufficiently large fixed $k$, we determine the condensation threshold exactly, and at every fixed clause density below it, we give a deterministic polynomial-time algorithm that approximates the number of solutions to any prescribed relative accuracy with high probability.

Let $F=F(k,n,m)$ be a random $k$-SAT formula on $n$ Boolean variables (including any isolated variables, with $n$ provided as part of the input) with $m=\lfloor\alpha n\rfloor$ clauses, where each clause independently chooses a uniformly random $k$-subset of variables and negates each chosen variable independently with probability $1/2$.
Write $\Sol(F)$ for the set of satisfying assignments of $F$, $Z(F)=|\Sol(F)|$ for their number, and, when $Z(F)>0$, let $\mu_F$ denote the uniform distribution on $\Sol(F)$.
Set $\theta=k^{-3}$ and call two assignments \emph{close} if their Hamming distance is at most $\theta n$.
Let $K_F(\sigma)$ count the solutions close to $\sigma$, so that for two independent solutions $\sigma,\tau\sim\mu_F$,
\[
    \Prb_{\sigma,\tau\sim\mu_F}\bigl(d_H(\sigma,\tau)\le\theta n\bigr)
    =\bbE_{\sigma\sim\mu_F}\!\left[\frac{K_F(\sigma)}{Z(F)}\right].
\]
We locate condensation by comparing tree predictions for $\frac1n\log K_F(\sigma)$ and $\frac1n\log Z(F)$.
Just below their crossing, the gap between these two predictions provides quantitative control over the overlap of two independent solutions, which in turn enables us to approximate $Z(F)$ even at densities where no efficient algorithm is known for finding a single solution.

\paragraph{The satisfiability threshold.}
Every fixed assignment satisfies each random clause with probability $1-2^{-k}$, and consequently
\[
    \bbE Z(F)=2^n(1-2^{-k})^m.
\]
By Markov's inequality, $F$ is unsatisfiable with high probability whenever $\alpha>\log 2/(-\log(1-2^{-k}))$.
Cavity-method analyses from statistical physics motivated the satisfiability conjecture and predicted the fine structure of the solution space~\cite{MPZ02,MMZ05}.
Friedgut~\cite{Fri99} proved a sharp satisfiability transition at a possibly $n$-dependent density.
Achlioptas and Peres~\cite{AP04} used the second-moment method to locate this transition within $O(k)$ of $2^k\log 2$, and Coja-Oghlan and Panagiotou~\cite{COP16} determined the constant-order correction.
For every sufficiently large fixed $k$, Ding, Sly, and Sun~\cite{DSS} established the existence of a limiting satisfiability threshold (see \cref{sec:model} for the transfer to our model), with large-$k$ expansion
\[
    \alphaSAT(k)=2^k\log 2-\frac{1+\log 2}{2}+o_k(1)
\]
(for a recent determination of $\alphaSAT(k)$ for all $k\ge 3$, see~\cite{AV26}).

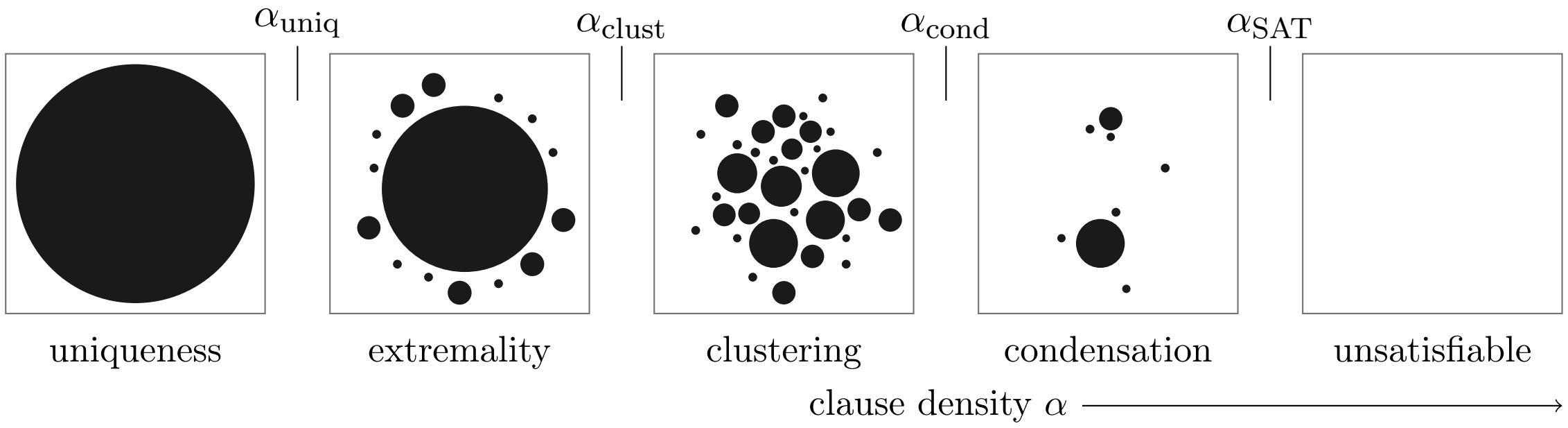
\begin{figure}[htbp]
    \centering
\begin{tikzpicture}[
    x=.15\linewidth, y=.15\linewidth,
    panel/.style={draw=black!55, line width=.4pt},
    phase/.style={font=\small, anchor=north, inner sep=0pt, text height=1.6ex, text depth=.4ex},
    threshold/.style={anchor=south, inner sep=2pt},
    cluster/.style={fill=black!90}
]
    \foreach \leftedge/\name in {0/uniqueness,1.25/extremality,2.5/clustering,3.75/condensation,5/unsatisfiable} {
        \draw[panel] (\leftedge,0) rectangle ++(1,1);
        \node[phase] at (\leftedge+.5,-.075) {\name};
    }
    \foreach \gap/\symbolname in {1.125/\alphaUniq,2.375/\alphaClust,3.625/\alphaCond,4.875/\alphaSAT} {
        \draw[thin] (\gap,.82) -- (\gap,1.03) node[threshold] {$\symbolname$};
    }

    \fill[cluster] (.5,.5) circle[radius=.46];

    \begin{scope}[shift={(1.25,0)}]
        \fill[cluster] (.52,.48) circle[radius=.32];
        \foreach \cx/\cy/\rad in {
            .15/.33/.045, .17/.56/.017, .18/.69/.017, .28/.80/.046,
            .40/.88/.046, .65/.83/.017, .78/.75/.017, .86/.62/.017,
            .90/.36/.046, .78/.19/.046, .65/.115/.017, .50/.08/.046,
            .38/.14/.017, .26/.19/.017
        } {
            \fill[cluster] (\cx,\cy) circle[radius=\rad];
        }
    \end{scope}

    \begin{scope}[shift={(2.5,0)}]
        \foreach \cx/\cy/\rad in {
            .16/.32/.017, .18/.69/.017, .24/.45/.017, .27/.38/.044,
            .28/.80/.045, .32/.54/.077, .32/.65/.018, .32/.29/.016,
            .366/.385/.042, .38/.14/.017, .39/.62/.018, .42/.70/.045,
            .46/.27/.094, .46/.59/.017, .49/.49/.079, .50/.76/.045,
            .50/.08/.045, .531/.633/.041, .54/.39/.016, .575/.76/.016,
            .581/.55/.015, .603/.70/.043, .61/.22/.045,
            .628/.634/.014, .65/.83/.017, .66/.36/.075, .68/.70/.016,
            .70/.54/.092, .74/.29/.015, .74/.19/.017, .79/.40/.045,
            .86/.62/.017, .91/.36/.045
        } {
            \fill[cluster] (\cx,\cy) circle[radius=\rad];
        }
    \end{scope}

    \begin{scope}[shift={(3.75,0)}]
        \foreach \cx/\cy/\rad in {
            .32/.29/.016, .43/.71/.017, .47/.27/.094, .51/.75/.045,
            .51/.68/.016, .53/.39/.017, .57/.095/.016, .72/.56/.017
        } {
            \fill[cluster] (\cx,\cy) circle[radius=\rad];
        }
    \end{scope}

    \draw[->,thin] (4.15,-.355) node[left, font=\small] {clause density $\alpha$} -- (6,-.355);
\end{tikzpicture}
    \captionsetup{font=small}
    \caption[Phase diagram for random $k$-SAT]{
        Conjectural phase diagram for random $k$-SAT, adapted from~\cite{KMRTSZ,DSS}.
        Within each panel, larger disks indicate greater solution mass (rather than connectivity).
    }
    \label{fig:thresholds}
\end{figure}

\paragraph{The geometry of the solution space.}
\Cref{fig:thresholds} illustrates the predicted evolution of $\mu_F$ as $\alpha$ increases: its mass spreads from a single dominant region over exponentially many clusters and eventually concentrates on a few of them~\cite{MMZ05,KMRTSZ,MM09,DM10}.

On the limiting Poisson tree, \emph{uniqueness} requires the influence of distant boundary conditions on the root marginal to vanish even in the worst case; Montanari and Shah~\cite{MS07} obtained $\alphaUniq(k)=(2+o_k(1))\log k/k$ for exponential decay at all temperatures.
\emph{Extremality} requires only that the influence of a typical boundary sampled from the Gibbs measure vanish~\cite{KMRTSZ,MM09}.
Thus, in the second panel of \cref{fig:thresholds}, exceptional boundary conditions can still bias the root, whereas a typical distant boundary reveals vanishing information about it.

For a satisfiable formula $F$, choose a uniform variable $v$ and independently sample $\sigma\sim\mu_F$.
Let $\Delta_r$ be the absolute change in the conditional probability that $v$ is true, relative to its marginal under $\mu_F$, upon revealing the values of $\sigma$ outside the radius-$r$ neighborhood of $v$ in the incidence graph (or factor graph); set $\Delta_r=0$ if $F$ is unsatisfiable.
Reconstruction is possible if $\lim_{r\to\infty}\limsup_{n\to\infty}\bbE\Delta_r>0$, where the expectation is over $F$, $v$, and $\sigma$.
The \emph{clustering} (or \emph{reconstruction}) \emph{threshold} $\alphaClust(k)$ is the infimum of densities at which reconstruction is possible and $F$ is satisfiable with high probability.
Building on earlier reconstruction bounds for random constraint satisfaction problems~\cite{MRT11}, Wang, Yin, Yu, and Zhang~\cite[Theorem~1.2]{WYYZ} showed that $\alphaClust(k)=(1+o_k(1))2^k\log k/k$.

The middle panel of \cref{fig:thresholds} illustrates a distinct geometric phenomenon known as \emph{shattering} (together with the emergence of frozen variables~\cite{ART06}).
Achlioptas and Coja-Oghlan~\cite[Theorem~2]{ACO08} proved that for some $\delta_k\to0$ and every density
\[
    (1+\delta_k)\frac{2^k\log k}{k}\le\alpha\le(1-\delta_k)2^k\log 2,
\]
the solution set splits with high probability into exponentially many regions at pairwise Hamming distance $\Omega(n)$, each carrying exponentially small $\mu_F$-mass.

Condensation governs how the solution mass is distributed among these clusters.
In the predicted condensed phase, a bounded number of clusters (depending on the target mass accuracy) carry almost all of the mass, which implies in particular that two independent uniform solutions have a nonvanishing probability of belonging to the same cluster.
Rigorous condensation thresholds have been established in several symmetric or permissive random constraint satisfaction models, including random hypergraph $2$-coloring~\cite{CZ12}, random graph coloring~\cite{BCHRV16}, random regular NAE-SAT~\cite{SSZ22,NSS1,NSS2}, and broad classes of random factor graphs admitting quiet planting or positive-temperature relaxations~\cite{CKPZ18,CEJKK18,CP19}.
By contrast, for ordinary hard-constraint random $k$-SAT, the cavity method~\cite[Eq.~(80)]{MRTS} predicts
\[
    \alphaCond(k)=2^k\log 2-\frac32\log 2+o_k(1),
\]
only a constant distance below $\alphaSAT(k)$, yet determining $\alphaCond(k)$ rigorously has remained open.
We adopt the pair criterion to define $\alphaCond(k)$ below, prove this asymptotic expansion, and identify $\alphaCond(k)$ exactly for every sufficiently large fixed $k$ via an equation on the limiting Poisson tree.

\paragraph{Search, sampling, and counting.}
Coja-Oghlan's algorithm~\cite{Coj10} finds a satisfying assignment with high probability up to density $(1-o_k(1))2^k\log k/k$, matching the leading order of $\alphaClust(k)$, a factor of order $k/\log k$ below $\alphaSAT(k)$.
On the negative side, belief propagation and basic survey propagation guided decimation fail on random formulas at comparable or lower densities~\cite{Coj17,Het16}, while Bresler and Huang~\cite{BH22} established an overlap-gap barrier (see~\cite{Gam21}) for low-degree polynomial search algorithms at sufficiently large constant multiples of this scale.
Whether general polynomial-time search algorithms can proceed substantially further remains open.

Given $F$ and an accuracy parameter $\eps>0$, approximate counting asks for an estimate $\widehat Z$ satisfying
\[
    (1-\eps)Z(F)\le \widehat Z\le (1+\eps)Z(F).
\]
Even an $o_n(1)$ error in the free entropy $n^{-1}\log Z(F)$ leaves a multiplicative uncertainty of $\exp(o(n))$ in $Z(F)$.
One can estimate $Z(F)$ by sampling nearly uniform solutions of each clause prefix to estimate the fraction satisfying the next clause.
Each prefix still has the random $k$-SAT law.
To sample using a counting oracle, the classical self-reduction~\cite{JVV86} pins variables one at a time, choosing each value in proportion to its number of satisfying extensions.
Pinning can shorten clauses, so our guarantee for prefixes does not directly yield a sampling or search algorithm.
Deterministic correlation-decay methods~\cite{BG08,MS07} approximate the normalized log-partition function without sampling, though in random $k$-SAT they were limited to the Gibbs uniqueness regime $(2+o_k(1))\log k/k$.

For worst-case bounded-degree $k$-CNF formulas, approximate counting and sampling are computationally hard once variable degrees reach $\Omega(2^{k/2})$~\cite{BGGGS19}.
Algorithms in the Lov\'asz local lemma (LLL) regime have developed from Moitra's linear-programming approach~\cite{Moi19} through Markov chains and recursive sampling~\cite{FGYZ21,JPV21,HWY22,WY24}.
For $k$-SAT, the symmetric counting and sampling criterion of Liu et al.~\cite{LWYZZ26} is $4\mathrm{e}p(D+1)^2\le1$, where $p=2^{-k}$ and $D$ is the maximum degree of the graph joining clauses that share a variable.
Two independent clauses intersect with probability $k^2/n+O_k(n^{-2})$, so substituting the expected degree $\alpha k^2+o_n(1)$ for $D$ suggests a density scale of order $2^{k/2}/k^2$.
For fixed $k$ and $\alpha>0$, however, $D$ diverges in probability.
The cliques responsible for this also preclude a direct application of the asymmetric criterion of Jain et al.~\cite{JMP26}.\footnote{%
    Order the variables of each clause independently and uniformly.
    For fixed $r$, the fraction of variables appearing first in exactly $r$ clauses converges in probability to $e^{-\alpha}\alpha^r/r!>0$, since the counts for any two distinct variables converge jointly to independent Poisson variables of mean $\alpha$.
    Clauses with the same first variable form a clique.
    The asymmetric criterion includes all neighbors at distance one or two, so the smallest parameter $z$ in an $r$-clique must satisfy $p\le cz(1-z)^{r-1}\le c/r$ for an absolute constant $c$, impossible for $r>c/p$.}

Exploiting the random formula structure directly, Galanis, Goldberg, Guo, and Yang~\cite{GGGY21} adapted Moitra's method~\cite{Moi19} to count solutions at densities up to $2^{k/300}/k^3$ for sufficiently large $k$.
Concurrently, Chen, Galanis, Goldberg, Guo, Herrera-Poyatos, Mani, and Moitra~\cite{CGGGHMM24} developed a spectral-independence sampler running in nearly linear time up to $2^{0.039k}$, while He, Wu, and Yang~\cite{HWY23} pushed sampling up to $2^{k/3}/\poly(k)$.
Subsequently, Chen, Lonkar, Wang, Yang, and Yin~\cite{CLWYY} obtained polynomial-time algorithms for both counting and sampling at densities up to $2^k/\poly(k)$ (in the model allowing repeated variables within a clause, whose high-probability guarantees transfer to our distinct-variable model since no clause repeats a variable with limiting probability $e^{-\alpha k(k-1)/2}>0$), and in this regime He, Li, and Yang~\cite{HLY} achieved a universal polynomial degree in the sampling time independent of $k$ and $\alpha$.

More recently, Galanis, {\v S}tefankovi{\v c}, and Zhang~\cite{GSZ} gave a polynomial-time sampler for all sufficiently large $k$ and every fixed density below the reconstruction threshold.
In concurrent work, Wang, Yin, Yu, and Zhang~\cite[Theorem~1.2]{WYYZGlauber} showed that in the same density range, single-site Glauber updates after each clause insertion suffice to track the uniform solution distribution of every prefix.
The ratio of the condensation threshold to the reconstruction threshold grows as $(\log 2+o_k(1))k/\log k$.
Our algorithm counts throughout the entire intervening interval by estimating the effect of each new clause directly from joint spin moments of the solution variables.

\subsection{Main results}

\paragraph{The condensation criterion.}
For $F_m=F(k,n,m)$, let $g(n,m)$ be the probability that two independent uniform solutions of $F_m$ are close: we first sample the formula, then draw two independent solutions from $\mu_{F_m}$, assigning probability zero to the event whenever $F_m$ is unsatisfiable.
Define
\begin{equation}\label{eq:condensation}
    \alphaCond(k)\defeq\inf\left\{x\ge0\,\middle|\,\limsup_{n\to\infty}g(n,\lfloor xn\rfloor)>0\right\}.
\end{equation}
Near the threshold, \cref{lem:ball-agreement} shows that with high probability the Hamming balls of radius $\theta n$ around solutions, restricted to the solution space, partition $\Sol(F_m)$ into clusters; on this event, the conditional probability of a close pair given $F_m$ equals the sum of the squared cluster masses.

\paragraph{The entropy crossing.}
Our first theorem identifies $\alphaCond(k)$ by comparing two entropies on a Poisson tree.
Write $B(x)=B_k(x)$ for the free-boundary Bethe prediction for $n^{-1}\log Z(F_m)$ at density $x$, defined via belief propagation (BP) in \cref{sec:bethe}, and let the local entropy $\su(x)$, defined in \cref{sec:tree}, predict $n^{-1}\log K_{F_m}(\sigma)$ around a uniform solution.
We compare these two functions on the compact interval $I=[x_-,x_+]$, where
\[
    p=2^{-k},\qquad x_-=\frac{\log 2-k^{-2}}{p},\qquad x_+=\frac{\log 2}{p}.
\]
The Bethe threshold $\alphaBethe(k)$ marks the onset of a strict deficit in free entropy.
With $\log 0=-\infty$, define
\[
    \mathcal D_k=\left\{x\in[0,x_+]:\exists c>0,\quad
    \Prb\left(\frac1n\log Z(F_{\lfloor xn\rfloor})\le B(x)-c\right)\to1\right\},
    \qquad \alphaBethe(k)=\inf\mathcal D_k.
\]
(As shown in \cref{lem:tree-input}, $B(x)$ is finite and continuous on $[0,1/p]\supset[0,x_+]$, and extending the domain of $\mathcal D_k$ beyond $x_+$ does not alter $\inf\mathcal D_k$ because $(x_\dagger,x_+]\subseteq\mathcal D_k$.)

\paragraph{Correlations, overlap, and local convergence.}
Three additional criteria characterize the same transition.
Represent assignments as spins in $\{-1,+1\}^n$ and write $R(\sigma,\tau)=n^{-1}\sum_{v=1}^n\sigma_v\tau_v$ for their overlap.
For $x\in[0,x_+]$, the free BP fixed point $\mu_x$ of \cref{lem:tree-input} predicts the overlap $q_{\mathrm{RS}}(x)=\bbE_{Q\sim\mu_x}[(2Q-1)^2]$.
For a satisfiable formula $F$, define the mean squared two-point covariance and the mean squared deviation from the predicted overlap by
\[
    \Xi(F)=\frac1{n^2}\sum_{u,v=1}^n\Cov_{\mu_F}(\sigma_u,\sigma_v)^2,
    \qquad
    V_x(F)=\bbE_{\sigma,\tau\sim\mu_F}\!\left[(R(\sigma,\tau)-q_{\mathrm{RS}}(x))^2\right],
\]
where $\sigma,\tau$ are independent given $F$, and set both statistics to zero when $Z(F)=0$.

For local weak convergence, root the formula at a uniformly chosen variable and mark all variables with the spins of an independent uniform solution.
We require the expectation of every bounded, relabeling-invariant observable of a fixed-radius signed and marked neighborhood to converge to its expectation on the marked BP tree $\cT_x$ of \cref{sec:marked}, averaging over the formula, root, and solution with unsatisfiable formulas contributing zero, as in \eqref{eqv:eq:local}.
With $m=\lfloor xn\rfloor$, set
\begin{align*}
    \alpha_{\mathrm{RS}}(k)&=\inf\{x\ge0:\limsup_{n\to\infty}\bbE\Xi(F_m)>0\},\\
    \alpha_{\mathrm{ov}}(k)&=\inf\{x\in[0,x_+]:\limsup_{n\to\infty}\bbE V_x(F_m)>0\},\\
    \alpha_{\mathrm{loc}}(k)&=\inf\{x\in[0,x_+]:\text{local convergence to }\cT_x\text{ fails}\}.
\end{align*}

\begin{theorem}[The condensation threshold]\label{th:condensation}
    For every sufficiently large fixed $k$, the equation $B(x)=\su(x)$ has a unique solution $x_\dagger=x_\dagger(k)$ in $I$.
    It satisfies $x_-<x_\dagger<x_+$ and
    \[
        \begin{aligned}
            \alphaCond(k)&=\alphaBethe(k)=\alpha_{\mathrm{RS}}(k)=\alpha_{\mathrm{ov}}(k)=\alpha_{\mathrm{loc}}(k)\\
            &=x_\dagger(k)=2^k\log 2-\frac32\log 2+o_k(1).
        \end{aligned}
    \]
    More precisely, the following hold:
    \begin{enumerate}[label=(\roman*)]
        \item For every deterministic sequence $m/n\to x$ with $0\le x<x_\dagger$,
        \[
            g(n,m)\to0,\qquad \bbE\Xi(F_m)\to0,\qquad \bbE V_x(F_m)\to0,
        \]
        and the marked neighborhood converges locally to $\cT_x$.
        \item For every deterministic sequence $m/n\to x$ with $x_\dagger<x<\alphaSAT(k)$,
        \[
            \liminf_{n\to\infty}g(n,m)>0,\qquad \liminf_{n\to\infty}\bbE V_x(F_m)>0,
        \]
        and local convergence to $\cT_x$ fails.
        \item For Lebesgue almost every $x\in(x_\dagger,\alphaSAT(k))$,
        \[
            \limsup_{n\to\infty}\bbE\Xi(F_{\lfloor xn\rfloor})>0.
        \]
    \end{enumerate}
\end{theorem}

Thus all five thresholds coincide for each sufficiently large fixed $k$, and their common value lies only $\log 2-1/2+o_k(1)$ below $\alphaSAT(k)$.
At every fixed $x\in(x_\dagger,\alphaSAT(k))$, local convergence fails and the formula averages in part~\textup{(ii)} stay bounded away from zero.
For the mean squared covariance, part~\textup{(iii)} gives a positive upper limit at almost every density.
The behavior exactly at the threshold $x_\dagger(k)$ remains open.

\paragraph{The counting guarantee.}
Our second theorem provides a deterministic approximate counting algorithm throughout the entire regime below $\alphaCond(k)$.
Write $F_i$ for the prefix consisting of the first $i$ clauses of $F$, viewed on the original $n$ variables.

\begin{theorem}[Counting below condensation]\label{th:counter}
    There exists a deterministic algorithm with the following guarantee.
    Fix a sufficiently large integer $k$ and a real number $0\le a<\alphaCond(k)$, and let $F$ consist of $\lfloor an\rfloor$ independent random clauses.
    With probability $1-O_{k,a}(1/n)$ over $F$, simultaneously for all $0\le m\le\lfloor an\rfloor$ and all $0<\eps\le1/2$, on input $(F_m,\eps)$ the algorithm outputs $\widehat Z(F_m,\eps)$ satisfying
    \[
        (1-\eps)Z(F_m)\le\widehat Z(F_m,\eps)\le(1+\eps)Z(F_m).
    \]
    On every input $(F_m,\eps)$ with $m\le an$ and $0<\eps\le 1/2$, the algorithm runs in time $(n/\eps)^{O_{k,a}(1)}$, with $\eps$ specified by the binary integer $j=\lceil\log_2(1/\eps)\rceil$ (\cref{sec:bits}).
\end{theorem}

The algorithm takes only the formula and the accuracy parameter as inputs; it requires no estimate of $\alphaCond(k)$ or of the distance to the threshold, and the running-time bound holds in the bit-complexity model (\cref{sec:implementation}).
By \cref{th:condensation}, for every fixed $\delta>0$ and all sufficiently large $k$, the guarantee extends to density $2^k\log2-\frac32\log2-\delta$, improving upon the $2^k/\poly(k)$ density bound of Chen et al.~\cite{CLWYY}.

\paragraph{Free entropy and overlap bounds.}
Our third theorem supplies the quantitative estimates underlying both main proofs.
Whereas earlier rigorous free-entropy results for random $k$-SAT addressed positive-temperature relaxations~\cite{Tal01,FL,PT,CMR} or, for hard constraints, densities up to the Gibbs uniqueness threshold~\cite{CCGP25}, we extend convergence to the free-boundary Bethe prediction all the way to $x_\dagger$ and establish a strict free-entropy deficit above it.
Below the entropy crossing, we bound the number of solution pairs with atypical overlap uniformly over all clause prefixes and all deletions of a sufficiently small linear fraction of the variables; this uniformity under variable deletions allows us to apply the bound inside the counting recursion.

For a formula $G$ on $N$ variables, let $\cE_b(G)$ denote the number of ordered pairs of satisfying assignments $(\sigma,\tau)$ such that
\[
    \left|\frac1N\sum_{v=1}^N\sigma_v\tau_v\right|>b.
\]
For a set of variables $U$, let $G\del U$ be the formula obtained by deleting the variables in $U$ together with all clauses incident to them.

\begin{theorem}[Free entropy and overlap bounds]\label{th:structure}
    Fix a sufficiently large $k$ and let $x_\dagger$ denote the unique solution of $B(x)=\su(x)$ in $I$.
    For every fixed $0\le a<x_\dagger$,
    \[
        \frac1n\log Z(F_{\lfloor an\rfloor})\xrightarrow{\Prb}B(a).
    \]
    Moreover, for each such $a$, there exist constants $g,c,\rho>0$ depending only on $k$ and $a$ such that, for all sufficiently large $n$,
    \begin{equation}\label{eq:goal}
        \Prb\left( \exists\, i\le\lfloor an\rfloor,\ U\subseteq[n],\ |U|\le\rho n,\ \cE_\theta(F_i\del U)>\exp(2nB(i/n)-8gn) \right)\le e^{-cn}.
    \end{equation}
    Above the crossing, $(x_\dagger,x_+]\subseteq\mathcal D_k$.
\end{theorem}

We first establish the existence and uniqueness of the crossing on the tree (\cref{lem:cross}), which allows us to prove \cref{th:structure} before identifying the crossing with condensation.
The free entropy estimates yield $\alphaBethe(k)=x_\dagger$, while the overlap bound and a lower bound on the solution count yield the counting guarantee below $x_\dagger$ (\cref{pr:count-below-crossing}).
Once \cref{th:condensation} identifies $x_\dagger$ with $\alphaCond(k)$, this guarantee immediately implies \cref{th:counter}.

\paragraph{Above condensation.}
We also analyze how both our counting algorithm and the solution mass behave in the condensed phase.
For every sufficiently large fixed $k$, every fixed density $x\in(x_\dagger,\alphaSAT(k))$, every fixed positive linear cutoff $\beta$, and every fixed $0<\eps\le1/2$, the truncated log-product produced by our counting recursion still tracks the Bethe prediction on the exponential scale (\cref{bar:th:out}), while the true free entropy falls strictly below it.
Consequently, with high probability $F_{\lfloor xn\rfloor}$ is satisfiable and \cref{alg:count} with fixed cutoff either aborts, returns zero, or overestimates the solution count by an exponential factor (\cref{cor:failure}).
The certificate search of the uniform algorithm eventually fails to find a record covering this density.
Whether a different polynomial-time algorithm can count throughout this regime remains open.

To describe the cluster-mass distribution at fixed additive offsets above $x_*=2^k\log2-\frac32\log2$, fix $0<\delta<\log 2-1/2$ and take $k$ sufficiently large depending on $\delta$.
At density $x_*+\delta$, the formula is satisfiable with high probability, and for every $0<\eta<1$ there exists a constant $K=K(k,\delta,\eta)$ such that, with probability at least $1-\eta$ for all sufficiently large $n$, the $K$ largest Hamming clusters carry at least $1-\eta$ of the solution mass (\cref{mass:cor:cover}).
By contrast, the close-pair criterion alone permits a positive fraction of the mass to remain spread across small clusters; whether this stronger form of mass concentration begins precisely at $\alphaCond(k)$ for every sufficiently large fixed $k$ remains open (\cref{sec:equivalence}).

\subsection{Technique overview}\label{sec:overview}

Both the counting algorithm and the characterization of condensation hinge on a recursion for joint spin moments.
Below $x_\dagger$, the exponential bound on exceptional pairs in \cref{th:structure} is hereditary under variable deletions, allowing us to control the error of the recursion to the precision required for relative counting.
Above $x_\dagger$ and below $\alphaSAT(k)$, we examine the consequences of assuming that the close-pair probability vanishes along a subsequence: even this qualitative hypothesis forces the local statistics of a uniform solution to converge to the marked tree prediction, contradicting the free entropy upper bound.
This identifies $x_\dagger$ as the condensation threshold and completes the counting guarantee.

\paragraph{Counting below the crossing.}
Both the algorithm and the free entropy proof track the fraction $r_i$ of solutions of $F_i$ that satisfy the $(i+1)$-st clause.
For every satisfiable formula $F_m$, telescoping these ratios gives
\[
    \log Z(F_m)=n\log 2+\sum_{i=0}^{m-1}\log r_i,\qquad r_i=\frac{Z(F_{i+1})}{Z(F_i)}.
\]
Below $x_\dagger$, \cref{th:structure} implies $\log Z(F_m)=nB(m/n)+o(n)$ with high probability at each fixed density; for our product estimator, to achieve relative error $\eps\in(0,1/2]$, it suffices to approximate the sum for the given formula to additive error $\eps/2$.

Each clause ratio is determined by joint spin moments whose mean squares are governed by the overlap of two independent uniform solutions.
Although the probability of an atypical overlap equals $\cE_\theta(F_i)/Z(F_i)^2$, which appears to require a lower bound on the very count $Z(F_i)$ that the ratios must determine, the proof avoids circularity by bounding the numerator $\cE_\theta(F_i\del U)$ directly and uniformly over small deletions.
Near $x_\dagger$, the key step counts close pairs by summing Hamming ball sizes over all solutions: just below the crossing, the gap $B(x)-\su(x)>0$ renders this sum exponentially smaller than $\exp(2nB(x))$, while just above it, the reverse inequality forces a strict loss in free entropy.

\paragraph{From counting to joint moments.}
Let $f$ be the $(i+1)$-st clause with variable set $\partial f$, let $\sigma$ be a uniform solution of $F_i$, and let $s_{fv}$ be the spin that falsifies the literal of $v$ in $f$.
Writing $m_{F_i}(S)=\bbE\prod_{v\in S}\sigma_v$ and expanding the clause violation indicator gives
\begin{equation}\label{eq:intro-ratio}
    r_i=1-\bbE\prod_{v\in\partial f}\frac{1+s_{fv}\sigma_v}{2}
    =1-p\sum_{S\subseteq\partial f} \left(\prod_{v\in S}s_{fv}\right)m_{F_i}(S).
\end{equation}
Because the variables of $f$ are sampled independently of $F_i$, below the crossing a product of depth-$L$ BP spin means $\prod_{v\in S}b_{F_i,L}(v)$ approximates each of these $2^k$ moments with vanishing mean square error as $n\to\infty$ followed by $L\to\infty$ (and with $o_n(1)$ error when $L$ grows slowly with $n$, as in \cref{pr:finiteBP}).

To attain the higher precision required for relative counting, \cref{alg:moments} maintains a table of joint moments indexed by subsets of a reservoir $R$ of variables.
To estimate a moment containing a pivot $v\in R$, we delete $v$ together with all clauses incident to it and expand the product of the satisfaction indicators of the deleted clauses in the Walsh basis.
Each term is a product of deleted literal signs multiplied by a moment in the smaller formula.
Although distinct terms may query the same child moment, distinct choices of incident positions produce orthogonal functions of the deleted signs; after squaring the resulting linear numerator and denominator error sums and dropping any parent event that depends on the deleted signs, averaging over these signs decomposes the mean square error into a sum of squared coefficients.
Crucially, the order of conditioning matters: conditioning on a lower bound on $Z(F_i)$ before averaging over the deleted signs can already destroy this orthogonality.

\paragraph{Controlling the error of the recursion.}
Two obstacles arise in analyzing this recursion.
First, the cardinality of a queried subset can grow during the recursion.
For independent uniform solutions $\sigma,\tau$, expanding the square gives
\[
    \frac{1}{\binom nt}\sum_{|S|=t}m_F(S)^2 =\bbE_{\sigma,\tau}\!\left(\frac{1}{\binom nt}\sum_{|S|=t} \prod_{v\in S}\sigma_v\tau_v\right),
\]
whose contribution from typical low-overlap pairs decays exponentially in $t$ (up to a small linear fraction of $n$), up to an exponentially small atypical-overlap tail controlled by \eqref{eq:goal} together with a lower bound on the subformula solution count.
Accordingly, the algorithm projects the computed vector at each order $t$ onto a Euclidean ball of the corresponding mean square radius, preventing an inaccurate denominator estimate from blowing up the vector; applying \eqref{eq:goal} and the count lower bound to the subformulas bounds the projection error incurred by the true moments.

Second, restoring the clauses incident to $v$ requires dividing by their joint satisfaction probability, and bounding each step's probability separately would accumulate losses along the recursion.
Instead, we normalize each clause by $1-p$.
Along any deletion path removing a variable set $U$, the product of the true normalizing factors telescopes to
\[
    \frac{Z(F_i)}{2^{|U|}Z(F_i\del U)(1-p)^{d_i(U)}},
\]
where $d_i(U)$ counts the clauses incident to $U$.
In particular, this product depends only on the set $U$ and not on the deletion order.
Restoring a collection of clauses while pinning variables one at a time yields a truncated negative-moment estimate (restricted to suitable expansion and pair events) that controls every reachable deletion set from the same initial reservoir $R$.
Because the resulting subproblem depends only on $U$, the algorithm can cache a single table per deleted set $U$.

\paragraph{Locating the crossing and bounding exceptional pairs.}
To avoid circularity before a lower bound on $Z(F)$ is known, we bound the \emph{number} of exceptional pairs on the scale $\exp(2nB(x))$.
The main difficulty stems from close pairs, whose expected count can exceed this scale exponentially even below $x_\dagger$ (see \cref{sec:close-second-moment}).

The pivotal estimate is that for every fixed $\eps>0$, there exists $b>0$ such that, uniformly for $x=m/n\in I$ and with exponentially high probability,
\begin{equation}\label{eq:ball}
    \#\left\{\sigma\in\Sol(F_m)\,\middle|\, \left|\frac1n\log K_{F_m}(\sigma)-\su(x)\right|>\eps \right\} \le \exp\bigl(n(B(x)-b)\bigr).
\end{equation}
To prove \eqref{eq:ball}, we expose a collection of disjoint local neighborhoods and apply a diluted spin interpolation to the unexposed formula, obtaining an exponential bound on the number of solutions with atypical local statistics.
Clauses with a unique true literal then identify a set of variables outside which any nearby solution can make only a small number of flips, and the entropy of the residual formula on this set is approximated by a local observable.
Combining these two ingredients yields \eqref{eq:ball}.
When $B(x)>\su(x)$, typical Hamming balls are exponentially smaller than the Bethe scale $\exp(nB(x))$; when $B(x)<\su(x)$, even a single typical ball would contradict the upper bound on $Z(F_m)$.
Moreover, $B-\su$ is strictly decreasing and changes sign on $I$, yielding a unique crossing $x_\dagger$.

\paragraph{Removing the lower cutoff.}
We apply the pair bound to the logarithm of $Z(F_i)$ floored at $nB(i/n)-gn$.
As long as its expectation stays within $gn/8$ of $nB(i/n)$, a variance estimate and the moment recursion (taking $n\to\infty$ before sending the BP depth $L\to\infty$) identify each expected increment up to $o_n(1)$, matching $B'(i/n)$.
Summing up to the first deterministic index at which the expectation could drop by $gn/8$ rules out the existence of such an index, allowing us to remove the lower cutoff simultaneously for all prefixes.
With this lower bound on $Z(F_m)$ in hand, comparing \eqref{eq:ball} against a direct planted estimate of the size of a typical Hamming ball and letting the density approach $x_\dagger$ from below gives $\su(x_\dagger)=p\log 2+o_k(p)$, which determines the large-$k$ expansion of $x_\dagger$.

Combining the count lower bound with \eqref{eq:goal} yields the exponential overlap control needed to run the recursion to depth $O(\log(n/\eps))$.
Finally, searching for finite rational certificates of the strict tree-entropy inequalities selects the algorithm's depth cutoff without requiring knowledge of $x_\dagger$.

\paragraph{Why the crossing is the condensation threshold.}
Below $x_\dagger$, close pairs have overlap at least $1-2\theta>\theta$, so the preceding bounds immediately imply $g(n,m)\to 0$.
For the converse, fix $x_\dagger<x<\alphaSAT(k)$ and suppose for contradiction that $g(n,m)\to 0$ along a sequence with $m/n\to x$.
Extending solutions across a fixed set of deleted variables transfers this hypothesis to every shifted formula distribution encountered at fixed recursion depth, and a first-moment bound then rules out nonvanishing mass at large absolute overlap.

Because the true normalizing factors need not satisfy the lower bounds used below $x_\dagger$, we weight the moment errors by products of BP normalizing factors instead.
A lower-tail bound on these products, developed in \cref{sec:barrier} to analyze the projected recursion above the crossing, lets us remove the weights after taking the large-$n$ limit at fixed depth.
The resulting moment estimates imply local convergence to the marked BP tree $\cT_x$.
However, we construct a bounded local observable whose spatial average is at most $n^{-1}\log Z(F_m)$ on every solution, yet whose tree expectation strictly exceeds $B(x)$, contradicting the free entropy upper bound.

\paragraph{Two-point correlations.}
If $\bbE\Xi(F_{\lfloor xn\rfloor})\to 0$ at some $x\in(x_\dagger,\alphaSAT(k))$, then the lower bound on $g(n,\lfloor xn\rfloor)$ forces a single Hamming ball to carry nearly all of the solution mass with probability bounded away from zero.
Because all solutions in that ball agree on a common set of more than $(1-\theta)n$ variables, a single fresh random clause eliminates the entire ball with probability bounded away from zero, causing the expected drop in $\log\max\{Z,1\}$ at density $x$ to diverge.
Since the integral of this drop over densities is bounded by $\log 2$ via telescoping, Fatou's lemma confines such densities to a Lebesgue null set.

\paragraph{Why the recursion fails above condensation.}
Even when the true moments violate the overlap bounds used below $x_\dagger$, the vectors computed by \cref{alg:moments} still satisfy the projection constraints deterministically.
These constraints allow us to compare the top levels of the recursion with free BP, showing that at any fixed density $0<x\le 1/p$ and fixed tolerance $0<\eps\le 1/2$, the truncated log-product of the fixed-cutoff recursion continues to track the Bethe prediction $B(x)$.
Whenever the true free entropy lies strictly below $B(x)$, the joint probability that the fixed-cutoff recursion returns a positive estimate without overestimating $Z(F_m)$ by an exponential factor therefore tends to zero.

\Cref{tab:recursions} summarizes the four instances of the moment recursion used across Sections~\ref{sec:bridge}--\ref{sec:condensation} and \cref{sec:rates}.
The comparisons in \cref{sec:bridge,sec:long} weight errors by true solution-count ratios $D_v$ (requiring denominator lower bounds), whereas those in \cref{sec:barrier,sec:condensation} weight errors by BP factors $D_v^*$ (which remain defined even on unsatisfiable parent formulas).
In every case, we first square the update identity and drop all parent events that depend on the deleted literal signs, then average orthogonally over those signs, and finally invoke the product structure on the child formula.

\begin{table}[htbp]
    \centering
    \small
    \setlength{\tabcolsep}{4.5pt}
    \begin{tabular}{@{}p{2.8cm}lllp{4.4cm}@{}}
        \hline
        Result & Comparison & Path weight & Denom.\ factor & Step before dropping parent test \\ \hline
        \cref{lem:single}, \cref{pr:finiteBP} & true vs.\ BP & true $D_v$ & BP product & average BP$^2$ over $T$; isolate bad layer \\
        \cref{pr:quant} & projected vs.\ true & true $D_v$ & proj.\ radius & apply \eqref{eq:proj-var} and projection excess \\
        \cref{bar:lem:compare} & projected vs.\ BP & BP $D_v^*$ & good-layer BP & isolate BP update error and bad layer \\
        \cref{eqv:lem:bp-moments} & true vs.\ BP & BP $D_v^*$ & true moment & average true $m^2$ via \eqref{eqv:eq:goodlayer} \\ \hline
    \end{tabular}
    \caption{The four moment-recursion comparisons used in the paper.}
    \label{tab:recursions}
\end{table}

\subsection{Organization}

\Cref{sec:preliminary} introduces notation and establishes the BP estimates on Poisson trees.
\Cref{sec:probe,sec:tree} prove the local statistics bound, construct the marked-tree local entropy, and establish the existence and uniqueness of the entropy crossing $x_\dagger$.
\Cref{sec:graph} derives the Hamming ball estimate (\cref{pr:ball} and \eqref{eq:ball}), the free entropy deficit above $x_\dagger$, and the hereditary overlap bound \eqref{eq:goal} below $x_\dagger$.
\Cref{sec:bridge} proves the matching free entropy limit below $x_\dagger$, completing the proof of \cref{th:structure}, and derives the large-$k$ expansion of $x_\dagger$.
\Cref{sec:long} analyzes deletion paths, the projected moment recursion, the counting algorithm and its bit complexity, and the uniform certificate search establishing \cref{pr:count-below-crossing}.
\Cref{sec:barrier} investigates the projected recursion above $\alphaBethe(k)$ and establishes the BP path-weight bounds (\cref{bar:lem:weight}) also used in the following section.
\Cref{sec:condensation} proves \cref{th:condensation} and completes the proof of \cref{th:counter}.
\Cref{sec:geometry} establishes the canonical signed-core decomposition, strong mass concentration onto finitely many clusters at fixed additive offsets above $x_*$, and the translation of \cref{th:condensation} into cluster-mass criteria.

Readers focused primarily on the condensation threshold (\cref{th:condensation}) may proceed after \cref{sec:bridge} directly to the BP path-weight estimates in \cref{sec:barrier} (Subsections~8.2--8.3) and to \cref{sec:condensation}, consulting only the without-replacement recurrence for $K_l$ at the start of the proof of \cref{lem:layers} and deferring the projected counting recursion and certificate search in \cref{sec:long}.
Conversely, readers focused on the counting algorithm below $x_\dagger$ (\cref{pr:count-below-crossing}) need only Sections~\ref{sec:preliminary}--\ref{sec:long}.

In the appendices, \cref{sec:rates} establishes finite-size convergence rates for BP and prefix counts, and \cref{sec:obstructions} collects examples illustrating conditioning caveats and unicyclic obstructions for BP.
\Cref{sec:residual} analyzes exact residual cluster counting, the cluster size spectrum, and cluster power sums.
\Cref{sec:recover} develops reductions between single-density counting and heavy-cluster recovery together with pair-correlation sensitivity.
Finally, \cref{sec:conditional} studies conditional reductions for counting above the Bethe threshold, obstructions to single-variable approaches, and open problems.

\section{Preliminaries}\label{sec:preliminary}

\subsection{Notation and the random formula}\label{sec:model}

For an integer $n\ge1$, let $[n]=\{1,\ldots,n\}$.
All logarithms are natural unless a base is specified.
Let $H_2(u)=-u\log u-(1-u)\log(1-u)$ denote the binary entropy (with $0\log0=0$), and write $(n)_j=n(n-1)\cdots(n-j+1)$ for the falling factorial.
An event holds \emph{with high probability} if its probability is $1-o_n(1)$, and \emph{with exponentially high probability} if its failure probability is at most $e^{-cn}$ for all sufficiently large $n$ and a constant $c>0$ that may depend on the other fixed parameters.
The notation $o_k(1)$ denotes a quantity tending to zero as $k\to\infty$.

A clause $f$ consists of its variable set $\partial f$ and its falsifying vector $s_f\in\{-1,+1\}^{\partial f}$.
The clauses of $F_m=(f_1,\ldots,f_m)$ are indexed, so two clauses with the same variables and signs may occur at different indices.
Whenever an ordering of the variables in a random clause is needed, we choose it uniformly and independently.
The \emph{incidence graph} is the bipartite graph on the variables and clause indices with an edge $(v,f)$ whenever $v\in\partial f$.
Two variables are adjacent if they appear together in a clause, and \emph{variable distance} is graph distance under this adjacency relation.

For a formula $G$ on a nonempty finite variable set $V$, let $\Sol(G)$ be its set of satisfying assignments, including all possible spin choices on isolated variables, and when $Z(G)>0$, write $\mu_G$ for the uniform distribution on $\Sol(G)$.
For any $S\subseteq V$, set
\[
    \chi_S(\sigma)=\prod_{v\in S}\sigma_v,\qquad m_G(S)=\bbE_{\sigma\sim\mu_G}\chi_S(\sigma),
\]
so that $m_G(\varnothing)=1$.
We abbreviate $G\del\{v\}$ by $G\del v$.
For a pair of solutions of $G$, define
\[
    R(\sigma,\tau)=\frac1{|V|}\sum_{v\in V}\sigma_v\tau_v =1-\frac{2d_H(\sigma,\tau)}{|V|},\qquad K_G(\sigma)=\#\{\tau\in\Sol(G):d_H(\sigma,\tau)\le\theta|V|\}.
\]
Thus $\cE_b(G)$ counts ordered pairs $(\sigma,\tau)\in\Sol(G)^2$ with $|R(\sigma,\tau)|>b$.
Later we also use $R$ to denote the reservoir of variables in a moment table, or the radius of a local neighborhood, where the meaning will be clear from context.

\paragraph{Satisfiability at a fixed clause count.}
We invoke the satisfiability threshold $\alphaSAT(k)$ of Ding, Sly, and Sun~\cite[Theorem~1 and (1.3)]{DSS} (together with the matching upper bound in~\cite{DSS,COP16}) for deterministic sequences $m/n\to x$.
Their model uses a Poisson number of clauses, where the $k$ variables of each clause are sampled independently with replacement.
If $x<\alphaSAT(k)$, choose $y\in(x,\alphaSAT(k))$ and sample their model at density $y$, retaining the first $m$ clauses that have $k$ distinct variables.
Since each clause contains a repeated variable with probability $O_k(1/n)$, by Poisson thinning the number of clauses with $k$ distinct variables is at least $m$ with high probability.
Conditional on having at least $m$ such clauses, the retained list has the law of $F(k,n,m)$, and discarding extra clauses preserves satisfiability.
Hence $F(k,n,m)$ is satisfiable with high probability, and the same holds after any fixed shift of $n$ and $m$.

Conversely, if $x>\alphaSAT(k)$, choose $y\in(\alphaSAT(k),x)$.
At density $y$, the number of clauses containing a repeated variable is Poisson with bounded mean, so the event that there are none has probability bounded away from zero.
Conditional on this event, the formula remains unsatisfiable with high probability and has at most $m$ clauses with high probability; moreover, given its clause count, the formula consists of independent clauses from our model.
Appending independent clauses to reach $m$ preserves unsatisfiability, so $F(k,n,m)$ is unsatisfiable with high probability.

\subsection{Belief propagation on a Poisson tree}\label{sec:bethe}

Consider a random tree rooted at a (possibly specified) variable $o$, in which every variable independently has $\Poi(kx)$ child clauses, every clause has $k-1$ child variables, and all literal signs are independent and uniform.
Suppose that the probability of spin $+1$ at each child variable in the absence of its parent clause has a law $\mu$ that is symmetric about $1/2$.
By symmetry, the probability of falsifying the incoming literal also has law $\mu$.
For independent random variables $Q_1,\ldots,Q_k\sim\mu$, write
\[
    S=\prod_{j=1}^{k-1}Q_j,\qquad P=\prod_{j=1}^{k}Q_j,\qquad \ell(\mu)=\bbE\log(1-P).
\]
For each child clause $f$ of the root, take an independent copy $S_f$ of $S$.
Indexing the root spins $-1,+1$ by $b=0,1$, respectively, define
\[
    W_b\defeq\prod_{f:\,s_{fo}=2b-1}(1-S_f),\qquad \BP_x(\mu)\defeq\Law\left(\frac{W_1}{W_0+W_1}\right).
\]
Indeed, a child clause whose root literal is false is satisfied with probability $1-S_f$, whereas a child clause whose root literal is true contributes a factor of $1$.

\begin{definition}[Free-boundary Bethe prediction]\label{def:bethe}
    Set $\mu_{x,0}=\delta_{1/2}$ and $\mu_{x,t+1}=\BP_x(\mu_{x,t})$ for $t\ge 0$.
    Define
    \[
        B(x,\mu)=\bbE\log(W_0+W_1)-(k-1)x\ell(\mu),\qquad B(x)=\liminf_{t\to\infty}B(x,\mu_{x,t}).
    \]
\end{definition}

The clause normalization is $1-P$, while the incidence normalization is $1-QS$ with $Q\sim\mu$ independent of $S$.
Since these have the same distribution, the clause and incidence contributions to the Bethe functional combine to $(x-kx)\ell(\mu)=-(k-1)x\ell(\mu)$, with all three terms evaluated at the same input law.
For background on belief propagation and Bethe free energy on sparse random factor graphs, see~\cite{MM09,DM10}; for related analyses of random $k$-SAT at positive temperature, see~\cite{Tal01,CMR}.
The next lemma establishes the required tree estimates directly for hard constraints.

\begin{lemma}\label{lem:tree-input}
    There exists a universal constant $C>0$ such that for every sufficiently large $k$ and every $0\le x\le 1/p$, the iterates $\mu_{x,t}$ converge weakly (in fact, their log odds converge in $2$-Wasserstein distance, and in $L^2$ and almost surely on a common infinite Poisson tree) to a fixed point $\mu_x$ of $\BP_x$, and the $\liminf$ in \cref{def:bethe} is a limit.
    Let $Q\sim\mu_x$, $\ell_x=\ell(\mu_x)$, and $A_x=\bbE\log(W_0+W_1)$ at this fixed point.
    Uniformly over $x\in[0,1/p]$,
    \begin{equation}\label{eq:tree}
    \begin{aligned}
        &0<Q<1\ \text{a.s.},\qquad \bbE(1-Q)^{-1}\le3,\qquad \bbE Q^2\le 1/4+k^2p,\\
        &B(x)=A_x-(k-1)x\ell_x,\qquad B'(x)=\ell_x\le\log(1-p)\le-p,\\
        &0\le f_{\ann}(x)-B(x)\le Ck^3p^2,\qquad f_{\ann}(x)=\log2+x\log(1-p),
    \end{aligned}
    \end{equation}
    where the derivatives at the endpoints are one-sided.
    Moreover, for all $0\le x\le 2/p$, the fixed point $\mu_x$ exists and the first line of \eqref{eq:tree} holds both at every finite depth $t\ge 0$ and at $\mu_x$.
\end{lemma}

\begin{proof}
    The density $x$ enters $B(x)$ through the root degree distribution, the coefficient of $\ell(\mu_x)$, and the input law $\mu_x$.
    The key to proving $B'(x)=\ell_x$ is that the first-order effects of perturbing the input law cancel between the two terms of $B(x,\mu)$.
    We first control the BP iterates and their regularity in $x$, and then exploit this cancellation to differentiate with the input law held fixed.

    \paragraph{Moment bounds.}
    Write $d=kx$, $M=1/4+k^2p$, and $h(s)=-\log(1-s)$.
    For the moment and contraction bounds, allow $0\le x\le 2/p$.
    Suppose the input law is symmetric about $1/2$ and satisfies the first line of \eqref{eq:tree}, as does $\delta_{1/2}$.
    Applying the Cauchy--Schwarz inequality to $h(s)=\int_0^s(1-t)^{-1}\,\satdiff t$ yields $h(s)^2\le s^2/(1-s)$.
    Since $S\le Q_1$, independence gives
    \[
        \bbE h(S)^2\le\bbE\frac{S^2}{1-S}\le\bbE\frac{1}{1-Q_1}\prod_{j=2}^{k-1}\bbE Q_j^2\le 3M^{k-2}=O(p^2),
    \]
    because $M^{k-2}=16p^2(1+4k^2p)^{k-2}$ and $k^3p=o_k(1)$.

    By Poisson thinning, the two root signs split the child clauses into independent groups of sizes $D_0,D_1\sim\Poi(d/2)$.
    Hence $W_0$ and $W_1$ are independent, identically distributed, and strictly positive, so $Q'=W_1/(W_0+W_1)$ lies in $(0,1)$ almost surely and has a symmetric law.
    Using the Poisson generating function,
    \[
        \bbE W_1=\exp\!\left(-\frac d2\bbE S\right),\qquad \bbE W_0^{-1}=\exp\!\left(\frac d2\bbE\frac S{1-S}\right).
    \]
    The terms linear in $S$ cancel in the product, leaving
    \[
        \bbE(1-Q')^{-1}=1+\bbE W_1\,\bbE W_0^{-1}=1+\exp\!\left(\frac d2\bbE\frac{S^2}{1-S}\right)=2+O(kp).
    \]
    For $0<z<1$, the identity $z(1-z)=1/4-(z-1/2)^2$ implies $1/(z(1-z))\ge 4+16(z-1/2)^2$.
    By symmetry, $4+16\Var(Q')\le\bbE\bigl[1/(Q'(1-Q'))\bigr]=2\bbE(1-Q')^{-1}$.
    Hence $\bbE(1-Q')^{-1}\le3$ and $\bbE(Q')^2=1/4+\Var(Q')=1/4+O(kp)\le M$ for sufficiently large $k$, closing the induction over depth.

    \paragraph{Contraction in the log odds.}
    Write $q(w)=(1+e^{-w})^{-1}$, so that a child with log odds $w$ takes spin $s\in\{-1,+1\}$ with probability $q(sw)$.
    For $D\sim\Poi(d)$ child clauses, the output log odds are
    \[
        X'=\log(W_1/W_0)=\sum_{f=1}^D\eta_f h(S_f),\qquad \eta_f=-s_{fo}.
    \]
    Couple two BP updates using the same tree and literal signs, with independent copies of a coupling $(X,Y)$ of the two input log-odds laws at the children, assuming both input probability laws are symmetric and satisfy the first line of \eqref{eq:tree}.
    We claim that for $u\in\{3/2,2\}$,
    \begin{equation}\label{eq:tree-contract}
        \bbE|X'-Y'|^u\le c_u(x)\bbE|X-Y|^u,\qquad c_u(x)=d(k-1)^u M^{u(k-2)/2}.
    \end{equation}

    To prove \eqref{eq:tree-contract}, condition first on everything except the independent fair root signs $\eta_f$.
    For the clause differences $a_f=h(S_f)-h(\widetilde S_f)$, since $u/2\in(0,1]$,
    \[
        \bbE_\eta\left|\sum_f\eta_f a_f\right|^u\le\left(\bbE_\eta\left|\sum_f\eta_f a_f\right|^2\right)^{u/2}=\left(\sum_f a_f^2\right)^{u/2}\le\sum_f|a_f|^u.
    \]
    Within a single clause, replace the $k-1$ child inputs one at a time.
    If $A$ denotes the product of the other $k-2$ falsification probabilities, then
    \[
        \left|\frac{\partial}{\partial w}h(Aq(sw))\right|=\frac{Aq(sw)(1-q(sw))}{1-Aq(sw)}\le A.
    \]
    At each replacement, $A$ is independent of the pair being changed, and $\bbE A^u\le(\bbE A^2)^{u/2}\le M^{u(k-2)/2}$.
    Each single-child replacement therefore has $u$-th absolute moment at most $M^{u(k-2)/2}\bbE|X-Y|^u$.
    Applying Minkowski's inequality across the $k-1$ children incurs a factor $(k-1)^u$, and taking expectations over $D$ gives \eqref{eq:tree-contract}.

    Since $c_u(x)=O(k^{u+1}p^{u-1})$ uniformly on $[0,2/p]$, for sufficiently large $k$ both $c_{3/2}(x)$ and $c_2(x)$ are at most $1/2$, and $c_2(x)\le e^{-k/2}$.
    Compute the free-boundary log odds $X_t$ for all depths $t\ge 0$ on a common infinite Poisson tree, starting from $X_0=0$.
    The first update satisfies $\bbE X_1^2=d\,h(2^{-(k-1)})^2$ by independence of the root signs.
    Applying \eqref{eq:tree-contract} to consecutive depths yields
    \[
        \|X_{t+1}-X_t\|_2\le e^{-kt/4}\|X_1\|_2,
    \]
    so the differences are summable in $L^2$ and absolutely summable almost surely.
    In particular, $X_t$ converges in $L^2$ and almost surely to a finite limit $X_\infty$ satisfying $\bbE|X_t-X_\infty|^2\le C_k e^{-kt/2}$.
    Passing to the limit in the recursion over the finitely many independent child subtrees shows that $\mu_x=\Law(q(X_\infty))$ is a fixed point of $\BP_x$, and Fatou's lemma transfers the first line of \eqref{eq:tree} to $\mu_x$.
    Finally, $|\log(1-P)|\le h(S)$ and $|\log(W_0+W_1)-\log 2|\le\sum_{f=1}^D h(S_f)$; since $\bbE h(S)^2$ and $\bbE D^2$ are uniformly bounded in $t$, both log normalizations are uniformly integrable in $t$, whence they converge in mean and $B(x)=B(x,\mu_x)$.

    \paragraph{Dependence on the density.}
    Let $\Wass_u(\mu,\nu)$ denote the $u$-Wasserstein distance between the corresponding log-odds laws.
    For $0\le x<y\le1/p$, couple the fixed-point updates at $x$ and $y$ using $\Poi(kx)$ common clauses and an independent $\Poi(k(y-x))$ extra clauses at density $y$, with an optimal coupling of the input log odds on each common child.
    Applying the signed-sum bound to the common and extra clauses together gives
    \[
        \Wass_u(\mu_x,\mu_y)^u\le c_u(x)\Wass_u(\mu_x,\mu_y)^u+k(y-x)\bbE_{\mu_y}h(S)^u,
    \]
    where the last expectation uses independent inputs of law $\mu_y$.
    Taking $u=3/2$ and using $c_{3/2}(x)\le1/2$ yields
    \begin{equation}\label{eq:bp-continuity}
        \Wass_1(\mu_x,\mu_y)\le\Wass_{3/2}(\mu_x,\mu_y)\le C_k|x-y|^{2/3}.
    \end{equation}
    The choice $u=3/2$ ensures that $\Wass_1(\mu_x,\mu_y)^2=o(|x-y|)$, which is used next.

    \paragraph{Stationarity of the Bethe functional.}
    Fix $x,y\in[0,1/p]$ and set $w=\Wass_1(\mu_x,\mu_y)$.
    We show that at fixed density $x$, replacing $\mu_x$ by $\mu_y$ changes $B(x,\cdot)$ by only $O_k(w^2)$, by isolating the effect of changing each input separately while holding the others at law $\mu_x$.

    Consider first either log normalization $H=\log(1-P)$ or $H=\log(W_0+W_1)$, conditioning in the latter case on the root degree $D$ and the root signs.
    Let $z_1,\ldots,z_b$ denote the log odds of the $b$ input falsification probabilities, so $b=k$ for a clause and $b=(k-1)D$ for the root star.
    In both cases,
    \[
        H(z)=\log\sum_{\omega\in\Omega}\exp\!\left(\sum_{i=1}^b\omega_i z_i\right)-\sum_{i=1}^b\log(1+e^{z_i}),
    \]
    where $\Omega$ consists of the satisfying assignments of the clause or star (including both root spins with unit weight for the star), and $\omega_i\in\{0,1\}$ indicates that input $i$ falsifies its literal.
    Under the tilted probability measure proportional to the exponential weights, $\partial_i H=\bbE\omega_i-q(z_i)$ and $\partial_i\partial_j H=\Cov(\omega_i,\omega_j)$ for $i\ne j$.
    Consequently, $|\partial_i H|\le1$ and $|\partial_i\partial_j H|\le1/4$.

    For each input $i$, take an independent optimal coupling $(X_i,Y_i)$ of the log odds under $\mu_x$ and $\mu_y$, so $\bbE|X_i-Y_i|=w$.
    Write $X^{(i)}$ for $X$ with only coordinate $i$ replaced by $Y_i$.
    Replacing the coordinates sequentially gives
    \[
        \left|\bbE(H(Y)-H(X))-\sum_{i=1}^b\bbE(H(X^{(i)})-H(X))\right|\le\frac14\binom b2 w^2.
    \]
    Indeed, changing an earlier coordinate $j<i$ alters the increment at coordinate $i$ by the integral of $\partial_i\partial_j H$ over the rectangle with opposite corners $(X_i,X_j)$ and $(Y_i,Y_j)$, whose modulus is at most $|Y_i-X_i||Y_j-X_j|/4$; independence and summation yield the bound.

    For a single clause, the expected change at any one input is
    \[
        \delta=\bbE\bigl(\log(1-q(Y_1)S)-\log(1-q(X_1)S)\bigr),
    \]
    where $S$ is the product of $k-1$ independent inputs from $\mu_x$, independent of $(X_1,Y_1)$, whence $\ell_y-\ell_x=k\delta+O_k(w^2)$.

    For the root star, mark the clause containing the input being changed and temporarily remove it.
    Let $r$ be the probability under the remaining root weights that the root falsifies its literal in the marked clause.
    If the marked input has falsification probability $a$, restoring the clause multiplies the root normalization by
    \[
        1-ra\prod_{j=1}^{k-2}Q_j.
    \]
    Given $D=j\ge1$, there are $j$ choices of the marked clause and $j-1$ remaining clauses at the root.
    Since $j\Prb(D=j)=kx\Prb(D=j-1)$, averaging the sum over marked clauses amounts to attaching one fresh clause to a $\Poi(kx)$ star and multiplying by $kx$.
    In this experiment, $r$ has law $\BP_x(\mu_x)=\mu_x$ by symmetry and is independent of the restored inputs; thus $r\prod_{j=1}^{k-2}Q_j$ has the law of $S$, so the expected change at each input is again $\delta$.

    Write $A(x,\mu)$ for the expected root log normalization at density $x$ with input law $\mu$.
    Each marked clause has $k-1$ inputs, and the pairwise error averages to $O_k(w^2)$ since $\bbE b^2=O_k(1)$.
    The first-order terms therefore cancel in
    \[
        \begin{aligned}
            B(x,\mu_y)-B(x,\mu_x)&= A(x,\mu_y)-A(x,\mu_x)-(k-1)x(\ell_y-\ell_x)\\
            &= kx(k-1)\delta-(k-1)x\,k\delta+O_k(w^2)=O_k(w^2).
        \end{aligned}
    \]

    \paragraph{Differentiation in the density.}
    Changing first the density from $x$ to $y$ and then the input law at density $y$, stationarity at $y$ together with \eqref{eq:bp-continuity} gives
    \[
        \begin{aligned}
            B(y)-B(x)&=\bigl(B(y,\mu_x)-B(x,\mu_x)\bigr)+\bigl(B(y,\mu_y)-B(y,\mu_x)\bigr)\\
            &=B(y,\mu_x)-B(x,\mu_x)+O_k(|y-x|^{4/3}).
        \end{aligned}
    \]
    It remains to vary the density with the input law held fixed at $\mu_x$.
    Let $g(j)$ denote the expected root log normalization with exactly $j$ clauses and input law $\mu_x$.
    Since $|g(j)|\le\log2+j\bbE h(S)$, termwise differentiation of the Poisson series gives
    \[
        \left.\frac{\partial}{\partial z}A(z,\mu_x)\right|_{z=x}=k\bbE(g(D+1)-g(D)),\qquad D\sim\Poi(kx).
    \]
    Adding one independent clause changes the log normalization by $\log(1-rS)$, where the old root falsification probability $r$ has law $\mu_x$ and is independent of $S$, so the expected increment equals $\ell_x$.
    Hence $B'(x)=k\ell_x-(k-1)\ell_x=\ell_x$, with one-sided derivatives at the endpoints.
    Moreover, $|\partial_i H|\le1$ for a clause gives $|\ell_y-\ell_x|\le k w$, so $B'$ is continuous.

    \paragraph{Comparison with the annealed bound.}
    By symmetry, $\bbE P=p$, so Jensen's inequality gives $\ell_x\le\log(1-p)\le-p$.
    To bound the gap, the second-moment estimate gives
    \[
        \bbE P^2=(\bbE Q^2)^k=p^2(1+O(k^3p)),\qquad \Var(P)=O(k^3p^3).
    \]
    Symmetry about $1/2$ also implies $\bbE Q^3=1/8+(3/2)\Var(Q)=1/8+O(k^2p)$, and separating one factor yields
    \[
        \bbE\frac{P^3}{1-P}\le 3(\bbE Q^3)^{k-1}=O(p^3).
    \]
    Applying $0\le h(s)-s-s^2/2\le s^3/(1-s)$ to $P$ and $p$ gives
    \[
        0\le\log(1-p)-\ell_x\le\tfrac12\Var(P)+O(p^3)=O(k^3p^3).
    \]
    Since $B(0)=\log 2$, integrating over $[0,x]$ with $x\le1/p$ yields $0\le f_{\ann}(x)-B(x)\le Ck^3p^2$.
\end{proof}

\subsection{Marked neighborhoods}\label{sec:marked}

A \emph{marked neighborhood} of radius $R\ge 1$ records the root $o$ and its spin together with all clauses incident to variables at variable distance strictly less than $R$ from the root, along with all of their variables, literal signs, and spins.
On the Poisson tree, assign to the variables at distance $R$ independent exterior probabilities of spin $+1$ drawn from $\mu_x$, and give all interior variables counting measure.
Conditional on the tree, literal signs, and exterior probabilities, draw a spin configuration from the resulting normalized satisfying weight.
Denote the law of this marked neighborhood by $\cT_x$, and write $\cT_x\phi$ for the expectation of a bounded, relabeling-invariant rooted observable $\phi$.

To verify that these laws are consistent across radii, sum out the last generation: each frontier variable of the smaller ball receives the BP message from its own descendant tree, and by the fixed-point identity these messages are independent with law $\mu_x$, while their normalizations cancel in the conditional spin distribution.
By Kolmogorov's extension theorem, this projective consistency uniquely extends $\cT_x$ to the infinite marked Poisson tree.
Note that in this construction the exterior probabilities are sampled before normalizing the spin distribution; reweighting the exterior trees by their numbers of solutions would define a different experiment.

For the coupled depth truncations in \cref{sec:tree}, we realize the signed tree, all cavity BP log odds, and the spin configuration on a common probability space as follows.
Write $q(w)=(1+e^{-w})^{-1}$ and let $\nu_x=\Law\bigl(\log(Q/(1-Q))\bigr)$ for $Q\sim\mu_x$ denote the symmetric law of the cavity log odds of spin $+1$.
Sample the entire signed Galton--Watson tree $T$ without conditioning on survival.
For each potential variable vertex $v$, on the event that $v$ exists in $T$, \cref{lem:tree-input} ensures that the depth-$t$ free-boundary BP log odds of spin $+1$ on its descendant cavity tree $T_v$ converge almost surely as $t\to\infty$ to a finite limit $X_v^+$ whose law conditional on existence is $\nu_x$.
Because the potential variable vertices form a countable set, on a single full-probability event all limits $X_v^+$ exist simultaneously and satisfy the BP recursion at every variable vertex of $T$.
Conditional on $T$, placing the boundary probabilities $q(X_v^+)$ at distance $R$ yields conditional spin distributions on the radius-$R$ balls that are projectively consistent across $R\ge 1$ by the pointwise BP recursion, and hence determine a unique probability measure on spin configurations on $T$, from which we draw one spin configuration $\sigma$.
Averaging out the unexposed exterior subtrees recovers the exact radius-$R$ marked neighborhood law $\cT_x$ above, since the exterior subtrees at distance $R$ are independent with limiting cavity messages distributed as $\mu_x$.
With respect to $\sigma$, set $X_v=\sigma_v X_v^+$ at every variable vertex $v$ of $T$; in particular, for the root of a separately sampled cavity tree, the aligned field $X$ follows the tilted law $m_x$ in \eqref{eq:align} below (rather than the symmetric law $\nu_x$).

\section{Local Statistics of Satisfying Assignments}\label{sec:probe}

This section bounds the number of satisfying assignments whose local statistics deviate from the prediction of the marked tree.
For a function $\phi$ of a rooted marked neighborhood, let $\phi_v(F,\sigma)$ denote its value at variable $v$ of $F$ under the assignment $\sigma$, following the boundary convention of \cref{sec:marked}.

\begin{proposition}\label{pr:local}
    Fix a sufficiently large $k$, an integer $R\ge 1$, and a constant $\eps>0$.
    Let $\phi$ be a relabeling-invariant function of the signed and marked neighborhood of radius $R$ with $|\phi|\le 1$.
    There exist constants $b,c>0$ depending only on $k,R,\eps$ such that, for all sufficiently large $n$ and uniformly for $x=m/n\in I$, with probability at least $1-e^{-cn}$,
    \begin{align}
        Z(F_m)&\le e^{n(B(x)+\eps)},\label{eq:upper}\\
        \#\bigg\{\sigma\in\Sol(F_m): \bigg|\frac1n\sum_{v=1}^n\phi_v(F_m,\sigma)-\cT_x\phi\bigg|>\eps\bigg\} &\le e^{n(B(x)-b)}.\label{eq:rigid}
    \end{align}
    Moreover, \eqref{eq:upper} holds uniformly for all $0\le x\le x_+$.
\end{proposition}

The main difficulty in proving \eqref{eq:rigid} is that no lower bound on $Z(F_m)$ is available at this stage.
To bypass this obstacle, we independently mark each variable with a small probability and expose the neighborhoods of the marked variables, called \emph{probes}.
Among the exposed neighborhoods, we retain a collection of disjoint trees and tilt the weight of each assignment according to $\phi$ on the retained trees.
An interpolation argument bounds the resulting tilted partition function from above, with first-order term matching the tree prediction in \eqref{eq:rigid}.

\subsection{An interpolation inequality}

The following inequality is a form of the diluted spin interpolation of Franz and Leone~\cite{FL} and Panchenko and Talagrand~\cite{PT}.
Consider $N$ bulk variables together with an arbitrary finite set of additional variables, and let $H$ be a fixed nonnegative function of all variables with positive total mass.
In both models below, $H$ contributes a factor to the weight of every assignment.
Fix $0<u<1$ and a reference distribution $\mu_x$ as in \cref{sec:bethe}.
Consider the following two random models:
\begin{itemize}
    \item In the first model, sample $\Poi(Nz)$ independent random clauses on the bulk variables, where each clause $a$ contributes a factor $1-u\ii_{\{a\text{ is violated}\}}$.
    \item In the second model, sample independently $\Poi(kz)$ unary constraints at each bulk variable, where each constraint selects a uniform spin and assigns it weight $1-uS$ and the opposite spin weight $1$, with $S$ the product of $k-1$ independent samples from $\mu_x$ drawn afresh for each constraint.
\end{itemize}
Let $\Zbulk_H$ and $\Zfields_H$ be the respective partition functions, and set $L_u=\bbE\log(1-uP)$, where $P$ is the product of $k$ independent samples from $\mu_x$.

\begin{lemma}\label{lem:probe-interpolation}
    Fix any $z_0>0$.
    For $N\ge k$ and $0\le z\le z_0$,
    \begin{equation}\label{eq:int}
        \bbE\log \Zbulk_H \le \bbE\log \Zfields_H-(k-1)Nz L_u+O_{k,z_0,u}(1),
    \end{equation}
    where the implicit constant is uniform over $z\in[0,z_0]$, all $H$, and all reference laws $\mu_x$.
    Moreover, for any fixed $\delta>0$ and all sufficiently large $N$, the probability that $|\log \Zbulk_H-\bbE\log\Zbulk_H|>\delta N$ is exponentially small in $N$, uniformly over $z\in[0,z_0]$, all $H$, and all reference laws $\mu_x$.
\end{lemma}
\begin{proof}
    The case $z=0$ is immediate.
    For $s\in[0,1]$, sample independent Poisson numbers of clauses and unary constraints with means $sNz$ and $(1-s)kNz$, respectively, assigning each unary constraint to a uniformly random bulk variable, and let $\Phi(s)$ denote the expected log partition function.
    Given the instance, draw $l$ independent assignments $\sigma^1,\ldots,\sigma^l$ from the normalized measure and define
    \[
        r_l=\frac1{2N}\sum_{v=1}^N \ii_{\{\sigma^1_v=\cdots=\sigma^l_v\}}, \qquad m_l=\bbE Q^l\quad (Q\sim\mu_x).
    \]
    Write $\langle\cdot\rangle$ for expectation over these assignments.
    Conditional on the assignments, a fresh uniform literal is false in all $l$ of them with probability $r_l$.
    Thus a fresh clause is violated in all $l$ assignments with probability $r_l^k+O(k^2/N)$, since sampling variables with replacement gives $r_l^k$ and the probability of choosing a repeated variable is at most $\binom{k}{2}/N$.

    Adding a clause changes the log partition function by $\log\bigl(1-u\langle\ii_{\{a\text{ is violated}\}}\rangle\bigr)$.
    Expanding this logarithm and the analogous term for a unary constraint, Poisson differentiation gives
    \begin{align*}
        \frac{\Phi'(s)}{Nz} &=-\sum_{l\ge1}\frac{u^l}{l} \bbE\langle r_l^k-k r_l m_l^{k-1}\rangle +O_k\!\left(\frac{|\log(1-u)|}{N}\right)\\
        &\le (k-1)\sum_{l\ge1}\frac{u^l}{l}m_l^k +O_k\!\left(\frac{|\log(1-u)|}{N}\right) =-(k-1)L_u+O_k\!\left(\frac{|\log(1-u)|}{N}\right),
    \end{align*}
    where the inequality follows from the convexity of $r\mapsto r^k$ on $[0,\infty)$, and all series converge absolutely since $u<1$.
    Integrating over $s\in[0,1]$ yields \eqref{eq:int} uniformly over $z\in[0,z_0]$.

    For concentration, note that adding, deleting, or replacing one clause changes $\log\Zbulk_H$ by at most $|\log(1-u)|$, since the partition function is multiplied by a factor in $[1-u,1]$ upon inserting a clause.
    Conditional on the number of clauses, the bounded-differences inequality therefore applies.
    Coupling two clause lists of distinct lengths as prefixes of the same list shows that the conditional expectation is $|\log(1-u)|$-Lipschitz in the length, so its value at $\lfloor Nz\rfloor$ differs from the unconditional expectation by $O_{k,z_0,u}(\sqrt N+1)$.
    Restricting the clause count to a sufficiently small linear neighborhood of $Nz$ via the Poisson tail bound completes the proof uniformly over $z\in[0,z_0]$ and $H$.
\end{proof}

\paragraph{The contribution of the unexposed variables.}
Consider first a Poisson number of clauses with mean $xn$.
Testing a variable reveals all clauses incident to it.
Suppose an exploration tests $I_0$ distinct variables, deciding which variable to test next and when to stop using only the revealed information and independent randomness.
Conditional on this history, the unexposed clauses form a Poisson formula on the remaining $N=n-I_0$ variables with effective density $z$ satisfying
\[
    Nz=xn\frac{(N)_k}{(n)_k}.
\]
Indeed, the multiplicities of distinct signed clauses are independent Poisson random variables; each test reveals the multiplicities of the remaining clauses containing the tested variable while leaving all others independent.
In particular, the history reveals neither the total number of clauses nor any ordering of the unexposed clauses.

Let $A_u(z)$ denote the expected log normalizer at a single variable in the second model, with reference law $\mu_x$ held fixed.
At $u=1$,
\[
    A_1(x)=A_x,\qquad A_1'(x)=k\ell_x,\qquad |A_1''(z)|\le 3k^2.
\]
Indeed, adding one unary constraint changes the log normalizer by $\log(1-rS)$, where $r\in(0,1)$ is the current marginal probability of the penalized spin.
At $z=x$, the fixed-point identity ensures that $r$ has law $\mu_x$ and is independent of $S$, giving $A_1'(x)=k\ell_x$.
Moreover, for any fixed number of existing constraints, $0\ge \log(1-rS)\ge \log(1-S)\ge -(1-Q_1)^{-1}$, whose expectation lies in $[-3,0]$ by \eqref{eq:tree}.
Since the difference of two consecutive expected increments therefore lies in $[-3,3]$, differentiating the Poisson series twice gives $|A_1''(z)|\le 3k^2$.

Write $v=I_0/n\le 1/2$.
Substituting $z=x-(k-1)xv+O_k(v^2+1/n)$ into the first-order Taylor expansion around $x$ yields
\begin{equation}\label{eq:account}
    N\bigl(A_1(z)-(k-1)z\ell_x\bigr) =nB(x)-I_0 A_x+O_k(nv^2+1),
\end{equation}
where the coefficient of $I_0$ is $-B(x)-(k-1)x\ell_x=-A_x$.
Replacing $A_1(z)$ and $\ell_x$ by $A_u(z)$ and $L_u$ incurs an additional error of $O_k((1-u)n)$, because the change in log weight is at most $(1-u)S/(1-S)$ for each unary constraint and $(1-u)P/(1-P)$ for the clause term, both of which have bounded expectation by \eqref{eq:tree}.

Taking $I_0=0$ and $H\equiv 1$ in \cref{lem:probe-interpolation} already proves \eqref{eq:upper} in the Poisson model: since the softened partition function upper-bounds $Z(F)$, it suffices to choose $u$ sufficiently close to $1$ before applying concentration.

\subsection{Exposing the neighborhoods of the probes}

Independently designate each variable as a probe with probability $t$.
For each probe, explore its neighborhood in breadth-first order to variable distance $R$, testing all variables at distance strictly less than $R$.
Stop the exploration as soon as the degree of a tested variable exceeds $D$ or a collision occurs (revisiting the same parent clause in the incident list of a child is permitted, whereas encountering any other clause that contains a variable, other than the currently tested variable, already in the probe's recorded set---updating the recorded set as each clause is processed---triggers a collision).
Record the probe itself together with all variables appearing in the exposed clause lists, including the entire last list even if its degree exceeds $D$.
Explore each probe as if it were the only one, reusing previously revealed incident lists whenever encountered.

Retain a probe if its exploration finishes without stopping and its recorded variable set is disjoint from that of every other probe, including stopped ones.
Let $\mathcal J$ be the set of retained probes, $T_j$ the signed tree rooted at $j\in\mathcal J$, and $i(T)$ the number of interior variables of a tree $T$.
All boundary variables of the retained trees are distinct and untested.
Since each exploration tests at most $C_D=(2+kD)^{2R+3}$ variables,
\[
    0\le I_0-\sum_{j\in\mathcal J}i(T_j) \le C_D\cdot\#\{\text{discarded probes}\},
\]
and the retention decisions are completely determined by the exploration history.

For a fixed signed tree $T$, assign independent boundary probabilities of spin $+1$ with law $\mu_x$ and counting measure in its interior.
Let $a(T)$ be the expected log partition function of $T$, and let $f(T)$ be the expected value of $\phi$ under the resulting normalized satisfying weight.
For a random signed Poisson tree $T$ of depth $R$,
\begin{equation}\label{eq:balance}
    \bbE\bigl(a(T)-i(T)A_x\bigr)=0,\qquad \bbE f(T)=\cT_x\phi.
\end{equation}
To verify the first identity, eliminate the variables from the boundary toward the root: the log partition function equals the sum of the log normalizers over all interior variables, and conditional on reaching any interior variable, its descendant tree has the original offspring law with expected log normalizer $A_x$.
The sum is integrable because the expected tree size is finite.
In fact, $|a(T)|\le 3|T|$, where $|T|$ is the number of variables in $T$: dropping all clauses gives $a(T)\le |T|\log 2$, while keeping a single satisfying assignment (every finite $k$-SAT tree with $k\ge 2$ is satisfiable) and applying \eqref{eq:tree} to each boundary weight gives the lower bound.

\begin{lemma}\label{lem:probe-history}
    In the Poisson model of mean $xn$, for every $\eta>0$, if $D$ is sufficiently large and then $t>0$ is sufficiently small, the following inequalities hold simultaneously with exponentially high probability over the formula and probes, uniformly for $x\in I$ and all sufficiently large $n$:
    \begin{align}
        \#\{\text{probes}\}&\le 2tn,\qquad C_D\cdot\#\{\text{discarded probes}\}\le\eta tn,\nonumber\\
        \bigg|\sum_{j\in\mathcal J}\bigl(a(T_j)-i(T_j)A_x\bigr)\bigg|&\le\eta tn,\qquad \bigg|\sum_{j\in\mathcal J}f(T_j)-tn\,\cT_x\phi\bigg|\le\eta tn. \label{eq:history}
    \end{align}
\end{lemma}
\begin{proof}
    Call a probe \emph{clean} if its radius-$(2R+1)$ neighborhood is a tree, every variable within distance $2R$ has degree at most $D$, and no other probe lies within distance $2R$.
    Every clean probe is retained, because every probe records only variables within distance $R$ of itself.

    Consider first the limiting Poisson tree conditional on the root being a probe.
    Summing over the first $2R+1$ generations shows that the probability of exceeding the degree cutoff $D$ decays faster than any inverse polynomial in $D$, while the probability of finding another probe within distance $2R$ is $O_{k,R}(t)$.
    Thus the probability $q_D$ of failing cleanliness can be made smaller than any prescribed multiple of any inverse polynomial in $D$ by choosing $D$ large and then $t$ small.
    Moreover, the second moment of the depth-$R$ tree size is uniformly bounded on $I$, so Cauchy--Schwarz implies that restricting the expectations in \eqref{eq:balance} to clean probes introduces an error of $O_{k,R}(\sqrt{q_D})$.

    For each fixed clean radius-$(2R+1)$ signed tree type, its count concentrates on every fixed linear scale.
    Inserting or deleting one clause can alter a clean probe's type only if some endpoint of that clause lies within distance $2R$ of the probe in the instance where it is clean: following the exploration up to the first changed incidence shows that every variable on the common path to this endpoint, including the endpoint itself, has degree at most $D$ in the clean instance.
    Tracing such paths backwards from the endpoints of the clause bounds the number of affected probes by $O_{k,R,D}(1)$, and flipping one probe bit obeys the same bound.
    Conditional on the total clause count, the bounded-differences inequality therefore applies, since replacing a clause is equivalent to a deletion followed by an insertion.

    Next, for a fixed clause count $m$, the expected count of each clean type divided by $n$ converges uniformly for $m/n$ in any compact neighborhood of $I$ in $(0,2/p)$ (say $[x_-/2,2x_+]$) to its limiting tree probability: up to the degree cutoff, the number of tested variables is bounded, each new degree among unexposed clauses avoiding previously tested variables is binomial with mean $k(m/n)+O_{k,R,D}(1/n)$, and the collision probability is $O_{k,R,D}(1/n)$.
    For a Poisson clause count, restricting the realized density to a small neighborhood of $x$ (in particular inside $[x_-/2,2x_+]$) via the Poisson tail bound both yields the same uniform convergence of expectations by continuity of the finitely many type probabilities and transfers the conditional bounded-differences concentration above to unconditional exponentially high probability.

    Finally, the total number of probes concentrates by the Chernoff bound, and the number of nonclean probes is the difference between the total probe count and the sum of the clean type counts.
    On retained trees, all summands in \eqref{eq:history} are polynomially bounded in $D$.
    Choosing $D$ large and then $t$ small ensures that replacing clean probes by all retained probes changes either sum by at most $\eta tn/2$.
    Combining these estimates with \eqref{eq:balance} yields \eqref{eq:history}.
\end{proof}

Crucially, cleanliness is used only inside the proof of \cref{lem:probe-history}.
We apply \cref{lem:probe-interpolation} conditional solely on the recorded exploration history; conditioning on cleanliness would constrain degrees of untested boundary variables and distort the law of the unexposed clauses.

\subsection{The weighted count on the retained trees}

\begin{proof}[Proof of \cref{pr:local}]
    Having already noted \eqref{eq:upper} in the Poisson model, we now establish \eqref{eq:rigid}.
    Fix an exploration history satisfying \eqref{eq:history}, discard all exposed clauses outside the retained trees, and define
    \[
        H(\sigma)= \bigg(\prod_{j\in\mathcal J}\ii_{\{\sigma\text{ satisfies }T_j\}}\bigg) \exp\!\bigg(\lambda\sum_{j\in\mathcal J}\phi_j(F,\sigma)\bigg), \qquad 0<\lambda\le 1.
    \]
    Each $\phi_j$ is determined by $T_j$ and its spins, so every satisfying assignment of $F$ contributes to this weighted count with its exact values of $\phi_j$.
    Because the retained trees are disjoint and every finite $k$-SAT tree is satisfiable, $H$ has positive total mass.

    On the field side of \eqref{eq:int}, factor out the $N$ individual unary-field normalizers first.
    Each tested variable outside the retained trees contributes a factor of $2$, while the remaining partition function factors over the retained trees endowed with independent normalized boundary fields.
    We claim that for each retained tree $T$, its expected log contribution is at most
    \begin{equation}\label{eq:tilt}
        a(T)+\lambda f(T)+\lambda^2/2+O_{k,R,D}(|z-x|)+O_{k,R,D}(1-u).
    \end{equation}
    Indeed, at $z=x$ and $u=1$, the normalized boundary fields are independent with law $\mu_x$; differentiating the cumulant generating function in $\lambda$ yields first derivative $f(T)$ at $\lambda=0$ and second derivative equal to the variance of $\phi$ under the tilted measure, which is at most $1$ since $|\phi|\le 1$.
    To compare two field rates or soften $u<1$, note that multiplying the unnormalized weight of one spin by a factor $r\in(0,1]$ multiplies the two normalized spin probabilities by factors lying in $[r,1]$ and $[1,1/r]$, respectively, so the log of either normalized spin weight changes in absolute value by at most $-\log r$.
    Coupling the Poisson field counts by adding independent fields (with $r=1-S$) and changing $u$ to $1$ (with $r=(1-S)/(1-uS)$) therefore changes each boundary log weight by at most $-\log(1-S)$ per added field and $\log(1-uS)-\log(1-S)$ per softened field.
    Taking expectations yields \eqref{eq:tilt} uniformly over the retained trees.

    Combining \eqref{eq:int}, \eqref{eq:account}, \eqref{eq:history}, and \eqref{eq:tilt} (provided $2C_D t\le 1/2$, so $v=I_0/n\le 1/2$) gives
    \begin{align}
        \bbE(\log \Zbulk_H\mid\text{history}) &\le nB(x)+\lambda tn\,\cT_x\phi\nonumber\\
        &\quad+\bigl(C_k\eta+\lambda^2+O_{k,R,D}(t)\bigr)tn +O_{k,R,D}(1-u)n+O_{k,R,D,u}(1).\label{eq:probe}
    \end{align}
    Here, the sum of $a(T_j)$ differs from $I_0 A_x$ by at most $(1+|A_x|)\eta tn$, canceling the linear term $-I_0 A_x$ in \eqref{eq:account}; the tested variables outside the retained trees contribute at most $\eta tn\log 2$, and $I_0\le 2C_D tn$.

    Now choose $\lambda<\min(1,\eps/64)$, then $\eta<\eps/4$ sufficiently small, then $D$ sufficiently large, then $t>0$ sufficiently small (in particular ensuring $2C_D t\le 1/2$ so $N\ge n/2$), and finally $u\in(0,1)$ sufficiently close to $1$.
    Under these choices, all error terms in \eqref{eq:probe} sum to at most $\lambda\eps tn/8$ for all sufficiently large $n$.
    Applying the conditional concentration bound of \cref{lem:probe-interpolation} with deviation $\lambda\eps tn/8$ together with \cref{lem:probe-history}, we conclude that \eqref{eq:history} and
    \[
        \log \Zbulk_H\le nB(x)+\lambda tn(\cT_x\phi+\eps/4)
    \]
    hold jointly with exponentially high probability.

    To remove the randomness of the probes, fix a formula $F$ and let $\mathcal A$ be the set of its solutions for which $n^{-1}\sum_{v=1}^n\phi_v(F,\sigma)\ge\cT_x\phi+\eps$.
    For each $\sigma\in\mathcal A$, independence of the probe bits and Hoeffding's inequality give
    \[
        \Prb\bigg(\sum_{v\text{ a probe}}\phi_v(F,\sigma) <tn(\cT_x\phi+3\eps/4)\bigg)\le e^{-\Omega_{t,\eps}(n)}.
    \]
    By linearity of expectation and Markov's inequality, for large $n$ the probability over the probes that at least half of $\mathcal A$ satisfy this lower bound is at least $3/4$ (trivially $1$ if $\mathcal A=\varnothing$).
    On the other hand, except on a set of formulas $F$ of exponentially small probability, both \eqref{eq:history} and the upper bound on $\log\Zbulk_H$ hold with conditional probability at least $3/4$ over the probes.
    Fixing any realization of the probes satisfying both events, discarding the unretained probes decreases $\sum\phi_v(F,\sigma)$ by at most $\#\{\text{discarded probes}\}\le C_D\cdot\#\{\text{discarded probes}\}\le\eta tn$ (since $|\phi_v|\le 1$).
    Consequently,
    \[
        \frac{|\mathcal A|}{2} \exp\bigl(\lambda tn(\cT_x\phi+\eps/2)\bigr) \le \Zbulk_H \le \exp\bigl(nB(x)+\lambda tn(\cT_x\phi+\eps/4)\bigr).
    \]
    Applying the same argument to $-\phi$ establishes \eqref{eq:rigid} in the Poisson model.
    Finally, conditioning on the Poisson clause count being equal to $m=xn$ multiplies the failure probabilities in \eqref{eq:upper} and \eqref{eq:rigid} by at most $O_k(\sqrt n+1)$, completing the proof.
\end{proof}

\section{Local Entropy on the Marked Tree and the Entropy Crossing}\label{sec:tree}

This section defines the local entropy $\su$ and the local observable used with \cref{pr:local}, bounds the dependence of $\su$ on the clause density, and establishes the unique crossing between the Bethe free entropy $B$ and $\su$.
Throughout this section, $C>0$ denotes a universal constant (independent of $k$, $x$, and $y$) that may change from line to line.
Fix a satisfying assignment $\sigma$.
A clause with exactly one true literal under $\sigma$ \emph{supports} the variable of that literal.
Flipping a variable $v$ while preserving satisfiability requires simultaneously flipping at least one other variable in every clause supporting $v$, which motivates the following peeling construction.

\subsection{The residual formula and the local entropy}

For a set of variables $W$, a support of $v$ is \emph{blocking} with respect to $W$ if all of its variables other than $v$ lie outside $W$.
Set $D_0=24$ (chosen to match the sparsity threshold $25>2\cdot 12$ in \cref{lem:ball-comparison}, and distinct from the signed-core peeling threshold $D_{\mathrm{core}}$ in \cref{sec:geometry}) and define recursively
\begin{equation}\label{eq:peel}
    \begin{aligned}
        W_0&=\varnothing,\qquad W_\infty=\bigcup_{t\ge0} W_t,\\
        W_{t+1}&=\{v:\text{at most }D_0\text{ supports of }v \text{ are blocking with respect to }W_t\}.
    \end{aligned}
\end{equation}
The sequence $(W_t)_{t\ge 0}$ is nondecreasing because enlarging $W$ can only decrease the number of blocking supports.
Variables in $W_t$ are called \emph{eligible} at round $t$.

To form the residual formula on $W$, fix all variables outside $W$ to their values in $\sigma$, retain a clause if and only if all of its true literals belong to $W$, and within each retained clause keep every literal on a variable in $W$ (including false literals, and in particular unit clauses).
Two variables in $W$ are adjacent if they appear together in a retained residual clause.
For a finite connected component $\mathcal C$ of this graph, let $Z_{\mathcal C}$ denote the number of satisfying assignments of its residual formula, and define
\[
    h_v(W)= \begin{cases}
        |\mathcal C|^{-1}\log Z_{\mathcal C},&v\in\mathcal C,\ |\mathcal C|<\infty,\\
        0,&v\notin W\text{ or the component of }v\text{ is infinite}.
    \end{cases}
\]
Note that $0\le h_v(W)\le\log 2$.
On a finite formula, summing $h_v(W)$ over all variables equals the logarithm of the number of solutions agreeing with $\sigma$ outside $W$.

\begin{definition}\label{def:local-entropy}
    Let $o$ be the root of the marked tree with law $\cT_x$.
    The \emph{local entropy} at density $x$ is
    \[
        \su(x)=\bbE_{\cT_x} h_o(W_\infty).
    \]
\end{definition}

To apply \cref{pr:local}, we must approximate $\su(x)$ by a function of a bounded neighborhood.
The next two subsections establish a recursion for the root's residual component and bound its expected size.

\subsection{A recursion for the root component}

At any variable $v$ other than the root, deleting the parent clause leaves its descendant subtree $T_v$, called the \emph{cavity tree} of $v$.
We first verify that eligibility of the root $o$ at every round $t$ depends only on the cavity-tree eligibility of its children.
More generally, we claim by induction on $t\ge 0$ that for every variable $v$ whose parent clause does not support $v$ (including $v=o$, which has no parent clause), $v\in W_t(T)$ if and only if $v\in W_t(T_v)$.
The base case $t=0$ is immediate.
For the inductive step, every support $g$ of $v$ in $T$ is a child clause of $v$, and since a clause supports at most one variable, no other variable $w\in\partial g\setminus\{v\}$ is supported by $g$.
Applying the inductive hypothesis to each such $w$ both inside $T$ and inside $T_v$ yields $w\in W_t(T)\iff w\in W_t(T_w)\iff w\in W_t(T_v)$, so $g$ is blocking for $v$ at round $t$ in $T$ if and only if it is blocking in $T_v$; this closes the induction.

Suppose next that a variable $v$ lies in $W_\infty(T)$, and let $u$ be a child of $v$ in $T$.
We claim that $W_\infty(T)\cap T_u=W_\infty(T_u)$, so that $u$ is eligible in $T$ if and only if it is eligible in its cavity tree $T_u$.
For the forward inclusion, induction on $t\ge 0$ shows $W_t(T)\cap T_u\subseteq W_t(T_u)$ because deleting the parent clause of $u$ can only remove a support of $u$ without adding any blocking supports in $T_u$.
For the reverse inclusion, suppose $v\in W_{t_0}(T)$; then the parent clause of $u$ ceases to be blocking for $u$ from round $t_0$ onward, and induction on $s\ge 0$ yields $W_s(T_u)\subseteq W_{t_0+s}(T)$ for every variable in $T_u$.
Taking unions over $t$ and $s$ proves $W_\infty(T)\cap T_u=W_\infty(T_u)$.
Since the root $o$ has finite degree almost surely, $o\in W_\infty(T)$ holds if and only if at most $D_0$ child clauses of $o$ support $o$ with all $k-1$ child variables outside $W_\infty(T_w)$ (in which case all finitely many eligible children in the remaining supporting clauses enter $W_t$ by some common finite round $t$).

This yields a recursive construction of the limiting residual component of an eligible root: for every child clause, retain it if all children with true literals are eligible in their cavity trees, and attach the limiting cavity components of \emph{all} eligible children in the retained clause (if there are none, the retained clause contributes a unit constraint on the root).

Encode the rooted component, its incidences, and the truth values of its literals relative to the sampled assignment by a discrete type $\xi$, setting $\xi=\perp$ when the root is ineligible.
These data determine $Z_{\mathcal C}$, since every assignment on $\mathcal C$ is specified by the set of variables on which it differs from the sampled assignment.
Also record the log odds $X$ of the sampled root spin under its cavity marginal.
With $q(w)=(1+e^{-w})^{-1}$ and $\nu_x$ denoting the symmetric law of the log odds of spin $+1$ induced by $\mu_x$, the law $m_x$ of $X$ satisfies
\begin{equation}\label{eq:align}
    m_x(\satdiff X)=2q(X)\nu_x(\satdiff X),
\end{equation}
because the root spin is sampled according to its marginal and both spins contribute equally by reflection symmetry.

We call the pair $(X,\xi)$ a \emph{decorated message}.
For a depth-$t$ truncation, initialize at depth $0$ with the exact cavity log odds $X$ and $\xi=\perp$, and at each subsequent step apply the eligibility and attachment rules above to the depth-$(t-1)$ child decorations.
We use this truncation to analyze the limiting component; at finite $t$, the resulting component may differ from the component of the full set $W_t$ (see \cref{sec:conditioning}).

\paragraph{The distribution of the decorated message.}
Draw $D\sim\Poi(kx)$ and, independently for each of the $D$ child clauses, draw $k-1$ independent child messages from their cavity laws.
Fix a candidate root spin; relative to this spin and the sampled child spins, the literal signs in the $D$ new clauses are independent and uniform.
In clause $a$, set $Q_{aj}=q(X_{aj})$ if the $j$-th child literal is false and $Q_{aj}=1-q(X_{aj})$ otherwise, and define
\[
    S_a=\prod_{j=1}^{k-1}Q_{aj},\qquad \ell_a=-\log(1-S_a),\qquad X'=\sum_{a=1}^D \begin{cases}
        \ell_a,&\text{the root literal is true},\\
        -\ell_a,&\text{the root literal is false}.
    \end{cases}
\]
Let $\xi'$ be determined by the eligibility and attachment rules above (setting $\xi'=\perp$ whenever a root clause is violated, as such outcomes carry zero weight below).

\begin{lemma}\label{lem:decorated-law}
    Let $\bbE_{\prodLaw}$ denote expectation under the product experiment described above.
    For every bounded or nonnegative measurable function $f$, the output message $(X,\xi)$ under the marked tree law (both for the depth-$(t+1)$ truncation with depth-$t$ child inputs and, once finiteness is established, for the limiting component) satisfies
    \[
        \bbE_{\cT_x} f(X,\xi)=\bbE_{\prodLaw}\bigl(K f(X',\xi')\bigr),
    \]
    where
    \begin{equation}\label{eq:weight}
        K=2q(X')\prod_{a=1}^D J_a,\qquad J_a=\begin{cases}
            1,&\text{the root literal is true},\\
            \displaystyle\frac{\ii_{\{\text{some child literal is true}\}}}{1-S_a}, &\text{the root literal is false}.
        \end{cases}
    \end{equation}
    Under the product law,
    \begin{equation}\label{eq:J}
        Q_{aj}\sim\mu_x,\quad \Prb(\text{child literal false}\mid Q_{aj})=Q_{aj},\quad \bbE\bigl(J_a\mid (Q_{aj})_j,\text{root sign}\bigr)=1.
    \end{equation}
\end{lemma}
\begin{proof}
    Condition on the signed descendant trees and their exterior probabilities.
    First sample the candidate root spin uniformly and draw the child assignments independently from their cavity measures.
    Since $0<Q_{aj}<1$ almost surely by \cref{lem:tree-input}, we have $0<S_a<1$ almost surely.
    The ratio of the normalized satisfying weight to this product weight is (with $W_0,W_1$ the cavity root weights from \cref{sec:bethe})
    \[
        \frac{2}{W_0+W_1} \prod_{a:\,\text{root literal false}}\ii_{\{a\text{ is satisfied}\}} =2q(X')\prod_{a=1}^D J_a,
    \]
    because the unnormalized weight of the candidate root spin is the product of $1-S_a$ over the clauses in which its literal is false.
    The new literal signs are independent of the child messages since they do not appear in the cavity trees, and reflecting the root spin together with all its incident signs preserves the output expressed relative to that spin; hence the candidate root spin may be fixed in the product experiment.
    This proves the depth-$(t+1)$ identity for every bounded measurable $f$, and monotone convergence on the truncations $f\wedge M\uparrow f$ ($M\uparrow\infty$) extends it to every nonnegative measurable $f$.
    Once almost-sure finiteness of the limiting component is established, couple all depth truncations on the common infinite marked tree of \cref{sec:marked} (keeping the exact cavity log odds fixed while truncating only the discrete decorations at depth $t$).
    Because the eligibility of every vertex in the finite limiting component and of the finitely many neighboring vertices on its incident clauses stabilizes at some finite depth, the truncated decoration $\xi_t$ becomes eventually constant almost surely.
    For every bounded measurable $f$, dominated convergence (using $\bbE_{\prodLaw}[K]=1$) therefore yields the limiting identity; applying monotone convergence to $f\wedge M\uparrow f$ as $M\uparrow\infty$ then extends the limiting identity to every nonnegative measurable $f$.

    To verify \eqref{eq:J}, consider a single child and write $Q$ for its falsification probability.
    For every bounded measurable $g$, by \eqref{eq:align},
    \[
        \bbE\bigl(g(Q)\ii_{\{\text{literal false}\}}\bigr) =\frac12\int g(q(w))m_x(\satdiff w) =\int u g(u)\mu_x(\satdiff u).
    \]
    By reflection symmetry, the contribution of a true literal is $\int(1-u)g(u)\mu_x(\satdiff u)$.
    This establishes the first two relations in \eqref{eq:J}.
    When the root literal is false, independence across the $k-1$ children then yields conditional satisfaction probability $1-S_a$, proving the third identity.
\end{proof}

The same calculation holds when the input densities vary across child positions, using the corresponding law at each position.
In particular, $\bbE(K\mid D)=1$ remains valid for heterogeneous inputs: first average each $J_a$ conditional on $(Q_{aj})_j$ and the root signs, and then reflect all root signs to obtain $\bbE(2q(X')\mid D)=1$.
We emphasize that the last identity of \eqref{eq:J} need not hold after conditioning further on the child decorations (see \cref{sec:conditioning}).

\subsection{Size of the root component}

\begin{lemma}\label{lem:small-tree-component}
    Let $b_0=p^{9/10}$.
    For all sufficiently large $k$ and all $x\in I$, the probability that $o\in W_\infty$ is at most $b_0$, and the expected size of the residual component of $o$ in $W_\infty$ (counted as zero if $o\notin W_\infty$) is at most $2b_0$.
\end{lemma}
\begin{proof}
    We first bound the eligibility probability at depth $t$ by induction on $t$.
    The base case $t=0$ is trivial.
    Suppose each child is eligible at depth $t$ with probability at most $b_0$.
    Under the product measure reweighted by $\prod_{a=1}^D J_a$, conditional on $D$ the child clauses remain independent and each factor $J_a$ has mean $1$.
    A clause is a blocking support of the root precisely when the root literal is true and all $k-1$ child literals are false with ineligible children.
    On this event, $J_a=1$, so each clause is a blocking support with probability at least $p(1-b_0)^{k-1}$.
    Since $2q(X')\le 2$, \cref{lem:decorated-law} bounds the depth-$(t+1)$ eligibility probability by
    \begin{equation}\label{eq:rare}
        2\Prb\bigl(\Poi(kxp(1-b_0)^{k-1})\le D_0\bigr)\le b_0,
    \end{equation}
    because the Poisson mean is $k\log 2+O(1/k+k^2 b_0)$ and its lower tail at $D_0$ is $O_{D_0}(k^{D_0}p)\le b_0/2$ for sufficiently large $k$.
    This completes the induction.

    Next, fix a child position in a clause $a$, let $R$ denote the product of the falsification probabilities of the other $k-2$ children, and let $V$ be the event that every true literal among those $k-2$ children belongs to an eligible variable.
    Under the unweighted product measure,
    \begin{equation}\label{eq:side}
        \Prb(V)\le \bigg(\frac{1+b_0}{2}\bigg)^{k-2}\le Cp,\qquad \bbE(1-R)^{-4}\le 3^4,\qquad \bbE\bigg(\frac{\ii_V}{1-R}\bigg)\le Cp^{3/4}.
    \end{equation}
    Indeed, for the second bound, selecting four distinct positions among the $k-2$ children and using $1-R\ge 1-Q_{aj}$ at each of them together with \eqref{eq:tree} yields $\bbE(1-R)^{-4}\le 3^4$; the third bound follows by H\"older's inequality.
    Notice that $J_a\le (1-R)^{-1}$ pointwise (since $S_a\le R$ whenever the root literal is false and $J_a=1$ otherwise), and this upper bound is independent of the distinguished child.

    Let $M_t$ be the expected size of the depth-$t$ component.
    The root itself contributes at most $b_0$ to $M_{t+1}$.
    For the depth-$t$ component of a specified child in clause $a$ to be attached, the event $V$ must occur in clause $a$ and there can be at most $D_0$ blocking supports among the remaining $D-1$ clauses.
    Summing over the choice of clause using $j\Prb(D=j)=kx\Prb(D=j-1)$, the remaining clauses have their original $\Poi(kx)$ distribution; under their product of $J$-weights, the probability of at most $D_0$ blocking supports is at most $b_0/2$ by \eqref{eq:rare}.
    Applying \eqref{eq:side} to the marked clause and using $2q(X')\le 2$ in \cref{lem:decorated-law} yields
    \begin{equation}\label{eq:comp}
        M_{t+1}\le b_0+Ckx(k-1)b_0p^{3/4}M_t \le b_0+\tfrac12 M_t,
    \end{equation}
    where the second inequality uses $x\le x_+$ and $k^2 p^{13/20}=o_k(1)$.

    Now couple all depth-$t$ truncations on the common infinite marked tree constructed in \cref{sec:marked}, keeping the exact cavity log odds at the cutoff so that the marginal laws at every depth match \cref{lem:decorated-law}.
    Once a child is attached, it remains attached at all subsequent depths, and every finite path in the limiting component is included at some finite depth; thus the truncated component sizes increase monotonically to the limiting size.
    Since $M_0=0$ implies $M_t\le 2b_0$ for all $t$, monotone convergence proves both claims of the lemma.
    In particular, the limiting component is almost surely finite, and the same holds for each attached cavity component by absolute continuity in \eqref{eq:weight}.
\end{proof}

For the full peeling process \eqref{eq:peel}, the root component in $W_t$ is contained in its limiting component in $W_\infty$, because enlarging $W$ can only retain additional clauses or enlarge existing residual clauses.
Define $h_v^{(M)}(W)$ by also setting $h_v(W)$ to zero whenever the residual component of $v$ has size greater than $M$.
By \cref{lem:small-tree-component} and Markov's inequality, the probability that $o$ belongs to a component of size greater than $M$ is at most $2b_0/M$, uniformly in $t$.
Moreover, all variables and incident clauses of a finite limiting component stabilize at some finite round $t$, so bounded convergence gives
\begin{equation}\label{eq:localapprox}
    \lim_{M\to\infty}\lim_{t\to\infty} \bbE_{\cT_x} h_o^{(M)}(W_t)=\su(x).
\end{equation}
For fixed $M$ and $t$, both $h_o^{(M)}(W_t)$ and the indicator of a component of size exceeding $M$ are bounded local functions: exploring the residual component can stop as soon as $M+1$ variables are found (within distance $M$ of the root), and testing eligibility at round $t$ for each encountered variable uses at most $t$ additional generations.

\subsection{Density stability of the log odds}\label{sec:stab}

By \eqref{eq:tree}, the Bethe free entropy decreases at rate at least $p$ as the density increases.
Uniqueness of the crossing between $B$ and $\su$ will follow from a Lipschitz bound on $\su$ that applies to arbitrarily close densities in $I$.

\begin{proposition}\label{pr:slope}
    For all sufficiently large $k$ and all $x,y\in I$,
    \[
        |\su(y)-\su(x)|\le C k^3 p^{19/10}|y-x|\le \tfrac12p|y-x|.
    \]
\end{proposition}

The proof compares the distributions of the decorated message from \cref{lem:decorated-law} at densities $x$ and $y$.
We first control the variation of the numerical log-odds field, and then use the small eligibility probability from \cref{lem:small-tree-component} to bound the effect of perturbing the attached discrete component.

\paragraph{A bound for the log odds.}

For centered probability laws $\nu,\nu'$ on $\mathbb R$ with finite second moments, define
\[
    d_2(\nu,\nu')=\sup_{f\in C^2,\ \|f''\|_\infty\le1} \left|\int f\,\satdiff(\nu-\nu')\right|.
\]
Subtracting the affine part of $f$ at zero leaves the integral against $\nu-\nu'$ unchanged, so the supremum is finite.

\begin{lemma}\label{lem:field-stability}
    For all sufficiently large $k$ and all $x,y\in I$, $d_2(\nu_x,\nu_y)\le Ckp^2|x-y|$.
\end{lemma}
\begin{proof}
    We compare the fixed-point equations for $\nu_x$ and $\nu_y$.
    First, hold the Poisson mean fixed at $kx$ and switch the input law from $\nu_x$ to $\nu_y$ one child position at a time.
    Given the other clauses, their signed sum $z$, and the remaining inputs of the marked clause, averaging over the independent root sign of that clause tests the marked input $w$ via
    \[
        g(w)=\tfrac12\bigl(f(z+\ell(w))+f(z-\ell(w))\bigr),\qquad \ell(w)=-\log(1-Rq(w)),
    \]
    where $R$ is the product of the other $k-2$ child falsification probabilities in the marked clause.
    By symmetry, reflecting $w$ according to the sign of the child literal leaves its law unchanged.
    Differentiating gives
    \[
        \ell'(w)=\frac{Rq(w)(1-q(w))}{1-Rq(w)}\le\min\bigl(R,q(w)\bigr),
        \qquad \ell''(w)=\ell'(w)\bigl(1-2q(w)+\ell'(w)\bigr),
    \]
    and since $0\le\ell'\le q\le 1$, we have $|1-2q+\ell'|\le 1$ and hence $|\ell''|\le R$.
    Since $|f'(z+\ell)-f'(z-\ell)|\le 2\ell\|f''\|_\infty\le 2\ell$, the second derivative of $g$ satisfies
    \[
        |g''(w)|=\left|\tfrac12\bigl(f''(z+\ell)+f''(z-\ell)\bigr)(\ell')^2+\tfrac12\bigl(f'(z+\ell)-f'(z-\ell)\bigr)\ell''\right|
        \le (\ell')^2+\ell|\ell''|\le R^2+\frac{R^2}{1-R}.
    \]
    Separating one factor for $(1-R)^{-1}$ and using $\bbE Q^2\le 1/4+k^2p$ on the remaining $k-3$ positions shows that $\bbE[R^2+R^2/(1-R)]=O(p^2)$.
    Because the expected number of input positions is $kx(k-1)$, the total change in $\bbE f$ from switching all inputs is at most $Ck^2 p\,d_2(\nu_x,\nu_y)$.

    Next, with the input law fixed at $\nu_y$, couple the two Poisson clause counts by adding $\Poi(k|x-y|)$ independent clauses to the smaller star.
    The added signed sum $U$ is independent of the old field and has mean zero.
    Using $h(S)^2\le S^2/(1-S)$ (from the proof of \cref{lem:tree-input}) and \eqref{eq:tree},
    \[
        \bbE U^2=k|x-y|\bbE h(S)^2 \le k|x-y|\bbE\frac{S^2}{1-S} \le Ckp^2|x-y|.
    \]
    By Taylor's theorem, $\bigl|\bbE\bigl(f(z+U)-f(z)\bigr)\bigr|\le\frac12\bbE U^2$ for every $z\in\mathbb R$.
    Taking the supremum over admissible $f$ and invoking the fixed-point identities yields
    \begin{equation}\label{eq:d2}
        d_2(\nu_x,\nu_y)\le C k^2p\,d_2(\nu_x,\nu_y)+Ckp^2|x-y| \quad \Longrightarrow\quad d_2(\nu_x,\nu_y)\le Ckp^2|x-y|
    \end{equation}
    for all sufficiently large $k$.
\end{proof}

By \eqref{eq:align}, for every $f\in C^2(\mathbb R)$ with $\|f\|_{C^2}=\max_{0\le j\le 2}\|f^{(j)}\|_\infty\le 1$, the product $2q f$ has uniformly bounded second derivative, and hence
\[
    \bigg|\int f\,\satdiff(m_x-m_y)\bigg| =\bigg|\int 2q f\,\satdiff(\nu_x-\nu_y)\bigg| \le C d_2(\nu_x,\nu_y).
\]

\subsection{A bound for the decorated message}

\begin{proof}[Proof of \cref{pr:slope}]
    Let $\cM_x$ denote the law of the limiting decorated message $(X,\xi)$ at density $x$, whose component is finite almost surely by \cref{lem:small-tree-component}.
    Define
    \[
        \Delta=\sup_f\bigg|\int f\,\satdiff(\cM_x-\cM_y)\bigg|,
    \]
    where the supremum runs over all functions $f$ satisfying $f(w,\perp)=0$ and $\sup_{\xi}\|f(\cdot,\xi)\|_{C^2}\le1$ (allowing arbitrary dependence on the discrete type $\xi$).
    In particular, $|f(w,\xi)|\le\ii_{\{\xi\ne\perp\}}$ implies $\Delta\le 2b_0<\infty$.
    Let $\Psi_z$ denote the update operator of \eqref{eq:weight} at Poisson mean $kz$, so that $\cM_x=\Psi_x\cM_x$ and $\cM_y=\Psi_y\cM_y$ by the recursive construction.
    For every admissible $f$,
    \[
        |(\cM_x-\cM_y)f| \le |(\Psi_x\cM_x-\Psi_x\cM_y)f| +|(\Psi_x\cM_y-\Psi_y\cM_y)f|.
    \]

    \paragraph{Changing the input distribution.}
    Hold the clause rate at $kx$ and switch the child input positions from $\cM_x$ to $\cM_y$ one at a time.
    For a marked child in clause $a$, holding all other data (including its relative sign) fixed, write $G(w,\xi)=K f(X',\xi')$ for the weighted output test.
    Whenever the other clauses alone contain more than $D_0$ blocking supports, the root is ineligible and $G$ vanishes.
    Let $H$ indicate that the other clauses contain at most $D_0$ blocking supports, and set $J_-=\prod_{b\ne a}J_b$.
    With $R$ and $V$ as in \eqref{eq:side}, we have
    \begin{align}
        \|G(\cdot,\perp)\|_{C^2}&\le C H J_-/(1-R),\nonumber\\
        \sup_\xi\|G(\cdot,\xi)-G(\cdot,\perp)\|_{C^2} &\le C H J_-\ii_V/(1-R).\label{eq:slot}
    \end{align}
    Indeed, at fixed relative signs, the eligibility, blocking, and attachment decisions do not depend on the numerical value $w$.
    If $V$ fails, some other child in clause $a$ with a true literal is ineligible, so clause $a$ can neither block the root nor enter the residual component, leaving the output decoration identical for $\xi$ and $\perp$.
    For the derivative bounds, note that $|(\log(1-S_a))'|,|(\log(1-S_a))''|\le R<1$, and therefore $|J_a'|\le J_a$ and $|J_a''|\le 2J_a$, even when the pass indicator vanishes or the root literal is true.
    Every bound in \eqref{eq:slot} is independent of the marked input.

    For a given marked position, decompose the difference of integrals as:
    \begin{align*}
        \int G\,\satdiff(\cM_x-\cM_y) &=\int G(w,\perp)\,\satdiff(m_x-m_y)(w)\\
        &\quad+\int \bigl(G(w,\xi)-G(w,\perp)\bigr)\,\satdiff(\cM_x-\cM_y)(w,\xi).
    \end{align*}
    The first integral is bounded in modulus by the first line of \eqref{eq:slot} times $C d_2(\nu_x,\nu_y)$, and the second by the second line times $\Delta$.
    It remains to average these bounds and sum over all positions.

    Conditional on $D=j$, the remaining $j-1$ clauses are independent under their normalized $J$-weights even when intermediate child positions carry mixed input laws.
    In each clause, the event of being a blocking support forces its weight $J_b$ to equal $1$, and occurs with probability at least $r=p(1-b_0)^{k-1}$.
    Hence the weighted expectation of $H$ is bounded above by the lower tail of $\Bin(j-1,r)$:
    \begin{align*}
        \sum_{j\ge1} j\Prb(D=j)\bbE(HJ_-\mid D=j) &\le \sum_{j\ge1} j\Prb(D=j) \Prb\bigl(\Bin(j-1,r)\le D_0\bigr)\\
        &=kx\Prb\bigl(\Poi(kxr)\le D_0\bigr)\le kxb_0/2,
    \end{align*}
    by \eqref{eq:rare}.
    This bounds the weighted expectation directly without conditioning \eqref{eq:J} on $H$.
    Since the remaining positions of the marked clause are independent of these data, combining \eqref{eq:side} and \eqref{eq:slot} yields
    \begin{equation}\label{eq:dec}
        |(\Psi_x\cM_x-\Psi_x\cM_y)f| \le C kx(k-1)b_0\bigl(d_2(\nu_x,\nu_y)+p^{3/4}\Delta\bigr).
    \end{equation}

    \paragraph{Changing the density.}
    Hold $\cM_y$ fixed and attach one independent clause to a star at density $z\in I$.
    If the existing star already has more than $D_0$ blocking supports, then both the old and new outputs vanish; hence the old product of $J$-weights multiplied by the indicator of at most $D_0$ blocking supports integrates to at most $b_0/2$.
    For the added clause, denote its weight by $J_+$ and let $V_*$ be the event that every true child literal belongs to an eligible variable, so $\Prb(V_*)=O(p)$.
    Off $V_*$, the output decoration cannot change, while the field changes in absolute value by $\ell$.
    Moreover,
    \[
        \bbE|J_+-1|=\bbE S=O(p),\qquad \bbE(J_+\ell)=\bbE\ell=O(p),\qquad \bbE(J_+\ii_{V_*})\le\Prb(V_*)+\bbE|J_+-1|=O(p).
    \]
    To see the first equality, note that conditional on the falsification probabilities and a false root literal, the clause passes with probability $1-S$, giving $\bbE[|J_+-1|\mid (Q_j)_j,\text{root literal false}]=(1-S)\frac{S}{1-S}+S=2S$, while $J_+=1$ when the root literal is true; averaging over the fair root sign gives $\bbE|J_+-1|=\bbE S$ without conditioning on any child's eligibility.
    The second bound uses \eqref{eq:J} together with $\bbE\ell\le\bbE S+\bbE\bigl(S^2/(1-S)\bigr)$.

    Set $g(w,\xi)=2q(w)f(w,\xi)$, which is bounded and uniformly Lipschitz in $w$.
    For the old and new outputs $(X',\xi')$ and $(X'',\xi'')$,
    \[
        |J_+g(X'',\xi'')-g(X',\xi')| \le C\bigl(|J_+-1|+J_+\ell+J_+\ii_{V_*}\bigr),
    \]
    and both terms on the left vanish whenever the old star has more than $D_0$ blocking supports.
    Multiplying by the product of the old $J$-weights and averaging bounds the expected absolute increment by $Cb_0p$.
    Since the conditional expectations at every degree $D$ are bounded by $\bbE(K\mid D)=1$, Poisson differentiation yields
    \[
        |(\Psi_y\cM_y-\Psi_x\cM_y)f|\le Ckb_0p|x-y|.
    \]

    \paragraph{Combining the two estimates.}
    Taking the supremum over admissible $f$ and applying \eqref{eq:d2} and \eqref{eq:dec} gives
    \[
        \Delta\le Ck^3pb_0|x-y|+Ck^2p^{13/20}\Delta.
    \]
    For sufficiently large $k$, the coefficient of $\Delta$ on the right-hand side is at most $1/2$, whence $\Delta\le Ck^3pb_0|x-y|$.
    Because the function assigning $|\mathcal C|^{-1}\log Z_{\mathcal C}\in[0,\log 2]$ to a finite component $\mathcal C$ and zero to $\perp$ is independent of $w$ and bounded by $1$, it is admissible, completing the proof.
\end{proof}

\begin{remark}[Exponential convergence of directed depth truncations]\label{rem:directed-rate}
    The same slot-replacement argument yields a geometric rate for the directed depth-$t$ truncations introduced in \cref{sec:tree}.
    For fixed $x\in I$, let $P_t$ denote the law of the depth-$t$ decorated message (retaining the exact cavity log odds $X$ while setting the boundary decorations to $\perp$) and let $P_\infty=\cM_x$ be the limiting law.
    Both $P_t$ and $P_\infty$ share the exact numerical marginal $m_x$.
    Define
    \[
        d_t=\sup_{|f|\le 1,\ f(w,\perp)=0}\left|\int f\,\satdiff(P_t-P_\infty)\right|,
    \]
    where the supremum ranges over bounded measurable functions vanishing at $\xi=\perp$ (requiring no smoothness in $w$).
    Switching child inputs one position at a time as in the proof of \cref{pr:slope}, the integral of $G(w,\perp)$ against $m_x-m_x$ vanishes identically, while the remaining test $G(w,\xi)-G(w,\perp)$ vanishes at $\xi=\perp$ and has modulus at most $4H J_-\ii_V/(1-R)$ pointwise (since $2q(X')\le 2$ and $J_a\le(1-R)^{-1}$).
    Because every mixed input still has eligibility probability at most $b_0$, the Poisson marking bound \eqref{eq:rare} and H\"older's inequality via \eqref{eq:side} give $\bbE[\ii_V/(1-R)]\le 3\bigl((1+b_0)/2\bigr)^{3(k-2)/4}$ and hence
    \[
        d_{t+1}\le 6kx(k-1)b_0\left(\frac{1+b_0}{2}\right)^{3(k-2)/4}d_t\le\tfrac12 d_t
    \]
    uniformly on $I$ for all sufficiently large $k$, because the coefficient is $O(k^2 p^{13/20})$.
    Since $P_0$ has decoration $\perp$ identically, $d_0\le b_0$ by \cref{lem:small-tree-component}; testing against the component entropy $h_o\in[0,\log 2]$ (which vanishes at $\perp$) therefore bounds the directed-truncation error by $b_0 2^{-t}$.
    We caution that this estimate applies to the directed depth-$t$ truncations rather than the full peeling sets $W_t$, for which finite-round discrepancies remain governed by the considerations in \cref{sec:conditioning}.
\end{remark}

\subsection{The intersection of the two entropies}

\begin{lemma}\label{lem:cross}
    For all sufficiently large $k$, there exists a unique $x_\dagger\in(x_-,x_+)$ such that $B(x_\dagger)=\su(x_\dagger)$.
    Moreover,
    \begin{align*}
        B(x)-\su(x)&\ge \tfrac12p(x_\dagger-x) &&\text{for }x\in[x_-,x_\dagger],\\
        \su(x)-B(x)&\ge \tfrac12p(x-x_\dagger) &&\text{for }x\in[x_\dagger,x_+].
    \end{align*}
\end{lemma}
\begin{proof}
    By \eqref{eq:tree} and \cref{pr:slope}, for every $x<y$ in $I$,
    \[
        \bigl(B(x)-\su(x)\bigr)-\bigl(B(y)-\su(y)\bigr)\ge \tfrac12p(y-x).
    \]
    It remains to check the signs at the endpoints of $I$.
    At $x_-$, \eqref{eq:tree} and \cref{lem:small-tree-component} give $B(x_-)\ge k^{-2}-O(p+k^3p^2)>b_0\log2\ge\su(x_-)$ for sufficiently large $k$.
    At $x_+$, since $\log(1-p)<-p$, we have $B(x_+)\le f_{\ann}(x_+)<0\le\su(x_+)$.
    Existence, uniqueness, and the stated slope bounds now follow by continuity.
\end{proof}

\section{Hamming Ball Sizes and Exceptional Pairs}\label{sec:graph}

Recall that $K_F(\sigma)$ counts the satisfying assignments of $F$ at Hamming distance at most $\theta n$ from $\sigma$, where $\theta=k^{-3}$.
We first establish the uniform Hamming ball estimate \eqref{eq:ball}, and then deduce both the free entropy deficit above $x_\dagger$ and the hereditary exceptional-pair bound \eqref{eq:goal} below $x_\dagger$ in \cref{th:structure}.
The main difficulty in proving \eqref{eq:ball} is that the variables on which a nearby solution differs from $\sigma$ need not belong to $W_t$.
Our first step is to show that, for all but a small number of satisfying assignments $\sigma$, few such variables can lie outside $W_t$.
The second step then bounds the effect of these exterior variables on the number of solutions of the residual formula.

\subsection{Sparsity of supports}

Given a formula $F$, a satisfying assignment $\sigma$, and a subset $Y\subseteq[n]$, let $N_\sigma(Y)$ denote the number of clauses of $F$ that support a variable in $Y$ and contain at least one other variable in $Y$.
The application below requires the following estimate for every fixed $\tau>0$, including arbitrarily small $\tau$ at a given $k$.

\begin{lemma}\label{lem:internal-support}
    Fix sufficiently large $k$ and $0<\tau<\theta$.
    There exist $b,c>0$ depending on $k,\tau$ such that, for all sufficiently large $n$ and uniformly for $x=m/n\in I$, with probability at least $1-e^{-cn}$ all but at most $e^{n(B(x)-b)}$ satisfying assignments $\sigma$ of $F_m$ satisfy
    \begin{equation}\label{eq:sparse}
        N_\sigma(Y)\le 12|Y| \qquad\text{for every }Y\subseteq[n]\text{ with } \tau n\le |Y|\le\theta n.
    \end{equation}
\end{lemma}
\begin{proof}
    Write $|Y|=yn$, where $yn$ is an integer with $\tau n\le yn\le\theta n=k^{-3}n$.
    Violating \eqref{eq:sparse} means that $N_\sigma(Y)>12|Y|$, so at least $12yn$ clauses of $F_m$ contribute to $N_\sigma(Y)$; note that $m=xn\ge x_-n\ge 12\theta n\ge 12yn$ for sufficiently large $k$.
    We split the range $[\tau,k^{-3}]$ at $p^{3/2}$, treating Case~1 as vacuous if $\tau>p^{3/2}$.
    Throughout the proof, $C,C',C''>0$ denote absolute constants, which may differ between the two cases.

    \paragraph{Case 1. $\tau\le y\le p^{3/2}$.}
    Ignoring literal signs, a random clause contains at least two variables of a fixed set $Y$ with probability at most $Ck^2y^2$.
    By a union bound over all $\binom{n}{yn}$ choices of $Y$ and all $\binom{m}{12yn}$ choices of $12yn$ clause indices, the probability that some set $Y$ of size $yn$ meets at least $12yn$ such clauses is at most
    \[
        \binom{n}{yn}\binom{m}{12yn}(Ck^2y^2)^{12yn} \le \left(\frac{e}{y}\left(\frac{C'k^2y}{p}\right)^{12}\right)^{yn},
    \]
    where we used $m/n=x\le x_+<1/p$.
    Since $y\le p^{3/2}$, the base of the power on the right-hand side is at most $C''k^{24}p^{9/2}<1/2$ for sufficiently large $k$.
    Because $yn\ge\tau n$, summing over the at most $n$ possible sizes in this range yields an exponentially small failure probability, and because literal signs were ignored, this bound holds simultaneously for all assignments.

    \paragraph{Case 2. $\max(\tau,p^{3/2})\le y\le k^{-3}$.}
    Fix an assignment $\sigma$ and condition on $\sigma\in\Sol(F_m)$.
    The clauses remain independent, and conditional on satisfying $\sigma$, any specified truth pattern with exactly one true literal occurs with probability $p/(1-p)$.
    A union bound over the $k$ possible positions of this unique true literal in $Y$ and the $k-1$ remaining positions for a second variable in $Y$ shows that each clause contributes to $N_\sigma(Y)$ with probability at most $Ck^2py^2$.
    Applying the same union bound over $Y$ and $12yn$ clause indices now gives
    \[
        \binom{n}{yn}\binom{m}{12yn}(Ck^2py^2)^{12yn} \le \left(\frac{e}{y}(C'k^2y)^{12}\right)^{yn} \le (C''k^{-9})^{yn},
    \]
    using $xp\le\log 2$ and $y\le k^{-3}$.
    Summing over the at most $n$ possible sizes $yn\ge p^{3/2}n$ and then over all $2^n$ assignments $\sigma$, we find that for sufficiently large $k$ and $n$, the expected number of solutions violating \eqref{eq:sparse} in this range is at most
    \[
        2^n(1-p)^m\exp(-c_0np^{3/2}\log k) =\exp\big(n(f_{\ann}(x)-c_0p^{3/2}\log k)\big)
    \]
    for some absolute constant $c_0>0$.
    Since $f_{\ann}(x)-B(x)=O(k^3p^2)=o_k(p^{3/2}\log k)$ by \eqref{eq:tree}, applying Markov's inequality and taking a union bound with Case~1 completes the proof.
\end{proof}

The following bound on the number of clauses incident to a small set of variables will also be used in \cref{sec:conclude}.

\begin{lemma}\label{lem:few-touched}
    For every fixed $\omega>0$ and sufficiently small fixed $\tau>0$, for all sufficiently large $n$, with exponentially high probability, every set of at most $\tau n$ variables meets at most $\omega n$ clauses of $F_m$, uniformly for $m/n\le x_+$.
\end{lemma}
\begin{proof}
    If $m<\lceil\omega n\rceil$, then the failure event is empty.
    Otherwise, enlarge any violating set of variables to size $\lceil\tau n\rceil$.
    For sufficiently large $n$, we have $\lceil\tau n\rceil\le 2\tau n$, so by a union bound over the $k$ variable positions, a fresh clause meets this set with probability at most $k\lceil\tau n\rceil/n\le 2k\tau$.
    Consequently, a union bound over the variable sets and clause indices bounds the failure probability by
    \[
        \binom{n}{\lceil\tau n\rceil} \binom{m}{\lceil\omega n\rceil}(2k\tau)^{\lceil\omega n\rceil} \le \exp\Biggl(n\biggl(H_2(\tau)+ \omega\log\frac{2ek\tau}{p\omega}+o_n(1)\biggr)\Biggr),
    \]
    using $m/n\le x_+<1/p$.
    The exponent is strictly negative for sufficiently small $\tau>0$, which gives the desired bound.
\end{proof}

\subsection{Comparison with the residual formula}

Fix $\sigma\in\Sol(F)$ and form $W_t$ according to \eqref{eq:peel}.
For an integer $M\ge1$, define
\[
    H_t=\sum_{v=1}^n h_v^{(M)}(W_t),\qquad \Bbig_t=\#\{v\in W_t:\text{the component of }v\text{ has size }>M\}.
\]

\begin{lemma}\label{lem:ball-comparison}
    Suppose that $\sigma$ satisfies \eqref{eq:sparse} and that every set of at most $\tau n$ variables meets at most $\omega n$ clauses.
    If $2^{-t}\theta\le\tau<1/2$ and $|W_t|\le\theta n$, then
    \begin{equation}\label{eq:sand}
        H_t\le\log K_F(\sigma) \le H_t+n H_2(\tau)+(\log2)(\Bbig_t+M\omega n).
    \end{equation}
    The upper bound holds without the assumption $|W_t|\le\theta n$.
\end{lemma}
\begin{proof}
    For the lower bound, choose a satisfying assignment independently on each residual component of $W_t$ of size at most $M$, while keeping every other variable fixed at its value in $\sigma$.
    Every clause of $F$ either has a true literal outside these small components or induces a residual clause contained in a single small component, so every resulting assignment satisfies $F$.
    This produces $e^{H_t}$ distinct solutions, each differing from $\sigma$ only on $W_t$ and hence on at most $|W_t|\le\theta n$ variables.

    For the upper bound, let $U$ be the set of variables on which an arbitrary solution in the Hamming ball differs from $\sigma$, and write $Y_j=U\setminus W_j$ for each $j\ge0$.
    Since $W_j\subseteq W_{j+1}$, the sets $Y_j$ are decreasing ($Y_{j+1}\subseteq Y_j$) and satisfy $|Y_j|\le|U|\le\theta n$.
    By \eqref{eq:peel}, each variable $v\in Y_{j+1}$ has at least $D_0+1=25$ supports whose other variables lie outside $W_j$.
    Each such supporting clause must contain at least one other variable in $U$, since otherwise flipping $U$ would falsify its unique true literal and leave the clause unsatisfied; moreover, this other variable must lie in $U\setminus W_j=Y_j$.
    Because $v\in Y_{j+1}\subseteq Y_j$ and each clause supports at most one variable, all of these clauses are distinct and contribute to $N_\sigma(Y_j)$.
    Applying \eqref{eq:sparse} therefore gives
    \[
        25|Y_{j+1}|\le N_\sigma(Y_j)\le 12|Y_j| \qquad\text{whenever }|Y_j|\ge\tau n.
    \]
    Since the sequence $|Y_j|$ is nonincreasing and $|Y_0|=|U|\le\theta n$, iterating this bound yields
    \begin{equation}\label{eq:outside}
        |U\setminus W_t|\le n\max(\tau,2^{-t}\theta).
    \end{equation}

    Because $2^{-t}\theta\le\tau<1/2$, there are at most $\sum_{j\le\tau n}\binom nj\le e^{nH_2(\tau)}$ choices for the set $Y=U\setminus W_t$ of exterior flips.
    Fix one such set $Y$.
    For any residual clause on $W_t$, all exterior literals of its original clause are false under $\sigma$.
    If that original clause avoids $Y$, then its exterior literals remain false after flipping $Y$, so the residual clause remains a necessary constraint on the restriction to $W_t$.
    Hence dropping every residual clause whose original clause meets $Y$, while ignoring all newly activated exterior constraints on $W_t$, can only increase the number of valid assignments on $W_t$.
    Furthermore, the original clause of each dropped residual clause has at least one true literal in $W_t$ under $\sigma$, and all of its variables in $W_t$ are pairwise adjacent in the residual graph; thus each dropped residual clause lies entirely within a single original residual component.
    Since $|Y|\le\tau n$ meets at most $\omega n$ clauses of $F$, at most $\omega n$ original residual components of size at most $M$ are affected.
    Each affected component $C$ originally contributed a factor $Z_C\ge 1$ (since $\sigma|_C$ satisfies it) to $e^{H_t}=\prod_{|C|\le M}Z_C$, so replacing $Z_C$ by $2^{|C|}\le 2^M Z_C$ multiplies $e^{H_t}$ by at most $2^M$ per affected component.
    Allowing all $2^{\Bbig_t}$ assignments on the residual components of size larger than $M$, and multiplying over the at most $e^{nH_2(\tau)}$ choices of $Y$, establishes the upper bound in \eqref{eq:sand}.
\end{proof}

\subsection{Proof of the Hamming ball estimate}

\begin{proposition}[Hamming ball size estimate]\label{pr:ball}
    For all sufficiently large fixed $k$ and every fixed $\eps>0$, there exist constants $b,c>0$ depending only on $k$ and $\eps$ such that, for all sufficiently large $n$ and uniformly for $x=m/n\in I$, \eqref{eq:ball} holds with probability at least $1-e^{-cn}$.
\end{proposition}
\begin{proof}
    Fix $\eps>0$ and $x_0\in I$; by compactness, it suffices to prove the estimate uniformly in a neighborhood of $x_0$.
    Without loss of generality, assume that $\eps<\theta$.
    Choose $M$ sufficiently large so that $2b_0/M<\eps/16$, and then choose $\omega>0$ with $M\omega<\eps/8$.
    Take $\tau\in(0,\theta)$ small enough to satisfy \cref{lem:few-touched} as well as $H_2(\tau)<\eps/8$.
    Finally, choose $t$ large enough that
    \[
        2^{-t}\theta\le\tau,\qquad \big|\bbE_{\cT_{x_0}}h_o^{(M)}(W_t)-\su(x_0)\big|<\eps/8.
    \]
    The second inequality is achievable by the stabilization in \eqref{eq:localapprox}, because the limiting truncation error at this fixed $M$ is at most $(2b_0\log 2)/M<\eps/16$.

    We apply \cref{pr:local} to the three rooted observables
    \[
        \ii_{\{o\in W_t\}},\qquad \ii_{\{o\in W_t,\ |C_o|>M\}},\qquad h_o^{(M)}(W_t),
    \]
    where $C_o$ denotes the residual component of $o$ in $W_t$.
    Each observable $\phi$ satisfies $|\phi|\le 1$, since $0\le h_o^{(M)}(W_t)\le\log 2<1$, and has radius at most $t+M$: indeed, breadth-first exploration of $C_o$ inspects clauses incident to at most $M$ connected vertices of $C_o$ (reaching variables at distance at most $M$ from $o$), and testing membership in $W_t$ for each discovered variable uses at most $t$ additional generations.
    To verify that the tree expectations of all three observables are continuous in $x\in[0,1/p]$, first truncate the number of variables in the fixed-depth tree at a large cutoff $K$.
    Because the offspring rate is bounded on $[0,1/p]$ and $|\phi|\le 1$, the truncation error tends to zero uniformly on $[0,1/p]$ as $K\to\infty$.
    For each of the finitely many finite signed trees $T$ of size at most $K$, the probability of $T$ varies continuously in $x\in[0,1/p]$.
    Moreover, every finite $k$-SAT tree with $k\ge 2$ is satisfiable, so its partition function is strictly positive on $(0,1)^{L(T)}$, where $L(T)$ denotes the set of boundary variables of $T$; hence the conditional expectation of $\phi$ given $T$ and the boundary probabilities is a bounded continuous function on $(0,1)^{L(T)}$.
    Since $\mu_x$ assigns full mass to $(0,1)$ by \eqref{eq:tree} and varies weakly continuously in $x$ by \eqref{eq:bp-continuity}, each tree expectation is continuous on $[0,1/p]$ (and in particular on $I$).

    By \cref{lem:small-tree-component}, the first two tree means are bounded uniformly on $I$ by $b_0<\theta/2$ and $2b_0/M$, respectively.
    Combining this with the continuity of $\bbE_{\cT_x}h_o^{(M)}(W_t)$ and the continuity of $\su$ from \cref{pr:slope}, we apply \cref{pr:local} with tolerance $\eps/8$ (noting $\eps/8<\theta/2$) to find a neighborhood of $x_0$ and a constant $b>0$ such that, throughout this neighborhood and with exponentially high probability, all but at most $e^{n(B(x)-b)}$ solutions satisfy
    \[
        |W_t|\le\theta n,\qquad \Bbig_t/n\le 2b_0/M+\eps/8,\qquad |H_t/n-\su(x)|\le\eps/3.
    \]
    Combining this with \cref{lem:internal-support,lem:few-touched,lem:ball-comparison} establishes the desired estimate on this neighborhood, after decreasing $b$ to absorb the finite union of exceptional sets.
    Extracting a finite subcover of $I$ yields the uniform statement.
\end{proof}

\subsection{Free entropy above the crossing}

We now derive the free entropy deficit above $x_\dagger$ and the overlap estimate \eqref{eq:goal} below $x_\dagger$ in \cref{th:structure}.
Recall that two assignments agreeing on a fraction $u$ of the variables have overlap $2u-1$.
For $|2u-1|>\theta/2$, a first-moment argument bounds the number of solution pairs unless $u>1-\theta$ and the density lies in $I$.
The remaining regime is handled by the Hamming ball estimate \eqref{eq:ball} proved above, and the following lemma first records a consequence of that same estimate above the crossing.

\begin{lemma}\label{lem:loss-above-crossing}
    For every fixed $y\in(x_\dagger,x_+]$, there exists $c>0$ such that, with exponentially high probability,
    \[
        Z(F_{\lfloor yn\rfloor})\le \exp(n(B(y)-c)).
    \]
    In particular, $(x_\dagger,x_+]\subseteq\mathcal D_k$ and $\alphaBethe(k)\le x_\dagger$.
\end{lemma}
\begin{proof}
    By \cref{lem:cross}, we have $\su(y)>B(y)$ and $x_\dagger>x_-$.
    Choose $0<\eps<(\su(y)-B(y))/3$, and set $x=\lfloor yn\rfloor/n$.
    Since $y\in(x_\dagger,x_+]$ and $x_\dagger>x_-$, we have $x\in I$ for all sufficiently large $n$, so both \eqref{eq:upper} and \eqref{eq:ball} apply at density $x$.
    By continuity of $B$ and $\su$ on $I$, it follows that $\su(x)-\eps>B(x)+\eps$ for all sufficiently large $n$.
    On the event in \eqref{eq:upper}, every solution $\sigma$ therefore satisfies
    \[
        K_{F_{\lfloor yn\rfloor}}(\sigma) \le Z(F_{\lfloor yn\rfloor}) \le e^{n(B(x)+\eps)}<e^{n(\su(x)-\eps)},
    \]
    and consequently belongs to the exceptional set in \eqref{eq:ball}.
    By \eqref{eq:ball}, the size of this exceptional set is at most $e^{n(B(x)-b)}$ with exponentially high probability for some $b>0$.
    Since $B(x)\to B(y)$ as $n\to\infty$, taking $c=b/2$ proves the lemma.
\end{proof}

\subsection{Pairs at a fixed density below the crossing}\label{sec:pairs-fixed}

\begin{lemma}\label{lem:fixed-pair-bound}
    Fix $0\le a<x_\dagger$.
    There exist constants $\lambda,c_1>0$ depending only on $k,a$ such that, for all sufficiently large $n$,
    \begin{equation}\label{eq:basic}
        \Prb(\cE_{\theta/2}(F_j)>e^{2nB(j/n)-\lambda n}) \le e^{-c_1 n}\qquad(0\le j\le an).
    \end{equation}
\end{lemma}
\begin{proof}
    Write $x=j/n$ and $F=F_j$, and consider an agreement fraction $u\in\{0,1/n,\ldots,1\}$ with $|2u-1|>\theta/2$.

    \paragraph{The first-moment estimate.}
    There are $2^n\binom{n}{un}$ ordered pairs of assignments agreeing on $un$ variables.
    For a fixed such pair, a random clause is violated by both assignments only if all $k$ of its variables lie in the agreement set and all its literal signs match the common assignment.
    Thus, the probability that both assignments satisfy a clause is
    \[
        1-2p+p\frac{(un)_k}{(n)_k}\le 1-2p+pu^k.
    \]
    By independence of the clauses, the expected number of such solution pairs is at most $\exp\bigl(n(2 f_{\ann}(x)+f_x(u))\bigr)$, where, using $\frac{1-2p+pu^k}{(1-p)^2}=1+\frac{pu^k-p^2}{(1-p)^2}\le 1+\frac{pu^k}{(1-p)^2}$ and $\log(1+t)\le t$,
    \[
        f_x(u)=H_2(u)-\log2+x\log\frac{1-2p+pu^k}{(1-p)^2} \le H_2(u)-\log2+\frac{xp}{(1-p)^2}u^k.
    \]
    We claim that $f_x(u)\le -c_0k^{-6}$ for an absolute constant $c_0>0$ whenever $1-u\ge\theta$ or $x\le x_-$.
    To verify this, set $y=1-u$ and consider three cases:
    \begin{itemize}
        \item If $y\ge k^{-1/2}$, then $u^k\le e^{-\sqrt k}$ and $\log2-H_2(u)\ge2(u-1/2)^2>k^{-6}/8$, so $f_x(u)\le -k^{-6}/16$ for sufficiently large $k$.
        \item If $\theta\le y\le k^{-1/2}$, then
            \[
                H_2(y)\le y(1+3\log k),\qquad 1-(1-y)^k\ge(1-e^{-1})\min(ky,1).
            \]
            Since $x\le a<x_+=(\log 2)/p$, we have $\frac{xp}{(1-p)^2}\le\log 2+O(p)$, and therefore
            \[
                f_x(u)\le H_2(y)-\log 2+(\log 2+O(p))(1-y)^k = H_2(y)-(\log 2)\bigl(1-(1-y)^k\bigr)+O(p).
            \]
            In this range, $y(1+3\log k)=o_k(1)\min(ky,1)$ and $\min(ky,1)\ge k^{-2}$, so the negative term $-(\log 2)(1-(1-y)^k)$ dominates both $H_2(y)$ and $O(p)$.
        \item If $y<\theta$ and $x\le x_-$, then $xp\le\log 2-k^{-2}$ and $H_2(u)=H_2(y)\le H_2(\theta)$, giving
            \[
                f_x(u)\le H_2(\theta)-k^{-2}+O(p)\le -k^{-2}/2.
            \]
    \end{itemize}
    This proves the claim.
    Since $2(f_{\ann}(x)-B(x))=O(k^3p^2)=o_k(k^{-6})$ by \eqref{eq:tree}, summing over the at most $n+1$ possible agreement fractions and applying Markov's inequality yields the desired exponential bound for all pairs with $1-u\ge\theta$ or $x\le x_-$.

    \paragraph{Pairs at distance at most $\theta n$.}
    It remains to consider $1-u<\theta$ and $x\in[x_-,a]$, which occurs only if $a\ge x_-$.
    Set $d=p(x_\dagger-a)/2>0$, so that $\su(x)\le B(x)-d$ by \cref{lem:cross}.
    Apply \eqref{eq:ball} with tolerance $d/4$ to obtain a constant $b>0$, and apply \eqref{eq:upper} with $\eta<\min(b/2,d/4)$ in place of $\eps$.
    Bounding $K_F(\sigma)$ by $e^{n(\su(x)+d/4)}$ for each solution outside the exceptional set of \eqref{eq:ball} and by $Z(F)$ for each solution inside that set, we find that, with exponentially high probability,
    \begin{align}
        \sum_{\sigma\in\Sol(F)} K_F(\sigma) &\le Z(F)e^{n(\su(x)+d/4)}+e^{n(B(x)-b)}Z(F)\nonumber\\
        &\le e^{2nB(x)}\big(e^{-nd/2}+e^{-nb/2}\big).\label{eq:near}
    \end{align}
    Since both estimates are uniform over their respective ranges of $x$, combining them and decreasing the positive constants yields \eqref{eq:basic}.
\end{proof}

\subsection{A simultaneous estimate for all deletions}\label{sec:conclude}

\begin{proof}[Proof of \eqref{eq:goal}]
    Fix $0\le a<x_\dagger$, let $\lambda,c_1>0$ be the constants of \cref{lem:fixed-pair-bound}, and set $\|B'\|_\infty=\sup_{x\in[0,x_+]}|B'(x)|$.
    Choose $\omega>0$ sufficiently small so that $2\|B'\|_\infty\omega<\lambda/4$ and, for all sufficiently large $n$,
    \[
        \sum_{i=0}^{\lfloor an\rfloor} \sum_{h=0}^{\min(i,\lfloor\omega n\rfloor)} \binom{i}{h}\le e^{c_1n/2},
    \]
    which is possible by the standard entropy bound on binomial coefficients.
    For each fixed prefix length $i\le\lfloor an\rfloor$ and each fixed choice of at most $\omega n$ clause indices to omit, the $j$ retained clauses have the same distribution as $F_j$ on the original $n$ variables.
    Hence, by \eqref{eq:basic} and a union bound, with probability at least $1-e^{-c_1n/2}$ the estimate $\cE_{\theta/2}\le e^{2nB(j/n)-\lambda n}$ holds simultaneously for all such choices; in particular, the omitted indices may now depend on the formula.

    By \cref{lem:few-touched}, for sufficiently small $\rho<\theta/8$, with exponentially high probability every set $U\subseteq[n]$ of at most $\rho n$ variables meets at most $\omega n$ clauses of the entire list.
    Fix such a set $U$ and any prefix $i\le\lfloor an\rfloor$.
    Omit the clauses of $F_i$ meeting $U$ (leaving $j$ clauses with $|i-j|\le\omega n$), and extend both assignments of each exceptional pair $(\sigma,\tau)$ of $F_i\del U$ by the same fixed assignment on $U$.
    This extension is injective, and both extended assignments satisfy all $j$ retained clauses.
    Moreover, since $\bigl|\sum_{v\notin U}\sigma_v\tau_v\bigr|>(n-|U|)\theta$ and $\sigma_v\tau_v=1$ for all $v\in U$, the reverse triangle inequality bounds the absolute overlap of the extended pair on $[n]$ by
    \[
        \frac{1}{n}\left|\sum_{v\notin U}\sigma_v\tau_v+|U|\right|
        \ge\frac{(n-|U|)\theta-|U|}{n}
        \ge (1-\rho)\theta-\rho>\frac{\theta}{2}.
    \]
    Therefore, simultaneously for all $i$ and $U$ under consideration,
    \[
        \cE_\theta(F_i\del U)\le e^{2nB(j/n)-\lambda n} \le e^{2nB(i/n)-\lambda n/2},
    \]
    where the second inequality follows from $|i-j|\le\omega n$ and $2\|B'\|_\infty\omega<\lambda/4$.
    Taking $g=\lambda/16$ (so that $8g=\lambda/2$) establishes \eqref{eq:goal}.
\end{proof}

\paragraph{The hereditary event.}
For the following sections, fix a reference prefix $i$ and write
\[
    \cB_i=e^{nB(i/n)},\qquad L_i=\cB_i e^{-gn}.
\]
For a formula $G$ on a set $V(G)$ of $n-j$ variables, with $0\le j\le\lfloor\rho n\rfloor$, define $\mathcal P_j(G)$ to be the event that
\[
    \cE_\theta(G\del U)\le\cB_i^2 e^{-8gn} \qquad\text{for every }U\subseteq V(G)\text{ with }|U|\le\lfloor\rho n\rfloor-j.
\]
The reference quantities $n$ and $i$ remain fixed in this definition.
In particular, $\mathcal P_j(G)$ implies $\mathcal P_{j+1}(G\del\{v\})$ for every variable $v\in V(G)$ whenever $j<\lfloor\rho n\rfloor$.
Moreover, on $\mathcal P_j(G)$, for \emph{any} subset of at least $L_i$ solutions of $G$, two independent uniform samples from this subset have absolute overlap greater than $\theta$ with probability at most
\[
    \frac{\cB_i^2e^{-8gn}}{L_i^2}=e^{-6gn}.
\]
This bound holds regardless of how the subset is chosen, and in particular applies when restoring clauses to a smaller formula.

\section{The Free Entropy Below the Crossing and the Location of the Bethe Threshold}\label{sec:bridge}

We complete the proof of \cref{th:structure} by showing that the free entropy converges to the Bethe prediction below $x_\dagger$ (establishing $\alphaBethe(k)=x_\dagger$ together with \cref{lem:loss-above-crossing}), and we then determine the large-$k$ asymptotic expansion of $x_\dagger$.
The main difficulty in applying \eqref{eq:goal} is that it bounds the \emph{number} of exceptional pairs, whereas bounding the probability that two independent uniform solutions form such a pair also requires a lower bound on the number of solutions.
We obtain this lower bound by adding the clauses one at a time.

Throughout this section, $k$ is fixed and sufficiently large.
For the proof of \cref{pr:bootstrap} in Subsections~6.1--6.4, fix $0\le a<x_\dagger$ and $m=\lfloor an\rfloor$.
By \cref{lem:cross} and the strict monotonicity of $B$ from \eqref{eq:tree}, we have $B(a)>B(x_\dagger)=\su(x_\dagger)\ge 0$.
We may therefore decrease $g>0$ in \eqref{eq:goal} if necessary so that $g<B(a)/4$, which guarantees that $L_i=\cB_i e^{-gn}\ge e^{3gn}\ge 1$ for every $0\le i\le m$, where $\cB_i=e^{nB(i/n)}$.
(The general negative-moment and deletion-path lemmas, \cref{lem:shortqueue,lem:deletion-set}, do not require $g<B(a)/4$ or $m=\lfloor an\rfloor\ge 1$, and apply to arbitrary $g,\rho>0$ satisfying \eqref{eq:goal} and all $0\le i\le m\le\lfloor an\rfloor$.)
For $0\le i\le m$, define
\[
    Q_i^f=\log\max(Z(F_i),L_i) \qquad\text{and}\qquad T_i=Q_i^f-Q_{i+1}^f\quad (i<m).
\]
Since $Z(F_i)$ and $L_i$ are both nonincreasing in $i$, we have $T_i\ge0$, and furthermore $0\le\log(L_i/L_{i+1})\le\|B'\|_\infty$ (taking the supremum over $[0,x_+]$).
The following proposition establishes the free entropy limit below $x_\dagger$.
\begin{proposition}\label{pr:bootstrap}
    For every sufficiently large fixed $k$, each fixed $0\le a<x_\dagger$, and $m=\lfloor an\rfloor$,
    \[
        \max_{j\le m}|\bbE Q_j^f-nB(j/n)|=o(n),\qquad \Prb(\forall j\le m:\ Z(F_j)\ge\cB_j e^{-gn/2})=1-O_{k,a}(1/n).
    \]
    In particular, $n^{-1}\log Z(F_m)\to B(a)$ in probability; holding for all $0\le a<x_\dagger$, this together with \cref{lem:loss-above-crossing} yields $\alphaBethe(k)=x_\dagger$.
\end{proposition}

In Subsections~6.1--6.4 we assume $m\ge1$, since the case of an empty formula is immediate.
The proof proceeds in two steps.
First, we bound the second moment of $T_i$ uniformly in $i$ without assuming a lower bound on $Z(F_i)$.
Second, we show that whenever the floor is inactive with sufficiently high probability at a single prefix, the expected increment is close to the corresponding increment of $-nB$.
Both estimates apply up to the first deterministic index at which $\bbE Q_i^f$ might deviate significantly from $nB(i/n)$.

\subsection{A truncated negative moment estimate}\label{sec:shortqueue}

The following estimate will be applied twice: with a polynomial truncation here and with an exponential truncation in \cref{sec:long}.
Set
\[
    s=128,\qquad A=s+0.001,\qquad b=\lfloor k/2\rfloor .
\]
Fix the reference index $i$, and let $G$ consist of a deterministic number (at most $m$) of independent random $k$-clauses on $N=n-j$ variables; we call $G$ the \emph{bulk}.
Independently of $G$, sample a list $\mathcal Q$ of independent random clauses of prescribed lengths in $[b,k]$, called the \emph{queue}, where each clause of length $l$ chooses a uniform $l$-subset of the $N$ variables and independent fair signs.
For the analysis, order the variable positions of each clause independently and uniformly at random, and write
\[
    w(\mathcal Q)=\sum_{c\in\mathcal Q}2^{-|\partial c|}.
\]
The two events in the estimate below play distinct roles: the hereditary event $\mathcal P_j(G)$ from \cref{sec:conclude} depends only on the bulk, whereas the expansion event $\mathcal H_j(G\cup\mathcal Q)$ requires that every indexed subfamily $A'$ of at most $q_n$ clauses in the combined list satisfy
\begin{equation}\label{eq:queue-expansion}
    |N(A')|\ge \max(b|A'|,(k-2)|A'|-j), \qquad N(A')=\bigcup_{c\in A'}\partial c .
\end{equation}

\begin{lemma}\label{lem:shortqueue}
    Let $J,q_n$ be positive integers and $M_*\ge1$ satisfy
    \[
        J\le\min(\rho n,n/10),\qquad \frac{2J}{k-2-b}+1\le q_n,\qquad \log M_*\le Apn/4.
    \]
    For $0\le j\le J$, let $K_j=1+M_*e^{j-J}$ and
    \[
        X=\min\left(M_*, \left(\frac{Z(G)}{\max(Z(G\cup\mathcal Q),L_i)}\right)^s\right).
    \]
    For all sufficiently large $k$ and all sufficiently large $n$, the following bound holds uniformly over the number of clauses in $G$ and the lengths in $\mathcal Q$:
    \begin{equation}\label{eq:shortqueue}
        \bbE\big(\ii_{\mathcal P_j(G)}\ii_{\mathcal H_j(G\cup\mathcal Q)}X\big) \le K_j e^{Aw(\mathcal Q)} .
    \end{equation}
\end{lemma}
\begin{proof}
    We proceed by backward induction on $j$ and, for each fixed $j$, by induction on $|\mathcal Q|$.
    If $j=J$, then $X\le M_*\le K_J e^{Aw(\mathcal Q)}$; if $|\mathcal Q|\ge n/4$, then $Aw(\mathcal Q)\ge Apn/4\ge\log M_*$, so again $X\le M_*\le e^{Aw(\mathcal Q)}\le K_j e^{Aw(\mathcal Q)}$.
    If $\mathcal Q=\varnothing$, then $X\le 1\le K_j$.
    It therefore suffices to consider $j<J$ and $0<|\mathcal Q|<n/4$.

    \paragraph{Pinning a variable.}
    Let $c$ be the last clause in the queue, and write $\mathcal Q^-=\mathcal Q\setminus\{c\}$.
    We first show that on $\mathcal H_j(G\cup\mathcal Q)$ there exists a variable of $c$ whose pinning satisfies $c$, keeps all surviving clause lengths in $[b,k]$, and preserves $\mathcal H_{j+1}$ after simplification.
    Call a subfamily $A'\subseteq G\cup\mathcal Q^-$ \emph{tight} if $|A'|\le q_n$ and $|N(A')|=b|A'|$.
    By \eqref{eq:queue-expansion}, every tight family satisfies $b|A'|\ge(k-2)|A'|-j$, and hence $|A'|\le j/(k-2-b)$.
    For any two tight families $A_1,A_2$, we therefore have
    \[
        |A_1\cup A_2|\le |A_1|+|A_2|\le \frac{2j}{k-2-b}<\frac{2J}{k-2-b}<q_n,
    \]
    so \eqref{eq:queue-expansion} applies to both $A_1\cup A_2$ and $A_1\cap A_2$.
    By submodularity of $|N(\cdot)|$,
    \[
        b(|A_1|+|A_2|)\ge |N(A_1\cup A_2)|+|N(A_1\cap A_2)| \ge b(|A_1\cup A_2|+|A_1\cap A_2|)=b(|A_1|+|A_2|).
    \]
    Both inequalities must be equalities, so $A_1\cup A_2$ is tight.
    Taking the union of all tight subfamilies yields a unique maximum tight subfamily $A_*\subseteq G\cup\mathcal Q^-$ with $|A_*|\le j/(k-2-b)$.
    Since $|A_*\cup\{c\}|\le\frac{j}{k-2-b}+1\le\frac{2J}{k-2-b}+1\le q_n$, applying \eqref{eq:queue-expansion} to $A_*\cup\{c\}$ shows that adding $c$ to $A_*$ introduces at least $b$ new variables outside $N(A_*)$.
    Pick any variable $v\in\partial c\setminus N(A_*)$ and pin it to satisfy $c$.
    Every clause $f\in G\cup\mathcal Q^-$ of length $b$ forms a tight singleton family $\{f\}$ (since $|\{f\}|=1\le q_n$ and $|N(\{f\})|=b$), so $\{f\}\subseteq A_*$ and hence $v\notin\partial f$; thus no clause of length $b$ is shortened, while every shortened bulk clause has length $k-1\ge b$.
    Moreover, pulling any surviving subfamily of the simplified formula back by clause index (so duplicate shortened clauses remain distinct), pinning $v$ leaves every tight neighborhood unchanged, while every nontight subfamily of size at most $q_n$ has slack at least one in the first bound of \eqref{eq:queue-expansion}, and the second bound decreases by one when $j$ increases to $j+1$.
    Removing satisfied clauses can only preserve both bounds, so $\mathcal H_{j+1}$ holds for the simplified formula.

    \paragraph{Adding a clause.}
    Let $l$ be the length of the last queued clause $c$, and use a superscript $-$ for quantities before adding $c$.
    Conditional on $(G,\mathcal Q^-)$, if $Z^-=Z(G\cup\mathcal Q^-)<L_i$, then $Z(G\cup\mathcal Q)\le Z^-<L_i$ and hence $X=X^-$.
    Otherwise, let $Y$ be the fraction of the $Z^-$ solutions that violate $c$.
    On $\mathcal P_j(G)$, before testing any expansion conditions involving $c$, we have
    \[
        \bbE_c Y=2^{-l},\qquad \bbE_c Y^2\le 2^{-l}\Bigl(\bigl((1+\theta)/2\bigr)^l+e^{-6gn}\Bigr).
    \]
    To verify the second inequality, sample two independent uniform solutions of $G\cup\mathcal Q^-$.
    By $\mathcal P_j(G)$ and $Z^-\ge L_i$, except with probability at most $e^{-6gn}$, the two solutions agree on at most $(1+\theta)N/2$ variables.
    For both solutions to violate $c$, all $l$ variables of $c$ must fall in the agreement set and all $l$ signs are then uniquely determined; sampling without replacement yields the stated bound.
    On the event $Y\le 1-\theta$, since $Z(G\cup\mathcal Q)=Z^-(1-Y)$ and $Z^-\ge L_i$, we have $\max(Z(G\cup\mathcal Q),L_i)\ge\max(Z^-,L_i)(1-Y)$, and since $(1-Y)^{-s}\ge 1$, capping both sides at $M_*$ gives
    \[
        X\le X^-(1-Y)^{-s} \le X^-\big(1+sY+\tfrac12 s(s+1)\theta^{-s-2}Y^2\big),
    \]
    where the second inequality follows from Taylor's theorem on $[0,1-\theta]$.
    Dropping the expansion tests involving $c$ and taking the expectation over $c$, we use $l\ge b$ and the fact that $\theta^{-s-2}$ is polynomial in $k$ together with the induction hypothesis for $\mathcal Q^-$ to bound the total contribution (including the case $Z^-<L_i$) by
    \[
        \big(1+(s+10^{-4})2^{-l}\big)K_j e^{Aw(\mathcal Q^-)}.
    \]

    \paragraph{The case $Y>1-\theta$.}
    Call a literal \emph{rare} if its probability of being true under the uniform distribution on the $Z^-$ solutions is less than $\theta$.
    When $Y>1-\theta$, every literal $\ell$ of $c$ satisfies $\Prb(\ell\text{ is true})\le\Prb(c\text{ is satisfied})=1-Y<\theta$, so all literals of $c$ are rare.
    On $\mathcal P_j(G)$ and $Z^-\ge L_i$, the expected overlap of two independent uniform solutions is at most $\theta+e^{-6gn}$; writing $\langle\cdot\rangle$ for expectation under this uniform distribution, this bound reads
    \[
        \frac1N\sum_v\langle\sigma_v\rangle^2\le\theta+e^{-6gn}.
    \]
    Every variable admitting a rare sign contributes at least $(1-2\theta)^2$ to the sum, so at most $2\theta N$ variables admit a rare sign (for large $k$ and $n$), and each admits at most one.

    For each fixed slot $t\in\{1,\ldots,l\}$ of $c$, let $v_t$ be its variable and pin $v_t$ to satisfy $c$.
    Let $G'_t=G\del v_t$ omit $v_t$ and all incident bulk clauses, and form $\mathcal Q'_t$ by appending the surviving shortened bulk clauses to the simplified old queue (excluding $c$).
    Write $X_t^*$ for the child capped quantity multiplied by both child indicators $\ii_{\mathcal P_{j+1}(G'_t)}\ii_{\mathcal H_{j+1}(G'_t\cup\mathcal Q'_t)}$, set to zero if any clause in $\mathcal Q'_t$ has invalid length outside $[b,k]$.
    By the pinning argument above and the hereditary property of $\mathcal P_j$, there exists a permissible slot $t$ for which both child tests and valid lengths hold.
    For that slot, restricting solutions of $G$ to $V(G)\setminus\{v_t\}$ produces solutions of $G'_t$ and is at most $2$-to-$1$, so $Z(G'_t)\ge Z(G)/2$; meanwhile, extending each solution of $G'_t\cup\mathcal Q'_t$ by the pinned value of $v_t$ gives a solution of $G\cup\mathcal Q$, so $Z(G'_t\cup\mathcal Q'_t)\le Z(G\cup\mathcal Q)$.
    Because $\min(M_*,2^s u)\le 2^s\min(M_*,u)$ for every $u\ge 0$, the integrand on $Y>1-\theta$ is bounded by
    \[
        2^s\ii_{\mathcal P_j(G)}\ii_{\{Z^-\ge L_i\}} \sum_{t=1}^l X_t^* \ii_{\{\text{all other slots of }c\text{ are rare}\}} ,
    \]
    where summing over all $l$ slots avoids conditioning on the choice of a permissible slot, which may depend on the entire clause $c$.
    For a \emph{fixed} slot $t$, condition on $(G,\mathcal Q^-)$ and the signed variable at slot $t$, which determines $X_t^*$.
    Reveal the remaining $l-1$ slots sequentially.
    At each step, the next slot selects a variable uniformly from at least $N-l$ unexposed variables and independently chooses a fair sign; hence, on $\mathcal P_j(G)\cap\{Z^-\ge L_i\}$, since at most $2\theta N$ variables admit a rare sign and each admits at most one, the conditional probability that this slot receives a rare literal is at most
    \[
        \frac{2\theta N}{N-l}\cdot\frac{1}{2}=\frac{\theta N}{N-l}\le\frac{3}{2}\theta.
    \]
    Dropping the two indicators outside the sum and using symmetry across the $l$ slots bounds the contribution of $Y>1-\theta$ by $2^s l(3\theta/2)^{l-1}\bbE X_1^*$.

    \paragraph{The law after pinning.}
    To evaluate $\bbE X_1^*$, start afresh with the designated signed variable at slot $1$, independent of $(G,\mathcal Q^-)$, and expose the indicator of whether each old clause contains this variable together with its sign there on a hit.
    Conditional on this history, all remaining variable sets are independent uniform subsets of their prescribed new sizes and all their signs are fair, with the bulk clause count and surviving queue lengths fixed; no parent test, permissibility choice, or child test enters this conditioning.
    Applying the induction hypothesis at $j+1$, note that each bulk clause hits the designated variable with probability $k/N$ and, conditional on hitting it, survives as a shortened $(k-1)$-clause only if its literal there is falsified by the pinned spin (which occurs with probability $1/2$; otherwise it is satisfied and deleted, adding nothing to $w(\mathcal Q'_1)$).
    We therefore charge $2p$ to $w(\mathcal Q'_1)$ for each surviving bulk hit (occurring independently with probability $k/(2N)$), and conservatively charge $2^{-b}$ for the weight increase at every old queue hit (even on discarded clauses).
    Conditional on the designated signed variable, these events are independent across clauses, so
    \begin{align*}
        \bbE X_1^* &\le K_{j+1}e^{Aw(\mathcal Q^-)} \exp\!\left(\frac{mk}{2N}(e^{2Ap}-1) +\frac{|\mathcal Q^-|k}{N}(e^{A2^{-b}}-1)\right)\\
        &\le K_{j+1}e^{Aw(\mathcal Q^-)+100k}
    \end{align*}
    for all sufficiently large $k$, where the second inequality uses $m\le(\log 2)n/p$ (as $a<x_\dagger<x_+$), $N\ge 0.9n$, and $|\mathcal Q^-|\le n/4$, giving exponent coefficient $(\log 2)(e^{2Ap}-1)/(1.8p)+(e^{A2^{-b}}-1)/3.6\to (2A\log 2)/1.8<99$.
    Since $K_{j+1}/K_j\le e$, the exceptional cost divided by $K_je^{Aw(\mathcal Q^-)}2^{-l}$ is at most $F_k(l)=2^{s+1}l(3\theta)^{l-1}e^{100k+1}$.
    Because $F_k(l+1)/F_k(l)\le 6k^{-3}<1$ for large $k$, the maximum over $l\in[b,k]$ is attained at $l=b=\lfloor k/2\rfloor$, where
    \[
        \log F_k(b)=k\left(100+\tfrac{1}{2}\log 3-\tfrac{3}{2}\log k\right)+O(\log k)\longrightarrow-\infty
    \]
    as $k\to\infty$, and hence $F_k(l)<10^{-4}$ for all sufficiently large $k$.
    Adding the two contributions and using $1+(s+2\cdot10^{-4})2^{-l}\le \exp(A2^{-l})$ completes the induction.
\end{proof}

The coefficient of $k$ in the bound on $\log F_k(b)$ is negative only for $k>3^{1/3}e^{200/3}\approx1.29\times10^{29}$.
This restriction is specific to our estimate of the rare-literal contribution.

\paragraph{Application to one additional clause.}
For \cref{lem:logmoment} (and again in \eqref{eq:shortpath} and \cref{lem:single} below), take
\[
    J=\lceil16\log n\rceil,\qquad q_n=\lceil(\log n)^2\rceil,\qquad M_*=n^8 .
\]
These choices satisfy the hypotheses of \cref{lem:shortqueue} for all sufficiently large $n$, and in particular $K_0\le 2$.
For an ordinary formula on $n$ variables with at most $m$ clauses, we have $\Prb(\mathcal H_0^c)=O_k(n^{-3})$.
Indeed, two clauses violating \eqref{eq:queue-expansion} must share at least five variables, which occurs with probability $O_k(n^{-5})$ for a fixed pair and hence $O_k(n^{-3})$ after a union bound over at most $\binom{m}{2}$ pairs.
For each $3\le l\le q_n$, a union bound gives
\begin{equation}\label{eq:expansion-union}
    \binom ml\binom n{(k-2)l}\left(\frac{(k-2)l}{n}\right)^{kl} \le (C_k l/n)^l,\qquad C_k=e^{k+1}2^k k^2 ,
\end{equation}
and the ratio of consecutive upper bounds is at most $eC_k(l+1)/n$.

\begin{lemma}\label{lem:logmoment}
    Uniformly in deterministic $i<m$, we have $\bbE T_i^2=O_{k,a}(1)$ and $\Var Q_j^f=O_{k,a}(n)$ for every $j\le m$.
\end{lemma}
\begin{proof}
    Set $V_i=\bigl(\log(Z(F_i)/\max(Z(F_{i+1}),L_i))\bigr)_+$, interpreting the value as zero when $Z(F_i)=0$.
    We claim that $0\le T_i\le V_i+\|B'\|_\infty$.
    Indeed, if $Z(F_i)\le L_i$, then $Q_i^f=\log L_i$ and $Q_{i+1}^f\ge\log L_{i+1}$, so $T_i\le\log(L_i/L_{i+1})\le\|B'\|_\infty$; if $Z(F_i)>L_i$, then $L_{i+1}\le L_i$ implies $\max(Z(F_{i+1}),L_{i+1})\ge\frac{L_{i+1}}{L_i}\max(Z(F_{i+1}),L_i)$, and taking logarithms again yields $T_i\le V_i+\log(L_i/L_{i+1})\le V_i+\|B'\|_\infty$.
    For $0<t\le t_0\defeq 4\log n/s$, the event $V_i>t$ implies $X>e^{st}$ for the queue consisting of one fresh clause (since $e^{st}\le n^4<M_*$).
    By \eqref{eq:goal}, expansion for $F_{i+1}$, and \cref{lem:shortqueue} together with Markov's inequality, we obtain
    \[
        \Prb(V_i>t)\le 2 e^{Ap-st}+O_k(n^{-3})+e^{-cn}.
    \]
    Integrating $2t\,\Prb(V_i>t)$ up to $t_0$ yields an $O_{k,a}(1)$ contribution, while above $t_0$ the bound $V_i\le n\log 2$ (from $L_i\ge 1$) gives a contribution of at most $(n\log 2)^2\Prb(V_i>t_0)=O_{k,a}(n^{-1})$.
    Hence $\bbE T_i^2=O_{k,a}(1)$.

    To bound the variance, the case $j=0$ is immediate.
    For $j\ge 1$, let $Q_j^{f,(l)}$ be obtained from $Q_j^f$ by resampling the $l$-th clause independently.
    Deleting the $l$-th clause from both the original and the resampled lists yields the same $(j-1)$-clause formula; subtracting $Q_j^f$ and $Q_j^{f,(l)}$ from the floored logarithm of this common formula (with floor $L_{j-1}$) produces two random variables each having the marginal law of $T_{j-1}$.
    Therefore, the Efron--Stein inequality~\cite{BLM13} gives
    \[
        \Var Q_j^f \le \frac12\sum_{l=1}^j \bbE\big((Q_j^f-Q_j^{f,(l)})^2\big) \le 2j\,\bbE T_{j-1}^2 = O_{k,a}(n). \qedhere
    \]
\end{proof}

\subsection{Products of the denominators along deletion paths}\label{sec:shortpath}

The recursion starts with a prescribed set $R_0$ of $k^2h$ variables, called the \emph{reservoir}, and deletes at most $h$ variables, where each deleted variable either belongs to $R_0$ or shares a clause with a previously deleted variable.
Accordingly, let $\mathcal U$ consist of all subsets $U\subseteq[n]$ of size at most $h$ such that every connected component of the variable adjacency graph of $F_i$ induced by $U$ meets $R_0$, and call the sets in $\mathcal U$ \emph{reachable}; in particular, $\varnothing\in\mathcal U$.
Let $d_i(U)$ count the clauses of $F_i$ meeting $U$, and on satisfiable formulas define
\[
    D_i(U)=\frac{Z(F_i)} {2^{|U|}Z(F_i\del U)(1-p)^{d_i(U)}} .
\]
Notice that $D_i(U)$ depends only on the set $U$ of deleted variables and equals the product of the normalizing constants along any recursive path deleting precisely $U$.
Let $\mathcal L_i$ denote the event that $\mathcal P_0(F_i)$ and $\mathcal H_0(F_i)$ hold (with whichever expansion threshold $q_n$ is in force) and $Z(F_i)\ge\cB_i e^{-gn/2}$.

\begin{lemma}\label{lem:deletion-set}
    Take $J,q_n,M_*$ as in \cref{lem:shortqueue}.
    Let $K=k^2/p$, $1\le h\le\min(J,q_n-1,n/K)$, and $K_h\le2$.
    For all sufficiently large $k$ and all sufficiently large $n$, and for any $d_*>0$ such that
    \[
        skh/16+2sp d_* \le \log M_*,
    \]
    the following probability bound holds:
    \begin{equation}\label{eq:capped-path}
        \Prb\big(\mathcal L_i,\ \exists U\in\mathcal U: d_i(U)\le d_*,\ D_i(U)<e^{-kh/16}\big)\le e^{-4kh}.
    \end{equation}
    Moreover, for every $c\ge0$ and $C(c)=(e^c-1)k/p+e^c$,
    \begin{equation}\label{eq:allU}
        \bbE\sum_{\varnothing\ne U\in\mathcal U}2^{s|U|}e^{c d_i(U)} \le h(e k^2K)^h\exp\bigl((1+s\log2+C(c))h\bigr).
    \end{equation}
\end{lemma}
\begin{proof}
    We first bound the contribution of a fixed set $U$ while retaining its reachability indicator, and then use independence across clauses to sum these bounds over all reachable sets.

    \paragraph{A fixed set of deleted variables.}
    Fix $U\subseteq[n]$ of size $u\in[1,h]$.
    For each clause of $F_i$, expose its slots hitting $U$ and the variable labels in those slots; expose the literal signs in those slots only if the clause hits $U$ at least three times.
    This exposure already determines both the reachability event $\{U\in\mathcal U\}$ and $d=d_i(U)$.
    On $\mathcal H_0(F_i)$, any $l\le q_n$ clauses each hitting $U$ at least three times contain at least $(k-2)l-(k-3)l=l$ distinct variables in $U$.
    In particular, there can be at most $u$ such clauses, since otherwise any $u+1\le q_n$ such clauses would contain at least $u+1$ distinct variables in $U$, contradicting $|U|=u$.
    By Hall's marriage theorem, these clauses can be matched to distinct variables in $U$.
    Using only the exposed data, choose such a matching, pin each matched variable to satisfy its matched clause, and fix all remaining variables of $U$ arbitrarily; if no matching exists, then the event in \eqref{eq:capped-path} cannot occur for this $U$.

    For each clause hitting $U$ in $l\in\{1,2\}$ positions, its signs at those positions remain unexposed and fair, so none of its pinned literals is true with probability $2^{-l}$, independently across clauses.
    Conditional on the exposure and these survival decisions, the surviving clauses (shortened by $l$ positions) form a queue $\mathcal Q$ on an independent ordinary bulk $G=F_i\del U$.
    On $\mathcal L_i$, the child event $\mathcal P_u(G)$ holds by inheritance, and every retained subfamily of size $l'\le q_n$ lost at most $\min(u,2l')$ variables, which gives $\mathcal H_u(G\cup\mathcal Q)$ because $k-4\ge b$.
    Moreover, $Z(F_i)\ge\max(Z(G\cup\mathcal Q),L_i)$, since every solution of $G\cup\mathcal Q$ extends to a solution of $F_i$ and $Z(F_i)\ge L_i$ on $\mathcal L_i$.
    Thus, on $\mathcal L_i\cap\{d\le d_*,\ D_i(U)<e^{-kh/16}\}$, both child tests hold and
    \[
        X\ge e^{skh/16}2^{-su}(1-p)^{-sd},
    \]
    because this lower bound holds for the untruncated $s$-th power by definition of $D_i(U)$ and its logarithm is at most $skh/16+2sp d_*\le\log M_*$.
    Conditional on the exposure and survival decisions alone (without conditioning on $\mathcal L_i$, while keeping the child indicators inside the expectation), \cref{lem:shortqueue} and Markov's inequality bound the conditional probability for this $U$ by
    \[
        2e^{-skh/16}2^{su}(1-p)^{sd}e^{Aw(\mathcal Q)},
    \]
    using $K_u\le K_h\le 2$.
    Averaging over the survival decision of a clause with $l\in\{1,2\}$ hits contributes the factor
    \[
        (1-p)^s\bigl(1+2^{-l}(e^{A2^l p}-1)\bigr)\le e^{0.002p},
    \]
    by $A-s=0.001$ and Taylor's theorem, whereas each clause with at least three hits contributes only $(1-p)^s\le 1$.
    Since reachability was already determined by the first exposure, dropping the restriction $d\le d_*$ in the resulting upper bound yields a contribution from $U$ of at most
    \begin{equation}\label{eq:perU}
        2e^{-skh/16}2^{su}\bbE\bigl(\ii_{\{U\in\mathcal U\}}e^{0.002p\, d_i(U)}\bigr).
    \end{equation}

    \paragraph{Summing over the reachable sets.}
    Write $j=|U\cap R_0|$ and $H_f=|\partial f\cap U|$ for each clause index $f$.
    A reachable nonempty set $U$ satisfies $j\ge 1$ and $\sum_f(H_f-1)_+\ge u-j$, since each clause reduces the number of connected components in the induced graph on $U$ by at most $(H_f-1)_+$ and at most $j$ components remain.
    Set $z=n/(Ku)\ge 1$ and $v=ku/n$, so that $zv=p/k\le 1$.
    The factorial moment bound $\Prb(H_f\ge l)\le\binom{k}{l}(u/n)^l\le v^l/l!$ implies
    \begin{align*}
        \bbE\bigl(e^{c\ii_{\{H_f>0\}}}z^{(H_f-1)_+}\bigr) &\le 1+(e^c-1)v+e^c\sum_{l\ge2}\frac{v^l z^{l-1}}{l!}\\
        &\le 1+(e^c-1)v+e^c v^2z,
    \end{align*}
    since $zv\le 1$ and $\sum_{l\ge 2}1/l!\le 1$.
    Multiplying over the $i$ independent clauses and using $iv\le ku/p$ and $iv^2z\le u$, we deduce that for $j\ge 1$,
    \[
        \bbE\bigl(\ii_{\{U\in\mathcal U\}}e^{c d_i(U)}\bigr)\le(Ku/n)^{u-j}e^{C(c)u}.
    \]
    Summing the factor $(Ku/n)^{u-j}$ over all $U$ of fixed size $u$ gives at most
    \[
        \sum_{j=1}^u\binom{k^2h}{j}\binom{n-k^2h}{u-j}(Ku/n)^{u-j} \le (e k^2)^h K^h \sum_{l=0}^{u-1}\frac{u^l}{l!}\le (e k^2K)^h e^h,
    \]
    where we used $\binom{k^2h}{j}\le (ek^2h/j)^j\le (ek^2)^h$ (as $j\mapsto (ek^2h/j)^j$ is increasing on $[1,h]$).
    Multiplying by $2^{su}e^{C(c)u}\le e^{(s\log 2+C(c))h}$ and summing over $1\le u\le h$ establishes \eqref{eq:allU}.
    At $c=0.002p$ or $c=0$, the logarithm of the right-hand side of \eqref{eq:allU} is at most $2kh$ for sufficiently large $k$, because $\log h\le h$ and the coefficient of $h$ is at most $(\log 2+0.003)k+4\log k+O(1)$.
    Summing \eqref{eq:perU} over all nonempty $U$ and noting that $D_i(\varnothing)=1$ yields $2e^{-skh/16+2kh}\le e^{-4kh}$, proving \eqref{eq:capped-path}.
\end{proof}

For fixed $h$, take $M_*=n^8$, $d_*=\log n$, and $J,q_n$ as in the one-clause application above.
By a binomial tail bound and a union bound over all $n$ variables, the maximum variable degree is at most $(\log n)/h$ with probability $1-o_n(1)$, so $d_i(U)\le\log n$ for every $|U|\le h$ on this event.
Applying \cref{lem:deletion-set} and a union bound therefore yields, uniformly over deterministic $i$ and $R_0$,
\begin{equation}\label{eq:shortpath}
    \Prb\big(\mathcal L_i,\ \exists U\text{ reachable},\ |U|\le h,\ D_i(U)<e^{-kh/16}\big) \le e^{-4kh}+o_n(1),
\end{equation}
where the $o_n(1)$ term may depend on $h$.

\subsection{Approximating joint moments at a fixed prefix}\label{sec:fixed}

For a satisfiable formula $G$, recall that $m_G(S)$ denotes the mean of $\prod_{v\in S}\sigma_v$ over uniform solutions.
Write $b_{G,L}(v)$ for the spin mean after $L$ free BP rounds, starting from fair messages $1/2\in(0,1)$ and applying the update of \cref{sec:bethe} on directed edges (excluding the recipient clause), while combining all incoming factors at a variable.
Because starting from messages in $(0,1)$ keeps $W_0,W_1>0$ inductively at every round, this defines spin means $b_{G,L}(v)\in(-1,1)$ on every graph $G$.
Set $y_{G,L}(S)=\prod_{v\in S}b_{G,L}(v)$.
The next lemma compares a joint moment with the product of the corresponding BP marginals for an arbitrarily prescribed set $S$ of variables, requiring a lower bound on the number of solutions only at the prefix $i$ under consideration.

\begin{lemma}\label{lem:single}
    For any deterministic sequence $i=i(n)\le m$ with $\Prb(Z(F_i)<\cB_i e^{-gn/2})=o(1)$ and any fixed number of distinct deterministic labels $S=S(n)$,
    \[
        \limsup_{L\to\infty}\limsup_{n\to\infty} \bbE\left(\ii_{\{Z(F_i)>0\}} (m_{F_i}(S)-y_{F_i,L}(S))^2\right)=0 ,
    \]
    where the integrand is set to zero on the unsatisfiable event.
\end{lemma}
\begin{proof}
    We introduce a path weight that compensates for the normalizing denominators in the recursion; the hypothesis on $Z(F_i)$ is invoked only at the very end to remove this weight.

    \paragraph{The weighted error.}
    Fix integers $h,L\ge 1$ independently of $n$, with $h$ large enough that $k^2h\ge|S|$.
    At remaining depth $a'\in[0,h]$, put $j=h-a'$ and $N=n-j$, and consider an ordinary bulk $G$ of any deterministic clause count $m'\le i$ on $N$ variables.
    Let $\mathcal G_{a'}(G)$ be the event that every further deletion of at most $a'$ variables (including none) leaves at least $L_i$ solutions and at most $\cB_i^2 e^{-8gn}$ exceptional pairs.
    At positive depth, $\mathcal G_{a'}(G)$ implies $\mathcal G_{a'-1}(G\del v)$ for every variable $v$, and no high-probability guarantee is needed for these events on intermediate bulks.

    For $v\in R$, let $D$ denote its degree in $G$, set $R'=(R\setminus\{v\})\cup\bigcup_{c\ni v}(\partial c\setminus\{v\})$, and let $D_v=Z(G)/(2Z(G\del v)(1-p)^D)$ whenever $G$ is satisfiable.
    Define $\mathcal W_0=1$ on satisfiable formulas and recursively set
    \[
        \mathcal W_{a'}(G,R)=\min\big(\{1\}\cup \{D_v \mathcal W_{a'-1}(G\del v,R'):v\in R\}\big)
    \]
    on satisfiable formulas, taking $\mathcal W_{a'}=0$ on unsatisfiable formulas.
    Along any stopping path starting from $(F_i,R_0)$ and deleting a set $U$ of variables, the product of the factors $D_v$ telescopes to $D_i(U)$ because each removed clause is charged exactly once; moreover, every removed variable either belongs to $R_0$ or was exposed by an earlier removal, so $U$ is reachable.

    For any fixed $r\ge k^2h-(h-a')$ and $0\le t\le r$, define
    \[
        E_{a'}^{m'}(r,t)=\bbE\left(\ii_{\mathcal G_{a'}}\mathcal W_{a'}(G,R)^2 (m_G(S)-y_{G,L}(S))^2\right),\quad |S|=t,\quad S\subseteq R,\quad |R|=r ,
    \]
    with the integrand set to zero outside $\mathcal G_{a'}$.
    By permutation invariance, every fixed nested pair $S\subseteq R$ of sizes $(t,r)$ yields the same expectation as a uniformly random nested pair of those sizes.
    Write $\overline E_{a'}(r,t)=\limsup_{n\to\infty}\max_{m'\le i}E_{a'}^{m'}(r,t)$.
    Observe that all squared errors are at most $4$ and that the $t=0$ coordinate has zero error.
    Set $\lambda=1/8$.
    We prove by induction on $a'\in[0,h]$ that, for all fixed $r,t$ in the stated range,
    \begin{equation}\label{eq:weighted}
        \overline E_{a'}(r,t)\le 4\lambda^t e^{-ka'/3}+C_k e^{4ka'}\eta,\qquad \eta=e^{-k^2h/256}+e^{-kL/4},
    \end{equation}
    where $C_k$ depends only on $k$.

    \paragraph{Tree approximation and the base case.}
    For fixed $r$ and $L$, the neighborhoods of the $r$ variables of $R$ through $L+1$ variable generations couple to independent signed Poisson trees of rate $km'/N$ with error $o_n(1)$, uniformly in $m'\le i$.
    Indeed, fix a large integer cutoff $M_0$ on the total number of explored variables and clauses, using the uniform finiteness of the expected tree size through depth $L+1$.
    After testing $u$ variables and exposing $d$ clause indices, the number of fresh clauses meeting the next variable is $\Bin(m'-d,k/(N-u))$ on the unexposed indices, so at fixed cutoff $M_0$ both its total variation distance to the corresponding Poisson law and the probability of any variable collision are $O_{k,M_0}(1/n)$; sending $n\to\infty$ and then $M_0\to\infty$ removes the cutoff.
    Furthermore, the pivot degree satisfies $\bbE e^{cD}\le\exp\bigl((2k/p)(e^c-1)\bigr)$ for every fixed $c>0$, and the tree moment and square contraction bounds in the proof of \cref{lem:tree-input} remain valid for densities up to $2/p$ (corresponding to rates up to $2k/p$).

    For the base case $a'=0$, let $\sigma,\tau$ be independent uniform solutions of $G$ on $\mathcal G_0$.
    Averaging over a uniform $t$-subset $S$ ($t\ge 1$) and comparing sampling without replacement to sampling with replacement (where the probability of a repeated variable is at most $\binom{t}{2}/N$) yields
    \[
        \bbE_S m_G(S)^2 =\bbE_{\sigma,\tau}\Biggl(\biggl(\frac1N\sum_v\sigma_v\tau_v\biggr)^t\Biggr) +O(t^2/N) \le \theta^t+e^{-6gn}+O(t^2/N).
    \]
    For the BP product, discard $\mathcal G_0$ and apply the independent tree coupling together with \eqref{eq:tree}, which bounds the expectation of each squared spin mean by $4k^2p<\lambda/2$.
    Using $(x-y)^2\le 2x^2+2y^2$ therefore yields $\overline E_0(r,t)\le 4\lambda^t$.

    \paragraph{Expansion at the pivot.}
    At positive depth $a'\ge 1$ and $t\ge 1$, take $S$ uniform of size $t$ within fixed $R$, pick $v$ uniformly in $S$, and set $T=S\setminus\{v\}$; conditional on $v$, the set $T$ is uniform among $(t-1)$-subsets of $R\setminus\{v\}$.
    Let $s_{cu}$ denote the falsifying spin for variable $u$ in clause $c$.
    Dividing the satisfaction indicator of each clause $c\ni v$ by $1-p$ yields the expansion
    \[
        1-\frac p{1-p}\sum_{\varnothing\ne C\subseteq\partial c} \prod_{u\in C}s_{cu}\sigma_u .
    \]
    A pattern $I$ selects a subset $C\subseteq\partial c$ for each clause $c\ni v$.
    Write $c_I$ for $(-p/(1-p))$ raised to the number of nonempty choices, $\chi_I$ for the product of the selected signs, $\pi_I\in\{0,1\}$ for the parity of the number of times $v$ is selected, and $B_I$ for the set of nonpivot variables selected an odd number of times.
    Under a uniform spin at $v$ independent of a uniform solution of $G'=G\del v$, the normalized product of the incident clause indicators has expectation $D_v$, while multiplying by $\sigma_v\prod_{u\in T}\sigma_u$ before taking this expectation selects precisely the patterns with $\pi_I=1$.
    Hence, on $\mathcal G_{a'}$,
    \begin{equation}\label{eq:walsh-true}
    \begin{aligned}
        D_v&=\sum_{\pi_I=0}c_I\chi_I m_{G'}(B_I),\\
        N_v(T)=D_v m_G(T\cup\{v\}) &=\sum_{\pi_I=1}c_I\chi_I m_{G'}(T\sym B_I).
    \end{aligned}
    \end{equation}

    \paragraph{The error in one BP update.}
    Replacing the true child moments by the child BP products $y_{G',L}$ in the same two sums defines $D^*$ and $N^*$.
    With $y=y_{G,L}(T\cup\{v\})$, set $H_L=N^*-D^*y$.
    Consider the product measure $\nu$ on $\{-1,+1\}^{V(G)}$ under which $v$ has a uniform spin and each $u\ne v$ has independent spin mean $b_{G',L}(u)$.
    Then $D^*=(1-p)^{-D}\bbE_\nu\bigl[\prod_{c\ni v}\ii_{\{c\text{ satisfied}\}}\bigr]$ and $N^*=(1-p)^{-D}\bbE_\nu\bigl[\sigma_v(\prod_{u\in T}\sigma_u)\prod_{c\ni v}\ii_{\{c\text{ satisfied}\}}\bigr]$, so $0\le D^*\le(1-p)^{-D}$ and $|N^*|\le D^*$, which implies $|H_L|\le 2(1-p)^{-D}$ on every graph.
    On the event that the depth-$(L+1)$ neighborhoods of the $r$ variables in $R$ are disjoint trees, the other roots in $T$ are unaffected by deleting $v$ and each child mean on $G'$ at a neighbor of $v$ is precisely the depth-$L$ directed BP message to the removed clause, so the BP update gives
    \[
        H_L=D^*(b_{G,L+1}(v)-b_{G,L}(v))\,y_{G,L}(T).
    \]
    By the square contraction bound in the proof of \cref{lem:tree-input} and the $1/2$-Lipschitzness of $b=\tanh(X/2)$, successive depths on the coupled Poisson tree satisfy $\bbE[(b_{L+1}-b_L)^2]\le C_{k,0} e^{-kL/2}$ (with a constant $C_{k,0}$ independent of the inductive constant $C_k$ in \eqref{eq:weighted}), and since $|b_{L+1}-b_L|\le 2$, its fourth moment is at most four times its second moment.
    Meanwhile, the fourth moment of $D^*$ is bounded via the exponential moment of $D$, and the tree-coupling failure contributes $o_n(1)$ by the same degree bound.
    Applying the Cauchy--Schwarz inequality therefore yields $\limsup_{n\to\infty}\max_{m'\le i}\bbE H_L^2\le C_{k,1} e^{-kL/4}$ for a constant $C_{k,1}$ depending only on $k$.

    \paragraph{Averaging over the incidence signs.}
    Call the layer $R\setminus\{v\}$ \emph{bad} if the average of $b_{G,L}(u)^2$ over $u\in R\setminus\{v\}$ exceeds $\lambda$.
    By the independent tree coupling and Hoeffding's inequality (since each squared tree mean has expectation at most $\lambda/2$), a layer is bad with probability at most $e^{-(r-1)/128}+o_n(1)$, contributing at most $4e^{-(r-1)/128}+o_n(1)$ to $E_{a'}^{m'}(r,t)$.
    On a good layer, the elementary symmetric mean inequality bounds the average of $y^2$ over $T$ by $\lambda^{t-1}$.
    On the parent event $\mathcal G_{a'}$, we have
    \[
        D_v(m_G(T\cup\{v\})-y) =(N_v-N^*)-(D_v-D^*)y+H_L .
    \]
    Writing $\mathcal W'=\mathcal W_{a'-1}(G',R')$ and using $\mathcal W_{a'}\le D_v\mathcal W'$, we bound the squared weighted error by
    \[
        3(\mathcal W')^2\big((N_v-N^*)^2+(D_v-D^*)^2y^2+H_L^2\big).
    \]
    Conditional on $G$, $R$, and $v$, both $(D_v-D^*)^2$ and the good-layer event are independent of $T$, so averaging first over $T$ bounds the contribution of $y^2$ on a good layer by $\lambda^{t-1}$.

    For every signing of the removed clauses, extend each child error $m_{G'}(A)-y_{G',L}(A)$ by zero outside $\mathcal G_{a'-1}(G')$, so that $N_v-N^*$ and $D_v-D^*$ equal the resulting pattern sums on $\mathcal G_{a'}$.
    Drop both the parent and good-layer indicators from the resulting nonnegative squared sums.
    Conditional on $R$, $v$, $T$, the incident clause indices, their unsigned variable positions, and $G'$, the child errors and $\mathcal W'$ are fixed while all signs of the removed clauses are independent and fair; distinct patterns are therefore orthogonal in these signs even when variable labels repeat.
    Next, integrate over $G'$ conditional only on the remaining data: under this conditioning, the $m'-D$ missed clauses form an ordinary independent formula on $N-1$ variables, with $0\le m'-D\le i$ and $|R'|\ge r-1\ge k^2h-(h-(a'-1))$, while $R'$ and each query set $A_I$ are fixed.
    This bounds the two difference contributions together by
    \begin{equation}\label{eq:bI-AI}
        3\,\bbE\sum_{I\ne\varnothing} b_I c_I^2 E_{a'-1}^{m'-D}(|R'|,|A_I|), \qquad (b_I,A_I)= \begin{cases}
            (1,T\sym B_I),&\pi_I=1,\\
            (\lambda^{t-1},B_I),&\pi_I=0 .
        \end{cases}
    \end{equation}
    Here, the empty pattern has zero error, and no neighborhood, layer, or parent test remains in the law of the child.

    \paragraph{Closing the induction.}
    Fix a degree cutoff $d_*$.
    On the event $D\le d_*$, collisions with old labels in $R$ or among fresh labels occur with probability $O_{k,r,d_*}(1/n)$; in the absence of collisions, $|R'|=r-1+(k-1)D$ and every pattern $I$ with $l$ selected nonpivot slots satisfies $b_I\lambda^{|A_I|}\le\lambda^{t-1}4^{-l}$.
    Since only finitely many child sizes occur when $D\le d_*$, the inductive $\limsup$ bounds apply to all of them with $o_n(1)$ slack.
    Beyond the cutoff ($D>d_*$), we use $E_{a'-1}^{m'-D}\le 4$ and $\sum_I c_I^2=(1-p)^{-D}$, whose tail expectation tends to zero uniformly as $d_*\to\infty$ by the exponential moment of $D$.
    Sending $n\to\infty$ and then $d_*\to\infty$ extends the coefficient bounds to all degrees.
    Explicitly, with $z_0=p/(1-p)$,
    \[
        \bbE\sum_{I\ne\varnothing}c_I^2\,4^{-l} =\bbE\bigl(1+z_0^2(2(5/4)^{k-1}-1)\bigr)^D-1\le e^{-0.42k}, \qquad \bbE(1-p)^{-D}\le e^{3k},
    \]
    where the first estimate follows from the degree exponential moment and $\log(8/5)>0.42$.
    Substituting the induction hypothesis therefore gives
    \[
        \overline E_{a'}(r,t) \le 12\lambda^{t-1}e^{-k(a'-1)/3-0.42k} +3C_k e^{4k(a'-1)+3k}\eta+C'_k\eta,
    \]
    where the final term absorbs both the BP update error and the bad-layer probability, using that $a'\ge 1$ gives $r-1\ge (k^2-1)h$ (and hence $e^{-(r-1)/128}\le e^{-k^2h/256}$ for large $k$).
    For sufficiently large $k$, we have $3e^{-(0.42-1/3)k}\le\lambda$ and $3e^{-k}\le 1/2$, so choosing $C_k\ge 2C'_k$ proves \eqref{eq:weighted}.

    \paragraph{Removing the weight.}
    Finally, pad the original label set $S$ to a fixed reservoir $R_0$ of size $k^2h$.
    Only now do we invoke the hypothesis $\Prb(Z(F_i)<\cB_i e^{-gn/2})=o(1)$, which together with expansion and \eqref{eq:goal} gives $\Prb(\mathcal L_i^c)=o(1)$.
    For fixed $h$, once $n$ is large enough that $h\le\rho n$ and $h\log 2\le gn/2$, the inequality $Z(F_i\del U)\ge 2^{-|U|}Z(F_i)$ ensures that $\mathcal L_i$ implies $\mathcal G_h$.
    Removing the weight $\mathcal W_h$ via \eqref{eq:shortpath} bounds the $\limsup_{n\to\infty}$ of the unweighted mean squared error by
    \[
        4e^{-4kh}+e^{kh/8} \big(4\lambda^{|S|}e^{-kh/3}+C_k e^{4kh}\eta\big).
    \]
    Setting $h=\lfloor L/32\rfloor$ for each sufficiently large fixed $L$ and then letting $L\to\infty$ makes all exponents strictly negative for sufficiently large $k$, completing the proof.
\end{proof}

\subsection{The first crossing of the expected logarithm}

\begin{proof}[Proof of \cref{pr:bootstrap}]
    Let $j_*$ be the first index $j\le m$ satisfying $\bbE Q_j^f<nB(j/n)-gn/8$, or set $j_*=m+1$ if no such index exists; note that $j_*$ is deterministic and positive since $Q_0^f=n\log 2=nB(0)$.
    For every $i<\min(j_*,m)$, we have $\bbE Q_i^f\ge nB(i/n)-gn/8$.
    Since $\bbE T_i\le C_{k,a}$ by \cref{lem:logmoment} and $B$ is nonincreasing, we also obtain $\bbE Q_{i+1}^f\ge nB((i+1)/n)-gn/8-C_{k,a}$, even when $i+1=j_*$.
    Because the threshold $\cB_l e^{-gn/2}$ exceeds the floor $L_l=\cB_l e^{-gn}$, applying Chebyshev's inequality separately at each of the two indices $l\in\{i,i+1\}$ with the variance bound of \cref{lem:logmoment} gives, uniformly for $i<\min(j_*,m)$,
    \[
        \Prb(Z(F_l)<\cB_l e^{-gn/2})=O_{k,a}(1/n) \qquad(l=i,i+1).
    \]
    Notice that this requires no simultaneous good event and relies only on the single-prefix comparison at $i$.

    \paragraph{The expected increment.}
    Consider any subsequence $n_r\to\infty$ and any deterministic sequence of indices $i=i(n_r)<\min(j_*,m)$ such that $i/n_r\to z\in[0,a]$; note that \cref{lem:logmoment,lem:single} hold identically along any subsequence $n_r\to\infty$.
    Condition on the independent $(i+1)$-st clause $c$, with falsifying spins $s_{cv}$.
    Whenever $Z(F_i)>0$, its exact survival ratio is
    \[
        1-p\sum_{S\subseteq\partial c} \left(\prod_{v\in S}s_{cv}\right)m_{F_i}(S),
    \]
    and replacing these moments by their BP products defines
    \[
        U_{i,L}=1-\prod_{v\in\partial c}\frac{1+s_{cv}b_{F_i,L}(v)}2 .
    \]
    By Jensen's inequality, the squared difference between the true ratio and $U_{i,L}$ is bounded by the average of the $2^k$ squared moment errors.
    Because $c$ is independent of $F_i$, \cref{lem:single} applies to each of these $2^k$ terms uniformly over labels by permutation invariance (preceding any restriction to the two high-probability events above).
    Since the true ratio equals $e^{-T_i}$ except with probability $O_{k,a}(1/n_r)$, and both $e^{-T_i}$ and $U_{i,L}$ lie in $[0,1]$, it follows that
    \[
        \limsup_{L\to\infty}\limsup_{r\to\infty} \bbE|e^{-T_i}-U_{i,L}|^2=0 .
    \]
    At fixed $L$, the independent tree coupling gives the weak limit of $U_{i,L}$, and letting $L\to\infty$ yields $1-\prod_{j=1}^k Q_j$ with independent $Q_j\sim\mu_z$.
    Testing against bounded Lipschitz functions shows that $e^{-T_i}$ converges in distribution to this same limit, which is strictly positive almost surely by \eqref{eq:tree}.
    Taking negative logarithms and invoking uniform integrability from the uniform $L^2$ bound in \cref{lem:logmoment} gives $\bbE T_i\to-\ell_z$.
    Since this holds along every subsequence for which $i/n$ converges, compactness of $[0,a]$ and continuity of $z\mapsto\ell_z$ imply
    \[
        \sup_{i<\min(j_*,m)}|\bbE T_i+\ell_{i/n}|=o(1).
    \]

    \paragraph{Ruling out a crossing.}
    For every $j\le\min(j_*,m)$, summing the expected increments gives, uniformly in $j$,
    \[
        \bbE Q_j^f=n\log2-\sum_{i=0}^{j-1}\bbE T_i =n\log2+\sum_{i=0}^{j-1}\ell_{i/n}+o(n)=nB(j/n)+o(n),
    \]
    where the last equality follows from $B'=\ell$ and the continuity of $\ell$.
    In particular, this estimate applies at $j_*$ itself whenever $j_*\le m$, contradicting the definition of $j_*$ for all sufficiently large $n$; hence $j_*=m+1$ for all large $n$.

    Now choose a fixed-size grid of indices containing $0$ and $m$ along which successive changes in $nB(j/n)$ are at most $gn/4$, which is possible because $\|B'\|_\infty<\infty$.
    By Chebyshev's inequality, the mean estimate above, and \cref{lem:logmoment}, we have $Q_j^f\ge nB(j/n)-gn/4$ simultaneously at all grid points except with probability $O_{k,a}(1/n)$.
    Because $nB(j/n)-gn/4>\log L_j$, on this event every grid count exceeds its floor and satisfies $Z(F_j)\ge\cB_j e^{-gn/4}$.
    Passing from each intermediate index to the next grid point to its right and using monotonicity of $Z(F_j)$ then yields $Z(F_j)\ge\cB_j e^{-gn/2}$ simultaneously for all $j\le m$.
    At $j=m$, the variance bound and the inactivity of the floor yield $n^{-1}\log Z(F_m)\to B(a)$ in probability.
    This excludes all densities below $x_\dagger$ from $\mathcal D_k$, while \cref{lem:loss-above-crossing} shows $(x_\dagger,x_+]\subseteq\mathcal D_k$; thus $\alphaBethe(k)=\inf\mathcal D_k=x_\dagger$ regardless of whether $x_\dagger\in\mathcal D_k$.
\end{proof}

\begin{proof}[Proof of \cref{th:structure}]
    Let $x_\dagger$ be the unique crossing in $I$ given by \cref{lem:cross}.
    For every fixed $0\le a<x_\dagger$, \cref{pr:bootstrap} establishes convergence of the free entropy to $B(a)$, while the simultaneous bound \eqref{eq:goal} was proved in \cref{sec:conclude} and \cref{lem:loss-above-crossing} gives $(x_\dagger,x_+]\subseteq\mathcal D_k$.
\end{proof}

\subsection{Dependence on the distance from the crossing}

The following proposition shows why the deletion budget and the exponent in the exceptional-pair estimate \eqref{eq:goal} must depend on $a$.

\begin{proposition}\label{pr:loss}
    For every sufficiently large fixed $k$ and every $x_-<a<x_\dagger$, suppose the bound on the pair count in \eqref{eq:goal} holds with probability tending to one.
    Then for any fixed $0\le r\le\min(\rho,1/(2k))$ such that $y=a(1-r)^{k-1}>x_-$,
    \begin{equation}\label{eq:loss}
        8g+\frac{k r}{16}\ \le\ B(a)-\su(a).
    \end{equation}
    In particular, as $a\uparrow x_\dagger$ at fixed $k$, necessarily $g=O(p(x_\dagger-a))$ and $\rho=O(p(x_\dagger-a)/k)$.
    No fixed positive gap works for the full list of prefixes up to or past $x_\dagger$, even without deletions, and with any positive deletion budget even the single prefix at $x_\dagger$ fails the bound with $g=0$ with probability tending to one.
\end{proposition}
\begin{proof}
    We first show that for each fixed $z\in(x_-,x_\dagger)$ and every $\eps>0$, with probability tending to one:
    \[
        \cE_\theta(F_{\lfloor zn\rfloor})\ge \exp\bigl(n(B(z)+\su(z)-\eps)\bigr).
    \]
    Indeed, apply \eqref{eq:ball} with tolerance $\eps/4$ to obtain a constant $b>0$.
    By \cref{pr:bootstrap} and continuity of $B$, with high probability $Z(F_{\lfloor zn\rfloor})\ge\exp\bigl(n(B(\lfloor zn\rfloor/n)-\min(b/2,\eps/4))\bigr)$.
    For large $n$, at least half of these solutions lie outside the exceptional set of \eqref{eq:ball}, and every neighbor of a nonexceptional solution in its Hamming ball of radius $\theta n$ has overlap at least $1-2\theta>\theta$.
    Counting each ordered pair by its first coordinate establishes the lower bound.

    Now also allow $a=x_\dagger$ provided $r>0$ and $y>x_-$.
    Delete a deterministic set of $\lfloor rn\rfloor$ variables from $F_{\lfloor an\rfloor}$, leaving $N=n-\lfloor rn\rfloor$ variables.
    The number $J$ of surviving clauses is binomial with success probability $(N)_k/(n)_k$, so $J/N\to y$ in probability.
    Conditional on $J$, the retained list is an ordinary independent formula on $N$ variables, which can be realized as the first $J$ clauses of a fresh sequence independent of $J$.
    For any fixed $z\in(y,x_\dagger)$, we have $J\le\lfloor zN\rfloor$ with high probability, and because adding clauses can only decrease the pair count $\cE_\theta$, applying the previous bound at $z$ and letting $z\downarrow y$ by continuity yields a lower bound of $\exp\bigl(n((1-r)(B(y)+\su(y))-\eps)\bigr)$ on the deleted pair count with high probability, for every fixed $\eps>0$.

    Write $P_0=B+\su$.
    By the slope bounds in \eqref{eq:tree} and \cref{pr:slope}, we have $P_0(y)\ge P_0(a)+p(a-y)/2$.
    Using $1-(1-r)^{k-1}\ge(k-1)r/2$, $pa>\log2-k^{-2}$, and $P_0(a)\le 2\log 2$, we obtain
    \[
        (1-r)P_0(y)\ge P_0(a)+ r\big((1-r)pa(k-1)/4-P_0(a)\big)\ge P_0(a)+kr/16
    \]
    for sufficiently large $k$.
    Comparing this with $2B(a)-8g$ establishes \eqref{eq:loss} and, at $a=x_\dagger$, yields the stated violation with $g=0$ for any sufficiently small fixed $r>0$.
    For $a$ near $x_\dagger$, there exists a fixed $r_0>0$ (depending only on $k$) that is admissible apart from the deletion budget, so we may take $r=\min(\rho,r_0)$.
    Since $|B'|=O(p)$ (by the proof of \cref{lem:tree-input}) and $|\su(a)-\su(x_\dagger)|\le\frac12 p(x_\dagger-a)$ by \cref{pr:slope}, the right-hand side of \eqref{eq:loss} is $O(p(x_\dagger-a))$.
    As $a\uparrow x_\dagger$, this forces $\rho<r_0$ eventually and yields both $g=O(p(x_\dagger-a))$ and $\rho=O(p(x_\dagger-a)/k)$.
    Even with $r=0$, letting fixed prefixes approach $x_\dagger$ rules out any uniform positive gap $g$.
    Note that these obstructions concern only the specific normalization and simultaneous tests in \eqref{eq:goal}; they do not imply any computational lower bound.
\end{proof}

\subsection{Asymptotic location of the Bethe threshold}\label{sec:location}

By \cref{pr:bootstrap}, the Bethe threshold equals the entropy crossing $x_\dagger$.
We now locate this crossing up to an additive $o_k(1)$ term.
By \eqref{eq:tree}, an error of order $p$ in $B(x_\dagger)$ corresponds to a constant-order error in $x_\dagger$, so our goal is to establish $B(x_\dagger)=p\log 2+o_k(p)$.

There are two ways of estimating $K_{F_j}(\sigma)$.
For a fixed assignment $\sigma$, conditioning on $\sigma\in\Sol(F_j)$ makes the numbers of clauses supported by the different variables straightforward to analyze after Poissonization.
On the other hand, \eqref{eq:ball} estimates $K_{F_j}(\sigma)$ for all but a small number of solutions of the ordinary random formula.
To compare the two estimates, it suffices to find a single solution that satisfies both; only this final step invokes \cref{pr:bootstrap}.

\begin{lemma}[The size of a planted Hamming ball]\label{lem:planted}
    Fix $0<\zeta<1/100$.
    For sufficiently large $k$ and then $n$, let $j/n\in I$ and fix an assignment $\sigma$.
    Conditional on $\sigma\in\Sol(F_j)$, with probability at least $1-e^{-c_\zeta pn}$,
    \[
        (1-2\zeta)p\log2\le n^{-1}\log K_{F_j}(\sigma) \le p(\log2+4\zeta),
    \]
    where $c_\zeta>0$ is independent of sufficiently large $k$.
\end{lemma}
\begin{proof}
    In the planted model, each clause independently chooses a uniformly random $k$-subset of variables and draws its set of true literals uniformly among the $2^k-1$ nonempty subsets.
    First replace the number of clauses by a $\Poi(j)$ random variable.
    Recall that a clause supports $v$ if its only true literal under $\sigma$ is at $v$.
    By Poisson thinning, the supports at distinct variables $v$ form independent Poisson processes of mean
    \[
        \ell=\frac{jkp}{n(1-p)}=k\log2+O(1/k),
    \]
    and in each support the other $k-1$ variables form a uniformly random subset of the remaining $n-1$ variables.
    Let $A$ be the set of variables with no support.
    Its size follows a binomial distribution with success probability $e^{-\ell}=(1+O(1/k))p$, so for sufficiently large $k$ a Chernoff bound gives $(1-\zeta)pn\le |A|\le(1+\zeta)pn$ with failure probability at most $2\exp(-\zeta^2pn/20)$.

    \paragraph{Lower bound.}
    Condition on the support processes (and hence on $A$) with $(1-\zeta)pn\le|A|\le(1+\zeta)pn$.
    In the Poissonized model, clauses with two or more true literals remain independent Poisson processes.
    For each true set of $l\ge 2$ positions, the probability that all of its variables lie in $A$ is at most $(|A|/n)^l$, so the expected number of clauses with at least two true literals and \emph{all} of their true variables in $A$ is at most
    \[
        \frac{jp}{1-p}\sum_{l=2}^k\binom kl (|A|/n)^l=O(k^2p^2 n).
    \]
    For sufficiently large $k$, this mean is at most $\zeta pn/4$, and therefore the Poisson upper tail at $\zeta pn$ is at most $(e/4)^{\zeta pn}$.
    In each such clause, select one true literal and keep its variable fixed at its value under $\sigma$.
    Every remaining variable in $A$ can then be flipped freely and simultaneously, since every other clause has at least one true variable outside $A$.
    These flips remain within Hamming distance $\theta n$ because $(1+\zeta)p<\theta$, and on the events above at least $(1-2\zeta)pn$ variables of $A$ are free, yielding $K_{F_j}(\sigma)\ge 2^{(1-2\zeta)pn}$.

    \paragraph{Upper bound.}
    Condition on $A$ satisfying $(1-\zeta)pn\le|A|\le(1+\zeta)pn$.
    Outside $A$, the support processes remain independent, each conditioned to be nonempty.
    For a solution $\tau$ in the Hamming ball around $\sigma$, let $B=\{v\notin A:\tau_v\ne\sigma_v\}$ and write $|B|=yn$.
    Every support of every variable $v\in B$ must contain at least one other variable in $A\cup B$.
    For a fixed set $B$ with $0<y\le k^{-3}$, a union bound over the $k-1$ other variable positions shows that each support of $v$ hits $A\cup B$ with probability at most $q_y=2k(2p+y)$.
    By Poisson thinning, the probability that $v$ has no missing supports and at least one hitting support is at most $e^{-\ell}(e^{\ell q_y}-1)$.
    Dividing by $1-e^{-\ell}$, the probability that the support process of $v$ is nonempty, yields the conditional bound
    \[
        \frac{e^{-\ell}(e^{\ell q_y}-1)}{1-e^{-\ell}}\le C p k^2(p+y),
    \]
    since $\ell q_y=O(1/k)$.
    Conditional on $A$, these events are independent across $v\in B$, and because the test allows a support to meet any variable of $A$ regardless of whether that variable is flipped, a union bound over $B$ suffices.
    For $y\ge\zeta p/k$, the base below is at most $C e p k^2(1+k/\zeta)\le e^{-k/2}$ for sufficiently large $k$ (since $p=e^{-k\log 2}$ and $\log 2>1/2$), so the union bound over all choices of $B$ of size $yn$ gives
    \[
        \left(\frac{e}{y}C p k^2(p+y)\right)^{yn}\le e^{-kyn/2}.
    \]
    Summing over the at most $n$ possible sizes $yn\ge\zeta pn/k$ contributes at most $n e^{-\zeta pn/2}$ to the failure probability for each such $A$.
    On the complementary event, counting all subsets of $A$ together with all outside flip sets $B$ of size at most $\zeta pn/k$ yields at most
    \[
        2^{(1+\zeta)pn}\exp(nH_2(\zeta p/k))\le\exp((\log 2+4\zeta)pn)
    \]
    solutions in the ball, using $H_2(x)\le x\log(e/x)$.
    Finally, conditioning the Poisson clause count back to $j$ costs a factor $O_k(\sqrt n)$ by Stirling's formula, and reducing $c_\zeta$ absorbs this factor together with the sum of the three tail bounds.
\end{proof}

\begin{proposition}\label{pr:location}
    As $k\to\infty$,
    \[
        B(x_\dagger)=p\log2+o_k(p),\qquad x_\dagger=x_*+o_k(1),\qquad x_*=2^k\log2-\tfrac32\log2 .
    \]
\end{proposition}
\begin{proof}
    Fix $\zeta\in(0,1/100)$, take $k$ sufficiently large, and fix $z\in(x_-,x_\dagger)$.
    With $j=\lfloor zn\rfloor$ and $x=j/n$, let $X$ count the solutions of $F_j$ for which the conclusion of \cref{lem:planted} fails.
    Conditioning on each assignment being a solution and summing over all $2^n$ assignments yields
    \[
        \bbE X\le 2^n(1-p)^j e^{-c_\zeta pn} \le e^{n(B(x)-c_\zeta p/2)},
    \]
    where \eqref{eq:tree} is used only at precision $o_k(p)$.
    By Markov's inequality, $X\le e^{n(B(x)-c_\zeta p/4)}$ with high probability.
    Meanwhile, for any fixed $\eps>0$, \eqref{eq:ball} bounds the number of solutions failing the tree prediction by $e^{n(B(x)-b)}$ with high probability for some $b>0$.
    Choose $\eta\in(0,\min(b,c_\zeta p/4))$.
    By \cref{pr:bootstrap}, the total number of solutions exceeds $e^{n(B(x)-\eta)}$ with probability tending to one.
    For all sufficiently large $n$, the sum of the two exceptional counts is strictly smaller than this lower bound, so with high probability there exists at least one solution satisfying both estimates.
    By continuity of $\su$ and then letting $\eps\downarrow 0$, we obtain the deterministic inequalities
    \[
        (1-2\zeta)p\log2\le\su(z)\le p(\log2+4\zeta).
    \]
    Letting $z\uparrow x_\dagger(k)$ at this fixed $k$ (using continuity from \cref{pr:slope}, without needing any uniformity in the count slack as $z$ approaches $x_\dagger(k)$) and recalling that $B(x_\dagger(k))=\su(x_\dagger(k))$ gives
    \[
        \forall\zeta\in(0,1/100)\quad\exists k_0(\zeta)\quad\forall k\ge k_0(\zeta),\qquad
        (1-2\zeta)\log 2\le\frac{B(x_\dagger(k))}{p}\le\log 2+4\zeta .
    \]
    Taking $\liminf_{k\to\infty}$ and $\limsup_{k\to\infty}$ first, and then letting $\zeta\downarrow 0$, yields $B(x_\dagger)=\su(x_\dagger)=p\log2+o_k(p)$.
    Substituting this into \eqref{eq:tree} gives
    \[
        x_\dagger=\frac{\log2-p\log2+o_k(p)} {p+p^2/2+O(p^3)} =2^k\log2-\tfrac32\log2+o_k(1). \qedhere
    \]
\end{proof}

The leading-order expansion agrees with the cavity prediction in \cite[Eq.~(80)]{MRTS}.
The following two calculations illustrate the distinction between a typical solution count in the ordinary model and an expectation under planting.

\subsection{Close pairs and the failure of the second moment}\label{sec:close-second-moment}
Let $X_u$ count ordered pairs of solutions agreeing on $un$ coordinates, rounded to the nearest integer.
Fix a constant $C$, set $x=2^k\log2-C$, and take $u=1-p$.
The first-moment calculation in \cref{sec:pairs-fixed} gives
\[
    \begin{aligned}
        \lim_{n\to\infty}\frac1n\log\frac{\bbE X_u}{(\bbE Z)^2} &=H_2(u)-\log2+x\log\frac{1-2p+pu^k}{(1-p)^2}\\
        &=p(1+\tfrac12\log2-C)+O(k^2p^2).
    \end{aligned}
\]
Indeed, $H_2(p)=p(k\log2+1)+O(p^2)$ and the logarithmic ratio is $p+(\tfrac12-k)p^2+O(k^2p^3)$, while rounding the agreement fraction to the nearest attainable value and sampling each clause without replacement both incur vanishing error as $n\to\infty$ at fixed $k$.
The exponent is positive for fixed $C<1+\tfrac12\log2$ and sufficiently large $k$.
In particular, choosing $\frac32\log2<C<1+\frac12\log2$ gives $x<x_\dagger$ for all sufficiently large $k$, yet $\bbE X_u$ is exponentially larger than $(\bbE Z)^2$.
By contrast, \eqref{eq:goal} bounds $X_u$ by an exponentially small fraction of $\exp(2nB(x))$ on a typical formula.

\paragraph{An upper bound from planting alone.}
A direct argument also yields a strict deficit in free entropy at any fixed positive offset above $x_*$.
For any fixed $0<\delta<\log2-1/2$, set $x=x_*+\delta$, $j=\lfloor xn\rfloor$, $\zeta=\delta/100$, $M=2^n(1-p)^j$, and $K=2^{(1-2\zeta)pn}$.
For sufficiently large $k$, we have $x=x_*+\delta\in(x_-,x_+)$, so $j/n\in I$ for large $n$ and \cref{lem:planted} applies.
Moreover,
\[
    n^{-1}\log M=(\log2-\delta)p+O(p^2)+O(1/n),\qquad n^{-1}\log(K/M)\ge\delta p/2
\]
for sufficiently large $k$ and then $n$.
\Cref{lem:planted} bounds the expected number $X_{<K}$ of solutions with Hamming ball size below $K$ by $Me^{-c_\zeta pn}$.
Whenever $Z<K$, every solution has this property, so Markov's inequality gives
\[
    \Prb(Z>Me^{-c_\zeta pn/2}) \le \Prb(Z\ge K)+\Prb(X_{<K}>Me^{-c_\zeta pn/2}) \le M/K+e^{-c_\zeta pn/2}.
\]
By \eqref{eq:tree}, it follows that $n^{-1}\log Z\le B(x)-c_\zeta p/4$ with high probability.
This one-sided argument uses only planting and the tree calculation, supplying an independent verification of the upper bound on $\alphaBethe(k)$ at fixed additive offsets above $x_*$.

\section{Deterministic Approximate Counting Below the Crossing}\label{sec:long}

The argument in \cref{sec:bridge} takes $n$ to infinity before increasing the recursion depth $h$.
By contrast, the counting algorithm requires a depth $h$ of order $\log(n/\eps)$; in particular, when $\eps$ is exponentially small in $n$, the depth may be linear in $n$.
This section establishes the deterministic counting guarantee below $x_\dagger$ (\cref{pr:count-below-crossing}).
We first bound the normalizing denominators and subproblem counts along deletion paths, then present and analyze the projected recursion for joint spin moments, next prove simultaneous accuracy and worst-case bit complexity at a fixed valid cutoff $\beta$, and finally construct an effective certificate search that selects $\beta$ without knowing the distance between $m/n$ and $x_\dagger$.

Throughout Sections~\ref{sec:long-paths}--\ref{sec:implementation}, fix $0\le a<x_\dagger$ and positive constants $g,\rho$ for which \eqref{eq:goal} holds up to the required prefix limit $m\le\lfloor an\rfloor$ (these may be smaller than the constants obtained in \cref{sec:conclude}).
We keep $\cB_i=e^{nB(i/n)}$ and $L_i=\cB_i e^{-gn}$ fixed throughout each prefix calculation; in particular, changing the number of variables or clauses in a subproblem never changes $L_i$.

\subsection{Uniform bounds for deletion paths}\label{sec:long-paths}

\paragraph{A lower bound for every choice of $g$.}
For \emph{every} fixed $g>0$,
\begin{equation}\label{eq:reslack}
    \Prb(\forall i\le\lfloor an\rfloor:\ Z(F_i)\ge\cB_i e^{-gn/2}) =1-O_{k,a,g}(1/n).
\end{equation}
Indeed, take the original slack $g_*$ of \cref{pr:bootstrap} at density $a$ together with its floored logarithms, and choose a fixed-size grid of indices containing $0$ and $\lfloor an\rfloor$ along which successive changes in $nB(j/n)$ are at most $n\min(g,g_*)/4$.
By the mean estimate in \cref{pr:bootstrap}, the variance bound in \cref{lem:logmoment}, and Chebyshev's inequality, the floored logarithm falls below $nB(j/n)$ by at most $n\min(g,g_*)/4$ simultaneously at all grid points, except with probability $O_{k,a,g}(1/n)$.
Since this lower bound stays strictly above the original floor, the actual solution counts satisfy $Z(F_j)\ge\cB_j e^{-gn/4}$ at every grid point, and monotonicity of $Z(F_i)$ from the next grid point to the right yields \eqref{eq:reslack}.
In particular, the numerical value of $g_*$ is never needed below.

\begin{remark}[Simultaneous empirical local statistics below $x_\dagger$]\label{rem:simultaneous-local}
    Combining \eqref{eq:reslack} with the exponential exceptional-solution counts of \cref{pr:local,pr:ball} upgrades those counts to simultaneous probability bounds under $\mu_{F_i}$ across all prefixes in $[x_-,a]$.
    Indeed, fix $x_-<a<x_\dagger$, a radius $R\ge 1$, a tolerance $\eps>0$, and a relabeling-invariant marked observable $\phi$ of radius $R$ with $|\phi|\le 1$, and let $b,c>0$ be the constants from \cref{pr:local} (depending only on $k,R,\eps$).
    Applying \eqref{eq:rigid} to every prefix with $i/n\in[x_-,a]$ via a union bound over at most $O_k(n)$ indices (with exponentially small failure probability) and intersecting with \eqref{eq:reslack} at $g=b$ shows that, with probability $1-O_{k,a,R,\eps}(1/n)$, simultaneously for every $i$ with $i/n\in[x_-,a]$,
    \[
        \mu_{F_i}\!\left\{\sigma\in\Sol(F_i):\left|\frac1n\sum_{v=1}^n\phi_v(F_i,\sigma)-\cT_{i/n}\phi\right|>\eps\right\}\le e^{-bn/2}.
    \]
    The same argument with \cref{pr:ball} yields the simultaneous bound $\mu_{F_i}\bigl\{\sigma:|n^{-1}\log K_{F_i}(\sigma)-\su(i/n)|>\eps\bigr\}\le e^{-bn/2}$ across $i/n\in[x_-,a]$.
    By contrast, for any fixed $x_\dagger<x<\alphaSAT(k)$, the witness $\phi=h_o^{(M)}(W_t)$ from the proof of \cref{eqv:pr:local-contradiction} together with \eqref{eq:upper} shows that with high probability \emph{every} solution of $F_{\lfloor xn\rfloor}$ has empirical average $n^{-1}\sum_v\phi_v(F_{\lfloor xn\rfloor},\sigma)$ strictly below $\cT_x\phi$ by a fixed positive constant, illustrating why the absolute exceptional-count bound \eqref{eq:rigid} controls typical solutions below $x_\dagger$ yet can accommodate all solutions above $x_\dagger$.
\end{remark}

\paragraph{Choice of constants.}
Set $s=128$, $A=s+0.001$, $b=\lfloor k/2\rfloor$, and
\[
    q=2^{-k^2},\quad K=k^2/p,\quad \lambda=1/8,\quad \xi=10^{-6},\quad \omega=p^2,\quad c_0=10^{-5}.
\]
First fix $J_0$, then $\tau_0$ and $d_0$, and finally $\beta$, all positive rationals satisfying
\begin{align}
    J_0&<\min(q/16,\rho/4),\qquad \tau_0<\min(J_0/8,p),\qquad d_0=\tau_0/(16sp),\nonumber\\
    \beta&<\min\left(J_0/4,q/4,\rho/2,1/K,\tau_0/(sk), \xi/(2k^2),g/(8k),\omega\xi/(16k)\right),\label{eq:choices}\\
    H_2(\beta)&+d_0\log(2 e k\beta/(p d_0))<0.\nonumber
\end{align}
The last inequality holds for all sufficiently small $\beta>0$ once the preceding constants are fixed.
Set $J=\lfloor J_0n\rfloor$, $B_*=\exp(\tau_0 n)$, and $K_j=1+B_*e^{j-J}$.
Our analysis covers all integer depths $1\le h\le\beta n$, and the counting algorithm (\cref{alg:count}) uses only $\beta$ from these density-dependent choices.

\paragraph{A common event for all prefixes.}
Set $q_n=\lfloor q n\rfloor$ in \eqref{eq:queue-expansion}.
With $\mathcal L_i$ defined as in \cref{sec:shortpath} using this value of $q_n$, let
\[
    \mathcal A_i=\mathcal L_i\cap \big\{d_i(U)\le d_0n \text{ for all }U\subseteq[n]\text{ with }|U|\le\beta n\big\}.
\]
These events satisfy
\begin{equation}\label{eq:common}
    \Prb(\exists i\le m:\mathcal A_i^c)=O_{k,a,g,\rho,\beta}(1/n),
\end{equation}
where the implicit constant may also depend on the constants in \eqref{eq:goal} and on the auxiliary choices in \eqref{eq:choices}.
Indeed, the ratio of consecutive bounds in \eqref{eq:expansion-union} is at most $eC_k q<1/2$ up to size $q_n$ for sufficiently large $k$, so summing those bounds for the longest prefix $F_m$ together with the two-clause case gives an expansion failure probability of $O_k(n^{-3})$.
For the incidence bound at prefix $F_m$, if $m<\lceil d_0 n\rceil$ then the incidence failure event is empty; otherwise, enlarging any violating set to $\lceil\beta n\rceil$ variables (which satisfies $\lceil\beta n\rceil\le 2\beta n$ for large $n$) and choosing $\lceil d_0n\rceil$ clauses meeting it yields a failure probability of at most
\[
    \binom n{\lceil\beta n\rceil}\binom m{\lceil d_0n\rceil} (2k\beta)^{\lceil d_0n\rceil} \le\exp\!\Biggl(n\biggl(H_2(\beta)+d_0\log\frac{2 e k\beta}{p d_0}+o(1)\biggr)\Biggr),
\]
whose exponent is strictly negative by \eqref{eq:choices}.
By monotonicity, both the expansion and incidence bounds pass immediately to all shorter prefixes $i\le m$, while the remaining two requirements in $\mathcal L_i$ hold simultaneously for all $i\le m$ by \eqref{eq:goal} and \eqref{eq:reslack}.

\paragraph{The denominator and the number of reachable sets.}

With the above choices of $J$ and $q_n$, the negative-moment estimate of \cref{lem:shortqueue} applies with an exponential truncation.

\begin{lemma}\label{lem:longqueue}
    For all sufficiently large $k$ and all sufficiently large $n$, for the independent bulk and queue of \cref{lem:shortqueue}, with any deterministic bulk count up to $m$ and any finite list of lengths in $[b,k]$, for $0\le j\le J$,
    \begin{equation}\label{eq:longcap}
        \bbE\Biggl(\ii_{\mathcal P_j(G)}\ii_{\mathcal H_j(G\cup\mathcal Q)} \min\biggl(B_*,\Bigl(\frac{Z(G)} {\max(Z(G\cup\mathcal Q),L_i)}\Bigr)^s\biggr)\Biggr) \le K_j e^{A w(\mathcal Q)}.
    \end{equation}
    Moreover, $K_j\le2$ for all $j\le J/2$.
\end{lemma}
\begin{proof}
    Apply \cref{lem:shortqueue} with $M_*=B_*$.
    By \eqref{eq:choices}, we have $J<\min(\rho n,n/10)$ and $2J/(k-2-b)+1\le q_n$ for all sufficiently large $n$, as well as $\log B_*=\tau_0 n<Apn/4$.
    Finally, for $j\le J/2$, the bound $B_*e^{j-J}\le e^{\tau_0 n-J/2}<1$ (valid for large $n$ since $\tau_0<J_0/8$) gives $K_j\le 2$.
\end{proof}

For fixed $i$ and $h$, let $R_0$ be a prescribed set of $k^2h$ variables, let $\mathcal U$ denote the family of reachable sets of size at most $h$ (including the empty set), and retain the definition of $D_i(U)$ from \cref{sec:shortpath}.
\begin{lemma}\label{lem:longpaths}
    For all sufficiently large $k$ and all sufficiently large $n$, for every $0\le i\le m$, every $1\le h\le\beta n$, and every prescribed $R_0$ as above,
    \begin{align}
        \Prb(\mathcal A_i,\ \min_{U\in\mathcal U}D_i(U)<e^{-kh/16}) &\le e^{-4kh},\label{eq:longpath}\\
        \Prb(|\mathcal U|>2^{5kh}\ \text{or}\ \max_{U\in\mathcal U} d_i(U)>3k2^k h) &\le e^{-kh}+e^{-k2^kh}.\label{eq:workevent}
    \end{align}
    Moreover, the probability that all events $\mathcal A_i$ ($0\le i\le m$) hold and some $r_i=Z(F_{i+1})/Z(F_i)<1/n$ ($0\le i<m$) is at most $2m e^{Ap}n^{-s}$.
\end{lemma}
\begin{proof}
    Apply \cref{lem:deletion-set} with $d_*=d_0n$ and $M_*=B_*$.
    By \eqref{eq:choices}, we have $h\le\min(J/2,q_n-1,n/K)$ (hence $K_h\le 2$ by \cref{lem:longqueue}) and
    \[
        skh/16+2sp d_0n\le (sk\beta/16+2sp d_0)n<\tau_0n=\log B_*.
    \]
    Since every $U\in\mathcal U$ satisfies $d_i(U)\le d_0 n$ on $\mathcal A_i$, \eqref{eq:capped-path} yields \eqref{eq:longpath}.

    For \eqref{eq:workevent}, apply \eqref{eq:allU} at $c=0$ and $c=1$.
    Using $2^{s|U|}\ge 1$ for every $U\in\mathcal U$ and accounting for the empty set (for which $d_i(\varnothing)=0$), we obtain
    \[
        \bbE|\mathcal U|\le e^{2kh},\qquad \bbE\sum_{U\in\mathcal U}e^{d_i(U)}\le e^{2k2^kh}
    \]
    for all sufficiently large $k$, since $e-1<2$.
    Applying Markov's inequality to each bound (using $5\log 2>3$ for the first) and taking a union bound proves \eqref{eq:workevent}.

    Finally, apply \eqref{eq:longcap} to a single fresh clause at $j=0$.
    On $\mathcal A_i\cap\mathcal A_{i+1}$, both $\mathcal P_0(F_i)$ and $\mathcal H_0(F_{i+1})$ hold, and $Z(F_{i+1})/L_i\ge e^{gn/2-\|B'\|_\infty}\ge1$ for all sufficiently large $n$.
    Consequently, whenever $r_i<1/n$, the truncated random variable in \eqref{eq:longcap} exceeds $n^s$ for all sufficiently large $n$ (since $B_*=e^{\tau_0 n}>n^s$).
    Because $K_0\le 2$, Markov's inequality and a union bound over $0\le i<m$ prove the final assertion.
\end{proof}

\subsection{The recursive algorithm}\label{sec:moments}

We now present a deterministic procedure for estimating $m_G(S)$ simultaneously for all subsets $S$ of a reservoir $R$.
Recall the pivot expansion at a variable $v$ from \cref{sec:fixed}.
A key difficulty in applying this expansion recursively is that the estimated denominator may be arbitrarily close to zero.
To prevent blowup, the algorithm projects the quotient onto a Euclidean ball with a separate radius for each cardinality of $S$, where the radii are guided by an overlap estimate for two independent solutions.

We first consider the recursion without any restriction on running time; it defines a deterministic function on every signed formula, including unsatisfiable formulas.
The work-limited algorithm in \cref{sec:bits} (implemented in \cref{sec:implementation}) imposes work limits only after the error bound has been established.

Let $h$ be the initial depth, and set $P=k^2h$ and $\Delta=2^{-P}$ throughout the recursion.
A recursive call takes as input a formula $G$, a reservoir $R$ of variables of $G$, and the remaining depth $u$, and returns a table $(\widehat m(S))_{S\subseteq R}$.
At positive depth, for every $v\in R$ the procedure makes one child call with
\[
    G'=G\del v,\qquad R'=(R\setminus\{v\})\cup\bigcup_{f\ni v}(\partial f\setminus\{v\}), \qquad u'=u-1,
\]
returning a table $\widehat m'$.
For each incident clause $f$, let $s_{fx}$ denote the falsifying spin at variable $x$.
The normalized satisfaction indicator of $f$ expands as
\[
    1-\frac{p}{1-p}\sum_{\varnothing\ne C\subseteq\partial f} \prod_{x\in C}s_{fx}\sigma_x .
\]
A pattern $I$ selects one subset $C\subseteq\partial f$ for each incident clause $f$.
Let $c_I=(-p/(1-p))^{\#\text{nonempty choices}}$, let $\chi_I$ be the product of the selected signs, let $\pi_I\in\{0,1\}$ be the pivot parity, and let $B_I$ be the set of nonpivot variables selected an odd number of times.
For every $T\subseteq R\setminus\{v\}$, form
\begin{equation}\label{eq:staralg}
    \widehat D_v=\sum_{\pi_I=0}c_I\chi_I\widehat m'(B_I),\qquad \widehat N_v(T)=\sum_{\pi_I=1}c_I\chi_I \widehat m'(T\sym B_I).
\end{equation}
Replacing $\widehat m'$ by the true child moments yields $D_v=Z(G)/(2Z(G')(1-p)^d)$ (where $d$ is the degree of $v$ in $G$) and $N_v(T)=D_v m_G(T\cup\{v\})$ on satisfiable parents, by integrating against an independent fair spin at $v$ and the uniform solution law on $G'$.
In particular, each $v\in S$ yields an expression for the same moment $m_G(S)$, and the algorithm treats all pivots symmetrically.

For $v\in R$ and $1\le t\le |R|$, write $\mathcal T_{v,t}=\{T\subseteq R\setminus\{v\}:|T|=t-1\}$.
On vectors indexed by $\mathcal T_{v,t}$, define the root mean square norm
\[
    \|y\|^2=\frac1{|\mathcal T_{v,t}|}\sum_{T\in\mathcal T_{v,t}}y_T^2.
\]
Let $\Pi_t$ denote Euclidean projection onto the ball of radius $R_*=\lambda^{(t-1)/2}$ in this norm, where $\lambda=1/8$, and let $[\,\cdot\,]_\Delta$ denote truncation toward zero to a multiple of $\Delta$, namely $[x]_\Delta=\sgn(x)\lfloor |x|/\Delta\rfloor\Delta$, applied entrywise to vectors.

\begin{algorithm}[tbp]
    \caption{$\Moments(G,R,u)$ (with fixed top-level invariants $P=k^2h$ and $\Delta=2^{-P}$)}\label{alg:moments}
    \DontPrintSemicolon
    Set $\widehat m(\varnothing)\gets1$ and $\widehat m(S)\gets0$ for every nonempty $S\subseteq R$\;
    \If{$u=0$}{\KwRet $\widehat m$\;}
    \ForEach{$v\in R$}{
        $G'\gets G\del v$,\quad $R'\gets(R\setminus\{v\})\cup\bigcup_{f\ni v}(\partial f\setminus\{v\})$\;
        $\widehat m'\gets\Moments(G',R',u-1)$\;
        Compute $\widehat D_v$ and $\widehat N_v(T)$ for all $T\subseteq R\setminus\{v\}$ by \eqref{eq:staralg}\;
        \For{$t=1,\ldots,|R|$}{
            \eIf{$\widehat D_v>0$}{
                $y\gets(\widehat N_v(T)/\widehat D_v)_{T\in\mathcal T_{v,t}}$\;
            }{
                $y\gets\mathbf 0$\;
            }
            $(z_v(T))_{T\in\mathcal T_{v,t}}\gets[\Pi_t(y)]_\Delta$\;
        }
    }
    \ForEach{nonempty $S\subseteq R$}{
        $\displaystyle\widehat m(S)\gets\left[\frac1{|S|} \sum_{v\in S}z_v(S\setminus\{v\})\right]_\Delta$\;
    }
    \KwRet $\widehat m$\;
\end{algorithm}

\Cref{alg:moments} first projects the vector for each pivot and then averages over all pivots in $S$.
Both operations commute with every permutation of the variable labels, which allows the induction hypothesis below to apply even though the child reservoir depends on the clauses incident to $v$.

\subsection{Bounding the error introduced by projection}
For any spin distribution, write $m(S)$ for its joint moments, let $\sigma,\tau$ be two independent samples, and set $z_x=\sigma_x\tau_x$, so that $m(S)^2=\bbE_{\sigma,\tau}\prod_{x\in S}z_x$.
The next lemma bounds the excess of the squared norm of the true moment vector above the squared projection radius.

\begin{lemma}\label{lem:layers}
    For all sufficiently large $k$ and $n$, suppose $N\ge n/2$ and $\Prb(|\sum z_x|>\theta N)\le e^{-6gn}$.
    For a fixed variable $v$ and a uniform $r$-subset $V$ of the remaining $N-1$ variables, let $A_l(V)$ denote the average of $m(T\cup\{v\})^2$ over all $l$-subsets $T\subseteq V$.
    For $0\le l\le r\le\xi n$,
    \[
        \bbE_V(A_l(V)-\lambda^l)_+\le 2e^{-r/10000}+e^{-6gn}.
    \]
    Moreover, the average of $m(S)^2$ over uniform $t$-subsets of all $N$ variables is at most $\lambda^t+e^{-6gn}$ for every $0\le t\le\xi n$.
\end{lemma}
\begin{proof}
    For any list of $r$ signs in $\{-1,+1\}$ with mean $\bar z$, let $K_l$ denote the average of the products over all $l$-subsets.
    Clearly, $K_0=1$ and, for $r>0$, $K_1=\bar z$.
    Multiplying an $l$-fold product by the sum of all $r$ signs and separating indices inside and outside the $l$-subset yields the recurrence
    \[
        (r-l)K_{l+1}=r\bar z K_l-lK_{l-1}\qquad(1\le l<r).
    \]
    We claim that if $|\bar z|\le 1/32$, then $|K_l|\le 16^{-l}$ for every $l\le 10^{-4}r$.
    Indeed, the cases $l=0,1$ are immediate, and the induction step follows from
    \[
        |K_{l+1}|\le16^{-l-1} \frac{16|\bar z|+256l/r}{1-l/r}\le16^{-l-1}.
    \]

    Condition on $\sigma,\tau$ satisfying $|\sum_x z_x|\le\theta N$.
    Omitting $v$ leaves $N-1$ signs whose absolute mean is at most $\theta+2/(N-1)\le 1/64$ for large $k$ and $n$.
    By Hoeffding's inequality for sampling without replacement, the absolute mean on a uniform $r$-subset $V$ exceeds $1/32$ with probability at most $2e^{-r/8192}$.
    For $1\le l\le 10^{-4}r$, convexity of the positive part gives
    \[
        \bbE_V(A_l(V)-\lambda^l)_+ \le \bbE_{V,\sigma,\tau}\big(z_vK_l(V)-\lambda^l\big)_+ \le 2e^{-r/8192}+e^{-6gn}.
    \]
    For $l>10^{-4}r$, we instead use $(A_l(V)-\lambda^l)_+\le A_l(V)$ and average over $V$ first; the resulting $l$-subset is uniform among all $l$-subsets of the $N-1$ variables other than $v$.
    Since $l\le \xi n\le 10^{-4}(N-1)$, applying the recurrence to this full list of $N-1$ signs yields
    \[
        \bbE_V A_l(V)\le 16^{-l}+e^{-6gn}\le e^{-r/10000}+e^{-6gn}.
    \]
    For $l=0$, the excess vanishes identically, proving the first bound.
    Applying the same recurrence to all $N$ signs without the factor $z_v$ establishes the second assertion.
\end{proof}

\subsection{Weighted error at every layer}
At $u$ remaining steps, put $j=h-u$ and $N=n-j$, and consider an ordinary bulk $G$ of any fixed clause count $m'\le m$ on the remaining $N$ variables.
As in \cref{sec:fixed}, $\mathcal G_u(G)$ is the event that every deletion of at most $u$ variables (including none) leaves at least $L_i$ solutions and at most $\cB_i^2e^{-8gn}$ exceptional pairs; thus $\mathcal G_u(G)$ implies $\mathcal G_{u-1}(G\del v)$ for every pivot $v$.
On $\mathcal A_i$, the root satisfies $\mathcal G_h$ because $Z(F_i\del U)\ge 2^{-|U|}Z(F_i)$, $h\log 2\le gn/2$, and $h\le\rho n$.
On every state passing its test $\mathcal G_u$, two independent uniform solutions have absolute overlap exceeding $\theta$ with probability at most $e^{-6gn}$, and intermediate child states require no independent probability guarantee for their tests.

We use the same path weight $\mathcal W_u$ as in \cref{sec:fixed}, equal to $1$ at satisfiable leaves, $0$ on unsatisfiable states, and
\[
    \mathcal W_u(G,R)=\min\big(\{1\}\cup \{D_v\mathcal W_{u-1}(G\del v,R'):v\in R\}\big)
\]
on satisfiable internal states.
Every product along a stopping path from the root telescopes to $D_i(U)$ because intermediate solution counts cancel and each removed clause is charged exactly once; the deleted set $U$ is reachable because every new reservoir variable is adjacent to an earlier deletion.
Hence \eqref{eq:longpath} bounds the loss incurred upon removing the weight.

Take $R$ uniformly of size $r$ independently of $G$, and take $S$ uniformly of size $t$ within $R$.
Define
\[
    E_u^{m'}(r,t)=\bbE\big(\ii_{\mathcal G_u}\mathcal W_u^2 (\widehat m(S)-m_G(S))^2\big),
\]
with the integrand set to zero outside $\mathcal G_u$.
Because any permutation of the variable labels reindexes every layer and child call, preserves all norms, and commutes with pivot averaging and truncation to multiples of $\Delta$, every fixed nested pair $S\subseteq R$ of sizes $(t,r)$ yields the same expectation over $G$ alone.
Recall that no work limits are imposed in this analysis.

The next proposition is the main error estimate for \cref{alg:moments}: its first term contracts with the depth $u$, while the three terms in $B_0(r)$ account respectively for projection and rounding, exceptional pairs, and reservoir growth.

\begin{proposition}\label{pr:quant}
    For all sufficiently large $k$ and all sufficiently large $n$, for all $1\le h\le\beta n$, $0\le u\le h$, $r\ge k^2h-(h-u)$, and $0\le t\le r\le N$, uniformly in $m'\le m$,
    \begin{equation}\label{eq:quant}
        E_u^{m'}(r,t)\le 2\lambda^t e^{-ku/3}+e^{4ku}B_0(r),\qquad B_0(r)=e^{-c_0k^2h}+e^{-5gn}+e^{\omega(r-\xi n)} .
    \end{equation}
\end{proposition}
\begin{proof}
    We proceed by induction on $u$.
    For every fixed input and $1\le t\le r$, Jensen's inequality and the definition of $\Pi_t$ imply
    \begin{equation}\label{eq:algorithm-layer}
        \binom rt^{-1}\sum_{|S|=t,\ S\subseteq R}\widehat m(S)^2 \le \frac1r\sum_{v\in R}\frac1{|\mathcal T_{v,t}|} \sum_{T\in\mathcal T_{v,t}} z_v(T)^2 \le \lambda^{t-1}
    \end{equation}
    whenever $u>0$, and the same upper bound holds trivially at $u=0$.
    Indeed, choosing a uniform $t$-subset $S\subseteq R$ and a uniform $v\in S$ has the same law as choosing a uniform $v\in R$ followed by a uniform $T\in\mathcal T_{v,t}$, and truncation toward zero can only decrease absolute values.
    Using $(a-b)^2\le 2a^2+2b^2$, this gives the uniform bound $E_u^{m'}(r,t)\le 4$ even though an individual entry $\widehat m(S)$ may exceed one in magnitude.
    If $r>\xi n$, then $B_0(r)>1$, so \eqref{eq:quant} follows directly from $E_u^{m'}(r,t)\le 4$ when $u>0$ (as $e^{4ku}\ge 4$) and from the trivial bound $E_0^{m'}(r,t)\le 1$ when $u=0$.
    If $r\le\xi n$ and $u=0$, then \eqref{eq:quant} follows from \cref{lem:layers} since $S$ is marginally uniform among all $t$-subsets of the $N$ variables.
    Moreover, at $t=0$ we have $\widehat m(\varnothing)=m_G(\varnothing)=1$, so the error vanishes identically.
    It therefore suffices to assume $u,t\ge 1$ and $r\le\xi n$.

    \paragraph{Removing the parent denominator.}
    Endow $\mathbb R^{\mathcal T_{v,t}}$ with the averaged inner product $\langle u,u'\rangle=|\mathcal T_{v,t}|^{-1}\sum_{T\in\mathcal T_{v,t}}u_T u'_T$ and induced root mean square norm $\|u\|=\sqrt{\langle u,u\rangle}$.
    On $\mathcal G_u$, note that $D_v>0$, and write $y_T=m_G(T\cup\{v\})$, $N_v=D_v y$, $\delta N=\widehat N_v-N_v$, $\delta D=\widehat D_v-D_v$, and $\mathcal W'=\mathcal W_{u-1}(G',R')$.
    Denote $\Pi_t$ by $\Pi$, set $w=\Pi(y)$, and let $z$ be the projected unrounded vector for pivot $v$ (equal to $\Pi(\widehat N_v/\widehat D_v)$ if $\widehat D_v>0$ and $\mathbf 0$ otherwise).
    We claim that for all real $\widehat D_v$,
    \begin{equation}\label{eq:proj-var}
        D_v\|z-w\|\le \|\delta N\|+R_*|\delta D|.
    \end{equation}
    Indeed, if $\widehat D_v>0$, then since both $w$ and $z$ lie in the closed ball $\{u:\|u\|\le R_*\}$, the variational characterization of orthogonal projection onto a closed convex set applied to $y=N_v/D_v$ (at $z$) and to $\widehat N_v/\widehat D_v$ (at $w$), after multiplying by $D_v>0$ and $\widehat D_v>0$, respectively, yields
    \[
        \langle N_v-D_v w,\, z-w\rangle\le 0,\qquad \langle \widehat N_v-\widehat D_v z,\, z-w\rangle\ge 0.
    \]
    Subtracting the first inequality from the second and rewriting $\widehat D_v z-D_v w=(\delta D)\,z+D_v(z-w)$ gives
    \[
        D_v\|z-w\|^2\le \langle \delta N-(\delta D)z,\, z-w\rangle\le\bigl(\|\delta N\|+R_*|\delta D|\bigr)\|z-w\|
    \]
    by the Cauchy--Schwarz inequality and $\|z\|\le R_*$, proving \eqref{eq:proj-var}.
    If instead $\widehat D_v\le 0$, then $z=\mathbf 0$, $\|z-w\|=\|w\|\le R_*$, and $D_v\le D_v-\widehat D_v=|\delta D|$, so $D_v\|z-w\|\le R_*|\delta D|$ and \eqref{eq:proj-var} again holds.

    Squaring \eqref{eq:proj-var} gives $D_v^2\|z-w\|^2\le 2\bigl(\|\delta N\|^2+R_*^2|\delta D|^2\bigr)$.
    Applying $\|z-y\|^2\le 2\|z-w\|^2+2\|w-y\|^2$, using $\mathcal W_u\le D_v\mathcal W'$ on the first term, $\mathcal W_u\le 1$ on the second, $R_*^2=\lambda^{t-1}$, and $\|w-y\|^2=(\|y\|-R_*)_+^2\le(\|y\|^2-R_*^2)_+$, we obtain
    \begin{equation}\label{eq:radial}
        \mathcal W_u^2\|z-y\|^2 \le 4(\mathcal W')^2(\|\delta N\|^2+\lambda^{t-1}|\delta D|^2) +2(\|y\|^2-\lambda^{t-1})_+ .
    \end{equation}
    Averaging over the pivot and rounding twice introduces an additional coordinatewise error of at most $2\Delta$; by $(a+b)^2\le 2a^2+2b^2$, this doubles the right-hand side of \eqref{eq:radial} and adds $8\Delta^2$.
    Conditional on $G$ and $v$, the remaining $r-1$ variables of $R$ form a uniform $(r-1)$-subset of $V(G)\setminus\{v\}$.
    Since $u\ge 1$ implies $r-1\ge(k^2-1)h$, we have $(r-1)/10000\ge 9c_0k^2h$ and hence $8e^{-(r-1)/10000}+8\Delta^2\le e^{-c_0k^2h}$ for sufficiently large $k$ (as $\Delta=2^{-k^2h}$).
    By \cref{lem:layers}, the combined contribution of the projection excess and rounding is therefore at most
    \[
        8e^{-(r-1)/10000}+4e^{-6gn}+8\Delta^2\le B_0(r).
    \]

    \paragraph{Removing the parent test before sign averaging.}
    Extend the child error $e'(A)=\widehat m'(A)-m_{G'}(A)$ by zero outside $\mathcal G_{u-1}(G')$.
    For every signing of the removed star at $v$, form
    \[
        U_N(T)=\sum_{\pi_I=1}c_I\chi_I e'(T\sym B_I),\qquad U_D=\sum_{\pi_I=0}c_I\chi_I e'(B_I).
    \]
    By inheritance ($\mathcal G_u(G)\subseteq\mathcal G_{u-1}(G')$), these coincide with $\delta N(T)$ and $\delta D$ on $\mathcal G_u$.
    Squaring the sums and then dropping the parent indicator on the resulting nonnegative terms gives
    \[
        E_u^{m'}(r,t)\le B_0(r)+8\,\bbE\bigl((\mathcal W')^2 (U_N(T)^2+\lambda^{t-1}U_D^2)\bigr) .
    \]
    Now condition on $R$, $v$, $T$, the incident clause indices, their unsigned ordered variables, and $G'$.
    Under this conditioning, the child table, child test, and child weight are fixed, while every incidence sign in the removed clauses is independent and fair (even at a repeated variable label).
    Since distinct patterns leave at least one incidence sign uncancelled, their cross terms average to zero:
    \[
        \bbE_{\signs} U_N(T)^2= \sum_{\pi_I=1}c_I^2e'(T\sym B_I)^2,\qquad \bbE_{\signs} U_D^2=\sum_{\pi_I=0}c_I^2e'(B_I)^2,
    \]
    which holds even when distinct patterns yield the same child query set.

    Next, condition on the same data except $G'$.
    Because only the miss status of the remaining $m'-d$ clauses was exposed, they form an ordinary independent formula on the $N-1$ remaining variables, while $R'$ and every query set $A_I$ are fixed.
    Applying the fixed-pair identity to the child yields
    \begin{align}
        E_u^{m'}(r,t)&\le B_0(r)+8\,\bbE\! \sum_{I\ne\varnothing} b_I c_I^2 E_{u-1}^{m'-d}(r',|A_I|), \quad r'=|R'|,\label{eq:masteralg}\\
        (b_I,A_I)&= \begin{cases}
            (1,T\sym B_I),&\pi_I=1,\\
            (\lambda^{t-1},B_I),&\pi_I=0 .
        \end{cases}\nonumber
    \end{align}
    Here, the empty pattern has zero child error, the inequality $r'\ge r-1\ge k^2h-(h-(u-1))$ ensures that the induction hypothesis applies, and the outer expectation averages the unrestricted incident data with no conditioning on $r'$ or on any work check.

    \paragraph{Parity collisions at growing depth.}
    Whereas discarding collisions at fixed depth costs only $o_n(1)$, at growing depth the required accuracy may be exponentially small; we therefore bound the effect of collisions directly on the factor $\lambda^{|A_I|}$ in the induction hypothesis.
    We split the outer expectation in \eqref{eq:masteralg} according to the events $\{kd\le\xi n\}$ and $\{kd>\xi n\}$.
    On $\{kd\le\xi n\}$, substituting the induction hypothesis \eqref{eq:quant} for $E_{u-1}^{m'-d}(r',|A_I|)$ yields a leading term $2\lambda^{|A_I|}e^{-k(u-1)/3}$, which is independent of $r'$ and therefore admits slot-by-slot averaging over the nonpivot labels, together with an additive term $e^{4k(u-1)}B_0(r')$ that we control below via $r'\le r+kd$.

    For the analysis of the leading term, order the $k-1$ nonpivot variables of each hit clause independently and uniformly at random; this leaves \eqref{eq:staralg} unchanged and introduces no randomness into the algorithm.
    On $\{kd\le\xi n\}$, fix $R$, $v$, $T$, the hit clause indices, and a pattern $I$ in slot coordinates before drawing the nonpivot variable labels.
    Its $l=l(I)$ selected nonpivot positions toggle the parity set starting from $T$ (when $\pi_I=1$) or $\varnothing$ (when $\pi_I=0$).
    Reveal these $l$ selected positions sequentially in a fixed order.
    At each step, within its clause at least $(N-1)-(k-2)=N-k+1>N-k$ labels remain equally likely, while the current odd set has size at most $r+kd\le 2\xi n$; since $N\ge(1-\beta)n>n/2$, the conditional probability of hitting the current odd set is at most $(r+kd)/(N-k)\le 5\xi$ for sufficiently large $n$.
    If the current odd set has size $w$, revealing the next label multiplies $\lambda^w$ by $\lambda^{-1}$ on a hit and by $\lambda$ otherwise.
    Iterating over the $l$ selected positions therefore gives, conditional on $R$, $v$, $T$, and the hit indices,
    \[
        \bbE(b_I\lambda^{|A_I|})\le \lambda^{t-1}\bigl(\lambda+5\xi(\lambda^{-1}-\lambda)\bigr)^l \le\lambda^{t-1}4^{-l}.
    \]
    Dropping the indicator of $\{kd\le\xi n\}$ and summing over $I\ne\varnothing$ yields, with $z_0=p/(1-p)$,
    \[
        \sum_{I\ne\varnothing}c_I^2 4^{-l(I)} =\bigl(1+z_0^2(2(5/4)^{k-1}-1)\bigr)^d-1 ,
    \]
    where the two choices at the pivot receive no parity penalty.
    Because $d\sim\Bin(m',k/N)$ has mean at most $2k/p$, the expectation of this sum is at most $\exp(4k z_0^2(5/4)^{k-1}/p)-1\le e^{-0.42k}$ for sufficiently large $k$, using $\log(8/5)>0.42$.
    Hence the leading term from \eqref{eq:masteralg} contributes at most
    \[
        16\lambda^{t-1} e^{-k(u-1)/3-0.42k}\le 2\lambda^t e^{-ku/3}
    \]
    as soon as $(8/\lambda)e^{-(0.42-1/3)k}\le 1$.

    \paragraph{Growing sets and large degrees.}
    For the additive term on $\{kd\le\xi n\}$, the size bound $r'\le r+kd$ implies $B_0(r')\le e^{\omega kd}B_0(r)$.
    Moreover, using $b_I\le 1$ and $\omega=p^2$, we have
    \[
        \sum_I c_I^2=(1-p)^{-d},\qquad \bbE\bigl((1-p)^{-d}e^{\omega kd}\bigr) \le\exp\bigl((2k/p)((1-p)^{-1}e^{\omega k}-1)\bigr)\le e^{3k}
    \]
    for sufficiently large $k$, so dropping the indicator of $\{kd\le\xi n\}$ bounds this additive contribution by $8e^{4k(u-1)+3k}B_0(r)$.
    On the complementary event $\{kd>\xi n\}$, use the uniform bound $E_{u-1}^{m'-d}(r',|A_I|)\le 4$ in \eqref{eq:masteralg} together with $b_I\le 1$, $\sum_{I\ne\varnothing}c_I^2\le(1-p)^{-d}$, and $\ii_{\{kd>\xi n\}}\le e^{\omega(kd-\xi n)}$, giving at most $32e^{3k-\omega\xi n}$.
    Summing the baseline $B_0(r)$ and both additive costs yields
    \[
        B_0(r)+8e^{4k(u-1)+3k}B_0(r)+32e^{3k-\omega\xi n} \le e^{4ku}B_0(r),
    \]
    since $e^{-\omega\xi n}\le B_0(r)$, $e^{4k(u-1)}\ge 1$, and $e^{-4ku}+40e^{-k}\le 1$ for sufficiently large $k$.
    Adding the leading term completes the induction and proves \eqref{eq:quant} without invoking a local tree approximation.
\end{proof}

\subsection{From joint moments to approximate counting}\label{sec:bits}

We now establish the counting guarantee for a fixed choice of $\beta$ satisfying \eqref{eq:choices} (together with some positive $J_0,\tau_0,d_0$).
Let $F_m$ be the input formula.
Whenever $F_m$ is satisfiable, its number of solutions telescopes as
\[
    Z(F_m)=2^n\prod_{i=0}^{m-1}r_i,\qquad r_i=\frac{Z(F_{i+1})}{Z(F_i)}.
\]
For $0\le i<m$, let $f$ be the $(i+1)$-st clause.
In the recursive branch $h\le\beta n$ of the algorithm below, we approximate $r_i$ at depth $h$ by forming an initial reservoir $R_0$ of size $k^2h$: starting from the $k$ variables in $\partial f$, we append the first $k^2h-k$ variables outside $\partial f$ in increasing label order.
Since \eqref{eq:choices} gives $\beta<\xi/(2k^2)$, we have $k^2h<\xi n/2<n$ throughout the recursive branch, so this construction is always well defined.
Given the table $\widehat m$ returned by $\Moments(F_i,R_0,h)$, the algorithm computes
\begin{equation}\label{eq:computed-ratio}
    \widehat r_i=\Clip_{[0,1]} \left(1-p\sum_{S\subseteq\partial f} \Big(\prod_{v\in S}s_{fv}\Big)\widehat m(S)\right).
\end{equation}
The corresponding exact identity for $r_i$ follows by expanding the indicator that $f$ is violated.
Because clipping to $[0,1]$ is nonexpansive and $p2^k=1$, the absolute error $|\widehat r_i-r_i|$ is at most the maximum absolute error among the $2^k$ entries queried in \eqref{eq:computed-ratio}.
The lower bound on $r_i$ in \cref{lem:longpaths} then converts this additive estimate into a relative error bound.

\paragraph{Precision convention.}
A rational tolerance $\eps$ can require arbitrarily many bits even when $1/\eps$ is bounded.
In $\Count(F_m,\eps,\beta)$ and $\widehat Z(F_m,\eps)$, the algorithm receives the precision index $j$ in binary and targets relative error $2^{-j}\le\eps$.
For $m\ge1$ we set
\begin{equation}\label{eq:depth}
    j=\lceil\log_2(1/\eps)\rceil,\qquad h=j+\lceil\log_2(16n(m+1))\rceil .
\end{equation}
The work limits in \cref{alg:count} are enforced independently for each top-level call to $\Moments$; see \cref{sec:implementation} for their implementation.

\begin{algorithm}[tbp]
    \caption{$\Count(F_m,\eps,\beta)$}\label{alg:count}
    \DontPrintSemicolon
    \If{$m=0$}{\KwRet $2^n$\;}
    Given $j=\lceil\log_2(1/\eps)\rceil\ge 1$, compute $h$ by \eqref{eq:depth}\;
    \If{$h>\beta n$}{\KwRet the exact count by enumerating all assignments\;}
    $P\gets k^2h$, \quad $\Delta\gets 2^{-P}$, \quad $\widehat Z\gets 2^n$\;
    \For{$i=0,\ldots,m-1$}{
        Let $f$ be the $(i+1)$-st clause and extend $\partial f$ to $R_0$ as above\;
        Run $\widehat m\gets\Moments(F_i,R_0,h)$ with a fresh cache, aborting before visiting more than $2^{5kh}$ distinct deletion sets or a set $U$ with $d_i(U)>3k2^kh$\;
        \If{the call aborts}{\KwRet failure\;}
        Compute $\widehat r_i$ by \eqref{eq:computed-ratio} and set $\widehat Z\gets\widehat Z\cdot\widehat r_i$\;
    }
    \KwRet $\widehat Z$\;
\end{algorithm}

For $m\ge1$, \eqref{eq:choices} gives $\beta<\tau_0/(128k)<J_0/(1024k)<2^{-k^2}/(16384k)$.
Thus \cref{alg:count} enumerates all assignments unless $n>16384kh\,2^{k^2}$, a necessary condition for $h\le\beta n$.
This restriction comes from our parameter choices and gives no lower bound on the complexity of approximate counting.

\paragraph{Simultaneous accuracy.}
For each prefix, it suffices to control the error at the finitely many integer depths $h\le\beta n$, since larger depths trigger exact enumeration.

\begin{proposition}\label{pr:fixed-count}
    For every sufficiently large fixed $k$, every $0\le a<x_\dagger$, all positive $g,\rho,\beta$ satisfying \eqref{eq:goal} up to $\lfloor an\rfloor$ and \eqref{eq:choices} (for some positive $J_0,\tau_0,d_0$), and every $0\le m\le\lfloor an\rfloor$, the following holds with probability $1-O_{k,a,g,\rho,\beta}(1/n)$ over $F_m$: simultaneously for every $0\le l\le m$ and every $0<\eps\le1/2$, $\Count(F_l,\eps,\beta)$ returns a number $\widehat Z$ satisfying
    \[
        (1-\eps)Z(F_l)\le\widehat Z\le(1+\eps)Z(F_l).
    \]
\end{proposition}
\begin{proof}
    The empty prefix $l=0$ is counted exactly as $2^n$, so the claim holds trivially when $m=0$; assume $m\ge1$.
    For sufficiently large $n$, fix an index $0\le i<m$ and an integer depth $\log n\le h\le\beta n$ (note that $h\ge1$).
    Consider first the full recursion in \cref{alg:moments} without work limits.
    By \cref{pr:quant} applied at $u=h$ and $r=k^2h$, the three additive terms in $e^{4kh}B_0(k^2h)$ in \eqref{eq:quant} are at most $e^{-kh}$, $e^{-36kh}$, and $e^{-4kh}$, respectively.
    Indeed, $c_0 k\ge5$ for sufficiently large $k$, while \eqref{eq:choices} gives $gn\ge8kh$ and $\omega(\xi n-k^2h)>\omega\xi n/2\ge8kh$.
    Each fixed entry therefore has expected weighted squared error at most $5e^{-kh/3}$.

    Condition on the $(i+1)$-st clause $f$ alone, which fixes $R_0$ and leaves the distribution of $F_i$ unchanged, and fix a subset $S\subseteq\partial f$.
    On $\mathcal A_i$, the root passes the hereditary test $\mathcal G_h$.
    Moreover, whenever $\mathcal W_h\ge e^{-kh/16}$ and $|\widehat m(S)-m_{F_i}(S)|>e^{-kh/32}$, the weighted squared error exceeds $e^{-3kh/16}$.
    Combining \eqref{eq:longpath} with Markov's inequality yields
    \begin{equation}\label{eq:entry}
        \Prb\bigl(\mathcal A_i,\ |\widehat m(S)-m_{F_i}(S)|>e^{-kh/32} \mid f\bigr) \le e^{-4kh}+5 e^{-7kh/48},
    \end{equation}
    where $1/3-3/16=7/48$.
    The work-limit bound in \eqref{eq:workevent} holds under the same conditioning.
    Averaging over $f$ and taking a union bound over $i$, $h$, and the $2^k$ queried subsets $S\subseteq\partial f$, we find that apart from \eqref{eq:common}, the failure probability is at most
    \[
        mn\big(2^k(n^{-4k}+5n^{-7k/48})+n^{-k}+n^{-k2^k}\big) +2m e^{Ap}n^{-s}=O_k(1/n).
    \]
    Notice that this bound counts the event of a small ratio $r_i<n^{-1}$ from \cref{lem:longpaths} only once across the entire prefix, and the same applies to the common event in \eqref{eq:common}.
    On the complementary event, simultaneously for all $0\le i<m$ and all integer depths $\log n\le h\le\beta n$, we have
    \[
        r_i\ge n^{-1},\qquad |\widehat r_i-r_i|\le e^{-kh/32},
    \]
    and no work limit is exceeded, so the cached work-limited depth-first search in \cref{alg:count} produces the exact same tables as the full recursion (see \cref{sec:implementation}).
    Since for each fixed $i$ and $h$ the computation depends only on $F_{i+1}$, these estimates apply simultaneously to every shorter prefix $F_l$ ($1\le l\le m$) as well.

    Now fix any $1\le l\le m$ and any $0<\eps\le1/2$.
    If the depth $h$ chosen by \eqref{eq:depth} for $F_l$ exceeds $\beta n$, then \cref{alg:count} enumerates all assignments and returns the exact count $Z(F_l)$.
    Otherwise, $\log n\le h\le\beta n$ and $e^{-kh/32}\le2^{-h}$ for sufficiently large $k$, so every $0\le i<l$ satisfies
    \[
        \left|\frac{\widehat r_i}{r_i}-1\right| \le n2^{-h}\le\frac{2^{-j}}{16(l+1)}.
    \]
    In particular, every estimated ratio $\widehat r_i$ is positive and satisfies $|\widehat r_i/r_i-1|\le1/2$.
    Applying $|\log(1+x)|\le2|x|$ for $|x|\le1/2$ gives
    \[
        \left|\log\frac{\widehat Z}{Z(F_l)}\right| \le\sum_{i=0}^{l-1}\left|\log\frac{\widehat r_i}{r_i}\right| \le \frac{2^{-j}}{8}.
    \]
    Set $\delta=2^{-j}/8$.
    Since $2^{-j}\le\eps\le1/2$, we have $\delta\le\eps/8\le1/16$, whence
    \[
        1-\eps<1-\delta\le e^{-\delta}\le\frac{\widehat Z}{Z(F_l)}\le e^{\delta}\le 1+2\delta<1+\eps.
    \]
    Together with the exact count for $l=0$, this completes the proof.
\end{proof}

\subsection{Implementation and bit complexity}\label{sec:implementation}

\paragraph{Caching by the deleted set.}
Recursive calls reached via different deletion orders can share a single cache entry, because for fixed $(i,h,R_0)$ deleting a set of variables $U$ produces a state uniquely determined by $U$.
Indeed,
\[
    G=F_i\del U,\qquad u=h-|U|,\qquad R(U)=\left(R_0\cup\bigcup_{f:\,\partial f\cap U\ne\varnothing} \partial f\right)\setminus U .
\]
Each clause contributes its variables the first time one of its variables is deleted and can never reintroduce a deleted variable; by induction, this identity holds even for clauses hit more than once.
Moreover, the current degree of any $v\in R(U)$ in $F_i\del U$ is $d_i(U\cup\{v\})-d_i(U)$, and at positive depth the child key $U\cup\{v\}$ is reachable.

The algorithm indexes cached states by storing an $n$-bit key for each set $U$ in a binary trie.
On a cache miss, it checks the limit of $2^{5kh}$ distinct states and reserves the new key upon entry before recursing on children.
Before allocating any table (even at a leaf), it scans the prefix $F_i$ to verify that $d_i(U)\le3k2^kh$.
Similarly, for each candidate extension $U\cup\{v\}$, it verifies the incidence bound for the child before allocating its vector or expanding the clauses incident to the pivot $v$.
If either limit is exceeded, the algorithm aborts and returns failure immediately.
Because every recursive call strictly increases $|U|$, a depth-first traversal evaluates each key at most once.
Consequently, outside the event in \eqref{eq:workevent}, the cached work-limited traversal computes the exact same table as the full recursion analyzed in the proof of \eqref{eq:entry}.

For every admitted state, we have $|R|\le k^2 h+k\,d_i(U)$, and for every admitted extension, the pivot degree satisfies $d\le3k2^k h$.
Each state therefore performs at most $|R|$ child calls or cache lookups, with $2^{|R|}$ coordinates per pivot and $2^{kd}$ patterns per coordinate.
Checking a rejected extension incurs only polynomial work in the input size and the bit-length of the counters.

\paragraph{Exact projection on a dyadic mesh.}
Let $q_*=2^k-1$.
At a single pivot $v$, the algorithm evaluates \eqref{eq:staralg} over the common denominator $2^Pq_*^d$, denoting by $A_T$ the integer numerator of $\widehat N_v(T)$ and by $\Bint$ the integer numerator of $\widehat D_v$.
By the layer norm bound, every child coordinate has modulus at most $2^{|R'|/2}$, including the exact empty coordinate.
Since $\sum_I|c_I|=2^d$, all partial integer sums have modulus at most $2^{P+|R'|/2}(2q_*)^d$; in particular, cancellations, even down to $\Bint=1$, require no extra precision.

When $\Bint\le0$, the projected vector is set to zero.
When $\Bint>0$, let $l=t-1$, $M=\binom{|R|-1}{l}$, $V=\sum_{T\in\mathcal T_{v,t}} A_T^2$, and $H=\max(M\Bint^2,8^l V)$.
Because $y_T=A_T/\Bint$, we have $\|y\|^2=V/(M\Bint^2)$ and $R_*^2=8^{-l}$.
If $\|y\|^2\le R_*^2$ (equivalently $8^l V\le M\Bint^2$, which includes $V=0$), then $H=M\Bint^2$ and $\Pi_t(y)_T^2=A_T^2/\Bint^2=M A_T^2/H$; otherwise $H=8^l V$ and $\Pi_t(y)_T^2=(R_*^2/\|y\|^2)y_T^2=M A_T^2/(8^l V)=M A_T^2/H$.
Moreover, since $\Bint>0$, we have $\sgn(\Pi_t(y)_T)=\sgn(A_T)$ in both cases.
Thus the signed integer representing $[\Pi_t(y)_T]_\Delta$ in mesh units of $\Delta=2^{-P}$ is
\[
    \sgn(A_T)\max\bigl\{b'\in\mathbb Z_{\ge0}: (b')^2 H\le2^{2P} M A_T^2\bigr\}.
\]
Since $M=\binom{|R|-1}{l}\le2^{|R|-1}$, we have $M A_T^2/H\le M 8^{-l}\le2^{|R|-1}$ (and $0$ when $V=0$), so every candidate satisfies $b'\le2^{P+\lfloor |R|/2\rfloor}$ (as $2^{2\lfloor |R|/2\rfloor}\ge 2^{|R|-1}$), and this maximum is computed by integer binary search (allowing equality) on $[0,2^{P+\lfloor |R|/2\rfloor}]$.
Because $M\le2^{|R|}$, all integers appearing in the comparison have $O(P+|R|+|R'|+kd+1)$ bits.
The algorithm then sums the signed mesh units over the $t$ pivot choices and divides by $t$ toward zero.
Each clipped ratio $\widehat r_i$ has denominator dividing $2^{P+k}$, so the final dyadic product $\widehat Z$ requires $O(n+m(P+k)+1)$ bits.
Under the integer precision convention, reading $j\ge 1$ takes $O(\log(j+1))=O(\log\log(2/\eps))$ bit operations, and the ceiling in $h=j+\lceil\log_2(16n(m+1))\rceil$ is computed directly from integer bit-lengths.
(If instead a general rational tolerance $\eps\in(0,1/2]$ is provided in $L$ bits as a numerator and denominator, computing $j=\lceil\log_2(1/\eps)\rceil$ requires a single shifted integer comparison in $O(L)$ bit operations.)

\paragraph{Running time.}
The following deterministic worst-case bound holds independently of \eqref{eq:goal} for all $n\ge 1$, $0\le m\le n/p=2^k n$ and $0<\eps\le1/2$.
We assume $0<\beta<\min(1/K,\xi/(2k^2))$ and a rational encoding of $\beta$ of bit-length $O(1+\log(\beta^{-1}))$.
The uniform algorithm in \cref{sec:uniform} satisfies both assumptions by choosing $\beta=2^{-r}$ subject to \eqref{eq:choices} and encoding it in $O(1+r)$ bits.
When $m=0$, \cref{alg:count} returns $2^n$ in $O(n)$ bit operations.
Assume now $m\ge1$; since $\eps\le1/2$, we have $j\ge1$, $h\ge6$, and $n/\eps\ge2$.
In the recursive branch, all $m$ calls together take $2^{O(k^2 2^k h)}\poly(n)$ bit operations.
By \eqref{eq:depth},
\[
    16n(m+1)2^j\le2^h\le64n(m+1)/\eps .
\]
In the recursive branch ($h\le\beta n$), the bounds $\beta<1/K=2^{-k}/k^2$ and $h\ge6$ imply $n>2^k$ and hence $m+1<2n^2$.
In the enumeration branch ($h>\beta n$), exact enumeration takes $2^n\poly(n,m,k)$ bit operations: if $n\le2^k$, this is at most $(n/\eps)^{O(2^k)}$ (as $n/\eps\ge2$), whereas if $n>2^k$, then $m+1<2n^2$ and $2^n<2^{h/\beta}\le(128n^3/\eps)^{1/\beta}$.
Under the binary integer precision convention $j=\lceil\log_2(1/\eps)\rceil$, the total worst-case running time of \cref{alg:count} (including reading the precision input) is therefore
\[
    (n/\eps)^{O(1+k^2 2^k+\beta^{-1})}.
\]
(If $\eps\in(0,1/2]$ is instead given as an arbitrary $L$-bit rational, this bound holds plus $O(L)$ bit operations to extract $j$.)
The remaining task is to select a valid cutoff $\beta$ without knowing $a$ or the constants in \eqref{eq:goal}.

\subsection{Effective bounds for the local statistics}

\Cref{pr:fixed-count} provides a deterministic counting algorithm for any valid choice of $\beta$.
We now show how to select $\beta$ from $k$, $n$, and $m$ alone, without estimating the distance between $m/n$ and $x_\dagger$.

The key observation is that the proof of \eqref{eq:goal} relies solely on strict inequalities over a compact interval.
To exploit this fact effectively, we require computable lower bounds on two quantities in the local estimate: the loss in the exponent of the number of exceptional assignments and the exponent of the failure probability.
The latter controls how many clauses may be omitted in the proof of \eqref{eq:goal}.
Together, these effective bounds yield a finite test certifying \eqref{eq:goal} on a prescribed interval, without requiring any rate of convergence in \cref{pr:bootstrap}.

\begin{lemma}\label{lem:effective}
    For every sufficiently large $k$, every rational $0<d<1$, and every integer $R\ge1$, there is an algorithm that, given $k$, $R$, and $d$, computes positive rational lower bounds for $b$ and $c$ in \cref{pr:local} with $\eps=d$, uniformly over all observables with $|\phi|\le1$.
    A positive rational failure exponent for \eqref{eq:upper} can also be computed uniformly over $[0,x_+]$.
\end{lemma}
\begin{proof}
    We make every parameter choice in the proof of \cref{pr:local} explicit.

    \paragraph{Concentration with a random number of clauses.}
    Set $C=1/p$.
    Suppose $Y$ is a function of a Poisson list of clauses of mean at most $Cn$ and at most $n$ independent probe bits, such that inserting or deleting a clause, or flipping a single probe bit, changes $Y$ by at most $L\ge1$.
    Then, for $0<s\le1$ and all sufficiently large $n$,
    \[
        \Prb(|Y-\bbE Y|>sn)\le \exp\bigl(-n\kappa(s,L)\bigr),\qquad \kappa(s,L)=\frac{s^2}{1000(C+2)L^2}.
    \]
    Indeed, restrict the clause count to lie within $sn/(4L)$ of its mean; by the Chernoff bound, the two Poisson tails cost at most $2\exp\bigl(-s^2 n/(48(C+1)L^2)\bigr)$.
    Coupling two lists of distinct lengths as prefixes shows that the conditional mean given any clause count in this window differs from $\bbE Y$ by at most $sn/4+L\sqrt{Cn}$.
    Because the clause count in the window is at most $(C+1)n$, applying the bounded differences inequality~\cite{BLM13} at scale $sn/2$ with replacement cost $2L$ per independent input yields the stated exponent.
    The same bound applies conditionally to a fresh Poisson clause list satisfying the same mean bound.

    \paragraph{The exploration history.}
    For the exploration history of \cref{sec:probe}, let $H_0=1+3kC$ and $U=(10k^2C)^{4R+6}$, and at degree cutoff $D$ define
    \[
        C_D=(2+kD)^{2R+3},\qquad M_D=(H_0+4)C_D,\qquad L_D=10k C_D M_D .
    \]
    The inverse moment bound in \eqref{eq:tree} gives $|A_x|\le H_0$ and $|\ell_x|\le3$.
    Moreover, the number of variables in a depth-$(2R+1)$ Poisson tree has second moment at most $U$.
    Indeed, if $V_j$ denotes the number of variables in a depth-$j$ Poisson tree, then $V_{j+1}=1+\sum_{a=1}^{D'}\sum_{l=1}^{k-1}V_{j,al}$ with $D'\sim\Poi(kx)$, and conditioning on $D'$ while applying Cauchy--Schwarz to the square of the sum bounds $\bbE V_{j+1}^2$ by $(10k^2C)^2\bbE V_j^2$.
    For any signed tree $T$, the single-assignment lower bound and the inverse moment bound at each frontier variable yield $|a(T)|\le 3|T|$, where $|T|$ counts the variables of $T$.
    Every retained tree contains at most $C_D$ variables, so each of $a(T)-i(T)A_x$ and $f(T)$ has modulus at most $M_D$; furthermore, every exploration tests at most $C_D$ variables even when stopped early.

    Choose rationals $\lambda_0=d/128$ and $0<\eta<\lambda_0 d/\bigl(256(H_0+4)\bigr)$.
    Conditional on the root being a probe, the limiting probability of failing cleanliness is at most
    \[
        q_D=U\bigl((3kC/D)^D+t\bigr)\qquad (D>3kC),
    \]
    by the Poisson tail at $D$ for the offspring count (allowing one parent incidence) and a union bound for encountering another probe.
    First choose an integer $D>3kC$ large enough that $M_D U(3kC/D)^D<\eta/100$ and $(H_0+4)U(3kC/D)^{D/2}<\eta/100$, which is possible because $(3kC/D)^D$ decays faster than every inverse polynomial in $D$.
    With $D$ fixed, define $C_*=1000 C^2 k^4 C_D^2$, which depends only on $k$, $R$, and $D$.
    Then choose a positive rational probe rate $t>0$ small enough that
    \[
        M_D q_D<\eta/50,\qquad (H_0+4)\sqrt{Uq_D}<\eta/50,\qquad C_D t<1/8,\qquad C_* t<\lambda_0 d/64 .
    \]

    Apply the concentration bound above separately to the total probe count, the number of nonclean probes, and the two sums in \eqref{eq:history} restricted to clean probes, whose uncentered summands have modulus at most $M_D$.
    Inserting or deleting a clause changes each of these four statistics by at most $L_D$.
    Indeed, in the instance in which a probe is clean, following its exploration up to the first changed incidence gives a common path from the probe to an endpoint of the changed clause of length at most $2R$, along which every variable (including the endpoint) has degree at most $D$.
    Exploring backwards from the $k$ endpoints therefore identifies at most $k C_D$ affected probe centers on each side, and changing a single probe bit obeys the same bound.
    By the fixed-cutoff exploration in \cref{sec:probe}, the normalized expectations converge to the corresponding tree expectations uniformly over $x\in I$ and over all observables with $|\phi|\le1$, because at fixed $D$ there are only finitely many clean signed tree types of radius $2R+1$.
    The resulting $o_n(1)$ error affects only how large $n$ must be.
    Relative to all tree probes, Cauchy--Schwarz bounds the lost expectation per probe in either sum by $(H_0+4)\sqrt{U q_D}$.
    With scale $s_1=t\eta/(10M_D)$ defined using the final value of $t$ chosen above, for all sufficiently large $n$ the nonclean probe count is at most $\eta tn/(4M_D)$ and each clean sum lies within $\eta tn/4$ of its target, outside an event of probability at most $4e^{-n\kappa(s_1,L_D)}$.
    Passing from clean probes to all retained probes now gives \eqref{eq:history}.
    As in \cref{sec:probe}, the concentration bound below is applied conditional on the recorded exploration history.

    \paragraph{The tilted partition function.}
    We now bound the remaining error terms in \eqref{eq:probe} explicitly using $C_*=1000 C^2 k^4 C_D^2$.
    For $v=I_0/n\le2C_D t$, the effective density $z=x\prod_{j=1}^{k-1}(1-I_0/(n-j))$ satisfies
    \[
        |z-x|\le2Ckv,\qquad |(1-v)(z-x)+(k-1)xv|\le C k^2(v^2+2/n),
    \]
    where the second inequality follows by telescoping the product against $(1-v)^{k-1}$ and expanding $(1-v)^k$ to first order.
    Since $|A_1''|\le3k^2$, the Taylor error per original variable in \eqref{eq:account} is at most $20 C^2 k^4(v^2+1/n)$.
    Softening the bulk comparison costs at most $6kC(1-u)$ per variable, while at each retained tree frontier variable the added or softened boundary fields in \eqref{eq:tilt} cost at most $3k|z-x|+3kC(1-u)$ in expected log weight.
    Because at most $2tn$ trees are retained, the excess in the conditional mean per original variable over $B(x)+\lambda_0 t\cT_x\phi$ is at most
    \[
        (H_0+4)\eta t+\lambda_0^2t+C_*\bigl(t^2+(1-u)\bigr)+o_n(1),
    \]
    where the $O_{k,u}(1)$ distinct-variable interpolation error is divided by $n$.
    Since $C_* t<\lambda_0 d/64$ already holds, we choose a rational $u\in(0,1)$ sufficiently close to $1$ that $C_*(1-u)<\lambda_0 td/64$.
    Then $C_*(t^2+1-u)<\lambda_0 td/32$, so the entire excess above is strictly below $s_2=\lambda_0 td/8$ for all sufficiently large $n$.
    Applying conditional concentration at scale $s_2$ with Lipschitz constant $L=(1-u)^{-1}$ yields an upper tail probability of at most $e^{-n\kappa(s_2,L)}$.

    For any fixed formula, the probe bits select at least half of the deviating assignments in the test from the proof of \cref{pr:local} with probability at least $3/4$.
    By Markov's inequality, outside a set of formulas of probability at most
    \[
        4\big(4e^{-n\kappa(s_1,L_D)}+e^{-n\kappa(s_2,L)}\big),
    \]
    both the history estimate and the upper bound on the tilted log partition function hold with conditional probability at least $3/4$ over the probe bits.
    Intersecting these events, discarding the contributions of nonretained probes, and repeating the argument for $-\phi$ establishes \eqref{eq:rigid} in the Poisson model.
    Conditioning on the exact clause count $m$ multiplies the failure probability by $O_k(\sqrt n+1)$.
    Consequently, for \eqref{eq:rigid} it suffices to take
    \[
        b=\lambda_0 td/16,\qquad c_{\mathrm{rigid}}=\tfrac14\min\bigl(\kappa(s_1,L_D),\kappa(s_2,L)\bigr).
    \]
    For \eqref{eq:upper} on $[0,x_+]$, note first that when $m=0$ we have $Z(F_0)=2^n=e^{nB(0)}$ deterministically.
    For $0<x\le x_+$, taking $I_0=0$ and $\lambda_0=0$ (i.e., $H\equiv 1$), choosing a rational $u'\in(0,1)$ with $6kC(1-u')<d/4$, and applying concentration at scale $d/2$ yields the uniform computable failure exponent $c_{\mathrm{up}}=\kappa(d/2,(1-u')^{-1})/4$.
    Finally, setting $c=\frac12\min(c_{\mathrm{rigid}},c_{\mathrm{up}})$ provides a common positive rational failure exponent for \eqref{eq:upper} and \eqref{eq:rigid} in \cref{pr:local}.
\end{proof}

\subsection{Certifying the exceptional-pair bound}\label{sec:certificate}

\begin{proposition}\label{pr:certificate}
    For every sufficiently large $k$, there is a deterministic enumeration of positive rational triples $(b_1,g,\rho)$ with the following properties:
    \begin{enumerate}
        \item Every enumerated triple satisfies \eqref{eq:goal} with $a=b_1$ for all sufficiently large $n$ and some $c>0$.
        \item For every rational $b_1\in(x_-,x_\dagger)$, the enumeration outputs at least one triple whose first coordinate is $b_1$.
    \end{enumerate}
\end{proposition}
\begin{proof}
    We specify the finite certificate data for a triple, show how to verify a certificate using rational interval arithmetic, and derive \eqref{eq:goal} for every accepted triple.

    \paragraph{The finite test.}
    Enumerate rational endpoints $b_1$ with $x_-<b_1<x_+$, and cover $[x_-,b_1]$ by finitely many closed subintervals (cells) with rational internal division points.
    On each cell, choose integers $t,M\ge1$ and rationals $0<d<1$, $0<\tau<\theta$, and $0<\gamma<1$, and consider the radius-$R$ observable ($R=t+M+2$)
    \[
        \phi=h_o^{(M)}(W_t)+(\log2)\ii_{\{o\in W_t,\ |C_o|>M\}} .
    \]
    Here $o$ is the root, $C_o$ is its residual component in $W_t$, and the indicator vanishes outside $W_t$, so $\phi$ takes values in $[0,\log 2]$.
    Extend $\phi$ by zero on inconsistent marked neighborhoods; it is evaluated only on satisfying assignments and in the marked tree experiment.
    We require the strict inequalities
    \begin{align}
        2^{-t}\theta&<\tau,\qquad H_2(\tau)+M\gamma<d,\nonumber\\
        H_2(\tau)+\gamma\log(2 e k\tau/(p\gamma))&<0,\nonumber\\
        \cT_x\phi+4d&<B(x)\qquad\text{throughout the cell}.\label{eq:cell}
    \end{align}
    Note that the second inequality in \eqref{eq:cell} uses $\log 2<1$ to bound the $(\log 2)M\gamma$ term in \eqref{eq:sand}.
    Furthermore, the upper bound in \eqref{eq:sand} requires no restriction on $|W_t|$, because once the flips outside $W_t$ are fixed, dropping the distance constraint on the remaining variables can only increase the number of valid extensions.

    Every rational $b_1\in(x_-,x_\dagger)$ admits such certificate data.
    Indeed, at each density $x\in[x_-,b_1]$, since $B(x)>\su(x)$, we may choose $d>0$ small enough that $\su(x)+5d<B(x)$.
    Using \eqref{eq:localapprox} and the uniform $2b_0/M$ bound on large residual components, we then choose $M$ sufficiently large, $\gamma$ sufficiently small, $\tau$ sufficiently small, and finally $t$ sufficiently large so that \eqref{eq:cell} holds strictly at $x$.
    By continuity, these strict inequalities persist on a neighborhood of $x$, and passing to a sufficiently fine finite partition of $[x_-,b_1]$ subordinate to these neighborhoods yields a valid certificate.
    Notice that this existence argument requires no effective rate of convergence for the infinite residual component.

    \paragraph{Checking the tree inequality.}
    The first three strict inequalities in \eqref{eq:cell} are directly certifiable via finite rational interval arithmetic.
    The final inequality requires additional care because the exterior log-odds fields are unbounded.
    To truncate them, replace every exterior field by its depth-$L$ free-boundary counterpart on the same tree.
    The expected absolute log-odds error satisfies
    \[
        \bbE|X_L-X_\infty|\le\delta_L\defeq 2\sqrt{6k/p}\,2^{-L}.
    \]
    Indeed, by sign symmetry and the bound $\log^2(1-S)\le(1-S)^{-1}$, the first BP update has second moment at most $6k/p$, while the square-root $L^2$ contraction factor in \cref{sec:bethe} is at most $1/2$.
    By the slot derivative bounds for the Bethe functional, the resulting expected error in $B(x)$ is at most $(2k^2/p)\delta_L$.
    For the marked observable, differentiating its normalized expectation with respect to one exterior log-odds variable yields a covariance of $\phi$ with a spin indicator, which has modulus at most $1$.
    Since the expected number of frontier variables at radius $R$ is at most $(1+k^2/p)^R$, the expected error in $\cT_x\phi$ is at most $(1+k^2/p)^R\delta_L$.

    \paragraph{Computing the finite-depth expectations.}
    At the resulting finite depths, enumerate ordered trees and literal signs up to a total variable-count cutoff $D_*$.
    For an explicit tail bound, all tree experiments for the two terms of $B$ and for the marked test have expected total variable count at most $V=(k+1)(1+k^2/p)^{L+R+2}$, including every attached field tree.
    By Markov's inequality, the probability of exceeding $D_*$ variables is at most $V/D_*$.
    Because $0\le\phi\le\log 2<1$, the truncation tail error for the finite-depth marked expectation $\cT_x^{(L)}\phi$ is at most $V/D_*$.
    For the Bethe functional, each log normalizer has second moment at most $20(1+k/p)^2$: at a variable node, this follows by combining the bound $\log 2+\sum_{a=1}^{D'}-\log(1-S_a)$ on the absolute value with the inverse moment bound and the Poisson second moment, while at a clause node it follows directly from $-\log(1-Q_1)$.
    The same second-moment estimates hold for the depth-$L$ inputs.
    By Cauchy--Schwarz and $1+(k-1)x\le 1+k/p$, the omitted contribution to the depth-$L$ Bethe functional is at most $5(1+k/p)^2\sqrt{V/D_*}$.

    Every remaining truncated expectation is a finite sum of products of Poisson probabilities, spin weights, and logarithms of positive computable numbers; on each fixed finite tree, the depth-$L$ free messages are rational and all spin sums can be evaluated exactly by enumeration.
    The endpoints $x_-=(\log 2-k^{-2})/p$ and $x_+=(\log 2)/p$ are computable.
    Using rational enclosures $[x_-^{\mathrm{lo}},x_-^{\mathrm{hi}}]\ni x_-$ and $[x_+^{\mathrm{lo}},x_+^{\mathrm{hi}}]\ni x_+$, we certify $x_-^{\mathrm{hi}}<q_1\le b_1<x_+^{\mathrm{lo}}$ (where $q_1$ is the first internal division point, taking $q_1=b_1$ if there is a single cell) and evaluate the leftmost cell on the rational enclosure $[x_-^{\mathrm{lo}},q_1]\subseteq[0,1/p]$.
    Since both $B(x)$ and $\cT_x\phi$ (for fixed $M$ and $t$) are continuous on all of $[0,1/p]$ by \cref{lem:tree-input} and \cref{sec:graph}, all tree bounds remain valid and the strict inequality in \eqref{eq:cell} persists on $[x_-^{\mathrm{lo}},q_1]$ once the enclosure is sufficiently tight.
    Rational enclosures for exponentials and logarithms are computed by Taylor expansion with range reduction.
    Subdividing cells and refining interval widths certifies the strict inequality whenever it holds: on a compact cell the margin is positive, so choosing $L$ and $D_*$ to reduce the uniform truncation errors below one quarter of this margin ensures that the interval enclosures separate as the subdivision and arithmetic precision are refined.
    By interleaving the verification across all candidate parameters, cutoffs, and refinements so that every candidate receives arbitrarily many computational steps, no invalid candidate can indefinitely delay the verification of a valid certificate.

    \paragraph{Turning a certificate into explicit pair losses.}
    On each cell of a certified partition, compute the positive rational lower bounds $b_{\mathrm{loc}},c_{\mathrm{loc}}$ from \cref{lem:effective} at tolerance $d$, and let $c_H>0$ be half of a certified positive rational lower bound on $-\bigl(H_2(\tau)+\gamma\log(2ek\tau/(p\gamma))\bigr)$ from the second line of \eqref{eq:cell}.
    By the incidence union bound in \cref{lem:few-touched}, the probability that some set of at most $\tau n$ variables meets more than $\gamma n$ clauses is at most $e^{-c_H n}$ for all sufficiently large $n$.
    The two support estimates in \cref{lem:internal-support} also yield explicit coarse losses for all sufficiently large $k$, independently of the cell: in Case~1 (the unsigned small-set range), the base of the power is below $1/2$, giving failure rate at least $\tau/4$; in Case~2 of \cref{lem:internal-support} (the planted range), the base is likewise below $1/2$, so the expected number of failing solutions is at most $(n+1)\exp\bigl(n(f_{\ann}(x)-(\log 2)p^{3/2})\bigr)$.
    Since $f_{\ann}(x)-B(x)=O(k^3p^2)=o_k(p^{3/2})$, Markov's inequality gives both a count loss of $p^2$ and a failure rate of $p^2$ for sufficiently large $k$.

    Choose a rational $0<b_2<\min(b_{\mathrm{loc}},p^2)/2$, and let $c_{\mathrm{ball}}>0$ be a rational satisfying $c_{\mathrm{ball}}<\min(c_H,\tau/4,p^2,c_{\mathrm{loc}})/2$.
    Except with probability at most $e^{-c_{\mathrm{ball}}n}$, all but at most $e^{n(B(x)-b_2)}$ solutions $\sigma$ satisfy
    \[
        n^{-1}\log K_F(\sigma)\le\cT_x\phi+d+H_2(\tau)+M\gamma < B(x)-2d .
    \]
    Next, apply the total-count bound \eqref{eq:upper} via \cref{lem:effective} with a new rational tolerance $0<\eta<\min(d,b_2/2)$, and denote its computed positive rational failure exponent by $c_\eta$.
    Combining these bounds shows that the close-pair count is at most $e^{2nB(x)}(e^{-nd}+e^{-nb_2/2})$.
    On the far overlap range of \cref{sec:pairs-fixed}, including the entire range at densities $x\le x_-$, both the count loss and the failure rate may be taken as $p^2$, because the $\Omega(k^{-6})$ gap from the proof of \cref{lem:fixed-pair-bound} dominates both $2(f_{\ann}-B)=O(k^3p^2)$ and $p^2$.
    All of these estimates hold above one absolute lower bound on $k$.
    Choosing positive rationals $\lambda_1$ and $c_1$ satisfying
    \[
        \lambda_1<\frac14\min\Bigl(\{p^2\}\cup\bigl\{\min(d,b_2/2):\text{cells}\bigr\}\Bigr),\qquad
        c_1<\frac14\min\Bigl(\{p^2\}\cup\bigl\{\min(c_{\mathrm{ball}},c_\eta):\text{cells}\bigr\}\Bigr),
    \]
    gives valid constants in \eqref{eq:basic} throughout $[0,b_1]$, with count loss $\lambda_1$ and failure rate $c_1$.
    These bounds hold uniformly for the density of a single formula; at each $n$, the union bound below ranges over only the finitely many choices of prefixes and omitted clause indices.

    Finally, choose positive rationals $\gamma_1$, $\rho<\theta/8$, and $g<\lambda_1/16$ satisfying
    \[
        6\gamma_1<\frac{\lambda_1}{4},\qquad
        \gamma_1\log\frac{e}{p\gamma_1}<\frac{c_1}{4},\qquad
        H_2(\rho)+\gamma_1\log\frac{2ek\rho}{p\gamma_1}<0.
    \]
    Note that $6\gamma_1<\lambda_1/4<p^2/16<1/p$, so the function $\alpha\mapsto\alpha\log(e/(p\alpha))$ is increasing on $[0,\gamma_1]$, which implies that every binomial term in the clause-omission union bound is at most $\exp\bigl(n\gamma_1\log(e/(p\gamma_1))\bigr)<e^{c_1 n/4}$.
    Since $\|B'\|_\infty\le3$, the omission and extension argument of \cref{sec:conclude} now establishes \eqref{eq:goal} with parameters $(b_1,g,\rho)$.
    All parameter selections above are effective via strict rational inequalities.
    Consequently, the enumeration outputs only valid triples (and by \cref{pr:loss}, every enumerated triple necessarily satisfies $b_1<x_\dagger$), while every rational $b_1\in(x_-,x_\dagger)$ is eventually verified and output.
\end{proof}

\begin{corollary}[Two-sided computability of $x_\dagger(k)$]\label{cor:computable-crossing}
    For every sufficiently large fixed $k$, given any integer $j\ge 1$, a deterministic algorithm outputs rational numbers $l<u$ satisfying $l<x_\dagger(k)<u$ and $u-l<2^{-j}$.
\end{corollary}
\begin{proof}
    On the lower side, \cref{pr:certificate} enumerates rational numbers $b_1$ all satisfying $b_1<x_\dagger(k)$, with every rational in $(x_-,x_\dagger(k))$ eventually appearing.

    On the upper side, we enumerate rational numbers $y\in(x_-,x_+)$ (certified via rational enclosures $x_-^{\mathrm{hi}}<y<x_+^{\mathrm{lo}}$ as in the proof of \cref{pr:certificate}) together with integers $M,t\ge 1$, and test the strict inequality
    \[
        \cT_y h_o^{(M)}(W_t)>B(y).
    \]
    Because $h_o^{(M)}(W_t)\in[0,\log 2]$ is a bounded local observable of radius at most $t+M+2$, the exterior-field truncation, tree-size cutoff, and rational interval arithmetic from the proof of \cref{pr:certificate} certify this strict inequality whenever it holds, with all candidate parameters, cutoffs, and precisions interleaved.

    If $y\in\mathbb Q\cap(x_\dagger(k),x_+)$, then $\su(y)>B(y)$ by \cref{lem:cross}, so \eqref{eq:localapprox} yields integers $M,t\ge 1$ with $\cT_y h_o^{(M)}(W_t)>B(y)$; hence every rational in $(x_\dagger(k),x_+)$ is eventually certified.
    Conversely, fix $y\in(x_-,x_\dagger(k))$ and any $M,t\ge 1$.
    For every satisfying assignment $\sigma$ of any formula $F$, freezing all spins outside $W_t(F,\sigma)$ as well as all spins in residual components of $W_t(F,\sigma)$ of size greater than $M$ to their values in $\sigma$, and choosing satisfying assignments independently on the remaining components of size at most $M$, yields $\exp\bigl(\sum_{v=1}^n h_v^{(M)}(W_t)(F,\sigma)\bigr)\le Z(F)$.
    For any fixed $\eta>0$, applying \cref{pr:local} to $h_o^{(M)}(W_t)$ and combining it with \cref{pr:bootstrap} shows that with high probability $F_{\lfloor yn\rfloor}$ has $n^{-1}\log Z(F_{\lfloor yn\rfloor})\le B(y)+\eta$ and admits at least one solution whose spatial average is at least $\cT_y h_o^{(M)}(W_t)-\eta$.
    Letting $\eta\downarrow 0$ gives $\cT_y h_o^{(M)}(W_t)\le B(y)$ for all $y\in(x_-,x_\dagger(k))$, and continuity of both sides in $y\in I$ (established in \cref{lem:tree-input} and the proof of \cref{pr:ball}) extends this inequality to $y=x_\dagger(k)$.
    Therefore every certified upper candidate satisfies $y>x_\dagger(k)$.

    Interleaving the lower and upper enumerations until a certified pair $(l,u)$ satisfies $u-l<2^{-j}$ terminates in finite time because rationals are dense on both sides of $x_\dagger(k)$.
\end{proof}

\subsection{The uniform algorithm}\label{sec:uniform}

\begin{proposition}[Counting below the crossing]\label{pr:count-below-crossing}
    There is a deterministic algorithm with the following guarantee for every sufficiently large fixed $k$ and every fixed $0\le a<x_\dagger$.
    With probability $1-O_{k,a}(1/n)$ over $F_{\lfloor an\rfloor}$, it approximates $Z(F_m)$ to relative error at most $\eps$ simultaneously for all $0\le m\le\lfloor an\rfloor$ and all $0<\eps\le1/2$.
    On every input $(F_m,\eps)$ with $m\le an$ and $0<\eps\le1/2$, it runs in time $(n/\eps)^{O_{k,a}(1)}$ (in the bit model, with $\eps$ encoded as in \cref{sec:bits}).
\end{proposition}
\begin{proof}
    If $m=0$, the algorithm returns $2^n$.
    Otherwise, it reads the clause width $k$ from $F_m$ and runs the deterministic enumeration of \cref{pr:certificate}.
    For each enumerated triple $(b_1,g,\rho)$, the procedure searches for positive rational constants $(J_0,\tau_0,d_0,\beta)$ satisfying \eqref{eq:choices}, restricting $\beta$ to dyadic rationals $2^{-r}$ (matching \cref{sec:implementation}), and outputs the completed record $(b_1,g,\rho,\beta)$.
    Because every inequality in \eqref{eq:choices} is strict and holds for all sufficiently small positive parameters in the prescribed order, certifying them via rational interval bounds always terminates in finite time for each triple $(b_1,g,\rho)$.
    Fix once and for all a deterministic schedule for this enumeration and verification, including the interleaving order.

    Given an input on $n$ variables, the algorithm simulates the first $n$ bit steps of this computation (including all inequality checks) and selects the first completed record with $b_1\ge m/n$.
    If no such record is completed within $n$ steps, it returns failure; otherwise, it outputs $\Count(F_m,\eps,\beta)$ using the selected cutoff $\beta$.
    Comparing the completed records against $m/n$ takes polynomial time whenever $m\le n/p$.

    Now fix $0\le a<x_\dagger$.
    Since $x_-<x_\dagger$, there exists a rational $b_1$ strictly between $\max(a,x_-)$ and $x_\dagger$.
    By \cref{pr:certificate} and the finite termination of the search for $\beta$, the first completed record whose first coordinate exceeds $a$ is produced after a finite number of bit steps depending only on $k$ and $a$.
    Let $\mathcal R$ denote the finite initial segment of completed records ending at this record.
    For all sufficiently large $n$ and all $1\le m\le an$, the simulation completes $\mathcal R$ and therefore selects a record $(b_1,g,\rho,\beta)\in\mathcal R$ with $b_1\ge m/n$, whence $m\le\lfloor\min(a,b_1)n\rfloor$.

    For each record $(b_1,g,\rho,\beta)\in\mathcal R$, we have $\min(a,b_1)\le a<x_\dagger$ and $\min(a,b_1)\le b_1$, so \eqref{eq:goal} holds up to $\lfloor\min(a,b_1)n\rfloor$ by \cref{pr:certificate} and \eqref{eq:reslack} applies with this $g$ at density $\min(a,b_1)$.
    Thus \cref{pr:fixed-count} applies to every record in $\mathcal R$ up to prefix length $\lfloor\min(a,b_1)n\rfloor$ using its own parameters $(g,\rho,\beta)$.
    Taking a union bound over the finitely many records in $\mathcal R$ yields the desired simultaneous accuracy guarantee with probability $1-O_{k,a}(1/n)$.
    Finally, the smallest cutoff $\beta$ appearing in $\mathcal R$ is strictly positive, and even for smaller $n$ with $m>0$ the algorithm either returns failure or invokes $\Count$ with a record from $\mathcal R$.
    Hence the worst-case bit complexity on every input $(F_m,\eps)$ with $m\le an$ and $0<\eps\le1/2$ is $(n/\eps)^{O_{k,a}(1)}$ by \cref{sec:implementation}.
\end{proof}

\begin{remark}
    The lower bound on $k$ in \cref{pr:count-below-crossing} is absolute: the tree estimates, the comparison of exponents, the bound on rare literals, and the contraction of the moment recursion all hold for sufficiently large $k$ independently of the final choice of $g$ and $\rho$.
    By contrast, the length of the finite initial segment $\mathcal R$ and the minimum value of $\beta$ may depend on both $k$ and $a$.
    In particular, this argument provides no uniform bound on the degree of the polynomial as $a\uparrow x_\dagger$.
\end{remark}

\section{The Projected Recursion above the Bethe Threshold}\label{sec:barrier}

This section analyzes the behavior of the projected recursion at densities above $\alphaBethe(k)$.
The proof of \cref{pr:count-below-crossing} invokes the overlap bound twice, both to control the true normalizing factors and to bound the error introduced by projection, and neither application is justified above the crossing.
Nevertheless, the vectors returned by \cref{alg:moments} satisfy the layer norm bounds imposed by the projection on \emph{every} input.
This property alone forces the floored log-product $P_m$ (defined below, which remains well defined even if a resource-limited run aborts) to track the free-boundary Bethe prediction on the exponential scale; in addition, the BP path-weight lower-tail bounds developed in this section are reused in \cref{sec:condensation} to prove \cref{th:condensation}.

\subsection{The logarithm of the computed product}
Let $0<x\le1/p$ and $m=\lfloor xn\rfloor$.
Consider the projected recursion of Sections~\ref{sec:moments}--\ref{sec:implementation} with a \emph{fixed} positive linear cutoff $\beta$, bypassing the certificate search of \cref{sec:certificate,sec:uniform}.
For any fixed $0<\eps\le1/2$, its depth $h$ eventually lies in $[\log n,4\log n]$ by \eqref{eq:depth}, so any fixed positive linear cutoff $\beta n$ for exact enumeration eventually exceeds $h$.
Its initial reservoir has $r_0=k^2h$ variables, its layer parameter is $\lambda=1/8$, and its dyadic mesh is $\Delta=2^{-k^2h}$.
Let $\widehat r_i$ be the ratio computed by the full recursion before any resource abort; throughout this section, $\widehat r_i$ may consistently be either clipped to $[0,1]$ or left unclipped.
To accommodate ratios that vanish, define the following quantities for the analysis:
\[
    d_n=p\Delta,\qquad Y_i=\log\max(d_n,|\widehat r_i|),\qquad P_j=n\log2+\sum_{i<j}Y_i .
\]
Every nonzero ratio $\widehat r_i$ has modulus at least $d_n$: each entry $\widehat m(S)$ returned by \cref{alg:moments} is an integer multiple of $\Delta=2^{-k^2h}$ and $p=2^{-k}$, so the Walsh sum in \eqref{eq:computed-ratio} is an integer multiple of $p\Delta=d_n$, a property preserved by clipping to $[0,1]$.
In particular, once $m\ge 1$, $k^2h\le n$, and $h\le\beta n$, the event $\{\widehat Z\text{ is returned and }\widehat Z\ne0\}$ implies $P_m=\log|\widehat Z|$.
Note that the statistic $P_m$ remains well defined even if a resource-limited implementation aborts early.

\begin{theorem}[Bethe limit of the projected recursion]\label{bar:th:out}
    For every sufficiently large fixed $k$, every fixed $0<x\le1/p$, and every fixed $0<\eps\le1/2$,
    \begin{equation}\label{bar:eq:out}
        \max_{j\le m}\left|P_j/n-B(j/n)\right| \ \xrightarrow{\Prb}\ 0 ,
    \end{equation}
    where $B(y)=B_k(y)$ is the free-boundary tree Bethe value and the intermediate log-products $P_j$ use the common depth $h$ chosen for the run at $m=\lfloor xn\rfloor$.
\end{theorem}

Suppose that $Z(F_m)>0$ with high probability and $n^{-1}\log Z(F_m)\le B(x)-c$ with high probability for some constant $c>0$.
It then follows directly from \eqref{bar:eq:out} that with high probability the algorithm either fails, outputs a nonpositive value, or overestimates $Z(F_m)$ by a factor of at least $e^{cn/2}$.
This conclusion concerns only the specified algorithm and yields no lower bound on the complexity of general approximate counting.

\paragraph{Proof overview.}
It suffices to compare the top $h_0$ levels of the recursion with free belief propagation (BP).
The vectors computed below these levels serve as boundary conditions and automatically satisfy the projection budget at every layer.
In place of the true normalizing factors used in \cref{sec:fixed}, the comparison employs BP normalizing factors.
On disjoint trees, the product of these BP factors is itself a partition function, and summing over ancestor-closed sets of deleted variables yields a negative moment bound for this product without requiring the input formula to be satisfiable.
In \cref{sec:condensation}, we reuse the same bound on BP normalizing factors to compare the true solution moments with free BP under the hypothesis that close pairs have vanishing probability.

\subsection{Tree estimates and the comparison weight}
Write $\mu_z$ for the free BP fixed point at density $z$ as before.
By \cref{lem:tree-input},
\begin{equation}\label{bar:eq:tree}
    B(y)=\log2+\int_0^y \ell_z\,\satdiff z,\quad \ell_z\text{ continuous},\quad \bbE(1-Q)^{-1}\le3,\quad \bbE Q^2\le1/4+k^2p.
\end{equation}
Both moment bounds hold at every finite depth with free boundary conditions as well.
On a common Poisson tree, the log odds $X_L$ satisfy $\bbE|X_L-X_\infty|^2\le C_k e^{-kL/2}$, because the squared contraction coefficient is $O(k^3p)\le e^{-k/2}$ and the successive $L^2$ differences are summable.
By the same estimates, both the moment bounds and the contraction inequality extend to densities up to $2/p$.

Let $b_{G,L}(v)$ be the free BP spin mean at variable $v$ after $L$ rounds starting from the fair initialization, and write $y_G(S)=y_{G,L}(S)=\prod_{v\in S} b_{G,L}(v)$.
Set
\begin{equation}\label{bar:eq:depth}
    h_0=\left\lfloor\frac{\log n}{4000 k}\right\rfloor,\qquad L=32h_0,\qquad J_n=\lceil\log n\rceil .
\end{equation}
For a pivot $v\in R$, let $G'=G\del v$ be obtained by deleting $v$ and its incident star of degree $D$, and set $R'=(R\setminus\{v\})\cup\bigcup_{a\ni v}(\partial a\setminus\{v\})$.
Evaluating the Walsh sums \eqref{eq:walsh-true} (equivalently \eqref{eq:staralg}) with the child input $y_{G'}$ defines $D_v^*$ and $N_v^*(T)$; these are the expectations, normalized by $(1-p)^{-D}$, of the star satisfaction indicator and its product with $\sigma_v\prod_{u\in T}\sigma_u$ under a fair pivot spin and independent neighboring spins with the indicated BP means.
On an arbitrary graph, the incident star may itself be contradictory, in which case $D_v^*=0$.
Define the BP path weight recursively by
\begin{equation}\label{bar:eq:path}
    W_0=1,\qquad W_a(G,R)=\min\big(\{1\}\cup \{D_v^* W_{a-1}(G',R'):v\in R\}\big).
\end{equation}
Thus $W_a$ is the minimum product of BP normalizing factors along any path of at most $a$ deletions (including the empty path); it is nonnegative on every formula and strictly positive on forests.

We now extend the neighborhood exploration of \cref{sec:fixed} to logarithmic depth.
For $N=n-O(\log n)$ variables and $m'\le m$ ordinary clauses, any $O_k(\log^2 n)$ fixed roots can be coupled to independent Poisson trees with variable offspring mean $d=km'/N$ through $L+h_0+1$ variable generations with failure probability $O_k(n^{-1/6})$.
Indeed, $d(k-1)\le e^k$ and $L+h_0+1\le(\log n)/(100k)$ for all sufficiently large $n$.
Stopping the exploration at $n^{1/5}$ discovered vertices, the expected forest size up to depth $L+h_0+1$ is at most $C_k(\log^2 n)\,e^{k(L+h_0+1)}$, so Markov's inequality bounds the probability that the Poisson forest reaches the cutoff by $O_k(n^{-1/6})$.
After testing $u$ variables and exposing $j$ clauses, the number of fresh clauses incident to the next variable has law $\Bin(m'-j,k/(N-u))$.
Prior to stopping, its mean differs from $d$ by $O_k(n^{1/5}/n)$, the binomial-to-Poisson approximation at its own mean costs $O_k(1/n)$ in total variation, and each new variable incurs a label collision with probability $O_k(n^{1/5}/n)$.
Summing over the at most $n^{1/5}$ steps adds $O_k(n^{-3/5})$ to the coupling failure probability.
Throughout the bounds below, the tree law is always taken unconditionally.

\subsection{Lower tail of the BP path weight}
Recall from Subsection~8.1 that $r_0=k^2h$ with $h\in[\log n,4\log n]$ (so $r_0/h_0=O(k^3)$).
\begin{lemma}\label{bar:lem:weight}
    For every sufficiently large fixed $k$ and all sufficiently large $n$, for every deterministic prefix length $i\le m$ and every deterministic set $R_0$ of size $r_0$,
    \[
        \Prb\big(W_{h_0}(F_i,R_0)<e^{-kh_0/16}\big) \le e^{-4kh_0}+O_k(n^{-1/6}).
    \]
\end{lemma}
\begin{proof}
    We first analyze the coupled independent trees and add the $O_k(n^{-1/6})$ coupling failure probability at the end.

    \paragraph{A product identity on the forest.}
    On the event that the neighborhood coupling succeeds, each deletion removes a root of the current forest and adds its children to the set of available variables.
    Any ancestor-closed set $U$ of deleted vertices formed by stopping along a deletion path contains every ancestor of each of its elements, and the order of deletion does not affect the product of star factors because the factor at a removed vertex depends only on its descendants.
    Let $D_v^\infty$ denote the star denominator at $v$ on the tree computed with infinite-depth child messages, and let $d_v$ be the number of child clauses of $v$.
    For every ancestor-closed set $U$,
    \begin{equation}\label{bar:eq:id}
        \prod_{v\in U}D_v^\infty= 2^{-|U|}(1-p)^{-\sum_{v\in U}d_v} \sum_{\sigma_U}\prod_{a:\,\parent(a)\in U} \left(1-I_{a,U}(\sigma_U) \prod_{w\in\children(a)\setminus U}Q_{aw}\right),
    \end{equation}
    where $Q_{aw}$ is the infinite-depth cavity probability that $w$ falsifies its literal in $a$, and $I_{a,U}(\sigma_U)$ indicates that all literals of $a$ on $U$ (including the parent literal) are falsified by $\sigma_U$.
    To verify \eqref{bar:eq:id}, sum over the spins in $U$ in reverse order of distance from the forest roots: at each selected vertex, the summation produces its normalizing factor $D_v^\infty$ and passes the normalized spin distribution at $v$ up to its parent clause, so iterating yields precisely the product on the left-hand side.

    \paragraph{A bound on the inverse moment.}
    Restrict the sum in \eqref{bar:eq:id} to the single assignment $\sigma_U$ that gives spin $+1$ to every selected forest root and assigns every selected nonroot vertex the spin satisfying its incoming clause.
    Every clause having at least one selected child is then satisfied.
    Write $\partial_0 U$ for the remaining clauses whose parent lies in $U$, and let $I_a$ indicate that the chosen parent spin falsifies its literal in $a$.
    With $s=160$, the inverse $s$-th power of the left-hand side of \eqref{bar:eq:id} is at most
    \begin{equation}\label{bar:eq:charge}
        C(U)=2^{s|U|}(1-p)^{s\sum_{v\in U} d_v} \prod_{a\in\partial_0 U}(1-S_a)^{-s I_a}, \qquad S_a=\prod_{w\in\children(a)}Q_{aw}.
    \end{equation}
    For each boundary clause $a\in\partial_0 U$, the expected factor including $(1-p)^s$ satisfies
    \[
        c_s=(1-p)^s\frac{1+\bbE(1-S_a)^{-s}}{2} \le1+C_s p^2 .
    \]
    Indeed, $\bbE S_a=2p$, and for every $u\in[0,1)$ we have the exact identity
    \begin{align*}
        (1-u)^{-s}-1-su
        &=(1-u)^{-s}\bigl(1-(1+su)(1-u)^s\bigr)\\
        &=(1-u)^{-s}\int_0^u s(s+1)t(1-t)^{s-1}\,\satdiff t
        \le\frac{s(s+1)}{2}u^2(1-u)^{-s}.
    \end{align*}
    Applying this bound at $u=S_a$, we charge one factor of $(1-S_a)^{-1}\le(1-Q_{aw})^{-1}$ to each of $s$ distinct child positions of $a$ and use $\bbE Q^2\le1/4+k^2p$ on the remaining $k-1-s$ positions; by \eqref{bar:eq:tree}, the remainder expectation is $O_s(p^2)$, while $(1-p)^s(1+sp)\le1$.

    \paragraph{Summation over the deleted sets.}
    Let $\Psi_j$ be the expected sum of $z^{|U|}C(U)$ over all nonempty ancestor-closed sets $U$ contained in the first $j$ variable levels of a single infinite tree (including the root), with $\Psi_0=0$.
    Only the choice of $U$ is restricted to the first $j$ variable levels; we evaluate $C(U)$ on the full tree, retaining all outgoing clauses of every selected vertex and using infinite-depth cavity messages at the boundary.
    By symmetry of the fresh outgoing signs at the root, the conditional expectation is independent of the chosen root spin.
    Conditional on the root spin, each child clause $a$ contributes
    \[
        (1-p)^s\left[(1-S_a)^{-sI_a}+\prod_{w\in\children(a)}(1+F_{w,j})-1\right],
    \]
    where $F_{w,j}$ is the sum of $z^{|U'|}C(U')$ over nonempty ancestor-closed selections $U'$ in the first $j$ levels of child $w$'s subtree (with the spin of $w$ fixed to satisfy $a$, independently of its own outgoing signs).
    Here the first term corresponds to selecting no child of $a$ (so $a\in\partial_0 U$), whereas the remaining terms correspond to selecting at least one child (so $a$ incurs no boundary factor); in particular, $S_a$ and $F_{w,j}$ never appear in the same product.
    Using $\bbE F_{w,j}=\Psi_j$, independence across child clauses and children, and the Poisson generating function therefore yield
    \begin{equation}\label{bar:eq:gen}
        \Psi_{j+1}=2^s z\exp\Bigl(d\bigl(c_s-1+ (1-p)^s((1+\Psi_j)^{k-1}-1)\bigr)\Bigr).
    \end{equation}
    Set $z=e^{-2k}$.
    Since $d=O(k/p)$ and $d(p^2+k2^{s+1}z)=o_k(1)$, induction gives $\Psi_j\le 2^{s+1}z$ for every $j\ge0$.
    Summing over the $r_0$ independent trees in the forest and using $r_0/h_0=O(k^3)$, we obtain
    \[
        \bbE\sum_{U:\,|U|\le h_0} C(U) \le z^{-h_0}(1+2^{s+1}z)^{r_0}\le e^{3kh_0}.
    \]
    By Markov's inequality, outside an event of probability at most $e^{-5kh_0}$, every product of infinite-depth denominators over $|U|\le h_0$ is at least $e^{-kh_0/20}$.

    \paragraph{Truncating the trees.}
    Because the coupling extends through $L+h_0+1$ variable generations, it determines all depth-$L$ child inputs for every vertex in the first $h_0$ levels of the forest.
    At any vertex, the derivative of $-\log(1-S)$ with respect to any child log-odds variable has modulus at most $1$ and log-sum-exp is $1$-Lipschitz in the maximum norm; summing child errors via the Poisson second moment therefore shows that $\log D_v^*$ differs from $\log D_v^\infty$ in mean square by at most $C_k e^{-kL/2}$.
    The expected number of vertices in the first $h_0$ levels is at most $C_k r_0 e^{kh_0}$, and whether a vertex exists at a given level is determined above it, independently of its descendant subtrees.
    By Markov's inequality and a union bound, the probability that any vertex in the first $h_0$ levels has $|\log D_v^*-\log D_v^\infty|>1$ is at most $C_k r_0 e^{kh_0-kL/2}=C_k r_0 e^{-15kh_0}$.
    On the complementary event, every product over $|U|\le h_0$ loses a factor of at most $e^{h_0}$, which is absorbed since $k/20+1\le k/16$.
    As $e^{-5kh_0}+C_k r_0 e^{-15kh_0}\le e^{-4kh_0}$ for all sufficiently large $n$, adding the $O_k(n^{-1/6})$ coupling failure probability proves the lemma.
\end{proof}

\subsection{Comparison of the computed vector with free BP}
Recall that the full recursion has initial depth $h$, and note that $h-h_0>0$ for all sufficiently large $n$.
In the induction below, $a$ ranges from $0$ to $h_0$, the remaining recursion depth is $h-h_0+a$, and the dyadic mesh $\Delta$ remains unchanged throughout.
Write $\widehat m$ for the full vector returned by \cref{alg:moments}, including both dyadic roundings.
The bulk formula $G$ has $N=n-h_0+a$ variables and any $m'\le m$ independent clauses, while the deterministic reservoir $R$ has size $r=|R|$ satisfying
\[
    r_0-(h_0-a)\le r\le r_0+(h_0-a)kJ_n .
\]
For any fixed subset $S\subseteq R$ of size $|S|=t$, define
\[
    E_a(r,t;m')=\bbE\bigl[W_a^2\bigl(\widehat m(S)-y_G(S)\bigr)^2\bigr].
\]
By permutation equivariance of both the full recursion and BP, this expectation depends only on the sizes $r$, $t$, and $m'$, while the weight $W_a$ is common to all coordinates.
At every remaining depth and on every input graph, the mean square of $\widehat m$ across layer $t\ge1$ is at most $\lambda^{t-1}$: each pivot vector, indexed by the $(t-1)$-subsets of the remaining reservoir variables, is projected onto that mean-square budget, and both pivot averaging (by Jensen's inequality) and rounding toward zero preserve the bound.
In particular, $E_a\le4$ even outside the displayed size range, and $E_a(r,0;m')=0$.

\begin{lemma}\label{bar:lem:compare}
    There exist a universal constant $C>0$ (taking $C=18$ suffices) and, for every sufficiently large fixed $k$, a constant $C_k>0$ such that for all sufficiently large $n$, uniformly over the displayed parameter ranges,
    \begin{equation}\label{bar:eq:ind}
        E_a(r,t;m')\le C\lambda^t e^{-ka/3} +C_k e^{4ka}\eta,\qquad \eta=n^{-1/12}+e^{-kL/4}+\Delta^2 .
    \end{equation}
\end{lemma}
\begin{proof}
    We proceed by induction on $a\in\{0,\ldots,h_0\}$.

    \paragraph{Boundary condition.}
    At $a=0$, the recursion still has remaining depth $h-h_0$, and our estimate uses only the deterministic layer mean-square budget of $\widehat m$.
    On independent trees, the product of squared BP spin means has expectation at most $(4k^2p)^t\le(\lambda/2)^t$.
    Coupling and boundedness of $y_G$ therefore yield $E_0\le2\lambda^{t-1}+2(\lambda/2)^t+O_k(n^{-1/6})\le 18\lambda^t+O_k(n^{-1/6})$ for $t\ge1$ (using $\lambda=1/8$).
    This bound holds unconditionally, even on graphs where an individual computed coordinate may be large.

    \paragraph{A single update.}
    For $a,t\ge1$, average over a uniform $t$-subset of $R$ and a uniform pivot within it, or equivalently over a uniform $v\in R$ followed by a uniform $(t-1)$-subset $T\subseteq R\setminus\{v\}$.
    Equip vectors indexed by $T\in\mathcal T_{v,t}$ with the root-mean-square norm $\|\cdot\|$, and set $R_*=\lambda^{(t-1)/2}$.
    Write $y_T=y_G(T\cup\{v\})$ and
    \[
        H_T=N_v^*(T)-D_v^*y_T,\qquad \delta N_T=\widehat N_v(T)-N_v^*(T),\qquad \delta D=\widehat D_v-D_v^* .
    \]
    On the coupled forest, deleting $v$ leaves the BP means at all other roots unchanged while the newly exposed child means supply the directed messages entering the star of $v$; hence $H_T=D_v^*\bigl(b_{G,L+1}(v)-b_{G,L}(v)\bigr)y_G(T)$ on the coupled event.
    On every graph, $|H_T|\le2(1-p)^{-D}$.
    Since $b_{G,L}(v)=\tanh(X_L/2)$, we have $|b_{G,L+1}(v)-b_{G,L}(v)|\le\frac12|X_{L+1}-X_L|$ and hence $|b_{G,L+1}(v)-b_{G,L}(v)|^4\le4|b_{G,L+1}(v)-b_{G,L}(v)|^2\le|X_{L+1}-X_L|^2$.
    Applying Cauchy--Schwarz together with the fourth-moment bound $\bbE(1-p)^{-4D}\le C_{k,0}$, tree contraction, and the $O_k(n^{-1/6})$ coupling error yields
    \begin{equation}\label{bar:eq:res}
        \bbE\|H\|^2\le C_{k,1}\bigl(e^{-kL/4}+n^{-1/12}\bigr),
    \end{equation}
    which holds on the coupled probability space without conditioning on coupling success.

    By Hoeffding's inequality on independent trees and the neighborhood coupling, except with probability $e^{-(r-1)/128}+O_k(n^{-1/6})$, the average of $b_{G,L}(u)^2$ over $u\in R\setminus\{v\}$ is at most $\lambda$.
    On this good-layer event, the inequality between arithmetic and elementary symmetric means implies $\|y\|\le R_*$.
    On its complement, both the projected vector and $y$ have norm at most $1$, so the complementary contribution is $O_k(\eta)$, since $r-1\ge k^2h-h_0$.

    Let $z$ denote the pivot vector immediately after radial projection (set to $\mathbf 0$ when $\widehat D_v\le0$).
    On the good-layer event, writing $W'=W_{a-1}(G',R')$, we claim that
    \begin{equation}\label{bar:eq:quot}
        W_a^2\|z-y\|^2\le 16(W')^2(\|\delta N\|^2+R_*^2|\delta D|^2)+16\|H\|^2.
    \end{equation}
    Indeed, if $D_v^*=0$, then $W_a=0$ and \eqref{bar:eq:quot} is trivial.
    If $\widehat D_v\ge D_v^*/2>0$, then since $\|y\|\le R_*$ we have $\Pi_t(y)=y$, so nonexpansiveness of $\Pi_t$ and the identity $\widehat N_v-\widehat D_v y=\delta N-(\delta D)y+H$ give $\|z-y\|\le(2/D_v^*)(\|\delta N\|+R_*|\delta D|+\|H\|)$; squaring via $(u+v+w)^2\le3(u^2+v^2+w^2)$ and using $W_a\le D_v^*W'\le D_v^*$ yields \eqref{bar:eq:quot} with factor $12\le16$.
    Otherwise $\widehat D_v<D_v^*/2$, so $|\delta D|>D_v^*/2$; since $\|z-y\|\le2R_*$, using $W_a\le D_v^*W'$ gives $W_a^2\|z-y\|^2\le(D_v^*W')^2(4R_*^2)\le16(W')^2R_*^2|\delta D|^2$, with exact factor $16$.

    \paragraph{Averaging over the deleted signs.}
    Applying Jensen's inequality to the pivot average and using $(u+v)^2\le2u^2+2v^2$ to absorb the two dyadic rounding errors (which together are at most $2\Delta$ per coordinate) doubles the right-hand side of \eqref{bar:eq:quot}, turning $16$ into $32\le64$, and adds $8\Delta^2$; the latter combines with \eqref{bar:eq:res} and the bad-layer cost into $C'_k\eta$ (with $C'_k$ independent of the inductive constant $C_k$ in \eqref{bar:eq:ind}).
    Because the right-hand side of \eqref{bar:eq:quot} is nonnegative, dropping the good-layer indicator preserves the upper bound.
    Recall that a pattern $I$ selects a subset of the variable slots in each incident clause, with $l$ the total number of selected nonpivot slots, $B_I$ the set of variables selected an odd number of times among those slots, $\pi_I$ the parity of pivot selections, and $c_I=(-p/(1-p))^{\#\text{nonempty clause choices}}$.
    Set $A_I=T\sym B_I$ and $b_I=1$ when $\pi_I=1$, and set $A_I=B_I$ and $b_I=\lambda^{t-1}$ when $\pi_I=0$.
    The Walsh sums for $\delta N$ and $\delta D$ have coefficients $c_I$ multiplying the child errors $\widehat m'(A_I)-y_{G'}(A_I)$.
    Conditional on the child graph $G'$ and the unsigned outside data, all deleted incidence signs are independent and fair, while $W'$ and the child errors are measurable; distinct patterns are therefore orthogonal.
    Next, integrate out $G'$ conditional only on the unsigned star, the incident clause indices, and the fixed query data: the remaining $m'-D$ clauses follow the ordinary product law.
    By permutation symmetry for fixed nested pairs,
    \begin{equation}\label{bar:eq:master}
        E_a(r,t;m')\le C'_k\eta+ 64\,\bbE\sum_{I\ne\varnothing} b_I c_I^2 E_{a-1}(|R'|,|A_I|;m'-D),
    \end{equation}
    since the empty pattern has zero error.
    Note that neither a neighborhood coupling event nor any parent denominator remains inside this expectation.

    \paragraph{The contraction.}
    Including the empty pattern, $\sum_I c_I^2=(1-p)^{-D}$.
    The event $D>J_n$ contributes $O_k(n^{-1})$ by the exponential moment of the binomial degree $D$.
    Conditional on the incident clause indices with $D\le J_n$, the probability of a repeated fresh variable or a collision with $R\setminus\{v\}$ is $O_k\bigl(J_n(r+kJ_n)/N\bigr)$; bounding $E_{a-1}\le4$ and integrating over $D$, these collisions contribute $O_k(\log^3 n/n)$.
    On the collision-free event with $D\le J_n$, we have $|R'|=r-1+(k-1)D$ (which lies in the child range) and $b_I\lambda^{|A_I|}=\lambda^{t-1+l}\le\lambda^{t-1}4^{-l}$.
    Substituting the induction hypothesis \eqref{bar:eq:ind} and then extending the nonnegative coefficient sums back to all degrees $D$ gives, with $z_0=p/(1-p)$,
    \[
        \bbE\sum_{I\ne\varnothing}c_I^2 4^{-l} =\bbE\big(1+z_0^2(2(5/4)^{k-1}-1)\big)^D-1\le e^{-0.42k},\qquad \bbE(1-p)^{-D}\le e^{3k},
    \]
    since $\bbE D\le2k/p$ and $\log(8/5)>0.42$.
    For sufficiently large $k$, the leading term contracts because $64e^{-(0.42-1/3)k}\le\lambda$, and absorbing the $D>J_n$ and collision costs into $C''_k\eta$ (independent of $C_k$), the additive term closes because $64e^{-k}+e^{-4k}\le1$ once $C_k\ge C'_k+C''_k$ (and $C_k$ also absorbs the $O_k(n^{-1/6})$ boundary error at $a=0$).
\end{proof}

\begin{proof}[Proof of \cref{bar:th:out}]
    We first remove the BP path weight to compare individual moments with free BP, and then pass from clause ratios to the truncated log-product $P_j$.

    \paragraph{Removing the weight.}
    For any prescribed $S\subseteq R_0$, the contribution of $\{W_{h_0}<e^{-kh_0/16}\}$ to the unweighted mean square $\bbE|\widehat m(S)-y_{F_i}(S)|^2$ is at most $4\Prb(W_{h_0}<e^{-kh_0/16})$.
    Indeed, the event $\{W_{h_0}<e^{-kh_0/16}\}$ is identical for all coordinates in the layer of size $|S|$, so averaging over that layer using permutation symmetry and the deterministic layer budget yields the factor $4$ without requiring any pointwise bound on individual coordinates.
    On the complementary event, multiplying \eqref{bar:eq:ind} at $a=h_0$ by $e^{kh_0/8}$ and applying Lemmas~\ref{bar:lem:weight} and \ref{bar:lem:compare} gives
    \begin{equation}\label{bar:eq:ms}
        \bbE|\widehat m(S)-y_{F_i}(S)|^2 \le C_k\left(e^{-5kh_0/24}+e^{33kh_0/8}\eta+e^{-4kh_0}+n^{-1/6}\right) \le C_k n^{-1/20000},
    \end{equation}
    where $h_0$ and $L$ are given by \eqref{bar:eq:depth}.
    This estimate holds for every fixed nested pair $S\subseteq R_0$ and every deterministic $i<m$ under the original formula law, without any satisfiability hypothesis.

    \paragraph{Approximating a clause ratio.}
    Condition on the independent $(i+1)$-st clause $c$ alone, which fixes the reservoir $R_0$ and all $2^k$ queried subsets $S\subseteq\partial c$.
    Let $s_{cv}$ be the spin falsifying the literal of $v$ in $c$.
    Replacing the computed moments in \eqref{eq:computed-ratio} by $y_{F_i}$ yields
    \[
        U_i=1-\prod_{v\in\partial c}\frac{1+s_{cv}b_{F_i,L}(v)}{2}\in[0,1].
    \]
    Since $2^k p=1$, the squared difference between the unclipped Walsh sum and $U_i$ is at most the average of the $2^k$ squared coordinate errors, and clipping to $[0,1]$ can only decrease the distance to $U_i$.
    Integrating out $c$, we couple the $k$ queried neighborhoods to $k$ independent Poisson trees at density $i/n$, extending each tree beyond depth $L$; sign symmetry absorbs the fixed literal signs of $c$.
    Combining tree contraction with the coupling error gives, for $\gamma=1/40000$,
    \begin{equation}\label{bar:eq:ratio}
        \bbE|\widehat r_i-V_i|^2\le C_k n^{-2\gamma},\qquad V_i=1-\prod_{j=1}^k Q_j,\quad Q_j\text{ i.i.d.\ with law }\mu_{i/n}.
    \end{equation}
    The same argument applies simultaneously to two conditionally independent probe clauses on the same prefix $F_i$, producing quantities $U_i^{(1)}, U_i^{(2)}$ and independent tree targets $V_i^{(1)}, V_i^{(2)}$.
    Their queried variable sets intersect with probability $O_k(1/n)$: on an intersection, we compare the bounded quantities $U_i^{(1)}, U_i^{(2)}$ against fresh independent trees; otherwise, we couple all $2k$ roots simultaneously.
    Although the two computed reservoirs may overlap arbitrarily, their respective errors against the quantities $U_i^{(1)}, U_i^{(2)}$ are bounded separately by \eqref{bar:eq:ms}.

    \paragraph{Approximating the log increments.}
    We next show that $\bbE|Y_i-\log V_i|^2=o(1)$ uniformly in $i<m$.
    First, $|Y_i|=O_k(\log n)$ deterministically on all inputs: the lower cutoff $d_n$ bounds $Y_i$ from below, while for unclipped ratios every queried entry of order at most $k$ has modulus at most the square root of its layer size by the deterministic layer budget, bounding $|\widehat r_i|$ polynomially in $n$ from above.
    Second, since $V_i\ge1-Q_1$, \eqref{bar:eq:tree} gives $\bbE V_i^{-1}\le\bbE(1-Q_1)^{-1}\le3$; combining this with the bound $(\log u)^4\le Cu$ for $u\ge1$ yields $\bbE|\log V_i|^4\le C$.
    By \eqref{bar:eq:ratio} and Markov's inequality, outside an event of probability $O_k(n^{-\gamma}+n^{-\gamma/4})$, both $|\widehat r_i-V_i|\le n^{-\gamma/2}$ and $V_i\ge n^{-\gamma/4}$ hold.
    On this good event, $\widehat r_i$ is positive, the lower cutoff $d_n$ is inactive, and $|\log\widehat r_i-\log V_i|=O(n^{-\gamma/4})$.
    On the complementary event, applying the deterministic $O_k(\log n)$ bound on $|Y_i|$ and Cauchy--Schwarz to $|\log V_i|$ shows that its contribution to $\bbE|Y_i-\log V_i|^2$ is $o(1)$ uniformly in $i$.

    \paragraph{Concentration of the product.}
    Let $\mathcal F_i$ be the $\sigma$-field generated by $F_i$, and set $g_i=\bbE[Y_i\mid\mathcal F_i]$.
    Draw two conditionally independent $(i+1)$-st clauses while keeping $m$, $h$, and $F_i$ fixed, and let $Y_i^{(1)},Y_i^{(2)}$ denote the resulting log increments with coupled independent tree targets $V_i^{(1)},V_i^{(2)}$.
    Since $V_i^{(1)}$ and $V_i^{(2)}$ are independent of each other and each satisfies $\bbE[\log V_i^{(r)}]=\ell_{i/n}$ (note that they need not be independent of $F_i$, and one-probe convergence in law alone would not justify this step), we have $\bbE\bigl[(\log V_i^{(1)}-\ell_{i/n})(\log V_i^{(2)}-\ell_{i/n})\bigr]=0$ and hence
    \begin{align*}
        \bbE(g_i-\ell_{i/n})^2
        &=\bbE\bigl[(Y_i^{(1)}-\ell_{i/n})(Y_i^{(2)}-\ell_{i/n})\bigr]\\
        &=\bbE\bigl[(Y_i^{(1)}-\log V_i^{(1)})(Y_i^{(2)}-\ell_{i/n})\bigr]
         +\bbE\bigl[(\log V_i^{(1)}-\ell_{i/n})(Y_i^{(2)}-\log V_i^{(2)})\bigr]
         =o(1),
    \end{align*}
    by Cauchy--Schwarz and the uniform $L^2$ convergence of $Y_i^{(r)}$ to $\log V_i^{(r)}$.
    Therefore $n^{-1}\sum_{i<m}|g_i-\ell_{i/n}|\to0$ in $L^1$.
    Moreover, the differences $Y_i-g_i$ form a martingale difference sequence with uniformly bounded second moments, so Doob's maximal inequality yields $n^{-1}\max_{j\le m}\bigl|\sum_{i<j}(Y_i-g_i)\bigr|\to0$ in probability.
    Combining these two estimates with the uniform convergence of the Riemann sums for the integral in \eqref{bar:eq:tree} establishes \eqref{bar:eq:out}.
\end{proof}

\subsection{A satisfiable interval on which the recursion fails}

\begin{corollary}\label{cor:failure}
    For every sufficiently large fixed $k$, every fixed $x\in(x_\dagger,\alphaSAT(k))$, every fixed positive linear cutoff $\beta$, and every fixed $0<\eps\le1/2$, with high probability $F_{\lfloor xn\rfloor}$ is satisfiable and the fixed-cutoff projected recursion fails to produce a relative $\eps$-approximation.
\end{corollary}
\begin{proof}
    For sufficiently large $k$, \cref{pr:location} and the large-$k$ expansion of $\alphaSAT(k)$ give $x_\dagger<\alphaSAT(k)<x_+<1/p$.
    Fix $x\in(x_\dagger,\alphaSAT(k))$, $\beta>0$, and $0<\eps\le1/2$, and set $m=\lfloor xn\rfloor$.
    By \cref{sec:model}, $Z(F_m)>0$ with high probability, and by \cref{lem:loss-above-crossing} there exists $c_x>0$ such that $Z(F_m)\le\exp(n(B(x)-c_x))$ with high probability.
    Meanwhile, \cref{bar:th:out} implies that $P_m\ge n(B(x)-c_x/2)$ with high probability.
    On the intersection of these three high-probability events (once $m\ge 1$, $k^2h\le n$, and $h\le\beta n$), if the recursion returns a positive output $\widehat Z$, then $\log\widehat Z=P_m$ and hence $\widehat Z/Z(F_m)\ge e^{c_x n/2}>1+\eps$ for sufficiently large $n$; if instead the recursion aborts or returns $\widehat Z\le 0$, it likewise fails to produce a relative $\eps$-approximation of $Z(F_m)>0$.
\end{proof}

For the uniform algorithm of \cref{sec:uniform}, the certificate search itself eventually fails above $x_\dagger$: every completed certificate has $b_1<x_\dagger$ by its simultaneous pair guarantee and \cref{pr:loss}, so at any fixed $x>x_\dagger$ there is eventually no completed record covering $m/n$.
Neither result determines whether the recursion succeeds at the endpoint $x_\dagger$.

More generally, rescaling a positive output by any factor whose logarithm is $o(n)$ cannot eliminate a gap of order $n$ in the log count (equivalently, a positive constant gap after division by $n$).
This conclusion applies specifically to the recursion with the prescribed projection, depth, and precision; the complexity of relative approximate counting by other algorithms in this regime remains open.

\section{The Condensation Threshold}\label{sec:condensation}

We now identify the entropy crossing $x_\dagger$ with the condensation threshold, completing the proof of \cref{th:condensation}; combining this identification with \cref{pr:count-below-crossing} will then yield \cref{th:counter}.
Below $x_\dagger$, the exceptional-pair bound already forces the probability of a close pair to vanish.
For $x_\dagger<x<\alphaSAT(k)$, we show that if this probability vanished along a subsequence, the local neighborhood of a uniformly random solution would converge weakly to the marked BP tree $\cT_x$.
Since $\su(x)>B(x)$, we can construct a bounded local observable whose tree expectation exceeds $B(x)$ even though its spatial average on every solution is bounded above by the normalized log count.
In \cref{sec:correlations}, we use the resulting nonvanishing close-pair probability to establish overlap fluctuations and to detect two-point correlations via the drop in the number of solutions caused by adding a single clause.

Fix a sufficiently large $k$ and set $J=[x_+-2,x_+]$, $q=10\sqrt p$, and $b=p^{3/4}$.
By \cref{pr:location} and the expansion of $\alphaSAT(k)$~\cite{DSS},
\[
    x_+-2<x_\dagger<\alphaSAT(k)<x_+.
\]
For any formula $F$ on $n$ variables, let $\mu_F$ denote the uniform measure on $\Sol(F)$, taking $\mu_F$ to be the zero measure when $Z(F)=0$, and write $\langle\cdot\rangle_F$ for integration against $\mu_F$.
For $F_m=F(k,n,m)$, the close-pair probability in \eqref{eq:condensation} is
\[
    g(n,m)=\bbE\left[\mu_{F_m}^{\otimes 2}\{d_H(\sigma,\tau)\le\theta n\}\right].
\]
Throughout this section, we work with deterministic clause counts and allow passage to subsequences of sizes.
By \cref{sec:model}, whenever $m/n\to x<\alphaSAT(k)$, the formula $F_m$ is satisfiable with high probability, and the same holds after any fixed changes in the numbers of variables and clauses.

\subsection{Close pairs below the crossing and local convergence}

Suppose $m/n\to x<x_\dagger$, and choose $a$ with $x<a<x_\dagger$, so that $m\le\lfloor an\rfloor$ eventually.
Let $g_0>0$ denote the slack in \cref{pr:bootstrap} at density $a$.
Because every close pair has overlap at least $1-2\theta>\theta$, \eqref{eq:goal} and \cref{pr:bootstrap} imply that, with probability $1-O_{k,a}(1/n)$,
\begin{equation}\label{eq:close-below}
    \mu_{F_m}^{\otimes2}\{d_H\le\theta n\}
    \le\frac{\cE_\theta(F_m)}{Z(F_m)^2}
    \le\frac{\exp(2nB(m/n)-8g_0n)}{\exp(2nB(m/n)-g_0n)}=e^{-7g_0n}.
\end{equation}
Taking expectations over $F_m$ shows that $g(n,m)\to0$.

\paragraph{The marked tree.}
To analyze densities above the crossing, we use the marked tree $\cT_x$ of \cref{sec:marked}.
For a sequence with $m/n\to x$, local weak convergence to $\cT_x$ means that for every fixed radius $R\ge1$ and every bounded, relabeling-invariant marked observable $\phi$ of radius $R$,
\begin{equation}\label{eqv:eq:local}
    \bbE\langle\phi_1(F_m,\sigma)\rangle_{F_m}\longrightarrow\cT_x\phi .
\end{equation}
By exchangeability, variable $1$ may be replaced by a uniformly chosen root.

Write $y_{H,L}(S)=\prod_{v\in S}b_{H,L}(v)$ for the free BP product of \cref{sec:fixed}.
For a sequence of random formulas $H$ whose number of variables tends to infinity, we will rely on the following moment approximation for every prescribed set $S$ of fixed size:
\begin{equation}\label{eqv:eq:below-single}
    \lim_{h\to\infty}\limsup_{n\to\infty}
    \bbE\left[\ii_{\{Z(H)>0\}}\bigl(m_H(S)-y_{H,32h}(S)\bigr)^2\right]=0 .
\end{equation}
Here and below, any integrand containing a true moment multiplied by $\ii_{\{Z(H)>0\}}$ is understood to vanish off the satisfiable event.

\begin{lemma}\label{lem:exterior-moments}
    Suppose $m/n\to x<\alphaSAT(k)$, and assume that for every fixed pair of integers $j\ge1$ and $d\ge0$ such that $m\ge d$ holds infinitely often, the formula $H=F(k,n-j,m-d)$ satisfies \eqref{eqv:eq:below-single} along all sizes with $m\ge d$.
    Then local weak convergence \eqref{eqv:eq:local} holds.
\end{lemma}
\begin{proof}
    Fix $R\ge1$ and expose the signed radius-$R$ neighborhood of variable $1$ as in \cref{sec:marked}.
    By the fixed-depth exploration in \cref{sec:fixed}, its distribution converges to that of the depth-$R$ signed Poisson tree at density $x$.
    Fix a finite tree type $T$ with $j$ interior variables, $d$ clauses, and boundary $\partial T$.
    Conditional on the labeled exploration (including the exposed clause indices), every unexposed clause independently avoids all interior variables; after relabeling, the exterior formula therefore has exactly the law of $H=F(k,n-j,m-d)$ with prescribed boundary labels.
    Note that this conditioning involves neither spins nor any satisfiability event.

    On $\{Z(H)>0\}$, let $\nu_H$ be the joint boundary marginal of $\mu_H$ on $\partial T$, and let $\nu_{H,L}$ be the product measure on $\{-1,+1\}^{\partial T}$ with depth-$L$ BP spin means $b_{H,L}(v)$.
    Applying Cauchy--Schwarz and Walsh--Parseval on $\{-1,+1\}^{\partial T}$ yields
    \[
        4\,d_{\mathrm{TV}}(\nu_H,\nu_{H,L})^2
        =\|\nu_H-\nu_{H,L}\|_1^2
        \le 2^{|\partial T|}\|\nu_H-\nu_{H,L}\|_2^2
        =\sum_{S\subseteq\partial T}\bigl(m_H(S)-y_{H,L}(S)\bigr)^2.
    \]
    Extend $\nu_H$ by an arbitrary probability vector on $\{Z(H)=0\}$.
    For each fixed $L$, the same fixed-depth exploration on $H$ shows that the boundary BP means converge jointly in law to independent tree means whose $+1$-probabilities follow $\mu_{x,L}$.
    By \eqref{eqv:eq:below-single} and \cref{lem:tree-input}, it follows that $\nu_H$ converges in distribution to the random product law $\nu_Q$ with independent $+1$-probabilities $Q_w\sim\mu_x$ ($w\in\partial T$): indeed, for any bounded Lipschitz test function of the probability vector, one lets $n\to\infty$ at $L=32h$ and then lets $h\to\infty$.

    For any probability law $\nu$ on $\{-1,+1\}^{\partial T}$, define
    \[
        Z_T(\nu)=\sum_{\eta\models T}\nu(\eta_{\partial T}),\qquad
        \Psi_T(\nu)=\frac{\sum_{\eta\models T}\phi(T,\eta)\nu(\eta_{\partial T})}{Z_T(\nu)},
    \]
    setting $\Psi_T(\nu)=0$ whenever $Z_T(\nu)=0$.
    Counting exterior extensions shows that the conditional spin average of $\phi_1(F_m,\sigma)$ given the explored neighborhood and $H$ is exactly $\ii_{\{Z(H)>0\}}\Psi_T(\nu_H)$.
    Because every finite clause tree is satisfiable and $0<Q_w<1$ almost surely, we have $Z_T(\nu_Q)>0$ almost surely, so $\Psi_T$ is almost surely continuous at $\nu_Q$.
    Averaging over $H$, by boundedness of $\Psi_T$ the conditional expectation given the explored tree type $T$ converges to $\bbE\Psi_T(\nu_Q)$ for each tree type $T$ of positive limiting probability.
    Truncating the neighborhood size first leaves only finitely many types, with the discarded probability tending to zero as the cutoff grows; summing over all types therefore yields \eqref{eqv:eq:local}, with the boundary probabilities drawn before normalization as required by $\cT_x$.
\end{proof}

\subsection{Overlap and the extension of close pairs}

We first rule out large absolute overlap among distant solutions throughout the interval $J$.
This first-moment bound will also be used below to analyze the geometry of solution clusters.

\begin{lemma}\label{le:far}
    Uniformly for $x\in J$ and all sufficiently large $n$, with probability at least $1-e^{-pn}$, every pair of solutions of $F_{\lfloor xn\rfloor}$ at Hamming distance greater than $\theta n$ satisfies $|R(\sigma,\tau)|\le q$.
\end{lemma}
\begin{proof}
    Put $M=\lfloor xn\rfloor$ and $f_{\ann}=f_{\ann}(x)=\log2+x\log(1-p)\le 2p$.
    For $u\in\{0,1/n,\ldots,1\}$, let $N_u$ be the number of ordered pairs $(\sigma,\tau)$ of solutions agreeing on exactly $un$ variables, so that $R=2u-1$.
    A clause is violated by both assignments precisely when all $k$ of its variables lie in the agreement set and its forbidden pattern matches $\sigma$.
    Consequently,
    \begin{align*}
        \bbE N_u &\le 2^n\binom n{un}(1-2p+pu^k)^M \le O(1)\exp(n\Psi(u)),\\
        \Psi(u)&=2f_{\ann}+H_2(u)-\log 2+ x\log\frac{1-2p+pu^k}{(1-p)^2}.
    \end{align*}
    We bound $\Psi(u)$ in three cases:
    \begin{itemize}
        \item If $u\le1/2+1/k$ and $|R|>q$, then the final term of $\Psi(u)$ is at most $2e^2p$, whereas $\log 2-H_2(u)\ge R^2/2>50p$.
        \item If $1/2+1/k<u\le1-1/\sqrt{k}$, then the final term is at most $2e^{-\sqrt k}$, whereas $\log 2-H_2(u)\ge2/k^2$.
        \item If $\theta\le y=1-u\le1/\sqrt k$, then the inequality $1-(1-y)^k\ge(1-e^{-1})\min(ky,1)$ yields
            \begin{align*}
                \Psi(1-y) &= f_{\ann}+H_2(y)+x\log\left(1-\frac{p(1-(1-y)^k)}{1-p}\right)\\
                &\le 2p+y(1+3\log k)-0.4\min(ky,1).
            \end{align*}
    \end{itemize}
    For sufficiently large $k$, we have $\Psi(u)\le-2p$ in all three cases.
    Taking a union bound over the at most $n+1$ choices of $u$ completes the proof.
\end{proof}

\begin{lemma}\label{lem:ball-agreement}
    There exists an absolute constant $c_1>0$ such that for all sufficiently large fixed $k$ and all sufficiently large $n$, uniformly for $m/n\in J$, outside an event of probability at most $e^{-c_1 pn}$ the following hold simultaneously:
    \begin{enumerate}[label=(\roman*)]
        \item For every solution $\tau$ of $F_m$, all solutions in the ball
        \[
            C(\tau)=\{\sigma\in\Sol(F_m):d_H(\sigma,\tau)\le\theta n\}
        \]
        agree with $\tau$ on a common set of more than $(1-b)n$ variables.
        \item In particular, the distinct balls $C(\tau)$ partition $\Sol(F_m)$, and every pair of solutions of $F_m$ either has Hamming distance less than $bn$ or has absolute spin overlap at most $q$.
    \end{enumerate}
\end{lemma}
\begin{proof}
    Fix an assignment $\tau$.
    Call a variable subset $Y\subseteq[n]$ \emph{closed} (under $\tau$) if every clause of $F_m$ supporting a variable of $Y$ under $\tau$ contains at least one other variable of $Y$.
    The disagreement set $\{v:\sigma_v\ne\tau_v\}$ between $\tau$ and any other solution $\sigma$ is closed, and any union of closed sets is again closed.

    Fix a subset $Y\subseteq[n]$ of integer size $s=yn$ with $b\le y\le 2\theta$.
    A random clause supports a variable of $Y$ under $\tau$ while placing all its remaining $k-1$ variables outside $Y$ with probability
    \[
        r(y)=kpy\,\frac{(n-|Y|)_{k-1}}{(n-1)_{k-1}}\ge kpy(1-ky),
    \]
    where the lower bound follows by a union bound over the remaining $k-1$ distinct positions (each hits $Y\setminus\{v\}$ with probability $(|Y|-1)/(n-1)\le y$).
    Because this event is disjoint from violation of the clause by $\tau$, the expected number of pairs $(\tau,Y)$ of size $s$ such that $\tau\in\Sol(F_m)$ and $Y$ is closed is at most
    \[
        2^n\binom n{yn}\bigl(1-p-r(y)\bigr)^m
        \le \exp\Bigl(n\bigl[2p+y(1+\tfrac34 k\log 2)-0.65ky\bigr]\Bigr)
    \]
    for sufficiently large $k$, using $f_{\ann}(m/n)\le 2p$ and $mp/n\ge\log 2-2p$ on $J$, $ky\le 2k\theta=2/k^2$, and $\log(1/y)\le\log(1/b)=\frac34 k\log 2$.
    Since $0.65>\frac34\log 2$ and $kb/p=kp^{-1/4}\to\infty$, the bracketed exponent is uniformly at most $-3p$ for sufficiently large $k$; summing over the at most $n$ integer sizes in $[\lceil bn\rceil,\lfloor 2\theta n\rfloor]$ rules out every closed set in this range outside probability $e^{-2pn}$ for sufficiently large $n$.

    On this event, fix any solution $\tau$ and form the cumulative union of the disagreement sets $\{v:\sigma_v\ne\tau_v\}$ over $\sigma\in C(\tau)$, adding one solution at a time.
    Each step adds a closed set of size at most $\theta n$.
    If the running union ever reached size at least $bn$, the first union to do so would be a closed set of size in $[bn,(b+\theta)n]\subseteq[bn,2\theta n]$, a contradiction.
    Thus all solutions in $C(\tau)$ agree with $\tau$ on more than $(1-b)n$ common variables, proving~\textup{(i)}.
    Since $b<\theta$, any two solutions in $C(\tau)$ differ on fewer than $bn<\theta n$ variables, so closeness is transitive and the distinct balls $C(\tau)$ partition $\Sol(F_m)$.
    Intersecting with \cref{le:far} (which fails with probability at most $e^{-pn}$) yields~\textup{(ii)} with $c_1=1/2$.
\end{proof}

\paragraph{Deleting a fixed set of variables.}
Fix $x_\dagger<x<\alphaSAT(k)$.
To derive a contradiction, suppose that along a sequence (possibly a subsequence of sizes),
\begin{equation}\label{eqv:eq:small}
    n\to\infty,\qquad m/n\to x,\qquad g(n,m)\to0 .
\end{equation}
The following lemma transfers this assumption to every fixed depth of the moment recursion.

\begin{lemma}\label{eqv:lem:extend}
    If \eqref{eqv:eq:small} holds, then $g(n-j,m-d)\to0$ for every fixed pair of integers $j\ge1$ and $d\ge0$.
    Moreover, for $H=F(k,n-j,m-d)$, including the unshifted case $(j,d)=(0,0)$,
    \begin{equation}\label{eqv:eq:small-overlap}
        \bbE\mu_H^{\otimes2}\{|R(\sigma,\tau)|>q\}\longrightarrow0 .
    \end{equation}
\end{lemma}
\begin{proof}
    Fix $j\ge1$ and a prescribed set $U$ of $j$ variables.
    The number $D$ of clauses meeting $U$ satisfies
    \[
        D\sim\Bin\left(m,1-\frac{(n-j)_k}{(n)_k}\right),\qquad
        \Prb(D=d)\longrightarrow e^{-kxj}\frac{(kxj)^d}{d!}>0.
    \]
    Condition on the $d$ hit clause indices and the variable sets of those $d$ clauses, so that the remaining $m-d$ clauses form an independent copy of $H$.
    Fix an assignment on $U$ and select the least-indexed variable in $U$ appearing in each hit clause.
    Independently of $H$, with probability $2^{-d}$ all $d$ selected literals evaluate to true under this fixed assignment.
    On this event, every solution of $H$ extends to a solution of $F_m$ via the chosen assignment on $U$, which embeds all close pairs of $H$ injectively into $F_m$ while preserving their Hamming distances (at most $\theta(n-j)\le\theta n$).
    Because $Z(F_m)\le 2^j Z(H)$, averaging over the formula yields
    \begin{equation}\label{eqv:eq:extend}
        g(n,m)\ge \Prb(D=d)\,2^{-d}4^{-j}\,g(n-j,m-d).
    \end{equation}
    If $Z(H)=0$, then $Z(F_m)=0$ as well, so both pair masses vanish.
    Since the prefactor in \eqref{eqv:eq:extend} has a strictly positive limit for each fixed $j$ and $d$, the first assertion follows.
    Finally, for every fixed shift $(j,d)$, including $(0,0)$, the density $(m-d)/(n-j)$ eventually lies in $J$, so \cref{le:far} bounds the expectation in \eqref{eqv:eq:small-overlap} by $g(n-j,m-d)+o(1)$.
\end{proof}

\subsection{BP moment approximation from vanishing close-pair probability}

Whereas the proof of \cref{lem:single} relied on lower bounds for the true denominators below $x_\dagger$, here we employ the BP denominators of \cref{sec:barrier}.
Because this substitution introduces a true moment into the denominator error term, we first bound the mean square of the true moments across a layer of the reservoir.

\paragraph{A layer estimate.}
Fix integers $h\ge1$, $r\ge r_0-h+1$ with $r_0=10^6 k^2h$, and $1\le t\le r$.
Let $G$ follow any sequence satisfying \eqref{eqv:eq:small}, and let $\mathcal R$ be a prescribed reservoir of size $r$.
Choose $v$ uniformly in $\mathcal R$ and $T$ uniformly among the $(t-1)$-subsets of $\mathcal R\setminus\{v\}$, and set $\lambda=1/8$.
On $\{Z(G)>0\}$, define $A=\bbE_T m_G(T\cup\{v\})^2$ with $G$, $\mathcal R$, and $v$ held fixed.
We claim that
\begin{equation}\label{eqv:eq:goodlayer}
    \limsup_{n\to\infty}\Prb\bigl(Z(G)>0,\ A>\lambda^{t-1}\bigr)\le e^{-k^2h/256}.
\end{equation}
By permutation symmetry, we may sample $G$ first and then draw $v$ uniformly among its variables and $\mathcal R\setminus\{v\}$ uniformly among all subsets of size $s=r-1$ of the remaining variables.
Write $l=t-1$.
The case $l=0$ is immediate.
For $l\ge kh$, comparing sampling without replacement against sampling $l+1$ variables with replacement gives
\[
    \bbE\bigl[\ii_{\{Z(G)>0\}}A\bigr]
    \le q^{l+1}+\bbE\mu_G^{\otimes2}\{|R(\sigma,\tau)|>q\}+O(r^2/n).
\]
By \eqref{eqv:eq:small-overlap} and Markov's inequality, the limiting upper bound on the failure probability is at most $(q/\lambda)^l\le 2^{-k^2h/4}\le e^{-k^2h/256}$ for sufficiently large $k$.

For $1\le l<kh$, we have $l\le10^{-4}s$.
For two independent solutions $\sigma,\tau\sim\mu_G$, set $z_u=\sigma_u\tau_u$, write $\bar z_{\mathcal R\setminus\{v\}}=s^{-1}\sum_{u\in\mathcal R\setminus\{v\}}z_u$, and let $K_l$ be the average of $\prod_{u\in T}z_u$ over $T$.
Then $A=\bbE_{\mu_G^{\otimes2}}[z_vK_l]$.
By the deterministic recurrence in the proof of \cref{lem:layers}, $|K_l|\le16^{-l}\le\lambda^l/2$ whenever $|\bar z_{\mathcal R\setminus\{v\}}|\le1/32$, and $|z_v K_l|\le1$ always.
Hence
\[
    A=\bbE_{\mu_G^{\otimes 2}}[z_v K_l]
    \le \frac{\lambda^l}{2}
        +\bbE_{\mu_G^{\otimes 2}}\Bigl[\ii_{\{|R(\sigma,\tau)|>q\}}
        +\ii_{\{|R(\sigma,\tau)|\le q,\ |\bar z_{\mathcal R\setminus\{v\}}|>1/32\}}\Bigr].
\]
In particular, the event $\{Z(G)>0,\ A>\lambda^l\}$ forces the second term on the right-hand side to exceed $\lambda^l/2$.
For any pair $(\sigma,\tau)$ with $|R(\sigma,\tau)|\le q$, the absolute mean of $z_u$ over all variables other than $v$ is at most $1/64$ for sufficiently large $k$ and $n$, so Hoeffding's inequality for sampling without replacement bounds the probability that $|\bar z_{\mathcal R\setminus\{v\}}|>1/32$ by $2e^{-s/8192}$.
Taking expectations and applying Markov's inequality at threshold $\lambda^l/2$ therefore gives
\[
    \Prb\bigl(Z(G)>0,\ A>\lambda^l\bigr)
    \le 2\lambda^{-l}\left(2e^{-s/8192}+\bbE\mu_G^{\otimes2}\{|R(\sigma,\tau)|>q\}\right).
\]
Applying \eqref{eqv:eq:small-overlap} at fixed $r$, $t$, and $h$ together with $s\ge 9\cdot10^5 k^2h$ yields \eqref{eqv:eq:goodlayer}.

\begin{lemma}\label{eqv:lem:bp-moments}
    For every sequence satisfying \eqref{eqv:eq:small}, the moment approximation \eqref{eqv:eq:below-single} holds for $H=F(k,n,m)$.
\end{lemma}
\begin{proof}
    Fix $h\ge1$, $L=32h$, and $r_0=10^6k^2h$.
    For each $0\le a\le h$, let $W_a(G,\mathcal R)$ be the BP path weight defined in \eqref{bar:eq:path} using depth-$L$ BP products, so that $W_0=1$ and $0\le W_a\le1$.
    For any sequence satisfying \eqref{eqv:eq:small}, any fixed $r\ge r_0-(h-a)$, and any $0\le t\le r$, take a prescribed nested pair $S\subseteq\mathcal R$ with $|S|=t$ and $|\mathcal R|=r$, and set
    \[
        E_a(n,m;r,t)=\bbE\left[\ii_{\{Z(G)>0\}}W_a(G,\mathcal R)^2
        \bigl(m_G(S)-y_{G,L}(S)\bigr)^2\right],\qquad G=F(k,n,m).
    \]
    By permutation symmetry, this expectation depends only on the sizes of $S$ and $\mathcal R$, and it is always at most $4$.
    We prove by induction on $a$ that
    \begin{equation}\label{eqv:eq:ind}
        \limsup_{n\to\infty} E_a(n,m;r,t)\le4\lambda^t e^{-ka/3}+C_k e^{4ka}\zeta,\qquad
        \zeta=e^{-k^2h/256}+e^{-kL/4},
    \end{equation}
    where $C_k$ is independent of $h$, $r$, $t$, and the sequence, and all limits in the induction are taken at fixed $h$, $r$, and $t$.

    \paragraph{Base case.}
    For $t\ge1$, averaging over a uniform $t$-subset and comparing against sampling with replacement bounds the expected squared true moment by
    \[
        q^t+\bbE\mu_G^{\otimes2}\{|R(\sigma,\tau)|>q\}+O(t^2/n).
    \]
    Meanwhile, the expected squared BP product has upper limit at most $(4k^2p)^t$ by the independent tree coupling and \eqref{eq:tree}.
    Since both $q\le\lambda$ and $4k^2p\le\lambda$, \eqref{eqv:eq:small-overlap} establishes \eqref{eqv:eq:ind} for $a=0$.
    The empty coordinate $t=0$ has zero error at every depth.

    \paragraph{A single update.}
    For $a,t\ge1$, average over $v$ and $T$ as in \eqref{eqv:eq:goodlayer}, so that $S=T\cup\{v\}$ is uniform on its layer.
    Delete the star of $v$, writing $D$ for its degree, $G'=G\del v$, and $\mathcal R'$ for the child reservoir of \cref{sec:fixed}.
    Denote by $D_v,N_v(T)$ the Walsh sums \eqref{eq:walsh-true} evaluated with the true child moments, and by $D_v^*,N_v^*(T)$ the corresponding sums evaluated with the depth-$L$ child BP products.
    Define $H_L(T)=N_v^*(T)-D_v^*y_{G,L}(S)$.
    On $\{Z(G)>0\}$, the child $G'$ is also satisfiable and $N_v(T)=D_v m_G(S)$, which gives
    \begin{equation}\label{eqv:eq:dual}
        D_v^*\bigl(m_G(S)-y_{G,L}(S)\bigr)
        =N_v(T)-N_v^*(T)-(D_v-D_v^*)m_G(S)+H_L(T).
    \end{equation}
    Set $W'=W_{a-1}(G',\mathcal R')$.
    Since $W_a\le D_v^*W'$ by definition, the following estimate holds even when $D_v^*=0$.
    On the good-layer event $\{A\le\lambda^{t-1}\}$, squaring \eqref{eqv:eq:dual} via $(u_1+u_2+u_3)^2\le3(u_1^2+u_2^2+u_3^2)$ and averaging over $T$ first shows that the term containing $m_G(S)^2$ contributes at most $3(W')^2\lambda^{t-1}(D_v-D_v^*)^2$, because $D_v$, $D_v^*$, and $W'$ do not depend on $T$.
    On the bad-layer event $\{A>\lambda^{t-1}\}$, we bound the original weighted squared error by $4$.

    Define $e'(B)=m_{G'}(B)-y_{G',L}(B)$ on $\{Z(G')>0\}$ and $e'(B)=0$ otherwise.
    On $\{Z(G)>0\}$, the differences $N_v(T)-N_v^*(T)$ and $D_v-D_v^*$ coincide with the Walsh sums \eqref{eq:walsh-true} evaluated on $e'$.
    Because both parent satisfiability and the good-layer event can depend on the removed literal signs, we square the sums first and drop both indicators from the resulting nonnegative terms before averaging over any signs.

    Let $\mathcal F$ record $\mathcal R$, $v$, $T$, the incident clause indices, and the unsigned star.
    Conditional on $\mathcal F$ and $G'$, the removed incidence signs are independent and fair while $W'$ and $e'$ are fixed, so distinct Walsh patterns are orthogonal even when they produce the same child query.
    Next, condition only on $\mathcal F$: every unexposed clause was tested only for avoiding $v$, so $G'$ has law $F(k,n-1,m-D)$, while the child reservoir $\mathcal R'$ and each query set $A_I$ in \eqref{eq:bI-AI} are determined by $\mathcal F$.
    Setting $r'=|\mathcal R'|$, permutation symmetry yields
    \[
        \bbE\bigl[(W')^2 e'(A_I)^2\mid\mathcal F\bigr]
        =E_{a-1}(n-1,m-D;r',|A_I|).
    \]
    Combining these estimates with the coefficients $b_I$ from \eqref{eq:bI-AI}, we obtain
    \begin{align}
        E_a(n,m;r,t)
        &\le4\Prb\bigl(Z(G)>0,\ A>\lambda^{t-1}\bigr)+3\bbE H_L(T)^2\nonumber\\
        &\quad+3\bbE\sum_{I\ne\varnothing} b_I c_I^2
            E_{a-1}(n-1,m-D;r',|A_I|),
        \label{eqv:eq:step}
    \end{align}
    where the empty pattern contributes zero error.
    By the unconditional fixed-depth comparison in \cref{sec:fixed}, $\limsup_n\bbE H_L(T)^2\le C'_k e^{-kL/4}$: on disjoint trees, $H_L(T)$ equals the change in the pivot BP mean from depth $L$ to $L+1$ multiplied by $D_v^*y_{G,L}(T)$ (bounded via \eqref{eq:tree-contract} and Cauchy--Schwarz), while on coupling failure $|H_L(T)|\le2(1-p)^{-D}$ is controlled using the uniform exponential moment of $D$.

    \paragraph{Applying the induction hypothesis.}
    Restrict the final sum in \eqref{eqv:eq:step} to $D\le d_*$ for a fixed integer cutoff $d_*$.
    For every fixed $D=d\le d_*$, the shifted sizes $(n-1,m-d)$ satisfy \eqref{eqv:eq:small} by \cref{eqv:lem:extend}.
    At bounded $D$, collisions among fresh variables or with $\mathcal R\setminus\{v\}$ occur with probability $O_{k,r,d_*}(1/n)$.
    In the absence of collisions, $r'=r-1+(k-1)D$ lies in the child range and any pattern selecting $l(I)$ nonpivot positions satisfies
    \[
        b_I\lambda^{|A_I|}=\lambda^{t-1+l(I)}\le\lambda^{t-1}4^{-l(I)}.
    \]
    Because only finitely many child sizes arise below $d_*$, we may take upper limits using \eqref{eqv:eq:ind} for each of them.
    Since $\sum_I c_I^2=(1-p)^{-D}$ and $E_{a-1}\le 4$, the truncated tail $D>d_*$ contributes at most
    \[
        12\bbE\bigl[\ii_{\{D>d_*\}}(1-p)^{-D}\bigr]\le 12e^{-d_*}\bbE\bigl[(e/(1-p))^D\bigr]\le \widetilde C_k e^{-d_*}
    \]
    uniformly for all sufficiently large $n$ (as $D\sim\Bin(m,k/n)$ has mean at most $2k/p$ eventually, for a constant $\widetilde C_k$ depending only on $k$).
    For each fixed $h$, $r$, and $t$, we first take the upper limit as $n\to\infty$ at a fixed degree cutoff $d_*$; because the discarded tail is bounded by $\widetilde C_k e^{-d_*}$ uniformly for all sufficiently large $n$, we may then send $d_*\to\infty$, and we let $h\to\infty$ only after removing the path weight.

    For the limiting degree $D\sim\Poi(kx)$, the pattern estimates in \cref{sec:fixed} give
    \[
        \bbE\sum_{I\ne\varnothing} c_I^2 4^{-l(I)}\le e^{-0.42k},
        \qquad \bbE(1-p)^{-D}\le e^{3k}.
    \]
    Substituting these bounds into \eqref{eqv:eq:step} together with \eqref{eqv:eq:goodlayer} yields
    \[
        \limsup_{n\to\infty} E_a(n,m;r,t)
        \le 12\lambda^{t-1}e^{-k(a-1)/3-0.42k}
        +3C_k e^{4k(a-1)+3k}\zeta+(4+3C'_k)\zeta .
    \]
    Because $3e^{-(0.42-1/3)k}\le\lambda$ and $3e^{-k}\le1/2$ for sufficiently large $k$, taking $C_k\ge2(4+3C'_k)$ closes the induction for \eqref{eqv:eq:ind}.

    \paragraph{Removing the BP path weight.}
    For all sufficiently large $h$, pad $S$ to a prescribed reservoir $\mathcal R_0$ of size $r_0$, and apply the forest argument from the proof of \cref{bar:lem:weight} with $h$ deletion steps and $L=32h$.
    At each fixed $h$, coupling through $L+h+1$ generations has failure probability $o_n(1)$.
    In \eqref{bar:eq:gen}, with $z=e^{-2k}$ and inverse moment order $160$, the expected sum of the upper bounds \eqref{bar:eq:charge} over all ancestor-closed sets of size at most $h$ is at most
    \[
        z^{-h}(1+2^{161}z)^{r_0}\le e^{3kh}.
    \]
    Markov's inequality therefore guarantees a lower bound of $e^{-kh/20}$ for every infinite-depth product outside probability $e^{-5kh}$.
    Moreover, the probability that any vertex in the first $h$ levels has a log-denominator truncation error exceeding $1$ is at most $C''_k r_0 e^{kh-kL/2}=C''_k r_0 e^{-15kh}$.
    Since $k/20+1\le k/16$, for all sufficiently large $h$ we obtain
    \[
        \limsup_{n\to\infty}\Prb\bigl(W_h(G,\mathcal R_0)<e^{-kh/16}\bigr)\le e^{-4kh}.
    \]
    Bounding the squared error by $4$ on $\{W_h<e^{-kh/16}\}$ and multiplying \eqref{eqv:eq:ind} at $a=h$ by $e^{kh/8}$ on the complementary event (recalling $L=32h$) gives
    \begin{align*}
        \limsup_{n\to\infty}\bbE\left[\ii_{\{Z(G)>0\}}\bigl(m_G(S)-y_{G,32h}(S)\bigr)^2\right]
        &\le 4e^{-4kh}+4\lambda^{|S|}e^{-5kh/24}\\
        &\quad+C_k\bigl(e^{-k(k-1056)h/256}+e^{-31kh/8}\bigr).
    \end{align*}
    For every sufficiently large fixed $k$ (in particular, $k>1056$ suffices for this final step), every exponent is strictly negative and the right-hand side tends to zero as $h\to\infty$, proving \eqref{eqv:eq:below-single}.
\end{proof}

\subsection{Geometric condensation above the crossing}

\begin{proposition}\label{eqv:pr:local-contradiction}
    For every $x_\dagger<x<\alphaSAT(k)$ and every sequence $m/n\to x$, local weak convergence \eqref{eqv:eq:local} fails and $\liminf_n g(n,m)>0$.
\end{proposition}
\begin{proof}
    By \cref{lem:cross}, $\su(x)>B(x)$, so by \eqref{eq:localapprox} there exist fixed integers $M,t\ge1$ such that the bounded local observable $\phi=h_o^{(M)}(W_t)$ satisfies $\cT_x\phi>B(x)$.
    For any solution $\sigma$ of any formula $F$, fix all spins outside $W_t$ as well as all spins in the residual components of $W_t$ of size greater than $M$ to their values in $\sigma$.
    Choosing a satisfying assignment independently on every residual component of size at most $M$ yields $\exp\bigl(\sum_v\phi_v(F,\sigma)\bigr)$ distinct solutions of $F$, and hence
    \[
        \frac1n\sum_{v=1}^n\phi_v(F,\sigma)\le\frac1n\log Z(F).
    \]
    Since $m/n\to x$, combining the total-count upper bound \eqref{eq:upper} with the continuity of $B$, exchangeability, and $0\le\phi\le\log2$ gives
    \begin{equation}\label{eqv:eq:det-upper}
        \limsup_{n\to\infty}\bbE\langle\phi_1(F_m,\sigma)\rangle_{F_m}
        \le B(x)<\cT_x\phi .
    \end{equation}
    Indeed, for any fixed $\eps>0$, the event $\{0<Z(F_m)\le\exp(n(B(m/n)+\eps))\}$ holds with probability $1-o(1)$ by \cref{sec:model} and \eqref{eq:upper}; its complement contributes at most $o(1)$ to the expected observable, and letting $\eps\downarrow0$ gives \eqref{eqv:eq:det-upper}.
    In particular, \eqref{eqv:eq:local} fails.

    If $\liminf_n g(n,m)=0$, then passing to a subsequence satisfying \eqref{eqv:eq:small}, \cref{eqv:lem:extend} implies that every fixed shift $(n-j,m-d)$ with $j\ge1$ and $d\ge0$ also satisfies \eqref{eqv:eq:small} along this subsequence.
    Applying \cref{eqv:lem:bp-moments} to every such shifted sequence and invoking \cref{lem:exterior-moments} then implies that \eqref{eqv:eq:local} holds along the subsequence, contradicting \eqref{eqv:eq:det-upper}.
\end{proof}

\subsection{Overlap fluctuations and two-point correlations}\label{sec:correlations}

\begin{lemma}\label{eqv:lem:below}
    For every deterministic sequence $m/n\to x$ with $0\le x<x_\dagger$, local weak convergence \eqref{eqv:eq:local} holds and $\bbE\Xi(F_m),\bbE V_x(F_m)\to0$.
\end{lemma}
\begin{proof}
    Choose $a$ with $x<a<x_\dagger$.
    For each fixed pair $j,d\ge0$, we eventually have $m-d\le\lfloor a(n-j)\rfloor$ whenever $m\ge d$, so \cref{pr:bootstrap,lem:single} yield \eqref{eqv:eq:below-single} both for $F_m$ and for every shifted formula $H$ arising in the exploration.
    (When $x=0$, the only tree type of positive limiting probability is the isolated root, which uses $d=0$.)
    \Cref{lem:exterior-moments} therefore establishes \eqref{eqv:eq:local}.

    By permutation symmetry, the off-diagonal contribution to $\bbE\Xi(F_m)$ is bounded by the expected squared covariance between variables $1$ and $2$, which vanishes by \eqref{eqv:eq:below-single} applied to $\{1\}$, $\{2\}$, and $\{1,2\}$ together with the product form of $y_{F_m,L}$, while the diagonal contributes at most $1/n$.
    Similarly, on $\{Z(F_m)>0\}$, expanding $(R(\sigma,\tau)-q_{\mathrm{RS}}(x))^2$ using $\sigma_v^2=1$ gives the exact identity
    \[
        V_x(F_m)=\frac1n+\frac1{n^2}\sum_{u\ne v}m_{F_m}(\{u,v\})^2
        -\frac{2q_{\mathrm{RS}}(x)}{n}\sum_{v=1}^n m_{F_m}(\{v\})^2+q_{\mathrm{RS}}(x)^2 .
    \]
    By the same moment comparison and the independent tree limit, the expected squared singleton and distinct-pair moments (taken as zero on unsatisfiable formulas) converge to $q_{\mathrm{RS}}(x)$ and $q_{\mathrm{RS}}(x)^2$, respectively.
    Since $F_m$ is satisfiable with high probability, we conclude that $\bbE V_x(F_m)\to0$.
\end{proof}

Above the crossing, the overlap fluctuation lower bound follows immediately from the close-pair probability.
Indeed, by symmetry and \cref{lem:tree-input}, $q_{\mathrm{RS}}(x)=4\Var_{\mu_x}(Q)\le4k^2p\le1/4$, while every close pair satisfies $R(\sigma,\tau)\ge1-2\theta\ge3/4$, whence
\begin{equation}\label{eq:overlap-from-close}
    \bbE V_x(F_m)\ge g(n,m)/4.
\end{equation}
Detecting two-point correlations poses an additional obstacle: if nearly all solution mass concentrates inside a single small Hamming ball, the overlap can be large even while pairwise covariances remain small.
We overcome this by using the common agreement set from \cref{lem:ball-agreement} to analyze the effect of adding one fresh clause to such a dominant ball.

\begin{proposition}\label{pr:correlations-ae}
    For Lebesgue-almost every $x\in(x_\dagger,\alphaSAT(k))$,
    \[
        \limsup_{n\to\infty}\bbE\Xi(F_{\lfloor xn\rfloor})>0.
    \]
\end{proposition}
\begin{proof}
    Couple all formulas $F_i$ using a single infinite sequence of independent clauses, and set
    \[
        \Phi_i=\log\max\{Z(F_i),1\},\qquad
        D_n(x)=\bbE\bigl[\Phi_{\lfloor xn\rfloor}-\Phi_{\lfloor xn\rfloor+1}\bigr].
    \]
    Since $\Phi_0=n\log2$ and $\Phi_i\ge0$ is nonincreasing, each $D_n$ is nonnegative and constant on every interval $[i/n,(i+1)/n)$ (hence Borel measurable).
    Telescoping over all indices therefore gives
    \begin{equation}\label{eq:integrated-drop}
        \int_{x_\dagger}^{\alphaSAT(k)}D_n(x)\,\satdiff x
        \le \frac1n\sum_{i\ge0}\bbE[\Phi_i-\Phi_{i+1}]\le\log2 .
    \end{equation}

    Fix $x\in(x_\dagger,\alphaSAT(k))$, put $m=\lfloor xn\rfloor$, and suppose that $\bbE\Xi(F_m)\to0$.
    Let $\mathcal H$ be the event that $F_m$ is satisfiable and satisfies the conclusions of \cref{le:far,lem:ball-agreement}.
    Because $x$ lies in the interior of $J$, \cref{sec:model} and these two lemmas give $\Prb(\mathcal H)=1-o(1)$.
    On $\mathcal H$, choose a ball $C(\tau)$ of maximum cardinality using only $F_m$, and set $w=\mu_{F_m}(C(\tau))$; off $\mathcal H$, set $w=0$.
    On $\mathcal H$, conditional on $F_m$ and a first uniform solution $\sigma$, the probability that an independent solution lies in $C(\sigma)$ is at most $w$, so \cref{eqv:pr:local-contradiction} yields
    \[
        \liminf_{n\to\infty}\bbE w\ge\liminf_{n\to\infty} g(n,m)=:c_x>0 .
    \]

    On $\mathcal H$, let $\Sigma=\Cov_{\mu_{F_m}}(\sigma)$ be the spin covariance matrix.
    Since $\tau\in\{-1,+1\}^n$ satisfies $\|\tau\tau^{\transpose}\|_{\Frob}=n$, the Frobenius Cauchy--Schwarz inequality gives $\tau^{\transpose}\Sigma\tau=\langle\Sigma,\tau\tau^{\transpose}\rangle_{\Frob}\le\|\Sigma\|_{\Frob}\|\tau\tau^{\transpose}\|_{\Frob}=n\|\Sigma\|_{\Frob}$.
    Applying the law of total variance conditioned on the indicator $I=\ii_{\{\sigma\in C(\tau)\}}\sim\mathrm{Bernoulli}(w)$ then gives
    \[
        \sqrt{\Xi(F_m)}
        =\frac{\|\Sigma\|_{\Frob}}{n}
        \ge\frac{\tau^{\transpose}\Sigma\tau}{n^2}
        =\Var_{\mu_{F_m}}\bigl(R(\sigma,\tau)\bigr)
        \ge\Var_{\mu_{F_m}}\!\bigl(\bbE_{\mu_{F_m}}[R(\sigma,\tau)\mid I]\bigr)
        \ge w(1-w)(1-2\theta-q)^2 ,
    \]
    because on $\mathcal H$, $R(\sigma,\tau)\ge1-2\theta$ for $\sigma\in C(\tau)$ whereas $|R(\sigma,\tau)|\le q$ for $\sigma\notin C(\tau)$ (and the inequality is trivial when $w\in\{0,1\}$).
    Since $\bbE\sqrt{\Xi(F_m)}\le(\bbE\Xi(F_m))^{1/2}\to0$, it follows that $\bbE[w(1-w)]\to0$.
    For every fixed $0<\eps<1/2$, the elementary inequality $w\le\ii_{\{w\ge1-\eps\}}+w(1-w)/\eps$ therefore implies
    \[
        \liminf_{n\to\infty}\Prb(w\ge1-\eps)\ge c_x .
    \]

    Whenever $w\ge1-\eps$ (in particular, $\mathcal H$ holds), adding the $(m+1)$-st clause eliminates the entire ball $C(\tau)$ if all $k$ of its variables fall in the common agreement set of \cref{lem:ball-agreement} and all $k$ literals are falsified by $\tau$.
    Conditional on $F_m$, by a union bound over the $k$ variable slots, all $k$ variables lie in the common agreement set of size greater than $(1-b)n$ with probability at least $1-kb\ge 1/2$ (for sufficiently large $k$), so this elimination event occurs with probability at least $p/2$, and on it $Z(F_{m+1})\le\eps Z(F_m)$.
    Whenever $Z(F_{m+1})>0$ as well, it follows that $\Phi_m-\Phi_{m+1}\ge\log(1/\eps)$.
    Because $\Prb(Z(F_{m+1})=0)=o(1)$ by \cref{sec:model} and $\Phi_m-\Phi_{m+1}\ge0$ everywhere, we deduce that
    \[
        \liminf_{n\to\infty} D_n(x)\ge \frac{pc_x}{2}\log(1/\eps).
    \]
    Letting $\eps\downarrow0$ shows that $\liminf_n D_n(x)=+\infty$ at every $x\in(x_\dagger,\alphaSAT(k))$ for which $\bbE\Xi(F_{\lfloor xn\rfloor})\to0$.
    Since each $D_n$ is nonnegative and Borel measurable, Fatou's lemma and \eqref{eq:integrated-drop} yield
    \[
        \int_{x_\dagger}^{\alphaSAT(k)}\liminf_{n\to\infty} D_n(x)\,\satdiff x\le\log2<\infty.
    \]
    Hence the set of densities where $\liminf_n D_n(x)=+\infty$ has Lebesgue measure zero; by completeness of Lebesgue measure, the exceptional set $\{x\in(x_\dagger,\alphaSAT(k)):\bbE\Xi(F_{\lfloor xn\rfloor})\to0\}$ is also a null set.
    By nonnegativity of $\Xi$, this proves the proposition.
\end{proof}

\begin{remark}[Quantitative measure bound on low-correlation densities]\label{rem:quant-corr}
    The proof of \cref{pr:correlations-ae} also yields a self-contained quantitative bound at finite $n$.
    With $\Delta=1-2\theta-q$, the same derivation gives, for every $x\in(x_\dagger,\alphaSAT(k))$, every $0<\eta_0<1/2$, and $m=\lfloor xn\rfloor$,
    \[
        D_n(x)\ \ge\ \log(1/\eta_0)\left[\frac{p}{2}\left(\bbE w-\frac{\sqrt{\bbE\Xi(F_m)}}{\eta_0\Delta^2}\right)-\Prb\bigl(Z(F_{m+1})=0\bigr)\right].
    \]
    On any compact subinterval $J'\subset(x_\dagger,\alphaSAT(k))$, there exists $w_0=w_0(k,J')>0$ such that $g(n,\lfloor xn\rfloor)\ge 2w_0$ uniformly for all $x\in J'$ and all sufficiently large $n$: otherwise, passing to a subsequence with $n_i\to\infty$, $x_i\in J'$, $x_i\to y\in J'$, and $g(n_i,\lfloor x_i n_i\rfloor)\to 0$, and extending $(m_n)$ by $m_n=\lfloor yn\rfloor$ off $\{n_i\}$, would give a deterministic sequence $m_n/n\to y\in(x_\dagger,\alphaSAT(k))$ with $\liminf_n g(n,m_n)=0$, contradicting \cref{eqv:pr:local-contradiction}.
    Because $\Prb(\mathcal H^c)\to 0$ and $\Prb(Z(F_{m+1})=0)\to 0$ uniformly on $J'$ (by uniformity of \cref{lem:ball-agreement} and monotonicity of satisfiability), we obtain $\bbE w\ge g(n,m)-\Prb(\mathcal H^c)\ge w_0$ and $\Prb(Z(F_{m+1})=0)\le pw_0/8$ uniformly on $J'$ for all sufficiently large $n$.
    Given any $\eta>0$, pick $0<\eta_0<1/2$ with $8\log 2/(pw_0\log(1/\eta_0))\le\eta$ and set $c=(\eta_0\Delta^2 w_0/2)^2$; then every $x\in J'$ with $\bbE\Xi(F_{\lfloor xn\rfloor})\le c$ satisfies $D_n(x)\ge(pw_0/8)\log(1/\eta_0)$, so \eqref{eq:integrated-drop} bounds the Lebesgue measure of $\{x\in J':\bbE\Xi(F_{\lfloor xn\rfloor})\le c\}$ by $8\log 2/(pw_0\log(1/\eta_0))\le\eta$ for all sufficiently large $n$.
\end{remark}

\subsection{Proofs of the main theorems on condensation and counting}

\begin{proof}[Proof of \cref{th:condensation}]
    By \cref{lem:cross}, the equation $B(x)=\su(x)$ has a unique solution $x_\dagger\in I$, with $x_-<x_\dagger<x_+$.
    The free entropy conclusions of \cref{th:structure} exclude all $0\le x<x_\dagger$ from $\mathcal D_k$ and include $(x_\dagger,x_+]\subseteq\mathcal D_k$, so $\alphaBethe(k)=x_\dagger$, and \cref{pr:location} gives the stated large-$k$ expansion.

    The exponential close-pair bound \eqref{eq:close-below} and \cref{eqv:lem:below} establish part~\textup{(i)}.
    \Cref{eqv:pr:local-contradiction} and \eqref{eq:overlap-from-close} establish part~\textup{(ii)}, while \cref{pr:correlations-ae} establishes part~\textup{(iii)}.

    Finally, taking $m=\lfloor xn\rfloor$, part~\textup{(i)} bounds all four thresholds $\alphaCond(k)$, $\alpha_{\mathrm{RS}}(k)$, $\alpha_{\mathrm{ov}}(k)$, and $\alpha_{\mathrm{loc}}(k)$ from below by $x_\dagger$.
    Since $x_\dagger<\alphaSAT(k)<x_+$, part~\textup{(ii)} provides the matching upper bound for $\alphaCond(k)$, $\alpha_{\mathrm{ov}}(k)$, and $\alpha_{\mathrm{loc}}(k)$.
    For $\alpha_{\mathrm{RS}}(k)$, part~\textup{(iii)} guarantees a density with $\limsup_n\bbE\Xi(F_m)>0$ inside every interval $(x_\dagger,x_\dagger+\delta)\subseteq(x_\dagger,\alphaSAT(k))$, so its infimum is also $x_\dagger$.
\end{proof}

\begin{proof}[Proof of \cref{th:counter}]
    Fix $0\le a<\alphaCond(k)$.
    By \cref{th:condensation}, we have $a<x_\dagger$, so the deterministic algorithm of \cref{pr:count-below-crossing} achieves the claimed worst-case running time and simultaneous accuracy guarantee for all prescribed prefixes and tolerances.
\end{proof}

\section{Cluster Structure and Strong Mass Concentration above Condensation}\label{sec:geometry}
This section analyzes the structure of the solution space over a constant-width density interval around the asymptotic condensation threshold, proves that a bounded number of clusters carry nearly all of the uniform solution mass at fixed additive offsets above $x_*=2^k\log 2-\frac32\log 2$, and translates \cref{th:condensation} into cluster-mass criteria.
For a formula $F$, write $Z=Z(F)$ and, when $Z>0$, let $\mu=\mu_F$ denote the uniform distribution on its satisfying assignments (extending $\mu_F$ to the zero measure when $Z=0$).
We retain the overlap cutoff $q=10\sqrt p$ from \cref{sec:condensation} and introduce two parameters $b$ and $D_{\mathrm{core}}$ for the cluster geometry.
Throughout Subsections~10.1--10.2, set
\[
    p=2^{-k},\quad x=2^k\log 2-c,\quad 0\le c\le 2,\quad M=\lfloor xn\rfloor,\quad \theta=k^{-3},\quad b=p^{3/4},\quad D_{\mathrm{core}}=\lfloor k/100\rfloor ,
\]
where $k$ is sufficiently large and fixed before $n\to\infty$, and all logarithms are natural (so $x\in J=[x_+-2,x_+]$).
This density interval includes $x=x_*+\delta$ for every fixed $0<\delta<\log 2-1/2$; for such $x$, satisfiability with high probability follows for sufficiently large $k$ from \cref{sec:model}.
The signed-core results in Subsections~10.1--10.2 hold throughout the entire range $0\le c\le 2$, with assertions quantified over satisfying assignments understood vacuously whenever $Z=0$.
(Subsections~10.3--10.6 specialize to $x=x_*+\delta$ with $\delta$ fixed before $k$, while Subsection~10.7 returns to $J$ and $I$ with $k$ fixed first.)

Each satisfying assignment determines a canonical partial assignment called its \emph{signed core}.
With high probability, two solutions share the same signed core if and only if their Hamming distance is at most $\theta n$.
Moreover, given any assignment within Hamming distance $\theta n/8$ of a solution, a deterministic polynomial-time procedure recovers the corresponding signed core exactly; the reductions in \cref{sec:recover,sec:conditional} exploit this decoder to convert estimates of joint probabilities into candidate clusters.

\subsection{Support counts and sparsity}
Fix an assignment $\sigma$.
A clause \emph{supports} a variable $v$ under $\sigma$ if its unique true literal is the literal on $v$.
For any $Y\subseteq[n]$, let $A_\sigma(Y)$ denote the number of clauses that contain at least two variables of $Y$ and have all of their true literals inside $Y$.
Set $d=\lfloor D_{\mathrm{core}}/4\rfloor$.
Writing $f_{\ann}=\log 2+x\log(1-p)$, the first moment bound gives
\[
    \bbE Z=2^n(1-p)^M\le 2\exp(n f_{\ann}),\qquad f_{\ann}\le 2p.
\]

\begin{lemma}\label{le:sparse}
    With high probability, every solution $\sigma$ simultaneously satisfies
    \[
        A_\sigma(Y)\le d|Y|\quad(1\le |Y|\le\theta n),\qquad |\{v:\ v\text{ has fewer than }2D_{\mathrm{core}}\text{ supports}\}|\le bn/4 .
    \]
\end{lemma}
\begin{proof}
    Set $y_0=10^5p/k^2$, and consider first the bound on $A_\sigma(Y)$.
    For $1\le s=yn\le y_0n$, it suffices to bound the number of clauses intersecting $Y$ in at least two variables, ignoring literal signs.
    For any fixed $Y$ of size $s$, a random clause intersects $Y$ at least twice with probability at most $k^2y^2$.
    Taking a union bound over all $Y$ of size $s$ and all choices of $ds$ clause indices, the probability of a violation at size $s$ is at most
    \begin{align*}
        \binom ns \binom M{ds} (k^2y^2)^{ds} &\le \left(\frac e y\left(\frac{e k^2 y}{dp}\right)^d\right)^s .
    \end{align*}
    At $y=y_0$, the logarithm of the base on the right-hand side is at most $k\log 2+O(\log k)+d\log(e\cdot 10^5/d)<-k$ for sufficiently large $k$.
    For $y<y_0$, this base acquires an additional factor of $(y/y_0)^{d-1}$.
    Consequently, the sum of failure probabilities over $1\le s\le\sqrt n$ is $o(1)$, and the sum over $\sqrt n<s\le y_0n$ is at most $\sum_{s>\sqrt n}e^{-ks}=o(1)$.

    For $y_0<y\le\theta$, fix $\sigma$ and condition on the event $\sigma\models F$.
    Under this planted distribution, the variable sets of the clauses retain their original independent uniform law, while conditional on the variable sets, the sets of true positions are independent and uniform over all nonempty subsets of $[k]$.
    For a fixed $Y$ of size $yn$ with $y\le\theta$, the probability that a clause contributes to $A_\sigma(Y)$ is at most
    \[
        \frac p{1-p}\sum_{j=2}^k \binom{k}{j} y^j (2^j-1) \le 10p k^2y^2,
    \]
    since by sampling without replacement, any specified $j$ positions fall inside $Y$ with probability at most $y^j$.
    In the planted distribution, a union bound over $Y$ and $ds$ clauses therefore bounds the violation probability at size $s=yn$ by
    \[
        \left(\frac e y\left(\frac{10e k^2 y}{d}\right)^d\right)^s \le \exp\bigl(-nd\, y\log(1/y)/2\bigr),
    \]
    where the final inequality follows from $d\ge k/500$ and $\log(1/y)\ge 3\log k$ for sufficiently large $k$.
    By monotonicity of $y\log(1/y)$ on $(0,\theta]$, we have $d y\log(1/y)/2\ge d y_0\log(1/y_0)/2>10p$.
    Summing over $s$ and over all $2^n$ assignments bounds the failure probability in the original formula distribution by $n e^{-10pn}\bbE Z=o(1)$.
    (This also explains why small sets $Y$ require a separate unsigned argument, as the factor $\bbE Z$ would otherwise dominate.)

    Next, consider the number of variables having fewer than $2D_{\mathrm{core}}$ supports under $\sigma$.
    In the planted distribution, temporarily replace the clause count $M$ by a Poisson random variable of mean $M$.
    By Poisson thinning, the support counts at the $n$ variables are independent Poisson random variables of mean $u=Mkp/\bigl(n(1-p)\bigr)$.
    By the Chernoff bound, for sufficiently large $k$ and then sufficiently large $n$,
    \[
        \Prb(\Poi(u)<2D_{\mathrm{core}})\le \exp\bigl(-u+2D_{\mathrm{core}}+2D_{\mathrm{core}}\log(u/(2D_{\mathrm{core}}))\bigr) \le p^{0.83},
    \]
    because $\log 2-0.02-0.02\log((\log 2)/0.02)>0.83\log 2$.
    By a standard binomial tail bound, the probability that more than $bn/4$ variables have fewer than $2D_{\mathrm{core}}$ supports is at most $(4e p^{0.83}/b)^{bn/4}$.
    Conditioning the Poisson clause count back to $M$ incurs a factor of at most $O_k(\sqrt n)$, so summing over all assignments bounds the failure probability in the original model by
    \[
        O_k(\sqrt n)\bbE Z\left(4e p^{0.83}/b\right)^{bn/4}=o(1).
    \]
    Notice that independence of the support counts is used only before conditioning on the total number of clauses.
\end{proof}

\subsection{Canonical cores and a robust decoder}\label{sec:cores}
For any assignment $\eta$, a subset of variables is called \emph{internally supported} under $\eta$ if every variable in the subset has at least $D_{\mathrm{core}}$ supporting clauses under $\eta$ whose variables all belong to the subset.
Starting from $[n]$, repeatedly delete any variable that has fewer than $D_{\mathrm{core}}$ such supporting clauses inside the current set.
Because every internally supported subset survives every deletion step, this peeling process terminates at the unique largest internally supported subset, independently of the order of deletions.
We denote this subset together with its spin values under $\eta$ by $K(\eta)$, using the same symbol for the underlying variable set when no ambiguity arises.
A \emph{cluster} is defined as a nonempty fiber of the map $\sigma\mapsto K(\sigma)$ restricted to satisfying assignments; note that this definition does not require connectivity under single-variable flips.

\begin{theorem}[Signed cores and decoding]\label{th:core}
    On the intersection of the events in \cref{le:sparse,le:far}, for all sufficiently large $n$, the following assertions hold simultaneously.
    \begin{enumerate}[label=(\roman*)]
        \item Every solution has at least $(1-b)n$ variables in its core.
            Two solutions have identical signed cores if and only if their Hamming distance is at most $\theta n$.
            Every solution extending a signed solution core lies in its fiber.
            Each fiber has diameter at most $bn$, and any two solutions in different fibers have absolute overlap at most $q$.
        \item Given any assignment $\eta$ at Hamming distance at most $\theta n/8$ from a solution $\sigma$, a deterministic polynomial-time algorithm recovers $K(\sigma)$ exactly, without knowledge of $\sigma$ or of the erroneous coordinates.
    \end{enumerate}
\end{theorem}
\begin{proof}
    Both the core size bound and the correctness of the decoding algorithm follow from the sparsity estimate in \cref{le:sparse}.

    \paragraph{Size of a core.}
    Fix a solution $\sigma$, and consider any prefix $Y$ of the peeling deletion order satisfying $|Y|\le\theta n$.
    Every deleted variable in $Y$ that initially had at least $2D_{\mathrm{core}}$ supports must have lost at least $D_{\mathrm{core}}$ of them to earlier deletions in $Y$.
    Each such lost clause contains another variable in $Y$, and every supporting clause has a unique supported variable.
    Hence,
    \[
        |Y|\le bn/4+A_\sigma(Y)/D_{\mathrm{core}}\le bn/4+|Y|/4,
    \]
    which rearranges to $|Y|\le bn/3<\theta n$.
    Therefore, the peeling process cannot reach $\lfloor\theta n\rfloor$ deletions, and the final deleted set $[n]\setminus K(\sigma)$ has size at most $bn/3\le bn$.

    \paragraph{Identification of the clusters.}
    Suppose $\tau$ is another solution at Hamming distance at most $\theta n$ from $\sigma$, and let $Y$ be the set of variables in $K(\sigma)$ on which $\sigma$ and $\tau$ disagree.
    Every internal $\sigma$-support of a variable in $Y$ must contain another disagreement in $Y$ in order to be satisfied by $\tau$, and its unique $\sigma$-true literal lies in $Y$.
    Since $|Y|\le\theta n$, the sparsity estimate yields
    \[
        D_{\mathrm{core}}|Y|\le A_\sigma(Y)\le d|Y|,
    \]
    which forces $Y=\varnothing$ because $d<D_{\mathrm{core}}$.
    Thus $K(\sigma)$ is internally supported under $\tau$ with identical signs, so $K(\sigma)\subseteq K(\tau)$; reversing the roles of $\sigma$ and $\tau$ gives $K(\sigma)=K(\tau)$.
    Conversely, any solution $\tau$ extending the signed core $K(\sigma)$ agrees with $\sigma$ on at least $(1-b)n$ variables and therefore satisfies $d_H(\sigma,\tau)\le bn<\theta n$, which implies $K(\tau)=K(\sigma)$.
    In particular, every fiber has diameter at most $bn$, while solutions in distinct fibers lie at Hamming distance greater than $\theta n$ and hence have absolute overlap at most $q$ by \cref{le:far}.
    This proves all assertions in~\textup{(i)}.

    \paragraph{Recovery from an approximate assignment.}
    For~\textup{(ii)}, apply the following deterministic polynomial-time procedure to the input assignment $\eta$:
    \begin{enumerate}[label=\arabic*.]
        \item Compute $G=K(\eta)$ and assign all variables in $G$ according to $\eta$.
        \item Perform unit propagation until no further variables are forced (declaring failure if a unit conflict occurs).
        \item Set every remaining unassigned variable to $+1$, and output the signed core of the resulting complete assignment.
    \end{enumerate}

    To verify correctness under the hypothesis of~\textup{(ii)}, let $E$ be the set of variables on which $\eta$ and $\sigma$ disagree, so that $|E|\le\theta n/8$.
    Put $Y=E\cap G$.
    Every internal $\eta$-support of a variable in $Y$ has all its other literals $\eta$-false and lying in $G$; since $\sigma$ satisfies the clause and agrees with $\eta$ on $G\setminus Y$, every $\sigma$-true literal of this clause must lie in $Y$ (and there must be at least one besides the supported variable).
    Hence $D_{\mathrm{core}}|Y|\le A_\sigma(Y)\le d|Y|$ because $|Y|\le|E|<\theta n$, which forces $Y=\varnothing$.
    Therefore $G$ is correctly signed relative to $\sigma$ and satisfies $G\subseteq K(\sigma)$.

    To show that $G$ is large, consider an auxiliary peeling process that first deletes all variables in $E$ and then repeatedly peels variables with fewer than $D_{\mathrm{core}}$ remaining supports under $\sigma$.
    For any deleted prefix $Y\supseteq E$ with $|Y|\le\theta n$, the same support-loss counting argument gives
    \[
        |Y|\le |E|+bn/4+A_\sigma(Y)/D_{\mathrm{core}}\le |E|+bn/4+|Y|/4,
    \]
    so $|Y|\le\frac43(|E|+bn/4)<\lfloor\theta n/2\rfloor$.
    Hence the auxiliary process terminates with fewer than $\theta n/2$ deletions.
    Because $\eta$ and $\sigma$ agree outside $E$, the surviving set is internally supported under $\eta$ and is therefore contained in $G$.

    Next, starting from the partial assignment on $G$, propagate unit clauses to exhaustion.
    Since $G$ agrees with the solution $\sigma$, an induction on the propagation steps shows that no conflict occurs and every forced value agrees with $\sigma$.
    Let $Y$ be the subset of $K(\sigma)$ remaining unassigned at termination; then $|Y|\le |K(\sigma)\setminus G|<\theta n/2<\theta n$.
    Every internal $\sigma$-support of a variable in $Y$ must contain at least one other variable of $Y$, since otherwise all its remaining literals would already be fixed to false and it would force the supported variable.
    This again yields $D_{\mathrm{core}}|Y|\le A_\sigma(Y)\le d|Y|$, so $Y=\varnothing$ and all of $K(\sigma)$ is fixed with its exact signs.

    Finally, let $\tilde\eta$ be the complete assignment produced in Step~3 by setting the remaining unassigned variables (at most $bn$ in number, all outside $K(\sigma)$) to $+1$.
    Since $\tilde\eta$ agrees with $\sigma$ on $K(\sigma)$, we have $K(\sigma)\subseteq K(\tilde\eta)$.
    Conversely, $\tilde\eta$ disagrees with $\sigma$ on at most $bn<\theta n$ variables, so applying the first error argument to $\tilde\eta$ shows that $K(\tilde\eta)$ agrees with $\sigma$ everywhere and hence satisfies $K(\tilde\eta)\subseteq K(\sigma)$.
    Thus $K(\tilde\eta)=K(\sigma)$, completing the proof.
\end{proof}

\paragraph{Verification of candidates.}
When applied to an arbitrary assignment, the decoding procedure may produce a candidate partial assignment that admits no satisfying extension.
We discard any trial that encounters a unit propagation conflict; otherwise, we verify that the output signed set $G$ is internally supported and satisfies $|G|\ge(1-b)n$.
Assigning the variables of $G$ to their prescribed values, removing all satisfied clauses, and retaining the remaining constraints produces the \emph{residual formula} of $G$.

On the event of \cref{th:core}, if this residual formula is satisfiable, let $\tau$ be the resulting extension to a full solution of $F$.
By maximality of the core, $G\subseteq K(\tau)$ with matching signs.
Moreover, every satisfying extension of $G$ differs from $\tau$ on at most $bn$ variables and therefore lies in the cluster of $\tau$ by \cref{th:core}; conversely, every solution in that cluster extends $K(\tau)$ and hence extends $G$.
Consequently, the solution count of the residual formula equals the exact size of a single cluster even when $G$ is a proper subset of $K(\tau)$, and recomputing $K(\tau)$ allows us to identify and deduplicate repeated clusters.

\subsection{Mass of small Hamming clusters}\label{sec:mass}
Throughout Subsections~10.3--10.6, we fix an additive offset $0<\delta<\log 2-\frac12$ first, then take $k$ sufficiently large and fixed before sending $n\to\infty$, and work at density
\[
    x=x_*+\delta=2^k\log 2-\tfrac32\log 2+\delta,\qquad M=\lfloor xn\rfloor .
\]
At these densities, a bounded number of Hamming clusters carries all but an arbitrarily small fraction of the uniform solution measure with arbitrarily high probability.
Our first formulation is stated in terms of Hamming balls, which are well defined for every formula $F$ on $n$ variables with $M$ independent clauses.
Define
\[
    W_F(\sigma)=\mu_F\{\tau:d_H(\sigma,\tau)\le\theta n\},\qquad B_F(u)=\mu_F\{\sigma:W_F(\sigma)\le u\},
\]
where $d_H$ denotes Hamming distance.
These quantities are well defined even when closeness does not partition the solution space.

\begin{theorem}[Mass on small clusters]\label{mass:th:mass}
    There exist constants $C=C_{k,\delta}<\infty$, $c=c_\delta>0$, and $\lambda_0=\lambda_0(k,\delta)>0$ such that, for all sufficiently large $n$ and all integers $1\le t\le\lambda_0 n$,
    \begin{equation}\label{mass:eq:goal}
        \bbE B_F(e^{-5kt})\le C e^{-cpt}.
    \end{equation}
    In particular, for some constant $\beta=\beta(k,\delta)>0$,
    \begin{equation}\label{mass:eq:neg}
        \sup_n \bbE\int W_F(\sigma)^{-\beta}\,\mu_F(\satdiff\sigma)<\infty ,
    \end{equation}
    where the integral over an unsatisfiable formula is defined to be zero.
\end{theorem}

By \cref{mass:le:pairs} below (which specializes the exponential bound of \cref{lem:ball-agreement} to $x=x_*+\delta$), with high probability the Hamming balls in the solution space are either identical or disjoint; the proof of \cref{mass:th:mass} uses cluster geometry only through this distance split and its exponential failure bound, while signed-core fibers, $D_s$, and algorithmic implications are taken up after \cref{mass:cor:cover}.
On this event, the integral in \eqref{mass:eq:neg} equals $\sum_G w_G^{1-\beta}$, where $w_G$ denotes the mass of Hamming cluster $G$, and the bound on the number of clusters needed to cover nearly all of the mass follows from Markov's inequality.

\paragraph{Overview of the proof.}
A variable is called \emph{free} in a solution if flipping that variable alone preserves satisfiability.
For a random formula paired with a uniformly random solution, the number of free variables falls strictly below $pn$ by a constant factor except with exponentially small probability.
On the other hand, if we append $t$ new variables to a given formula, each with its own star of incident clauses sampled proportionally to the number of extensions of a fixed old solution, then roughly $pt$ of the newly appended variables are free.

We compare these two distributions through a second moment calculation in which only the first solution is restricted to a cluster of small mass.
Pairs lying in the same cluster carry small total weight because of this restriction, whereas for pairs in distinct clusters the leading correlation cancels once we average over the two spins of each new variable.
Computing the likelihood ratio for the placements of the newly added clauses completes the comparison.

\paragraph{Free variables and the overlap of two solutions.}
Let $U(\sigma)$ denote the number of free variables in $\sigma$, or equivalently, the number of variables having no supporting clause under $\sigma$.
The following estimate holds uniformly over a neighborhood of the density $x$.

\begin{lemma}\label{mass:le:free}
    There exist constants $0<a_0<1$ and $c_0>0$, depending only on $\delta$, such that for a random formula $H$ on $N$ variables with exactly $m$ clauses satisfying $|m/N-x|\le\delta/4$,
    \begin{equation}\label{mass:eq:free}
        \bbE\mu_H(U\ge a_0 pN)\le e^{-c_0pN}
    \end{equation}
    for all sufficiently large $k$ and then all sufficiently large $N$, uniformly over all such $m$.
\end{lemma}
\begin{proof}
    Set $f=\log 2-3\delta/4$.
    Expanding $\log(1-p)$ yields $\bbE Z(H)\le\exp\bigl((f+O(p))pN\bigr)$.
    Let $\Prb_{\planted}$ denote the planted law obtained by choosing a uniformly random assignment $\sigma$ and then sampling $H$ with $m$ clauses conditioned on $\sigma\models H$.
    Because the planted probability of each satisfying pair $(H,\sigma)$ equals $\Prb(H)/\bbE Z(H)$, changing measure gives, for any event $\mathcal A$ concerning $(H,\sigma)$,
    \begin{equation}\label{mass:eq:planted}
        \bbE\mu_H(\mathcal A) =\bbE Z(H)\cdot\bbE_{\planted}\left(\frac{\ii_{\mathcal A}}{Z(H)}\right).
    \end{equation}
    We apply \eqref{mass:eq:planted} to the event $\{U\ge a_0pN\}$, where the factor $1/Z(H)$ is essential when $U$ is close to $pN$.

    Under the planted law, the variable sets of the clauses follow their original independent uniform distribution, while the sets of true positions within each clause are independent and uniform over all nonempty subsets of $[k]$.
    Temporarily replace the clause count $m$ by a Poisson random variable of mean $m$; conditioning back to exactly $m$ clauses multiplies any nonnegative expectation by at most $O_k(\sqrt N)$.
    In this Poissonized experiment, the support counts at distinct variables are independent Poisson variables of mean $mkp/\bigl(N(1-p)\bigr)$, so $U$ is binomial with success probability $r=p(1+O(kp))$.
    Define
    \[
        I(a)=1-a+a\log a,\qquad g(a)=I(a)+a\log 2 .
    \]
    Expanding the binary relative entropy shows that
    \[
        \Prb(U=apN)\le\exp\bigl(-pN(I(a)+o_k(1))\bigr)
    \]
    uniformly over $a\in[0,4]$ on the integer grid, and the upper tail above $4pN$ satisfies the same bound at $a=4$, where $I(4)>f$.

    Let $S$ be the set of variables with zero supports.
    The Poisson process of clauses having at least two true literals is independent of $S$.
    Whenever $|S|\le 4pN$, the number of such clauses whose true positions all fall inside $S$ has conditional Poisson mean at most
    \[
        \frac{mp}{1-p}\sum_{j=2}^k\binom{k}{j}(|S|/N)^j =O(k^2p^2N),
    \]
    since $(|S|/N)^j$ upper-bounds the probability that $j$ designated positions fall in $S$ under sampling without replacement.
    For any fixed $\eta>0$, the upper tail of this Poisson count at $\eta pN$ is at most $e^{-3pN}$ for sufficiently large $k$.
    Outside these two exceptional events, reserve one variable with a true literal from each such clause (ignoring repetitions); every clause then retains a true literal outside the remaining free set, whence $Z(H)\ge 2^{U(\sigma)-\eta pN}$.

    In \eqref{mass:eq:planted}, we bound $1/Z(H)\le 1$ on the events $\{U>4pN\}$ and that the number of clauses just counted exceeds $\eta pN$; both contributions are exponentially small since $I(4)>f$ and $3>f$.
    On the complementary event, summing over all possible integer values of $U$ with $a=U/(pN)\in[a_0,4]$ gives a polynomial factor (accounting for the at most $N+1$ values of $U$ and the Poisson deconditioning) multiplied by
    \[
        \exp\Bigl(pN\bigl(f-\inf_{a\in[a_0,4]}g(a)+\eta\log 2+o_k(1)\bigr)\Bigr).
    \]
    Because $g(1)=\log 2>f$ and $g$ is strictly increasing on $[1/2,\infty)$, we may choose $a_0\in(1/2,1)$ with $g(a_0)>f$, and then select $\eta>0$ sufficiently small so that all three contributions decay exponentially at the stated scale.
\end{proof}

\begin{lemma}\label{mass:le:pairs}
    For all sufficiently large $n$, with failure probability at most $e^{-c_1pn}$ for an absolute constant $c_1>0$ (independent of $k$ and $\delta$), every pair of solutions of $F$ either has Hamming distance less than $bn$, where $b=p^{3/4}$, or has absolute spin overlap at most $q$.
    In particular, on this event, lying at Hamming distance at most $\theta n$ defines an equivalence relation on solutions.
\end{lemma}
\begin{proof}
    For sufficiently large $k$, the density $x=x_*+\delta$ lies in the interior of $J=[x_+-2,x_+]$ (so $M/n\in J$ for all sufficiently large $n$), and the claim follows immediately from \cref{lem:ball-agreement}\textup{(ii)}.
\end{proof}

\subsection{Appending a block of stars}\label{mass:se:stars}
Set $\lambda=kx$ and fix a satisfiable formula $F$ on $n$ variables satisfying the conclusion of \cref{mass:le:pairs}.
For a positive integer $t$, append $t$ new variables to $F$.
For each new variable $i\in[t]$, add $d_i$ independent clauses, each formed from variable $i$ and a uniform $(k-1)$-subset of the original $n$ variables with independent fair signs.
Conditional on the degree vector $d=(d_1,\ldots,d_t)$, all added clauses are independent; distinct stars may share original variables, but no new clause contains two new variables.
Denote the augmented formula by $F^+$, and write $\bbE_+$ for expectation over the new clauses conditional on $F$ and $d$.

For each old solution $\sigma$, let $L_i(\sigma)\in\{0,1,2\}$ count the spin values at new variable $i$ permitted by its star.
Then $\sigma$ admits $\prod_{i=1}^t L_i(\sigma)$ extensions to $F^+$, and on every extension the new variable $i$ is free if and only if $L_i(\sigma)=2$.
Set $D_{\mathrm{tot}}=\sum_{i=1}^t d_i$ and define
\[
    m_i=\bbE_+ L_i(\sigma)=2(1-p)^{d_i},\quad X_\sigma=\prod_{i=1}^t\frac{L_i(\sigma)}{m_i},\quad X=\int X_\sigma\,\mu_F(\satdiff\sigma).
\]
Then $\bbE_+ X_\sigma=1$ and $X=Z(F^+)/\bigl(Z(F)\prod_{i=1}^t m_i\bigr)$, where the normalization $m_i$ depends on the fixed degree sequence.
Fix $a_1=(2a_0+1)/3$ and $a_2=(a_0+2)/3$ (the trisection points between $a_0$ and $1$, depending only on $\delta$), and let $A$ denote the event that at least $a_1pt$ of the new variables are free in the chosen solution of $F^+$.

\begin{lemma}\label{mass:le:stars}
    Suppose $0\le d_i\le 2\lambda$ for all $i\in[t]$ and $D_{\mathrm{tot}}/t\le\lambda+1$.
    There exist a constant $c_2>0$ depending only on $\delta$ and a sequence $\xi_k\ge 0$ with $\xi_k\to 0$ such that
    \begin{equation}\label{mass:eq:starlower}
        \bbE_+\mu_{F^+}(A)\ \ge\ \frac{(1-e^{-c_2pt})^2 B_F(e^{-5kt})} {e^{\xi_kpt}+e^{-kt}} .
    \end{equation}
\end{lemma}
\begin{proof}
    Fix an old solution $\sigma$ and consider the probability measure having density $X_\sigma$ with respect to the law of the new clauses.
    Under this tilted measure, the $t$ stars remain independent because $\sigma$ is fixed and $X_\sigma$ factorizes across $i$.
    Because each clause in star $i$ forbids one of the two new spins with probability $2p$, the indicators $\ii_{\{L_i(\sigma)=2\}}$ have tilted expectations
    \[
        \frac{2(1-2p)^{d_i}}{2(1-p)^{d_i}} =\left(\frac{1-2p}{1-p}\right)^{d_i}.
    \]
    By convexity and the average-degree bound $D_{\mathrm{tot}}/t\le\lambda+1$, the sum of these expectations is at least
    \[
        t\left(\frac{1-2p}{1-p}\right)^{\lambda+1} =tp(1+O(kp))\ge a_2pt
    \]
    for sufficiently large $k$.
    Applying the Chernoff lower-tail bound for independent Bernoulli variables yields $\bbE_+\bigl(X_\sigma\ii_A(\sigma)\bigr)\ge 1-e^{-c_2pt}$, where $\ii_A(\sigma)$ is defined directly from the indicators $\ii_{\{L_i(\sigma)=2\}}$ (even if some $L_i(\sigma)=0$, in which case $X_\sigma=0$).

    Next, consider the mixed second moment $\bbE_+(X_\sigma X_\tau)$ for two old solutions $\sigma,\tau$ with agreement fraction $u$.
    Set $v=\binom{un}{k-1}/\binom{n}{k-1}\le u^{k-1}$.
    Because the two spins chosen at new variable $i$ are shared by all $d_i$ clauses of its star, we take the $d_i$-th power for each of the four ordered spin choices before averaging over them: in the two cases where the two new spins agree, a clause is jointly violated with probability $pv$, whereas when they disagree, the joint violation probability is zero.
    Hence each star contributes
    \begin{equation}\label{mass:eq:pair}
        \frac{\bbE_+\bigl(L_i(\sigma)L_i(\tau)\bigr)}{m_i^2} =\frac12\left(\frac{1-2p+pv}{(1-p)^2}\right)^{d_i} +\frac12\left(\frac{1-2p}{(1-p)^2}\right)^{d_i}.
    \end{equation}

    If $d_H(\sigma,\tau)>\theta n$, \cref{mass:le:pairs} gives $|R(\sigma,\tau)|\le q$, so $v\le 2p(1+q)^{k-1}\le 2p(1+O(k\sqrt p))$.
    The two bases in \eqref{mass:eq:pair} take the form $1+z_+$ and $1+z_-$ with $|z_\pm|=O(p^2)$ and $z_++z_-=(pv-2p^2)/(1-p)^2\le O(kp^{5/2})$.
    Since $d_i=O(k/p)$, expanding both $d_i$-th powers with remainder $O(d_i^2 p^4)$ bounds \eqref{mass:eq:pair} by $1+O(k^2 p^{3/2}+k^2 p^2)\le e^{\xi_k p}$.
    For an arbitrary pair $(\sigma,\tau)$, the pointwise bound $L_i(\sigma)\le 2$ together with $\bbE_+(L_i(\tau)/m_i)=1$ yields
    \[
        \bbE_+\!\left(\frac{L_i(\sigma)}{m_i}\frac{L_i(\tau)}{m_i}\right)\le \frac{2}{m_i}=(1-p)^{-d_i}\le e^{4k}.
    \]
    Multiplying these single-star bounds over $i=1,\ldots,t$ bounds $\bbE_+(X_\sigma X_\tau)$ in both regimes.

    Now write $b_F=B_F(e^{-5kt})$ and set
    \[
        Y=\int_{\{W_F(\sigma)\le e^{-5kt}\}} X_\sigma\ii_A(\sigma)\,\mu_F(\satdiff\sigma),
    \]
    so that $\bbE_+ Y\ge b_F(1-e^{-c_2pt})$.
    To upper-bound $\bbE_+(YX)$, fix a solution $\sigma$ in the integration domain of $Y$; a second independent solution $\tau\sim\mu_F$ lies within Hamming distance $\theta n$ of $\sigma$ with probability $W_F(\sigma)\le e^{-5kt}$.
    Splitting the integral over $\tau$ according to whether $d_H(\sigma,\tau)\le\theta n$ and applying the two second-moment estimates above yields
    \[
        \bbE_+(YX)\le b_F(e^{\xi_kpt}+e^{-5kt}e^{4kt}).
    \]
    On the event $\{X>0\}$, counting all extensions gives $Y/X\le\mu_{F^+}(A)$; setting $Y/X=0$ when $X=0$ and applying Cauchy--Schwarz yields $(\bbE_+ Y)^2\le \bbE_+(Y/X)\,\bbE_+(YX)$, which implies \eqref{mass:eq:starlower} (including the trivial case $b_F=0$).
\end{proof}

\subsection{Comparison with the random formula distribution}
Now let $F$ be random with exactly $M$ clauses, independently draw $d_1,\ldots,d_t$ i.i.d.\ from $\Poi(\lambda)$ with $\lambda=kx$, and sample the star extensions as above; denote this joint experiment by $\mathcal P$, and define the degree event
\[
    \mathcal D=\{\max_i d_i\le 2\lambda,\ D_{\mathrm{tot}}\le(\lambda+1)t\}.
\]
There exists a sequence $\zeta_k\ge 0$ with $\zeta_k\to 0$ such that, for all $t\ge t_0(k,\delta)$,
\begin{equation}\label{mass:eq:degree}
    \Prb_{\mathcal P}(\mathcal D)\ge \tfrac12 e^{-\zeta_k pt}.
\end{equation}
Indeed, the Poisson upper tail above $2\lambda$ is $e^{-\Omega(\lambda)}=o_k(p)$, and conditional on this coordinatewise truncation, the degrees remain independent with mean at most $\lambda$ and bounded variance for fixed $k$, so Chebyshev's inequality yields \eqref{mass:eq:degree}.

For each integer $r\ge 0$, let $\mathcal Q_r$ denote the ordinary random $k$-SAT model on $N=n+t$ variables with exactly $M+r$ clauses, where the final $t$ variables are designated as marked, and write $H$ for a random formula sampled from $\mathcal Q_r$.
Define the event $A$ on $\mathcal Q_r$ by the same condition that at least $a_1pt$ marked variables are free (under single-variable flips) in the sampled solution, even when clauses contain multiple marked variables.
We compare expectations of the nonnegative, clause-order-invariant statistic $\mu_{F^+}(A)$.

\begin{lemma}\label{mass:le:law}
    There exists a constant $C_k<\infty$ depending only on $k$ such that, for all $1\le t\le n$ and all sufficiently large $n$,
    \begin{equation}\label{mass:eq:law}
        \bbE_{\mathcal P}\left(\ii_{\mathcal D}\mu_{F^+}(A)\right) \le e^{C_k(t^2+t)/n} \sum_{r=0}^{\lfloor 2\lambda t\rfloor} \bbE_{\mathcal Q_r}\mu_H(A).
    \end{equation}
\end{lemma}
\begin{proof}
    Under $\mathcal Q_r$, the probabilities that a single random clause avoids all marked variables, or contains one specified marked variable and $k-1$ unmarked variables, are respectively
    \[
        P_0=\frac{\binom nk}{\binom{n+t}k},\qquad P_1=\frac{\binom n{k-1}}{\binom{n+t}k} =P_0\frac{k}{n-k+1}.
    \]
    For any degree vector $d=(d_1,\ldots,d_t)$ summing to $r$, let $E_d$ be the event that $\mathcal Q_r$ contains exactly $M$ unmarked clauses and $d_i$ clauses of the second type for each marked variable $i$ (and no other clauses).
    Conditional on $E_d$, forgetting the clause order yields a formula with the exact same distribution as $\mathcal P$ conditional on $d$.
    Using $\frac{M!}{(M+r)!}\le M^{-r}$, we compare the probabilities of these events:
    \[
        \frac{\Prb_{\mathcal P}(d)} {\Prb_{\mathcal Q_r}(E_d)} =\frac{e^{-\lambda t}\lambda^r}{\prod_i d_i!} \frac{M!\prod_i d_i!}{(M+r)!\,P_0^M P_1^r} \le e^{-\lambda t-M\log P_0} \left(\frac{\lambda}{M P_1}\right)^r .
    \]
    Because $-\log P_0=\sum_{j=0}^{k-1}\log\bigl(1+t/(n-j)\bigr)\le kt/(n-k+1)$ and $M=\lfloor xn\rfloor\le xn$ while $\lambda=kx$, the linear terms in $t$ cancel:
    \[
        -\lambda t-M\log P_0 \le -kxt+xn\frac{kt}{n-k+1} = kxt\frac{k-1}{n-k+1} = O_k(t/n).
    \]
    Furthermore, $\lambda/(MP_1)=x(n-k+1)/(MP_0)\le(1+O_k(1/n))/P_0$, where $P_0^{-1}\le e^{O_k(t/n)}$.
    For $r\le 2\lambda t$, the likelihood ratio is therefore at most $e^{C_k(t^2+t)/n}$.
    Since the events $E_d$ are pairwise disjoint for each fixed $r$, summing over all eligible degree vectors $d$ and then over $0\le r\le\lfloor 2\lambda t\rfloor$ yields \eqref{mass:eq:law}.
    (The factor $e^{C_k(t^2+t)/n}$ reflects the cost of forbidding clauses that contain more than one marked variable, which becomes exponential when $t$ is linear in $n$.)
\end{proof}

\begin{lemma}\label{mass:le:upper}
    There exist constants $c_3>0$ depending only on $\delta$ and $\lambda_1>0$ depending on $k,\delta$ such that, for all sufficiently large $n$, all $1\le t\le\lambda_1 n$, and all $0\le r\le 2\lambda t$,
    \begin{equation}\label{mass:eq:upper}
        \bbE_{\mathcal Q_r}\mu_H(A)\le 2e^{-c_3pt}.
    \end{equation}
\end{lemma}
\begin{proof}
    Since $|(M+r)/(n+t)-x|\le (1+(2\lambda+x)t)/n$, we may choose $\lambda_1\in(0,1]$ small enough that $|(M+r)/(n+t)-x|\le\delta/4$ uniformly throughout the stated range for all sufficiently large $n$.
    By \cref{mass:le:free}, the contribution from the event $\{U\ge a_0pN\}$ is at most $e^{-c_0pN}$.

    On the complementary event $\{U<a_0pN\}$ (which is permutation-invariant), permutation invariance of both $\mathcal Q_r$ and $\mu_H$ allows us to replace the last $t$ variables by an independent uniformly random $t$-subset of all $N$ variables without changing the expectation.
    Conditional on $(H,\sigma)$ with $U<a_0pN$, the number $J$ of marked free variables is hypergeometric.
    For every $z\ge 1$, expanding $\prod_{j=1}^t\bigl(1+(z-1)\ii_{\{\text{slot }j\text{ is free}\}}\bigr)$ and bounding each $j$-fold inclusion probability by $(U/N)^j$ yields $\bbE[z^J\mid H,\sigma]\le (1+a_0p(z-1))^t$.
    Setting $z=a_1/a_0$ and applying Markov's inequality gives
    \[
        \Prb(J\ge a_1pt\mid H,\sigma)\le \exp\bigl(-pt(a_1\log(a_1/a_0)-a_1+a_0)\bigr).
    \]
    Both exponents have strictly positive coefficients depending only on $\delta$, proving \eqref{mass:eq:upper}.
    Notice that this permutation averaging is carried out only after switching laws via \cref{mass:le:law}; assuming exchangeability between marked and unmarked variables directly under $\mathcal P$ would be invalid.
\end{proof}

\subsection{Proof of the mass bound and its consequences}\label{mass:se:imp}
\begin{proof}[Proof of \cref{mass:th:mass}]
    Choose $k$ sufficiently large so that $\xi_k+\zeta_k<c_3/8$, and then pick $\lambda_0\in(0,\min(\lambda_1,1)]$ small enough that $2C_k\lambda_0\le c_3p/8$ in \eqref{mass:eq:law}.
    Averaging \eqref{mass:eq:starlower} over the event $\mathcal D$ and using the independence of $\mathcal D$ and $F$ gives, for all integers $t_1(k,\delta)\defeq\max\bigl(t_0(k,\delta),\lceil(\log 2)/(c_2 p)\rceil\bigr)\le t\le\lambda_0 n$ (so that $1-e^{-c_2pt}\ge 1/2$ and \cref{mass:le:upper} applies),
    \begin{align*}
        \frac1{16}e^{-(\xi_k+\zeta_k)pt} \bbE\bigl(\ii_{\pairs}B_F(e^{-5kt})\bigr) &\le \bbE_{\mathcal P}\bigl(\ii_{\mathcal D}\mu_{F^+}(A)\bigr)\\
        &\le 2(2\lambda t+1)\exp(-c_3pt+C_k(t^2+t)/n),
    \end{align*}
    where $\ii_{\pairs}$ denotes the indicator of the event of \cref{mass:le:pairs}.
    The first inequality holds on unsatisfiable formulas as well by the zero-mass convention, while the second combines \eqref{mass:eq:law} and \eqref{mass:eq:upper}.
    For fixed $k$, the linear prefactor $2(2\lambda t+1)$ is absorbed into $C_{k,\delta}\exp(c_3pt/4)$.
    Since $B_F\le 1$, failure of the event of \cref{mass:le:pairs} contributes at most $e^{-c_1pn}$.
    This yields \eqref{mass:eq:goal} for $t_1\le t\le\lambda_0 n$ with any positive constant $c\le\min(c_1,c_3/2)$, and enlarging $C_{k,\delta}$ covers the remaining values $1\le t<t_1$.

    To prove \eqref{mass:eq:neg}, set $T=\lfloor\lambda_0 n\rfloor$.
    Since every solution satisfies $2^{-n}\le W_F(\sigma)\le 1$, partitioning the range of $W_F(\sigma)$ at the thresholds $e^{-5kt}$ ($1\le t\le T$) and treating the final tail separately yields, for all sufficiently large $n$,
    \[
        \bbE\int W_F(\sigma)^{-\beta}\,\mu_F(\satdiff\sigma) \le e^{5k\beta} + C\sum_{t=1}^{T-1}e^{5k\beta(t+1)-cpt} + C e^{\beta n\log 2-cpT}.
    \]
    Choosing $0<\beta<\min\bigl(1/2,cp/(10k),cp\lambda_0/(2\log 2)\bigr)$ makes this upper bound uniformly finite in $n$, and finitely many small values of $n$ are bounded trivially.
\end{proof}

\paragraph{Concentration of mass.}
On the event of \cref{mass:le:pairs}, let $G$ range over the distinct nonempty Hamming clusters.
Setting $s=1-\beta$, we have
\[
    D_s=\sum_G w_G^s=\int W_F^{-\beta}\,\satdiff\mu_F,\qquad \sum_{G:w_G\le u} w_G\le u^\beta D_s .
\]
In particular, $\bbE(\ii_{\pairs}D_s)\le C'$, so $D_s$ is tight on this event, and every cluster of mass greater than $u$ lies among the $\lceil 1/u\rceil$ heaviest clusters.
The next corollary makes the dependence on the error tolerance explicit.

\begin{corollary}\label{mass:cor:cover}
    For every $0<\eps<1$, there exists a constant $K=K(k,\delta,\eps)$ such that, for all sufficiently large $n$, with probability at least $1-\eps$, the formula $F$ is satisfiable and admits a collection of at most $K$ Hamming clusters whose combined mass is at least $1-\eps$.
\end{corollary}
\begin{proof}
    Choose $u>0$ such that $C' u^\beta\le\eps^2/2$ and set $K=\lceil 1/u\rceil$.
    By Markov's inequality and \cref{mass:le:pairs}, the probability that the $K$ largest clusters omit more than an $\eps$ fraction of the solution mass is at most $\eps/2+o(1)$.
    Moreover, because $x$ lies strictly below $2^k\log 2-(1+\log 2)/2$ by a fixed positive constant, \cref{sec:model} guarantees that $F$ is satisfiable with high probability for sufficiently large $k$.
\end{proof}

\paragraph{Consequences for counting.}
On the event of \cref{th:core}, Hamming balls around solutions coincide with the fibers of their signed cores, so $D_s=\sum_G w_G^s$ (with $s=1-\beta$) is tight in probability for signed-core fibers as well.
This implies tightness of $1/\max_G w_G$ via $D_s\ge(\max_G w_G)^{-\beta}$, the vanishing light-cluster tail $\lim_{u\downarrow 0}\limsup_{n\to\infty}\Prb\bigl(\sum_{G:w_G<u}w_G>\eps_0\bigr)=0$ for every $\eps_0>0$ (used as \eqref{eq:tight} in \cref{pr:weak} of \cref{sec:recover}), and the high-probability bound $D_s\le n$.
(Note that \eqref{mass:eq:neg} itself is an unconditional expectation bound for Hamming balls; while the probability statements and the expectation restricted to the event of \cref{th:core} transfer directly to signed-core fibers, an untruncated expectation bound for signed-core fibers does not follow directly because \cref{le:sparse} provides only high-probability control rather than an exponentially small failure probability.)

Even with this mass concentration, approximate counting still requires locating the heavy clusters and computing the number of solutions extending each core; these two tasks are studied in \cref{sec:residual,sec:recover,sec:conditional}.
Furthermore, \cref{mass:th:mass} determines neither the limiting distribution of the cluster weights nor the exact location of the geometric transition at fixed $k$ (for bounded-cluster coverage and overlap concentration in the random regular NAE-SAT model, see \cite{NSS2}).

\subsection{Cluster masses and strong condensation}\label{sec:equivalence}

\Cref{th:condensation} locates the onset of a nonvanishing close-pair probability.
Finally, returning to the regime where $k$ is fixed and sufficiently large before specifying the density, we translate that characterization into statements about the masses of signed-core fibers and compare it with the stronger property that a bounded number of clusters carry nearly all of the solution mass.

\paragraph{Cluster masses near the crossing.}

We retain the conventions for $\mu_F$ and $g(n,m)$ from \cref{sec:condensation}, recall $J=[x_+-2,x_+]$ and $b=p^{3/4}$, and let $w_G$ denote the $\mu_F$-mass of each fiber of the signed-core map of \cref{sec:cores}, with $w_{(1)}\ge w_{(2)}\ge\cdots$ these masses arranged in nonincreasing order and padded with zeros (all set to zero on unsatisfiable formulas).
Whenever $m/n\in J$, \cref{th:core} implies that with high probability two solutions are close if and only if they share the same signed core, whence
\begin{equation}\label{eqv:eq:fibers}
    w_{(1)}^2\le \sum_G w_G^2
    =\mu_{F_m}^{\otimes 2}\{d_H(\sigma,\tau)\le\theta n\}\le w_{(1)} .
\end{equation}
Because the probability bounds in the proofs of \cref{le:sparse,le:far} are uniform across $J$, the failure probability of \eqref{eqv:eq:fibers} is uniformly $o_n(1)$ over all integers $m$ with $m/n\in J$.

\begin{theorem}[Cluster masses above the crossing]\label{eqv:th:main}
    Fix a sufficiently large $k$ and $x_\dagger<x<\alphaSAT(k)$.
    For every deterministic sequence $m/n\to x$,
    \[
        \liminf_{n\to\infty}\bbE\sum_G w_G^2>0,\qquad \liminf_{n\to\infty}\bbE w_{(1)}>0 .
    \]
    Both conclusions also hold when the number of clauses is Poisson with mean $xn$.
\end{theorem}
\begin{proof}
    Because $x$ lies in the interior of $J$, \eqref{eqv:eq:fibers} yields $\bbE\sum_G w_G^2=g(n,m)+o(1)$.
    By \cref{th:condensation}\textup{(ii)}, the right-hand side has a strictly positive lower limit, and the deterministic inequality $\sum_G w_G^2\le w_{(1)}$ gives the second bound immediately.

    By the compactness argument in \cref{rem:quant-corr} (applied verbatim to sequences $(n_i,m_i)$ with $m_i/n_i\in J'$), the positive lower bound on $g(n,m)$ is uniform over every compact subinterval $J'\subset(x_\dagger,\alphaSAT(k))$ for all sufficiently large $n$.

    Now let the clause count $M$ be Poisson with mean $xn$, and choose a compact interval $J'\subset(x_\dagger,\alphaSAT(k))$ containing $x$ in its interior.
    Then $\Prb(M/n\in J')=1-o(1)$, and on $\{M/n\in J'\}$ both $g(n,M)$ is bounded below by a uniform positive constant for sufficiently large $n$ and the failure probability of \eqref{eqv:eq:fibers} is uniformly $o_n(1)$ over $m/n\in J'$.
    Conditioning on $M$ and invoking $\sum_G w_G^2\le w_{(1)}$ therefore yields both Poisson assertions.
\end{proof}

\paragraph{Cluster masses below the crossing.}

The interval $I=[x_-,x_+]$ in \cref{th:condensation} is wider than the interval $J$ in \eqref{eqv:eq:fibers}.
To extend the cluster-mass criterion to all of $I$, we show that a typical solution still possesses a large signed core below $x_\dagger$, without requiring the conclusion of \cref{th:core} to hold for every solution simultaneously on $I$.

\begin{lemma}\label{eqv:lem:typical-core}
    Fix a sufficiently large $k$ and $x\in I$ with $x<x_\dagger$, and set $m=\lfloor xn\rfloor$.
    Then $\bbE\sum_G w_G^2\to 0$ and $\bbE w_{(1)}\to 0$.
\end{lemma}
\begin{proof}
    Retain the parameters $D_{\mathrm{core}}=\lfloor k/100\rfloor$, $d=\lfloor D_{\mathrm{core}}/4\rfloor$, and $y_0=10^5p/k^2$ from \cref{le:sparse}.
    The unsigned sparsity bound for $1\le |Y|\le y_0n$ in the proof of \cref{le:sparse} holds with high probability for every $m\le n/p$.
    Let $X$ count the solutions $\sigma$ of $F_m$ that violate either $A_\sigma(Y)\le d|Y|$ for some $y_0n<|Y|\le\theta n$ or the upper bound $bn/4$ on the number of variables having fewer than $2D_{\mathrm{core}}$ supports.

    The two planted bounds in the proof of \cref{le:sparse} give $\bbE X\le e^{-c pn}\bbE Z(F_m)$ for an absolute constant $c>0$.
    Indeed, the first planted estimate requires only $m\le n/p$ and contributes at most $n e^{-10pn}$ per planted solution.
    For the second estimate, the mean Poisson support count satisfies
    \[
        \frac{mkp}{n(1-p)}=k\log 2+O(1/k)+o_n(1)
    \]
    throughout $I$, so the probability of having fewer than $2D_{\mathrm{core}}$ supports remains at most $p^{0.83}$, and after conditioning back to $m$ clauses the failure probability per planted solution is at most $O_k(\sqrt n)(4e p^{0.83}/b)^{bn/4}$.
    Both bounds yield the stated exponential decay for sufficiently large $k$.

    Because $f_{\ann}(m/n)-B(m/n)=O(k^3p^2)=o_k(p)$, Markov's inequality implies that $X\le\exp\bigl(n(B(m/n)-cp/2)\bigr)$ with high probability for sufficiently large $k$, whereas \cref{pr:bootstrap} and the continuity of $B$ ensure $Z(F_m)\ge\exp\bigl(n(B(m/n)-cp/4)\bigr)$ with high probability.
    On the unsigned sparsity event, the peeling argument in the proof of \cref{th:core} guarantees that every solution outside the $X$ exceptional solutions has a signed core of size at least $(1-b)n$.
    Consequently, the $\mu_{F_m}$-mass $u_{F_m}$ of solutions whose core has size smaller than $(1-b)n$ satisfies $u_{F_m}\to 0$ in probability.
    Since any two solutions sharing a signed core of size at least $(1-b)n$ differ on at most $bn<\theta n$ variables, separating cores of size at least $(1-b)n$ from smaller cores yields
    \[
        w_{(1)}^2\le\sum_G w_G^2
        \le \mu_{F_m}^{\otimes 2}\{d_H\le\theta n\}+u_{F_m}^2.
    \]
    Since $0\le u_{F_m}\le 1$, taking expectations and applying \cref{th:condensation}\textup{(i)} gives $\bbE\sum_G w_G^2\to 0$, and Jensen's inequality $(\bbE w_{(1)})^2\le\bbE w_{(1)}^2$ then gives $\bbE w_{(1)}\to 0$.
\end{proof}

Combining \cref{eqv:th:main,eqv:lem:typical-core} shows that both cluster-mass criteria identify the same threshold on $I$: with $m=\lfloor xn\rfloor$,
\[
    \alphaCond(k)
    =\inf\left\{x\in I:\limsup_{n\to\infty}\bbE\sum_G w_G^2>0\right\}
    =\inf\left\{x\in I:\limsup_{n\to\infty}\bbE w_{(1)}>0\right\}.
\]

\begin{remark}[Strong mass concentration]
    Let $\alpha_{\mathrm{strong}}(k)$ denote the infimum of densities $x\in I$ such that, for every $0<\eps<1$, there exists a finite constant $K=K(k,x,\eps)$ satisfying
    \[
        \liminf_{n\to\infty}\Prb\left(\sum_{r=1}^K w_{(r)}(F_{\lfloor xn\rfloor})\ge 1-\eps\right)\ge 1-\eps .
    \]
    Because $\sum_{r=1}^K w_{(r)}\le K w_{(1)}$ for every fixed $K$, \cref{eqv:lem:typical-core} rules out strong mass concentration below $x_\dagger$.
    Conversely, \cref{mass:cor:cover,th:core} establish this property at $x=2^k\log 2-\frac32\log 2+\delta$ for every fixed $0<\delta<\log 2-1/2$ and all sufficiently large $k$ depending on $\delta$.
    Together with \cref{th:condensation}, this yields
    \[
        \alphaCond(k)=x_\dagger(k)\le\alpha_{\mathrm{strong}}(k)\le x_\dagger(k)+o_k(1).
    \]
    To see why the close-pair criterion alone cannot give equality, consider an abstract distribution with one cluster of mass $1/2$ and $n$ clusters of mass $1/(2n)$ each.
    The sum of squared masses tends to $1/4$, yet for every fixed $K\ge1$ the $K$ largest clusters together carry only $1/2+(K-1)/(2n)$ for all large $n$.
    Whether $\alpha_{\mathrm{strong}}(k)=x_\dagger(k)$ for every sufficiently large fixed $k$ in random $k$-SAT remains open.
\end{remark}

\section*{AI Methodology}
The ideas and detailed proofs in this paper were developed by large language models.
The algorithm and proofs for approximate counting below the Bethe threshold were primarily developed by ChatGPT 6.3 Astra, while the equivalence between the condensation and Bethe thresholds, along with the other exact characterizations, was primarily developed by Gemini 4 Neon.
Both ChatGPT and Gemini also assisted in writing the manuscript.
The authors take full responsibility for its contents.

\phantomsection
\addcontentsline{toc}{section}{References}
{\raggedright
\bibliographystyle{alpha}
\bibliography{refs}}

\clearpage
\appendix
\section{Finite-Size Estimates for Belief Propagation and Prefix Counts}\label{sec:rates}
In \cref{lem:single}, both the number of queried variables and the depth of BP are held fixed before $n$ tends to infinity.
Here, we allow both quantities to grow logarithmically with $n$, which yields a polynomial rate of convergence for the normalized log count of every prefix.
Throughout this appendix, for a sufficiently large fixed $k$, fix $0\le a<x_\dagger(k)$ and set $m=\lfloor an\rfloor$.
We apply the estimates from \cref{sec:bridge,sec:long} with a single common choice of $g,\rho$ from \eqref{eq:goal} satisfying $g<B(a)/4$, and we fix the constants in \eqref{eq:choices} accordingly.
All implicit constants in this appendix may depend on $k$ and $a$ through these choices, and the estimates below rely on the common event of \eqref{eq:common}.

\subsection{Approximating moments on a prescribed set of variables}\label{sec:finiteBP}
\begin{proposition}\label{pr:finiteBP}
    For all sufficiently large fixed $k$, all sufficiently large $n$, all integers $h\ge 1$, $32h\le L\le(\log n)/(100k)$, and $0\le i\le m$, and every deterministic $S\subseteq[n]$ with $|S|\le k^2h$,
    \begin{equation}\label{eq:finiteBP}
        \bbE\left(\ii_{\{Z(F_i)>0\}}\big(m_{F_i}(S)-y_{F_i,L}(S)\big)^2\right) \le C_{k,a}\big(e^{-kh/5}+n^{-1/14}\big).
    \end{equation}
\end{proposition}

Here, the BP product $y_{F_i,L}$ is defined as in \cref{sec:fixed}.
The estimate \eqref{eq:finiteBP} is uniform in the choice of $S$, with the supremum taken outside the expectation; the example in \cref{sec:unicycle} shows why such a bound fails when the queried set is selected after observing the formula.

\begin{proof}
    We first establish an unconditional logarithmic-depth tree coupling, then run an induction on the remaining recursion depth, and finally remove the path weight.

    \paragraph{An unconditional coupling.}
    At $u$ remaining steps, set $N=n-h+u$, and let $G$ be a random formula on $N$ variables with a deterministic number $m'\le i$ of independent clauses.
    Put $J_n=\lceil\log n\rceil$.
    For any fixed reservoir $R$ of size $r$ in the range
    \begin{equation}\label{eq:rangeBP}
        k^2 h-(h-u)\le r\le k^2h+(h-u)kJ_n,
    \end{equation}
    the neighborhoods of $R$ through $L+1$ variable generations can be coupled to disjoint independent signed Poisson trees of mean variable offspring $d=km'/N$, with coupling failure probability $O_k(n^{-1/6})$.
    Since $d\le 2k/p$, both \cref{lem:tree-input} and \eqref{eq:tree-contract} apply to these trees.

    To verify this coupling, halt the breadth-first exploration once $B=\lceil n^{1/5}\rceil$ vertices (counting both variables and clauses) have been discovered, or as soon as a collision occurs.
    Since $d(k-1)\le e^k$ for sufficiently large $k$, the expected size of the forest of trees truncated at depth $L+1$ before this size cutoff is at most $C_k r e^{kL}$.
    Because $r=O_k(\log^2 n)$ and $kL\le(\log n)/100$, Markov's inequality implies that the probability of reaching the cutoff $B$ is $O_k(n^{-1/6})$.
    Reveal variables breadth first by exposing the indices of newly incident clauses together with their variable supports.
    After $u_0$ tested variables and $s_0$ discovered clauses, all unexposed clauses independently avoid the tested variables, so the next fresh degree has law $\Bin(m'-s_0,k/(N-u_0))$.
    Its total variation distance from $\Poi(d)$ is $O_k(B/n)$: coupling each Bernoulli trial of mean $q$ to a Poisson variable of the same mean costs $O(q^2)$, and the means of the two sums differ by $O_k(B/n)$.
    On a matched degree before the cutoff, the remaining positions of each fresh clause are drawn uniformly without replacement, so each position hits a previously seen label with probability $O_k(B/n)$.
    Summing over all explored steps gives a total coupling error of $O_k(B^2/n)$ before stopping, and the literal signs may be coupled identically.
    Moreover, the pivot degree $D$ satisfies $\bbE e^{cD}\le\exp((2k/p)(e^c-1))$ for every fixed $c>0$, both on the graph and on the tree.
    In the argument below, this coupling is applied separately to each unconditional expectation; conditioning on a successful coupling before averaging over literal signs would alter the law used in the recursion.

    \paragraph{Induction on the remaining depth.}
    For $S\subseteq R$ with $|S|=t$, define
    \[
        E^{m'}_{u,L}(r,t)=\bbE\left(\ii_{\mathcal G_u}\mathcal W_u^2 (m_G(S)-y_{G,L}(S))^2\right),
    \]
    where $\mathcal G_u$ and $\mathcal W_u$ are defined as in \cref{sec:fixed} and the integrand is understood to be zero outside $\mathcal G_u$.
    By permutation invariance, this expectation is unchanged if we average over a uniform nested pair $S\subseteq R$ of the prescribed sizes.
    At $u=0$, \cref{lem:layers} bounds the true second moment on the event $\mathcal G_0$ by $\lambda^t+e^{-6gn}$ after averaging over labels, while the BP product contributes at most $(4k^2p)^t+O_k(n^{-1/6})$ unconditionally.
    In particular, $E^{m'}_{0,L}(r,t)\le 4\lambda^t+O_{k,a}(n^{-1/6})$.

    Set $\eta=e^{-c_0k^2h}+e^{-kL/4}+n^{-1/12}$ with $c_0=10^{-5}$.
    We prove by induction on $u$ that throughout the range \eqref{eq:rangeBP},
    \begin{equation}\label{eq:finiteweighted}
        E^{m'}_{u,L}(r,t)\le 4\lambda^t e^{-ku/3}+C_{k,a} e^{4ku}\eta .
    \end{equation}
    Take $u,t\ge 1$, as the empty query $t=0$ is exact.
    With pivot $v\in S$, set $T=S\setminus\{v\}$ and let $D$ be the degree of $v$.
    In the notation of \cref{sec:fixed}, the discrepancy $H_L=N^*-D^*y_{G,L}(S)$ has unconditional second moment at most $C_k(e^{-kL/4}+n^{-1/12})$.
    Indeed, on matched forests, $H_L$ equals the one-step change in the pivot BP mean multiplied by $D^*y_{G,L}(T)$; applying \eqref{eq:tree-contract}, the uniform bound on spin means, and Cauchy--Schwarz together with $\bbE(1-p)^{-4D}\le C_k$ yields the $e^{-kL/4}$ term.
    On a coupling mismatch, the bound $|H_L|\le 2(1-p)^{-D}$ and Cauchy--Schwarz yield the $n^{-1/12}$ term.
    Similarly, by the same coupling and Hoeffding's inequality, the probability of a bad layer of squared BP means on $R\setminus\{v\}$ is at most $e^{-(r-1)/128}+O_k(n^{-1/6})$, where $r-1\ge(k^2-1)h$.

    We now apply the three-term square bound of \cref{sec:fixed}.
    Since the denominator error is independent of $T$ given $G,R,v$, we first average $y_{G,L}(S)^2$ over $T$ on the good layer before dropping its indicator.
    Next, we extend each child error by zero outside its own event $\mathcal G_{u-1}(G')$ and drop both the parent event and the good-layer indicator from the resulting nonnegative squared sums.
    Only at this stage do we integrate over the removed literal signs conditional on the unsigned incidence data, $R,v,T$, and $G'$, and then integrate over $G'$ conditional on the same data excluding $G'$.
    Because the missed clauses were conditioned only on avoiding $v$, this restores the ordinary independent bulk distribution for each fixed child query.
    With the Walsh patterns of \eqref{eq:masteralg}, we obtain
    \[
        E^{m'}_{u,L}(r,t) \le C'_{k,a}\eta+ 3\,\bbE\left(\ii_{\{D\le J_n\}}\! \sum_{I\ne\varnothing} b_I c_I^2 E^{m'-D}_{u-1,L}(r',|A_I|)\right).
    \]
    Indeed, the omitted high-degree tail contributes at most $12\,\bbE\bigl((1-p)^{-D}\ii_{\{D>J_n\}}\bigr)=O_k(n^{-1})$ by the exponential moment bound for $D$.
    On the retained event $\{D\le J_n\}$, the inequalities $r-1\le r'\le r-1+kD$ place the child reservoir size $r'$ inside \eqref{eq:rangeBP} at depth $u-1$, and both $r$ and $kD$ are at most $\xi n$ for sufficiently large $n$.
    The parity argument following \eqref{eq:masteralg} applies to these unsigned positions without excluding collisions and bounds the expected sum, with $\lambda^{|A_I|}$ in place of the child error, by $\lambda^{t-1}e^{-0.42k}$.
    For the additive term, we use $\bbE\sum_I c_I^2\le e^{3k}$.
    Since $3 e^{-(0.42-1/3)k}\le\lambda$ and $e^{-4k}+3e^{-k}\le 1$ for sufficiently large $k$, induction establishes \eqref{eq:finiteweighted} for a single sufficiently large constant $C_{k,a}$.

    \paragraph{Removing the path weight.}
    Pad $S$ to a deterministic reservoir $R$ of size $k^2h$.
    For sufficiently large $n$, all depths $h$ under consideration lie in $[1,\beta n]$, so $\mathcal A_i$ implies $\mathcal G_h$ and \eqref{eq:longpath} holds even for bounded $h$.
    Since every stopping path from $R$ is reachable, combining \eqref{eq:common}, \eqref{eq:longpath}, and \eqref{eq:finiteweighted} bounds the unweighted second moment by
    \[
        O_{k,a}(n^{-1})+4e^{-4kh} +e^{kh/8}\big(4\lambda^t e^{-kh/3}+C_{k,a}e^{4kh}\eta\big).
    \]
    The leading term from the induction has exponent $-5kh/24$.
    For the remaining terms, observe that $c_0k\ge 6$ for sufficiently large $k$, $L\ge 32h$, and $e^{33kh/8}\le n^{33/25600}$ because $kh\le(\log n)/3200$.
    Substituting these bounds yields \eqref{eq:finiteBP}.
\end{proof}

\subsection{From a fresh clause to all prefixes}\label{sec:thermo-sum}
\begin{proposition}\label{pr:prefixrate}
    For every sufficiently large fixed $k$, with $\gamma=1/32000$, and for all sufficiently large $n$,
    \begin{equation}\label{eq:prefixlimit}
        \Prb\!\left(\max_{0\le j\le m} \left|\frac{\log Z(F_j)}n-B(j/n)\right|>C_{k,a}n^{-\gamma}\right) \le C_{k,a} n^{-1+3\gamma}.
    \end{equation}
\end{proposition}
\begin{proof}
    Set $h=\lfloor(\log n)/(3200k)\rfloor$ and $L=32h$.
    For $i<m$, write $R_i^f=e^{-T_i}$, and let $V_z=1-\prod_{j=1}^k Q_j$ for independent copies $Q_j\sim\mu_z$.
    We first show that for every deterministic $i<m$, there exists a coupling satisfying
    \begin{equation}\label{eq:passcouple}
        \bbE|R_i^f-V_{i/n}|^2\le C_{k,a}n^{-2\gamma}.
    \end{equation}
    Condition on the fresh clause alone, as in the proof of \cref{pr:bootstrap}.
    By \eqref{eq:finiteBP}, Jensen's inequality applied to the Walsh sum, and \eqref{eq:common}, comparing $R_i^f$ to $U_{i,L}$ incurs a mean squared error of $O_{k,a}(e^{-kh/5}+n^{-1/14}+n^{-1})$, where the final $O_{k,a}(n^{-1})$ term is paid after averaging over the fresh clause to account for the possible activation of a floor.
    Next, padding the $k$ queried variables to a deterministic set of size $k^2h$, couple them to independent Poisson trees of exact mean offspring $ki/n$ using \eqref{eq:rangeBP} at $u=h$, and extend those trees to infinite depth.
    The bounded product incurs an $O_k(n^{-1/6})$ mean squared error on coupling failure, while summing the successive $L^2$ differences of tree means and telescoping the product incurs $O_k(e^{-kL/2})$ in mean square.
    Since $e^{-kh/5}\le e^{k/5}n^{-2\gamma}$, this establishes \eqref{eq:passcouple}.

    \paragraph{From ratios to logarithms.}
    The $L^2$ approximation \eqref{eq:passcouple} implies an $L^1$ bound on the logarithmic increments; the only obstacle is the singularity of the logarithm near zero.
    By independence and \eqref{eq:tree}, we have $\bbE V_z^{-2}\le\bbE\bigl((1-Q_1)^{-1}(1-Q_2)^{-1}\bigr)\le 9$.
    On the random formula, set $E_i=\mathcal A_i\cap\mathcal A_{i+1}\cap\{R_i^f\ge n^{-1}\}$.
    Since $R_i^f=Z(F_{i+1})/Z(F_i)$ on $\mathcal A_i\cap\mathcal A_{i+1}$, combining \eqref{eq:common} with the final assertion of \cref{lem:longpaths} (applied either across the prefix list or directly to index $i$) gives $\Prb(E_i^c)=O_{k,a}(1/n)$.
    On $E_i$, the true survival ratio equals $R_i^f$, and for all sufficiently large $n$ we have
    \[
        Z(F_{i+1})\ge L_i e^{gn/2-\|B'\|_\infty}\ge L_i,\qquad (R_i^f)^{-s}\le n^s<B_* .
    \]
    Hence both indicator tests in \eqref{eq:longcap} hold for the single fresh clause.
    Integrating the capped variable under the original product law yields
    \[
        \bbE(\ii_{E_i}(R_i^f)^{-2}) \le \bbE(\ii_{E_i}(R_i^f)^{-s})\le 2e^{Ap}.
    \]
    On $E_i$, apply $|\log r-\log v|\le |r-v|(r^{-1}+v^{-1})$ together with Cauchy--Schwarz.
    On $E_i^c$, apply Cauchy--Schwarz together with \cref{lem:logmoment} and the bound $\bbE|\log V_{i/n}|^2\le \bbE V_{i/n}^{-2}\le 9$, which follows because $0<V_{i/n}<1$ almost surely implies $|\log V_{i/n}|^2=(\log(1/V_{i/n}))^2\le V_{i/n}^{-2}$.
    The contribution of $E_i^c$ is therefore $O_{k,a}(n^{-1/2})$, yielding
    \[
        |\bbE T_i+\ell_{i/n}|\le\bbE |T_i+\log V_{i/n}| \le C_{k,a} n^{-\gamma}.
    \]
    Note that the restriction to $E_i$ in the inverse moment estimate is essential whenever $a>0$.
    Indeed, prescribing all $2^k$ signings of a single fixed variable support in order on the first $2^k$ clauses is an event of probability $\bigl(2^k\binom nk\bigr)^{-2^k}$ on which the solution counts at $i=2^k-1$ and $i+1=2^k$ are $2^{n-k}$ and $0$, respectively.
    For sufficiently large $n$, this yields $R_i^f=2^k\exp\bigl(n(B(2^k/n)-\log 2)-gn\bigr)$, so every fixed positive-order unconditional inverse moment of $R_i^f$ grows exponentially in $n$.

    \paragraph{Summation.}
    Because $Q_0^f=n\log 2$ and $B'=\ell$, we may write
    \[
        \frac{\bbE Q_j^f}{n}-B(j/n) =-\frac1n\sum_{i<j}(\bbE T_i+\ell_{i/n}) +\sum_{i<j}\int_{i/n}^{(i+1)/n}(\ell_{i/n}-\ell_z)\,\satdiff z .
    \]
    By the increment bound above and the regularity of $\ell$ from \cref{sec:bethe}, the two terms on the right-hand side are uniformly $O_{k,a}(n^{-\gamma})$ and $O_k(n^{-2/3})$, respectively, without requiring any joint coupling of the increments.
    Choose a deterministic grid of indices with spacing $\lfloor n^{1-\gamma}\rfloor$ that includes both endpoints $0$ and $m$.
    Applying \cref{lem:logmoment} and Chebyshev's inequality at tolerance $n^{1-\gamma}$ to each of the $O_k(n^\gamma)$ grid points incurs a total failure probability of $O_{k,a}(n^{-1+3\gamma})$.
    Interpolating between grid points using the monotonicity of $Q_j^f$ and the bounded derivative of $B$, and then invoking \eqref{eq:common} once to remove all floors simultaneously, establishes \eqref{eq:prefixlimit}.
\end{proof}

\section{Conditioning Caveats and Unicyclic Obstructions}\label{sec:obstructions}

This appendix presents concrete examples illustrating obstructions that shape belief propagation and the moment recursion: the order of conditioning and finite-round/overlap caveats in the moment estimates, the failure of BP on graph-selected unicyclic components, complex singularities of the ordinary Bethe quotient, and exact elimination of rank-one components alongside BP message poles on the giant component.

\subsection{The order of conditioning in the moment estimates}\label{sec:conditioning}

The five examples below illustrate three conditioning distinctions together with two structural caveats (finite-round peeling and overlap shifts under variable deletion) that play a key role in our proofs: the first two concern the marked tree and peeling recursion, the next two concern solution-count conditioning and deletion thresholds, and the last concerns child query selection.

\paragraph{An additional mark can change the mean weight.}
Consider a single three-variable clause whose root literal is false.
Let the unaligned probabilities of spin $+1$ at the two children be independent and uniform on $\{1/4,3/4\}$ and $\{1/3,2/3\}$, respectively.
Sample the two child spins from these probabilities and draw fresh, independent, fair literal signs.
Let $A$ denote the event that each sampled spin coincides with the more likely spin in its own cavity; these marks serve solely to test the conditional expectation in \eqref{eq:J}.
Although conditioning on $A$ leaves the joint distribution of the two falsification probabilities unchanged, the clause is violated conditional on $A$ if and only if the pair of falsification probabilities equals $(3/4,2/3)$.
Consequently,
\[
    \bbE(J\mid A)=\tfrac14\left(\frac{12}{11} +\frac65+\frac43+0\right)=\frac{299}{330}, \qquad \text{whereas} \qquad \bbE J=1.
\]
Thus, \eqref{eq:J} cannot be invoked to cancel weights after conditioning on an event involving the marks.
For this reason, the proof of \eqref{eq:slot} bounds the entire marked clause weight pointwise; for the remaining clauses, the blocker event itself forces $J=1$, which directly determines its probability under the reweighted law.

\paragraph{A finite-round discrepancy.}
To compare the two peeling recursions, set $D_0=0$ in \eqref{eq:peel} and consider a single two-variable clause whose unique true literal lies at the child.
In the full process, the root first enters at round one and the child enters at round two, whereas in the descendant-only process, the child has no incident clauses and already enters at round one.
Accordingly, it is invalid to replace all finite-round full tests simultaneously by their directed counterparts; instead, the proof uses the limiting component for the directed recursion and the full process at finite rounds in \eqref{eq:sand}.

\paragraph{Conditioning on the number of solutions.}
Consider two clauses that share only the pivot and have $2k-2$ private variables.
By inclusion--exclusion, the number of satisfying assignments is $2^{2k-1}-2^k+1$ if the two pivot signs agree, and $2^{2k-1}-2^k$ otherwise.
Conditioning on the larger solution count therefore forces the product of the two pivot signs to be identically one.
Thus, even a lower bound on the parent solution count alone can alter which cross terms vanish, illustrating why \cref{lem:single} extends child errors by zero and drops all parent tests before averaging over literal signs.

\paragraph{Deletion changes the overlap threshold.}
As an illustration, at overlap threshold $1/10$, a sum of spin products equal to $-102$ on $1000$ variables is exceptional.
Extending both assignments by ten identical spins produces an absolute overlap of $92/1010<1/10$, even though the fraction of appended variables satisfies $10/1010<(1/10)/8$.
Using the halved threshold $\theta/2$ in \eqref{eq:basic} handles either sign of the original overlap uniformly.

\paragraph{Conditioning on the size of the child query.}
Recall the parameters $\lambda=1/8$ and $\xi=10^{-6}$ from \cref{sec:long}.
Suppose there is a single pivot clause, with $|R|=k$ and $T=R\setminus\{v\}$.
For a numerator pattern selecting the pivot and one additional slot, conditioning on $|R'|=k-1$ forces all remaining variables of the clause to lie in $T$.
The odd parity set therefore shrinks deterministically, multiplying $\lambda^{|T|}$ by $\lambda^{-1}=8$, whereas its unconditioned expected multiplier is at most $1/4$ for sufficiently large $N$.
This explains why the averaging over the child reservoir is performed in the order specified in \eqref{eq:masteralg}.

Even without conditioning on $|R'|$, treating sorted labels as though they were uniformly random slots can fail.
For example, when $N=10^8$, $k=32$, and $T$ consists of the first $50$ available labels, a uniformly chosen nonpivot slot hits $T$ with probability $50/(N-1)$, whereas the smallest label among the $31$ nonpivot variables hits $T$ with probability $1-\binom{N-51}{31}/\binom{N-1}{31}>5\xi$.

\subsection{Belief propagation on an isolated unicyclic component}\label{sec:unicycle}

The estimate in \cref{pr:finiteBP} requires the queried variables to be chosen independently of the formula.
The example below shows why this assumption is essential, even for a single queried variable chosen solely from the unsigned incidence graph.
The same family of components illustrates an obstruction to applying the complex interpolation method of~\cite{CWZ} directly to the ordinary Bethe quotient for random $k$-SAT.
Throughout Sections~\ref{sec:unicycle}--\ref{sec:unicycle-core}, we assign weight $1-z$ to each violated clause and weight $1$ to each satisfied clause.

Fix integers $k\ge 3$ and $t\ge 1$.
Consider a component in which two all-positive clauses share precisely two variables $x$ and $y$, while $t$ additional all-positive clauses meet the rest of the component only at $x$, with all private variables distinct.
This component has $e=t+2$ clauses and $v=(k-1)e$ variables, and its bipartite incidence graph has exactly one independent cycle.
Indexing Boolean spins by bits $0$ and $1$, set
\[
    w=z/2^{k-2},\quad u=1-w/2,\quad h=u^t,\qquad A=\begin{pmatrix}
        1-w&1\\
        1&1
    \end{pmatrix},\qquad M=\diag(h,1)A^2 .
\]
Here, $h$ denotes a local field only within \cref{sec:unicycle,sec:unicycle-poles}.
Summing out all private variables yields $Z(z)=2^{v-2}T$, where
\[
    T=\tr M=2+h(2-2w+w^2),\qquad D=\det M=hw^2.
\]
Near $z=0$, the ordinary BP Bethe value is $2^{v-2}\Lambda$, where $\Lambda$ is the eigenvalue of $M$ equal to $4$ at $z=0$.
To verify this, first contract all pendant branches using unnormalized messages: eliminate each leaf by summing its two weights against its adjacent factor, so that in the Bethe product its local normalization cancels its incident edge normalization in the unnormalized gauge, and iterate with the induced weights on the remaining boundary.
On the resulting cycle, write $B_j$ for the two-by-two transfer matrices incorporating the local field at their left endpoint.
Choose right and left BP vectors satisfying
\[
    B_j r_{j+1}=\lambda_j r_j,\qquad l_j^{\transpose} B_j=\lambda_j l_{j+1}^{\transpose},\qquad l_j^{\transpose} r_j=1
\]
cyclically; normalizing the left eigenvectors so that $l_j^{\transpose} r_j=1$ forces the same scalar factors $\lambda_j$ in both equations, since $l_j^{\transpose} B_j r_{j+1}=\lambda_j$.
The Bethe product on the cycle is therefore
\[
    \prod_j \frac{l_j^{\transpose} B_j r_{j+1}}{l_j^{\transpose} r_j}=\prod_j\lambda_j,
\]
which equals the eigenvalue $\Lambda$ of the transfer product $M$.
Because this eigenvalue is simple at $z=0$, these identities hold as analytic germs regardless of the message gauge, and the BP marginal probabilities at any variable on the cycle are the diagonal entries of the associated spectral projector $r_j l_j^{\transpose}$ at that variable.

\begin{lemma}\label{lem:cycles-poisson}
    For fixed $k,t$ and fixed density $\alpha>0$, the number of isolated copies of this signed component in $F(k,n,\lfloor\alpha n\rfloor)$ converges in distribution to a Poisson random variable with positive finite mean.
\end{lemma}
\begin{proof}
    At fixed density $\alpha>0$, let $m=\lfloor\alpha n\rfloor$, and let $C$ count isolated copies of this signed component.
    Write $a=2((k-2)!)^2 t!((k-1)!)^t$ for its automorphism count.
    For every fixed integer $j\ge 1$, distinct isolated copies are necessarily disjoint.
    Assigning variables and clause indices to ordered $j$-tuples of copies gives the exact factorial moment
    \[
        \bbE(C)_j=\frac{(n)_{jv}(m)_{je}}{a^j(2^k\binom nk)^{je}} \left(\frac{\binom{n-jv}{k}}{\binom nk}\right)^{m-je} \ \longrightarrow\ \left(\frac{(\alpha k!/2^k)^e \exp(-\alpha kv)}{a}\right)^j .
    \]
    Hence $C$ converges in distribution to a Poisson random variable with positive finite mean.
    For unsigned copies, omit the factor $2^k$ in the formula.
    In particular, any prescribed variable belongs to such a component with probability $O_{k,t,\alpha}(1/n)$.
\end{proof}

\begin{proposition}\label{pr:selected-center}
    Fix a sufficiently large $k$ and $0<\alpha<x_\dagger$, and let $F=F(k,n,\lfloor\alpha n\rfloor)$.
    There exists a variable $v=v(F)$ determined solely by the unsigned incidence graph such that, for every $L=L(n)\to\infty$,
    \[
        \liminf_{n\to\infty} \bbE\left(\ii_{\{Z(F)>0\}} \big(m_F(\{v\})-b_{F,L}(v)\big)^2\right)>0 .
    \]
\end{proposition}
\begin{proof}
    Fix any integer $t\ge 1$ (for instance, $t=1$) in the component family constructed above.
    At $z=1$, the transfer matrix $M$ has strictly positive entries.
    Put $a_0=M_{00}$, so that $M_{11}=2>a_0$ and $M$ has eigenvalues $\lambda_+>\lambda_->0$.
    The exact marginal probability of bit $0$ at the center $x$ is $a_0/T$, whereas free BP at $x$ converges to $(a_0-\lambda_-)/(\lambda_+-\lambda_-)$ by positive transfer iteration in both directions and the formula for the spectral projector.
    Their difference is strictly positive:
    \[
        \frac{(2-a_0)\lambda_-}{T(\lambda_+-\lambda_-)}>0.
    \]
    For example, when $k=3$ and $t=1$, the two probabilities are $15/47$ and $(1-17/\sqrt{2017})/2$, and a positive discrepancy persists for every fixed large $k$.

    Define $v(F)$ as follows: if an isolated unsigned copy of this component exists, select its center using a deterministic rule depending only on clause supports (breaking ties by variable labels); otherwise, set $v(F)=1$.
    By \cref{lem:cycles-poisson} and the independence of literal signs from the unsigned incidence graph, with probability bounded away from zero, at least one isolated unsigned copy exists and all literal signs of the selected copy are positive.
    Moreover, at every positive density covered by \cref{pr:bootstrap}, the full formula $F$ is satisfiable with high probability, in which case the marginal distribution on an isolated component is unaffected by the rest of the formula.
    Consequently, \eqref{eq:finiteBP} fails for this graph-dependent singleton whenever the recursion depth and BP depth $L$ in \eqref{eq:finiteBP} tend to infinity in the permitted range, even though the selector never inspects any literal sign.
    This also rules out moving the maximum over variable labels inside the expectation, whereas the query coming from a fresh independent clause in \cref{sec:thermo-sum} suffers no such selection bias.
\end{proof}

\subsection{The ordinary Bethe quotient near zero}\label{sec:unicycle-poles}

For an isolated component in this family, the ratio of its partition function to its BP Bethe value is $R=T/\Lambda$ near $z=0$.
Eliminating $\Lambda$ via its characteristic equation $\Lambda^2-T\Lambda+D=0$ yields
\begin{equation}\label{eq:unicycleR}
    DR^2-T^2R+T^2=0,\qquad (2DR-T^2)^2=T^2(T^2-4D).
\end{equation}
Set $s=tz/2^{k-1}$, so that $u=1-s/t$.
As $t\to\infty$, $T\to 2(1+e^{-s})$ locally uniformly on compact sets in the $s$-plane.
In a sufficiently small fixed disk around $i\pi$, the limit has a unique simple zero, so Rouch\'e's theorem implies that $T$ has a simple zero at $s=i\pi+o(1)$, where $D\ne 0$.
Any holomorphic continuation of $R$ to that point would therefore vanish.

In fact, no fixed disk about the origin admits a meromorphic continuation of $R$ for every member of this family.
Indeed, take $t$ even.
The two factors $T\pm 2wu^{t/2}$ of the discriminant $T^2-4D$ both converge locally uniformly to $2(1+e^{-s})$, so each has a unique simple zero near $i\pi$.
These two zeros cannot coincide because $wu^{t/2}\ne 0$ near $i\pi$, and at either zero we have $T\ne 0$.
Hence $T^2(T^2-4D)$ has a simple zero at both points.
Since a meromorphic square cannot possess a simple zero, the second identity in \eqref{eq:unicycleR} rules out even a meromorphic continuation of $R$ on any disk about the origin containing either point.

\paragraph{A sign comparison for the full quotient.}
On the same unsigned component with even $t$, reverse the center signs of exactly half of the $t$ pendant clauses.
The transfer matrix then becomes $u^{t/2}A^2$, whose scalar prefactor cancels from the quotient $R$, leaving the same nonvanishing analytic germ on a fixed small disk for all even $t$.
Now fix any density $\alpha>0$ and any disk of positive radius centered at the origin, and choose a sufficiently large even $t$ so that a simple zero of the discriminant constructed above lies inside both this disk and the disk of analyticity for the balanced signing.
Condition on the unsigned formula containing an isolated copy (chosen deterministically by labels) and on all literal signs outside that copy.
Each of the two prescribed signings on the copy has conditional probability $2^{-ke}$, and under the ordinary multiplicative Bethe normalization the outside quotient germ is identical and nonvanishing at the origin.
If both full quotients admitted meromorphic continuations to the fixed disk, then their ratio would provide a meromorphic continuation of the ratio of the two component germs, a contradiction.
Therefore, meromorphic continuation fails with $\liminf_{n\to\infty}$ probability at least $2^{-ke}(1-\exp(-\muUns))>0$, where $\muUns$ is the limiting mean number of isolated unsigned copies.
The same argument remains valid if only tree components are removed, although it does not preclude either a normalization that treats the two signings differently from ordinary Bethe or an algorithm operating on the remaining core.

\subsection{Exact elimination and the giant component}\label{sec:unicycle-core}
Classify each connected component of the incidence graph by its cyclomatic rank (the number of edges minus vertices plus one), so that rank zero includes isolated free variables and trees.
Along any tree branch, maintain a two-entry vector $u_v$ at each variable $v$ by multiplying incoming weights separately for each bit.
For a clause whose already eliminated neighbors $v$ have falsifying bits $f_v$, compute
\[
    A_c=\prod_v(u_v(0)+u_v(1)),\qquad B_c=\prod_v u_v(f_v).
\]
Its induced factor table on the remaining variables equals $A_c-zB_c$ when all remaining literals are false, and $A_c$ otherwise.
For a tree, sum at the last variable.
For a rank-one component, strip all leaves down to the unique cycle and take the trace of the product of the remaining two-by-two clause tables, inserting each diagonal variable weight once.
At higher rank, applying the same leaf-stripping elimination down to the incidence two-core preserves all remaining factor tables together with their overall scales without performing any division.
All of these steps take linear arithmetic time for a single evaluation of $z$, and at $z=1$ all intermediate partial counts have polynomial bit length.

Consequently, every connected component of rank at most one can be evaluated exactly.
The following modification of \cref{alg:count} incorporates this preprocessing while preserving the random-input guarantee: identify all components of rank at most one in the final input formula, evaluate them exactly at $z=1$, and retain in the telescoping product only those increments whose newly added clause belongs to an unextracted component.
Replace the initial factor $2^n$ by $2^{\nRem}$ times the exact count of the extracted components, where $\nRem$ is the number of unextracted variables, while keeping the original prefixes, reservoirs, depths, and budgets for all retained queries.
The resulting telescoping identity follows from component factorization at every prefix.
Because the uniform event of \cref{sec:bits} already controls every increment before component selection, the same bound on the sum of absolute logarithmic errors remains valid.
By contrast, applying the random-input theorem directly to the selected residual formula would require a separate distributional analysis.

\begin{proposition}\label{pr:message-poles}
    Fix $k\ge 3$, $\alpha\ge 1$, and $\delta>0$, and let $F=F(k,n,\lfloor\alpha n\rfloor)$.
    With high probability, after all components of rank at most one are removed, some normalized BP message has a pole in $\{z:|z|<\delta\}$.
\end{proposition}
\begin{proof}
    First expose the initial $\lfloor 0.9n\rfloor$ clauses.
    The probability that there exists a cut with at least $n/4$ variables on each side and no crossing clause is at most $2^n(7/16)^{\lfloor 0.9n\rfloor}=o(1)$, since $(3/4)^k+(1/4)^k\le 7/16$ for $k\ge 3$.
    On the complementary event, grouping smaller components if necessary shows that some connected component $G$ contains more than $3n/4$ variables.
    Moreover, by a first and second moment calculation on the indicators of variable isolation, the set $I$ of variables still isolated after $\lfloor 0.9n\rfloor$ clauses has size $(e^{-0.9k}+o(1))n$ with high probability.

    In the remaining $m'=\lfloor\alpha n\rfloor-\lfloor 0.9n\rfloor$ clauses, index a pattern solely by its center and $t$ sets of $k-1$ distinct leaf variables in $I$ (summing over all choices of the $r=t+1$ distinct clause indices, modulo fixed symmetries): it occurs if those $t$ all-positive star clauses on the $s_0=1+t(k-1)$ variables of $I$ and one all-positive attaching clause on that center and $k-1$ variables of $G$ appear among the remaining $m'$ clauses, and no other remaining clause touches any of the $s_0$ variables in $I$.
    Conditional on the first $\lfloor 0.9n\rfloor$ clauses (on the high-probability events for $G$ and $I$), the expected count of such patterns is $\Theta_{k,t,\alpha}(n)$: choosing the star variable labels and clause indices contributes order $n^{s_0+r}$ choices, each star clause has probability of order $n^{-k}$, the attaching clause has probability of order $n^{-1}$, and the avoidance requirement on the remaining clauses has probability bounded away from zero.
    Two distinct patterns intersecting in $I$ are mutually incompatible, whereas for two patterns disjoint in $I$, summing over disjoint tuples of $r$ clause indices gives a ratio of joint probability to product of marginal probabilities at most $\frac{(m')_{2r}}{(m')_r^2}\frac{A(2s_0)^{m'-2r}}{A(s_0)^{2(m'-r)}}=1+O(1/n)$, where $A(s)=\binom{n-s}{k}/\binom{n}{k}$ (and their attaching variables in $G$ are unrestricted relative to each other).
    Hence the conditional variance is $O(n)$, so by Chebyshev's inequality linearly many such patterns exist with high probability.
    Each attachment raises the cyclomatic rank of $G$ by $k-2\ge 1$, so with high probability the resulting giant component has rank at least two and survives rank-one elimination.

    With $u=1-z/2^{k-1}$ as in \cref{sec:unicycle}, in any such attached star the tree forces the normalized BP message from the center to the attaching clause for bit $0$ to equal $u^t/(1+u^t)$.
    This rational function has a pole at $u=e^{i\pi/t}$, which corresponds to $z$ of modulus $2^{k-1}|1-e^{i\pi/t}|$.
    Given any $\delta>0$, choosing a sufficiently large fixed $t$ first and then letting $n\to\infty$ establishes the message pole with high probability.
\end{proof}

In contrast, eliminating the star without normalizing messages produces an attaching factor proportional to
\[
    (1+u^t)-zu^t\ii_{\{\text{all remaining literals are false}\}},
\]
which remains a polynomial even at the pole of the individual message.
This argument leaves open whether the Bethe quotient on the remaining core admits a uniform disk of analyticity around the origin.

\section{Residual Cluster Counts, Size Spectrum, and Power Sums}\label{sec:residual}

This appendix studies exact counting of residual cluster formulas under a moment condition, and then estimates the number of clusters of each size and the resulting cluster power sums at fixed density offsets above $x_*$.

\subsection{Counting solutions of residual formulas}
We continue to work in the density range $0\le c\le 2$ of \cref{sec:geometry}.
Exact enumeration by connected components counts the solutions of a cluster efficiently whenever all connected components of its residual formula are small.
The following theorem provides a sufficient moment condition ensuring that this property holds simultaneously for all clusters of sufficiently large mass.

For any formula $F$ (even outside the geometric event of \cref{th:core}), let $z_G(F)$ denote the number of solutions whose \emph{exact} signed core is $G$, and define
\[
    Y_s(F)=\sum_G z_G(F)^s,\qquad w_G=z_G/Z,\qquad D_s=Y_s/Z^s=\sum_G w_G^s,\qquad 0<s\le 1,
\]
where the normalized quantities are defined for $Z>0$ and all sums range over positive terms only.
In the one-step replica symmetry breaking (1RSB) heuristic, $s$ plays the role of the Parisi parameter, though these finite sums are defined independently of that interpretation.

For any signed partial assignment $G$, set $W=[n]\setminus G$, and let $L_G$ be the maximum connected component size in the graph on $W$ joining pairs of variables that co-occur in a residual clause after substituting $G$ (with $L_G=0$ when $W=\varnothing$, and retaining this definition even if an empty residual clause is produced).
Component enumeration computes the exact residual count, together with a witness if one exists, in time $\poly(n+|F|)2^{L_G}$, whereas the bound $|W|\le bn$ alone still permits exponential complexity.

\paragraph{A sufficient moment condition.}
Fix $s\in(0,1]$ and $A\ge 1$.
Let $H_*(F)>0$ be a (possibly noncomputable) normalizer depending on $F$ only through its multiset of clauses (i.e., invariant under clause reordering), and define the capped cluster weight
\[
    U_G(F)=\min\bigl(1,(z_G(F)/H_*(F))^s\bigr).
\]
Assume that there exists a constant $\ell\ge 0$ such that, for every formula $F$ and every single added clause $a$,
\begin{align}
    H_*(F+a)&\ge e^{-\ell}H_*(F),\qquad \rho=128 k^2 b e^{s\ell}<1, \label{eq:lip}\\
    \bbE_{\poiModel}\sum_{G:\,|G|\ge(1-b)n} U_G(F)&\le n^A , \qquad \Prb_{M}\bigl(0<H_*(F)\le n^A Z(F)\bigr)=1-o(1). \label{eq:moment}
\end{align}
Here, $\bbE_{\poiModel}$ refers to a Poisson clause count of mean $M$, while $\Prb_M$ refers to the model with exactly $M$ clauses.
The cap guarantees that every core contributes at most one to the expectation in \eqref{eq:moment}, even when a cluster is exceptionally large.
All parameters may depend on $k,x,s$; for instance, $\ell\le k/4$ suffices for the second inequality in \eqref{eq:lip} once $k$ is sufficiently large.
Whether such a normalizer exists above the Bethe threshold remains an open problem.

\begin{theorem}[Residual size under a moment condition]\label{th:tail}
    Under \eqref{eq:lip}--\eqref{eq:moment}, with high probability at fixed clause count $M$, simultaneously for all integers $j\ge 1$,
    \[
        D_s\le n^B,\qquad \sum_{G:L_G\ge j} w_G^s\le n^B \rho^{(j-1)/2},\qquad B=2A+4 .
    \]
    In particular, on this single high-probability event, every cluster of weight $w_G\ge u$ (for every $0<u\le 1$) has a residual formula that can be counted exactly in time polynomial in $n/u$.
\end{theorem}
\begin{proof}
    Throughout the proof, fix a signed partial assignment $G$ with $|W|\le bn$.
    Call a clause \emph{eligible} if it has no true literal in $G$ and contains at least two variables of $W$.
    We first bound how $U_G$ behaves upon inserting eligible clauses.

    Inserting an eligible clause cannot increase $z_G$: deleting the added clause from any solution of the augmented formula with exact core $G$ preserves all internal supports of $G$, and clause deletion can never enlarge the largest internally supported set of a given assignment, so the solution already had exact core $G$ before insertion.
    Combining this monotonicity with \eqref{eq:lip} shows that, for any eligible clauses $a_1,\ldots,a_t$,
    \begin{equation}\label{eq:core-insertion}
        U_G(F+a_1+\cdots+a_t)\le e^{s\ell t}U_G(F).
    \end{equation}

    \paragraph{A tree witnessing a large component.}
    Suppose the residual graph on $W$ contains a connected component of size at least $j\ge 2$, and explore this component starting from a root variable.
    Each newly used eligible clause connects one previously discovered parent variable in $W$ to $r$ newly discovered child variables in $W$, where $1\le r\le k-1$ (since a $k$-clause contains at most $k-1$ variables besides the parent).
    Retain each used clause once, and on the final step retain only enough new children to reach exactly $j$ variables.
    This yields a rooted plane tree with $j$ variable vertices and $t\le j-1$ distinct clause vertices alternating by level, in which each clause vertex has $r\in[1,k-1]$ children (extra incidences are ignored).
    Summing the standard plane-tree bound $4^{v_0-1}$ over total vertex counts $v_0\le 2j-1$ yields at most $16^j$ possible tree shapes, and there are at most $n(bn)^{j-1}$ ways to assign distinct variable labels from $W$.

    \paragraph{Probability of a fixed tree.}
    For specified distinct parent and $r$ child variables in $W$ with $1\le r\le k-1$, set $m_0=k-r-1\ge 0$.
    In the Poisson model of mean $M$, the intensity of eligible clauses containing these $r+1$ designated variables is at most
    \begin{equation}\label{eq:residual-intersection}
        M(k/n)^{r+1}\left(\frac{1+b}{2}\right)^{k-r-1} \le 2(2k)^{r+1}n^{-r}.
    \end{equation}
    Indeed, by sampling without replacement, the probability of including the $r+1$ designated variables is at most $(k/n)^{r+1}$, after which the remaining fraction of variables belonging to $W$ is at most $b$.
    Conditional on including the designated variables, the probability that none of the $m_0=k-r-1\ge 0$ remaining positions yields a true literal in $G$ equals $\bbE\bigl[2^{-m_0}\prod_{i=1}^{m_0}(1+\ii_{\{v_i\in W\}})\bigr]$; expanding the product and bounding every $a$-fold joint inclusion probability by $b^a$ gives $((1+b)/2)^{m_0}$, establishing \eqref{eq:residual-intersection}.

    Now fix a labeled witness tree and order its $t$ clause vertices deterministically.
    Let $F$ have a Poisson number of clauses of mean $M$, and let $a_1,\ldots,a_t$ be independent fresh clauses.
    For any nonnegative function $\varphi$ depending on the formula only through its multiset of clauses and the ordered tuple of marked clauses, the Mecke identity for the Poisson process gives
    \begin{align*}
        &\bbE_{\poiModel}\sum_{i_1,\ldots,i_t\ \distinct} \varphi(F;C_{i_1},\ldots,C_{i_t})\\
        &\qquad=M^t\,\bbE_{\poiModel,a_1,\ldots,a_t} \varphi(F+a_1+\cdots+a_t;a_1,\ldots,a_t),
    \end{align*}
    where $C_i$ denotes the $i$-th clause (this holds directly because multiplying the Poisson weight at $m$ by the falling factorial $(m)_t$ produces $M^t$ times the Poisson weight at $m-t$, even when clause values repeat).
    Apply this identity to the product of $U_G$ and the indicators that the $t$ selected clauses are eligible and contain their prescribed variable sets, and then apply \eqref{eq:core-insertion} before integrating over $a_1,\ldots,a_t$.
    Since $1\le r\le k-1$, the right-hand side of \eqref{eq:residual-intersection} is at most $(8k^2/n)^r$ for every clause vertex.
    Using $\sum r=j-1$ and $t\le j-1$, summing over all labeled witness trees yields
    \[
        \bbE_{\poiModel}\!\left(U_G\ii_{\{L_G\ge j\}}\right) \le 16^j n(bn)^{j-1}\left(\frac{8 k^2 e^{s\ell}}{n}\right)^{j-1} \bbE_{\poiModel}U_G =16n\rho^{j-1}\bbE_{\poiModel}U_G .
    \]
    The bound also holds trivially for $j=1$, and note that this argument requires no conditional independence of residual clauses given a solution core.

    \paragraph{Simultaneous control over the cores.}
    Sum the preceding estimate over all signed partial assignments $G$ with $|G|\ge(1-b)n$ and condition back to exactly $M$ clauses at a multiplicative cost of $O_k(\sqrt n)$.
    By \eqref{eq:moment} and Markov's inequality applied at thresholds $n^{A+4}\rho^{(j-1)/2}$, the total failure probability across all $j\ge 1$ is at most $O_k(n^{-5/2})\sum_{j\ge 1}\rho^{(j-1)/2}=o(1)$.
    Apply Markov's inequality as well to the unrestricted sum $\sum_{|G|\ge(1-b)n}U_G$ at threshold $n^{A+4}$ in order to cover empty residuals.
    Intersect with the high-probability events of \cref{th:core} and \eqref{eq:moment}.
    On this intersection, we have $w_G^s=(z_G/Z)^s\le n^{As}U_G$ regardless of whether $z_G/H_*$ lies below or above the cap (since $w_G\le 1\le n^{A}$), yielding both displayed bounds with $B=2A+4$.
    Finally, if $w_G\ge u$ and $L_G>0$, then $u^s\le w_G^s\le n^B\rho^{(L_G-1)/2}$, which rearranges to
    \[
        L_G\le 1+\frac{2(B\log n+s\log(1/u))}{\log(1/\rho)},
    \]
    giving exact residual counting in time $\poly(n/u)$.
\end{proof}

\paragraph{Choice of the normalizer.}
For $s=1$ and the annealed normalizer $H_*(F)=2^n(1-p)^{|F|}$, the expectation of the uncapped sum over all signed cores equals one identically; however, whenever $Z$ is exponentially smaller than this annealed scale with high probability, the second condition in \eqref{eq:moment} fails.
Conversely, setting $H_*=Z$ can vanish and need not satisfy the stability inequality \eqref{eq:lip}.
This illustrates why knowing only the limiting free entropy does not suffice for \cref{th:tail}: the condition \eqref{eq:moment} requires an instance-dependent normalizer that controls the upper bound $H_*(F)/Z(F)\le n^A$ with high probability, controls the capped power sum in the Poisson model, and remains stable under clause insertion via \eqref{eq:lip}.

\subsection{Cluster size and entropy}\label{sec:spectrum}
Estimates on the number of clusters of each size identify an explicit range of exponents $s$ for which the normalized power sum $D_s$ is exponentially large.
Throughout the remainder of this appendix, fix $0<\delta<\log 2-\tfrac12$ first and set
\[
    x_*=2^k\log 2-\tfrac32\log 2,\quad x=x_*+\delta,\quad f=\log 2-\delta,\quad h=f-\tfrac12,
\]
so that $f_{\ann}=p(f+O(p))$.
All limiting inequalities below hold with high probability as $n\to\infty$ for every sufficiently large fixed $k$, where $o_k(1)$ indicates a slack that can be made arbitrarily small by choosing $k$ sufficiently large first.
Let $U_\sigma$ count the variables having no supporting clause under $\sigma$, and define
\[
    a_G=\frac{\log z_G}{pn\log 2},\quad I(a)=1-a+a\log a,\quad g(a)=I(a)+a\log 2=1-a+a\log(2a),
\]
with the convention $0\log 0=0$.
Under the planted law, $I(a)$ governs the large-deviation rate for the number of free variables in a solution; counting clusters requires dividing the number of solutions by their cluster size, which accounts for the additional $a\log 2$ term in $g(a)$.

\begin{lemma}\label{le:entropy}
    For every fixed $\eta>0$ and all sufficiently large $k$, with high probability every solution $\sigma$ and its exact signed core $G$ satisfy
    \[
        U_\sigma\le 4pn,\qquad |\log_2 z_G-U_\sigma|\le\eta pn .
    \]
\end{lemma}
\begin{proof}
    Assume without loss of generality that $0<\eta<1$.
    Fix an assignment $\sigma$ and consider the planted Poissonized formula from the proof of \cref{le:sparse}.
    By Poisson thinning,
    \[
        U_\sigma\sim\Bin\left(n,e^{-Mkp/(n(1-p))}\right), \qquad e^{-Mkp/(n(1-p))}=p(1+O(kp)+o_n(1)).
    \]
    By the Chernoff bound, the planted probability that $U_\sigma>4pn$ is at most $\exp\bigl(-(I(4)+o_k(1)+o_n(1))pn\bigr)$.
    Since $I(4)>f$, multiplying by $O_k(\sqrt n)$ to condition on $M$ clauses and by $\bbE Z$ to sum over all assignments still yields $o(1)$.

    \paragraph{Lower bound on the cluster size.}
    As in the proof of \cref{mass:le:free}, let $S$ be the set of all zero-support variables under $\sigma$.
    In the Poisson experiment, $S$ depends only on clauses with a unique true literal, whereas clauses with two or more true literals form an independent Poisson process.
    Conditional on $S$ with $|S|\le 4pn$, the number of clauses with at least two true literals whose true literals all lie in $S$ is Poisson with mean at most
    \[
        \frac{Mp}{1-p}\sum_{r=2}^k \binom{k}{r}(|S|/n)^r =O(k^2p^2 n).
    \]
    By the Poisson tail bound $(e\,\mean/(\eta pn))^{\eta pn}$, its upper tail at $\eta pn$ is at most $\exp(-3pn)$ for sufficiently large $k$.
    Outside this tail event, reserve one variable with a true literal from each such clause (ignoring repetitions).
    On the high-probability event of \cref{th:core}, flipping any subset of the unreserved variables in $S$ preserves satisfiability and stays within the same cluster since $|S|\le 4pn<\theta n$.
    The probability that this lower bound fails for some solution in the original model is at most $O_k(\sqrt n)\bbE Z\exp(-3pn)+o(1)$, where the $o(1)$ term accounts for solutions with $U_\sigma>4pn$ and failure of \cref{th:core}.

    \paragraph{Upper bound on the cluster size.}
    Let $T$ be the set of variables that vary across the cluster of $\sigma$.
    On the event of \cref{th:core}, $|T|\le bn$, and every $\sigma$-supporting clause of a variable in $T$ must contain a second variable of $T$ (otherwise its variable would be frozen throughout the cluster).
    Because $T$ depends on the entire formula, we bound the probability that \emph{any} subset $Y$ of size at most $bn$ has no external supporting clauses yet contains at least $\eta pn$ variables that have a supporting clause under $\sigma$.

    For a fixed subset $Y$ of size $yn\le bn$, conditioning on the unique true position and taking a union bound over the remaining $k-1$ positions shows that the number of clauses supporting a variable of $Y$ with all other variables outside $Y$ is Poisson with mean at least
    \[
        \frac{Mkp}{1-p}\,y(1-2ky) \ge ny(k\log 2-o_k(1)-o_n(1)).
    \]
    Independently, supporting clauses of variables in $Y$ that intersect $Y$ a second time form a Poisson process of mean at most $O(k^2 y^2 n)\le O(k^2 p^{3/2}n)$.
    Having at least $\eta pn$ supported variables in $Y$ with no external supports requires at least $\eta pn$ clauses from this second process, an event of probability at most $\exp(-6pn)$ for sufficiently large $k$.
    Meanwhile, for each fixed size $yn$, summing the probability of having no external support over all $\binom{n}{yn}$ subsets $Y$ yields at most
    \[
        \exp\Bigl(ny\bigl(\log(ep/y)+o_k(1)+o_n(1)\bigr)\Bigr)\le\exp(2pn),
    \]
    using that $\max_{y>0} y\log(ep e^v/y)=pe^v$.
    By independence of the two Poisson processes, taking a union bound over subsets, sizes, and assignments bounds the overall failure probability by
    \[
        O_k(\sqrt n)\bbE Z\cdot n\exp(2pn-6pn)=o(1).
    \]
    Consequently, simultaneously for every solution $\sigma$, at most $\eta pn$ variables of $T$ are supported under $\sigma$, whence $z_G\le 2^{|T|}\le 2^{U_\sigma+\eta pn}$.
\end{proof}

\subsection{Counting clusters according to their size}\label{sec:cluster-counts}

\begin{proposition}\label{pr:spectrum}
    For every fixed closed interval $J\subset[0,5]$, every $\xi>0$, and all sufficiently large $k$, with high probability,
    \begin{equation}\label{eq:sigma}
        \#\{G:z_G>0,\ a_G\in J\} \le \exp\Bigl(pn\bigl(\sup_{a\in J}(f-g(a))+\xi\bigr)\Bigr).
    \end{equation}
    Moreover, all nonempty clusters satisfy $a_G\le 5$ with high probability; in particular, a strictly negative exponent in \eqref{eq:sigma} rules out clusters with $a_G\in J$.
\end{proposition}
\begin{proof}
    Fix $\eta>0$ to be chosen shortly, and partition $J$ into finitely many closed subintervals $[u,v]$ of length at most $\eta$ (allowing singletons).
    Let $N_{u,v}$ count solutions $\sigma$ satisfying $U_\sigma/(pn)\in[u-\eta,v+\eta]$.
    On the event of \cref{le:entropy}, every cluster with $a_G\in[u,v]$ contains at least $2^{upn}$ such solutions, so
    \[
        \#\{G:z_G>0,\ a_G\in[u,v]\}\le 2^{-upn} N_{u,v}.
    \]
    Applying the binary relative entropy bound in the planted Poisson experiment and summing over the at most $n+1$ possible values of $U_\sigma$ bounds $\bbE N_{u,v}$ by
    \[
        O_k(\sqrt n)\exp\!\Biggl(pn\biggl(f- \inf_{a\in[u-\eta,v+\eta]\cap[0,6]}I(a)+o_k(1)+o_n(1)\biggr)\Biggr),
    \]
    where the expansion of the binary relative entropy divided by $p$ is uniform on $[0,6]$ (including at zero) and the polynomial factor from summing over $U_\sigma$ is absorbed into $o_n(1)$.
    Choose $\eta\in(0,1)$ small enough that the oscillation of $I$ over any subinterval of $[0,6]$ of length at most $2\eta$, plus $\eta\log 2$, is at most $\xi/4$ (note that every $a'\in[u-\eta,v+\eta]$ lies within distance $2\eta$ of $u$).
    By Markov's inequality, for sufficiently large $k$, with high probability
    \[
        2^{-upn} N_{u,v}\le \exp\Bigl(pn\bigl(\sup_{a\in[u,v]}(f-g(a))+\xi/2\bigr)\Bigr)
    \]
    simultaneously across all subintervals.
    Summing these finitely many bounds and intersecting with \cref{le:entropy} establishes \eqref{eq:sigma}, while \cref{le:entropy} with $\eta<1$ directly implies $a_G\le 5$ for all nonempty clusters.
\end{proof}

\begin{theorem}[Cluster counts and power sums]\label{th:small}
    Let $a_+\in(1/2,1)$ denote the unique upper root of $g(a_+)=f$.
    With high probability,
    \begin{align}
        \frac{\log\#\{G:z_G>0\}}{pn}&=h+o_k(1), \label{eq:num}\\
        h+\tfrac12\log 2-o_k(1)\le \frac{\log Z}{pn}&\le a_+\log 2+o_k(1), \label{eq:zup}\\
        \frac{\log D_s}{pn}&\ge h-s(a_+-1/2)\log 2-o_k(1) \qquad(0\le s\le 1), \label{eq:smin}
    \end{align}
    where at $s=0$ each nonempty cluster receives weight one.
    Furthermore, for every fixed $\eta>0$, the fraction of nonempty clusters with $|a_G-1/2|\ge\eta$ is exponentially small in $pn$ for sufficiently large $k$.
\end{theorem}
\begin{proof}
    Observe that $g'(a)=\log(2a)$, so $g$ achieves its unique minimum at $g(1/2)=1/2$ and is strictly increasing on $[1/2,5]$.
    \Cref{pr:spectrum} immediately yields the upper bound in \eqref{eq:num}; moreover, for any fixed $\eta\in(0,5-a_+]$, applying \cref{pr:spectrum} on $[a_++\eta,5]$ with an auxiliary tolerance $\xi'\in(0,g(a_++\eta)-f)$ rules out clusters with $a_G\ge a_++\eta$ with high probability (and for $\eta>5-a_+$ this holds trivially since $a_G\le 5$).
    Now fix any $\eta\in(0,1/2)$ and $\xi>0$.
    To prove the upper bound in \eqref{eq:zup}, we split the clusters at $a_+$.
    On $[0,a_+]$, since $I'(a)=\log a<0$ for $a\in(0,a_+]\subset(0,1)$, the exponent $f-g(a)+a\log 2=f-I(a)$ is strictly increasing and attains its maximum $f-I(a_+)=a_+\log 2$ at $a_+$; partitioning $[0,a_+]$ into finitely many closed bins of mesh at most $\eta$ and bounding each cluster size by the upper endpoint of its bin yields
    \[
        \sum_{G:\,a_G\le a_+} z_G\le \exp\Bigl(pn\bigl(a_+\log 2+\eta\log 2+\xi+o_n(1)\bigr)\Bigr)
    \]
    with high probability.
    For the remaining range $a_G>a_+$, monotonicity of $g$ on $[a_+,5]$ gives $\sup_{a\in[a_+,5]}(f-g(a))=f-g(a_+)=0$, so \cref{pr:spectrum} implies that $\#\{G:z_G>0,\,a_G\in[a_+,5]\}\le\exp(\xi pn)$ with high probability.
    Combining this with the exclusion of $a_G\ge a_++\eta$ yields
    \[
        \sum_{G:\,a_G>a_+} z_G\le \exp(\xi pn)\,2^{(a_++\eta)pn}=\exp\Bigl(pn\bigl(a_+\log 2+\eta\log 2+\xi\bigr)\Bigr)
    \]
    with high probability.
    Adding the two bounds and letting $\eta,\xi\downarrow 0$ proves the upper bound in \eqref{eq:zup}.

    \paragraph{Lower bound on the number of clusters.}
    The matching lower bound in \eqref{eq:num} follows from the satisfiability threshold.
    Fix $0<\xi<h$ and append $t=\lfloor(x+h-\xi/3)n\rfloor-M$ fresh independent clauses.
    Because
    \[
        x+h-\xi/3=2^k\log 2-(1+\log 2)/2-\xi/3,
    \]
    the augmented formula remains satisfiable with high probability by \cref{sec:model}.
    Conditional on the original formula on the event of \cref{th:core}, a cluster survives only if none of the $t$ fresh clauses lies entirely inside its core with all literals falsified.
    Each fresh clause falsifies a given core with probability at least $p(1-2b)^k$ for sufficiently large $n$.
    If fewer than $\exp\bigl((h-\xi)pn\bigr)$ clusters were present, then by a union bound over clusters the conditional probability of satisfiability would be at most
    \[
        \exp\bigl((h-\xi)pn-tp(1-2b)^k\bigr)=o(1)
    \]
    for sufficiently large $k$.
    Averaging over the original formula yields the lower bound in \eqref{eq:num}, without requiring independence of survival across distinct clusters.

    \paragraph{Lower bounds on the count and the power sums.}
    For every fixed $\eta\in(0,1/2)$ (which implies the claim for all fixed $\eta>0$ by monotonicity), because $g$ attains a strict minimum at $a=1/2$, applying \eqref{eq:sigma} to $[0,1/2-\eta]$ and $[1/2+\eta,5]$ with $\xi$ smaller than the strict gap proves that only an exponentially small fraction of clusters have $|a_G-1/2|\ge\eta$.
    In particular, exponentially many clusters satisfy $a_G\ge 1/2-\eta$; summing their sizes $z_G$ yields the lower bound in \eqref{eq:zup}, and summing $z_G^s$ over the same clusters gives
    \[
        \frac{\log Y_s}{pn} \ge h+s(1/2-\eta)\log 2-o_k(1).
    \]
    Combining this with $D_s=Y_s/Z^s$ and the upper bound in \eqref{eq:zup} proves \eqref{eq:smin}, since $\eta>0$ was arbitrary and $s\in[0,1]$.
\end{proof}

\subsection{Small exponents in the tilted distribution}\label{sec:tilted-exponents}
Define the two critical exponents
\[
    s_-=\frac{h}{(a_+-1/2)\log 2},\qquad \sTan=\frac{g'(a_+)}{\log 2}=\log_2(2a_+).
\]
For every fixed $0\le s<s_-$, \cref{th:small} gives $D_s\ge e^{\kappa pn}$ for some constant $\kappa>0$ with high probability.
Under the tilted cluster law $r_G=z_G^s/Y_s=w_G^s/D_s$, for any fixed $C>0$,
\[
    \sum_{G:w_G\ge n^{-C}} r_G\le n^C e^{-\kappa pn},
\]
so polynomially many independent draws from this tilt miss all clusters of inverse-polynomial mass with high probability, and the polynomial bound $D_s\le n^B$ of \cref{th:tail} cannot hold in this regime.
By strict convexity of $g$, we have $s_-<\sTan$, since $s_-\log 2$ is the secant slope of $g$ over $[1/2,a_+]$ whereas $\sTan\log 2$ is its derivative at $a_+$.
The maximizer of $f-g(a)+sa\log 2$ over $0\le a\le a_+$ first reaches the upper endpoint $a_+$ at $s=\sTan$; note that this calculation applies only to the upper bound in \eqref{eq:sigma} and yields neither a matching lower bound across all cluster sizes nor polynomial control of $D_s$ for $s\ge\sTan$.

\begin{table}[htbp]
    \centering
    \begin{tabular}{c|cccc}
        $\delta$ & $0.01$ & $0.05$ & $0.075$ & $0.10$\\ \hline
        $a_+$ & $0.9854$ & $0.9235$ & $0.8812$ & $0.8349$\\
        $s_-$ & $0.5443$ & $0.4876$ & $0.4472$ & $0.4013$\\
        $\sTan$ & $0.9788$ & $0.8852$ & $0.8175$ & $0.7396$
    \end{tabular}
    \caption{Values of the upper root and the two slopes, rounded to four decimal places.}
    \label{tab:cluster-slopes}
\end{table}
For example, by Table~\ref{tab:cluster-slopes}, at $\delta=0.10$ the exponent $s=0.4$ lies strictly below $s_-$.
Equation~\eqref{eq:zup} also yields a strict free-entropy loss relative to $f$ whenever $\delta>0$, because $f-a_+\log 2=I(a_+)>0$.
By \eqref{eq:tree}, $B(x)=f_{\ann}(x)+O(k^3p^2)$, and hence for each fixed $\delta\in(0,\log 2-1/2)$ and sufficiently large $k$,
\[
    \Prb\Bigl(0<Z\le \exp\bigl(n(B(x)-p I(a_+)/2)\bigr)\Bigr)\longrightarrow 1 .
\]
This exhibits an explicit deficit at the Bethe scale independently of the asymptotic expansion of $x_\dagger$ in \cref{pr:location}.

\section{Cluster Recovery from Counting and Pair-Correlation Sensitivity}\label{sec:recover}
In the first three subsections, we work in the density regime $x\in[2^k\log 2-2,2^k\log 2]$ of \cref{sec:geometry} with $k$ sufficiently large (so that $x\ge 1$ and the geometric event of \cref{th:core} holds with high probability).
Accurate estimates of pair correlations suffice to recover the signed cores of all clusters carrying constant mass; as a consequence, even a relative counter succeeding with high probability at a single fixed density produces a polynomial-size list containing all heavy cores.
In the final subsection, we prove that at fixed additive offsets above $x_*$, both the pair-correlation matrix and a single clause increment are sensitive to replacing even one random clause.

\subsection{From pair correlations to a list of signed cores}
Write $\mu_G$ for the uniform distribution on a nonempty cluster $G$, and let $\nu=\sum_G r_G\mu_G$ be any convex combination of cluster measures with nonnegative weights summing to one.
Define the uncentered normalized second-moment matrix
\[
    T=\frac1n\bbE_\nu(\sigma\sigma^{\transpose}),\qquad T\succeq 0,\quad \tr T=1 .
\]
In particular, the weights $r_G$ need not coincide with the uniform cluster masses $w_G$.
The proposition below holds on the geometric event of \cref{th:core}.

\begin{proposition}\label{pr:net}
    Given a formula $F$ and a rational symmetric matrix $\widehat T$ satisfying $\|\widehat T-T\|_{\op}\le\gamma$, there exists a deterministic algorithm running in time polynomial in $n$ and the bit-length of $(F,\widehat T)$ that outputs a polynomial-size list containing the exact signed core of every cluster with $r_G>0$ satisfying
    \begin{equation}\label{eq:spectral}
        \frac{1/(d_0+1)+2\gamma+1/n}{r_G}+4b <\theta/32,\qquad d_0=\left\lfloor\frac{\log n}{\log\log n}\right\rfloor .
    \end{equation}
    This holds on the geometric event of \cref{th:core} for all sufficiently large $n$ (the output list may also contain invalid candidates).
\end{proposition}
\begin{proof}
    We first compute an exact rational orthogonal matrix $U$ and a rational diagonal matrix $\Lambda$ with nonincreasing diagonal entries satisfying $\|\widehat T-U\Lambda U^{\transpose}\|_{\op}\le 1/(4n)$ in deterministic time polynomial in $n$ and $\operatorname{bit}(\widehat T)$.
    Set $B_*=1+\sum_{i,j}|\widehat T_{ij}|$, an easily computed rational satisfying $B_*\ge 1+\|\widehat T\|_{\Frob}$ and $\operatorname{bit}(B_*)=O(\operatorname{bit}(\widehat T)+\log n)$.
    Initialize $A\gets\widehat T$ and $Q\gets I$, maintaining both matrices as integer arrays over positive integer common denominators.
    Let $R$ denote the off-diagonal Frobenius norm of $A$.
    While $R>1/(4n)$, select an off-diagonal entry $a$ of $A$ of maximum modulus (so $|a|\ge R/n>1/(4n^2)$) and perform an exact rational Jacobi plane rotation on its two coordinates using
    \[
        (\cos\vartheta,\sin\vartheta)=\left(\frac{1-t^2}{1+t^2},\,\frac{2t}{1+t^2}\right),\qquad t=\tan(\vartheta/2)\in[0,1].
    \]
    Denoting the two diagonal entries of the pivot $2\times 2$ block by $d_1,d_2$, the rotated pivot entry $a'(t)=a\cos(2\vartheta)+\tfrac12(d_2-d_1)\sin(2\vartheta)$ satisfies $a'(0)=a$, $a'(1)=-a$, and $|da'/dt|\le 2\sqrt 2\|A\|_{\Frob}<4B_*$ on $[0,1]$ (since exact orthogonality preserves $\|A\|_{\Frob}=\|\widehat T\|_{\Frob}<B_*$).
    Bisecting $[0,1]$ via exact integer sign evaluations of $a'(t)$ to a dyadic rational $t$ inside an interval of width at most $1/(1000 n^2 B_*)$ bracketing a root gives $|a'(t)|\le 1/(250 n^2)<|a|/2$.
    Exact orthogonality leaves the sum of squares of all remaining off-diagonal pairs unchanged, so
    \[
        R_{\mathrm{new}}^2\le R^2-\tfrac32 a^2\le\left(1-\frac{3}{2n^2}\right)R^2,
    \]
    and the loop terminates in $M=O(n^2\log(nB_*))$ rotations with $R\le 1/(4n)$.
    Each rotation has rational denominator $d_m$ of bit-length $O(\log(nB_*))$, multiplying the common denominator of $Q$ by $d_m$ and that of $A$ by $d_m^2$; because exact orthogonality preserves $\|A\|_{\Frob}<B_*$ and $\|Q\|_{\Frob}=\sqrt n$, all numerators and denominators retain bit-length $O(\operatorname{bit}(\widehat T)+n^2\log^2(nB_*))=\poly(n,\operatorname{bit}(\widehat T))$.
    Setting $\Lambda$ to the diagonal of the final matrix $A$ and permuting its diagonal entries (and the corresponding columns of $Q$) into nonincreasing order yields an exact rational orthogonal matrix $U$ with $\|\widehat T-U\Lambda U^{\transpose}\|_{\op}=\|A-\Lambda\|_{\op}\le\|A-\Lambda\|_{\Frob}=R\le 1/(4n)$.

    For $n\ge 16$, set $L_n=\lceil\log_2 n\rceil$ and $d=\lceil 2L_n/\lfloor\log_2 L_n\rfloor\rceil$, which is computed directly from the bit-length of $n$ and satisfies $d\sim 2\log n/\log\log n$, hence $d\ge d_0$ for all sufficiently large $n$.
    Let $P$ denote the orthogonal projection onto the span of the first $d$ columns of $U$.
    Because $T$ is positive semidefinite with $\tr T=1$, its $(d+1)$-st largest eigenvalue is at most $1/(d+1)\le 1/(d_0+1)$.
    Writing $\widetilde T=U\Lambda U^{\transpose}$, we have $\|\widetilde T-T\|_{\op}\le\gamma+1/(4n)$, so the variational characterization of eigenvalues yields
    \[
        \sup_{v\in\ker P,\,\|v\|=1}v^{\transpose}Tv \le\lambda_{d+1}(\widetilde T)+\gamma+\frac{1}{4n} \le\lambda_{d+1}(T)+2\gamma+\frac{1}{2n}\le\frac{1}{d_0+1}+2\gamma+\frac{1}{2n} ,
    \]
    which fits strictly inside the $1/n$ slack in \eqref{eq:spectral} without requiring any spectral gap.
    Set $a=\bbE_{\mu_G}\sigma/\sqrt n$.
    By Jensen's inequality, $T\succeq r_G aa^{\transpose}$, so evaluating both quadratic forms on $(I-P)a$ yields
    \[
        r_G\|(I-P)a\|^4\le \left(\frac1{d_0+1}+2\gamma+\frac1n\right)\|(I-P)a\|^2 ,
    \]
    which bounds $\|(I-P)a\|^2$ by the first term in \eqref{eq:spectral}.
    Moreover, every solution $\sigma$ in cluster $G$ agrees with the cluster on its core and hence satisfies $\|\sigma/\sqrt n-a\|\le 2\sqrt b$.

    Choose a dyadic mesh $\delta_n=2^{-r}\le\sqrt\theta/(16\sqrt d)<2^{1-r}$ (using integer comparison on $\theta=k^{-3}$ and $d$), enumerate the deterministic grid $(\delta_n\mathbb Z)^d\cap[-1,1]^d$ in the exact rational orthonormal basis of $\operatorname{im}(P)$, and round each resulting rational vector in $\mathbb Q^n$ to its coordinatewise signs using a fixed tie-breaking rule.
    This grid has $\bigl(O_k(\sqrt d)\bigr)^d=n^{1+o(1)}$ elements (polynomial in $n$), and some grid point lies within Euclidean distance $\sqrt\theta/16$ of $Pa$.
    Using $\|(I-P)a\|+2\sqrt b\le\sqrt{2(\|(I-P)a\|^2+4b)}<\sqrt{2(\theta/32)}$ together with $\sqrt{2(\theta/32)}+\sqrt\theta/16<\sqrt{\theta/8}$, the Euclidean distance from that grid point to $\sigma/\sqrt n$ is strictly less than $\sqrt{\theta/8}$.
    Since every coordinate rounded to the wrong sign contributes at least $1/n$ to the squared distance, the corresponding rounded assignment disagrees with $\sigma$ on fewer than $\theta n/8$ variables.
    Running the deterministic decoder of \cref{th:core} on every rounded grid assignment therefore recovers the exact signed core of $G$ in deterministic time polynomial in $n$ and the bit-length of $(F,\widehat T)$.
\end{proof}

\subsection{A reduction from counting at a single density}
To estimate pair correlations from a counting oracle, one might attempt to append a single fresh clause and compare the resulting count with the original count; however, a counter guaranteed only at one prescribed clause count per input size need not apply to both formulas.
The following reduction preserves the exact clause schedule.

\begin{theorem}[From a counter to a list of heavy cores]\label{th:reverse}
    Suppose a deterministic polynomial-time relative counter succeeds with high probability at the single fixed density $x$, achieving relative accuracy $1/N$ on inputs of size $N$.
    Assume that $F(k,n,\lfloor xn\rfloor)$ is satisfiable with high probability.
    Then there exists a deterministic polynomial-time algorithm that outputs a list which, for every fixed $u>0$, contains the signed cores of all clusters with $w_G\ge u$ with high probability, where the algorithm itself does not depend on $u$.
    Furthermore, if $1/\max_G w_G$ is tight and a largest cluster satisfies $L_G=O(\log n)$ with high probability for a fixed implied constant, then a satisfying assignment can be found in deterministic polynomial time with high probability.
\end{theorem}
\begin{proof}
    By \cref{pr:net}, it suffices to approximate the normalized pair-correlation matrix $T$ for the uniform solution measure $\mu$.

    \paragraph{Construction of the queries.}
    Set $N=n+1$ and $a=\lfloor xN\rfloor-\lfloor xn\rfloor$, a positive integer bounded by $2^k$ that depends on $k,x,n$ (note that $1\le\lfloor x\rfloor\le a\le\lceil x\rceil\le 2^k$ throughout the density regime of \cref{sec:geometry}).
    When the clause schedule $N\mapsto\lfloor xN\rfloor$ is known, use this value of $a$; for the list-recovery conclusion without knowing $a$, simply run the procedure below for every integer $1\le a\le 2^k$ under the counter's polynomial time bound (setting any nonnumeric, timed-out, or overlong output to zero) and pool the resulting lists, which still runs in deterministic polynomial time.
    Only the true value of $a$ enters the analysis below.

    Append $a$ clauses to $F$ supported on pairwise disjoint uniformly random ordered $k$-tuples in $[n]$, leaving variable $N$ isolated.
    With independent fair literal signs, this augmented formula has the exact size-$N$ random law conditioned on variable $N$ being isolated and the final $a$ clause supports being pairwise disjoint.
    The isolation event has probability $(1-k/N)^{\lfloor xN\rfloor}\to e^{-kx}>0$, and conditional on isolation, the disjointness event occurs with probability $1-o(1)$.
    Thus the counter's failure probability remains $o(1)$ under this conditioning.
    Taking a union bound over the at most $2^{ka}$ sign assignments to the $a$ appended clauses (using that $k$ and $a$ are bounded constants), all queries for a random formula $F$ and a random layout are accurate simultaneously with probability $1-o(1)$.
    By Markov's inequality, with high probability over $F$, only an $o(1)$ fraction of layouts are bad; crucially, this avoids requiring the counter to succeed on any single designated layout.

    \paragraph{Estimating a pair correlation.}
    For a fixed layout, let $g_v$ denote the sum of solution counts over all sign patterns on the last $a-1$ appended clauses, with the first appended clause having forbidden pattern $v\in\{-1,+1\}^k$.
    Because variable $N$ is isolated and the $a$ supports are disjoint, we have the exact identity
    \[
        g_v=2(2^k-1)^{a-1}Z\,\bigl(1-\mu(\sigma_{\text{first block}}=v)\bigr) .
    \]
    If $i$ and $j$ are the first two variable labels of the first appended clause, summing against $v_1v_2$ therefore gives
    \[
        \bbE_\mu\sigma_i\sigma_j =-(2^k-1)\frac{\sum_v v_1v_2 g_v}{\sum_v g_v}.
    \]
    Write $\widehat g_v$ for the corresponding sum of oracle estimates.
    On a good layout, $|\widehat g_v-g_v|\le g_v/N$ for every $v$, so the estimated denominator is at least $(1-1/N)\sum_v g_v$, and the error in the ratio (including the factor $2^k-1$) is at most $2(2^k-1)/(N-1)=O_k(1/n)$.
    Clip the resulting estimate to $[-1,1]$ (also rounding to $\lceil\log_2 n\rceil+2$ fractional bits, incurring rounding error at most $1/(4n)$, and outputting zero if the estimated denominator is nonpositive or any query returns an invalid output).

    \paragraph{Averaging over layouts.}
    Enumerate all disjoint layouts of $a$ ordered $k$-tuples in $[n]$ and average the clipped estimates separately for each ordered pair $(i,j)$ of first labels, noting that every ordered pair $i\ne j$ occurs equally often.
    Let $\omega_F$ denote the fraction of bad layouts for $F$, and let $\widehat C_{ij}$ be the resulting averaged estimate for $i\ne j$.
    By Jensen's inequality,
    \[
        \frac1{n(n-1)}\sum_{i\ne j} \big(\widehat C_{ij}-\bbE_\mu\sigma_i\sigma_j\big)^2 \le O_k(1/n^2)+4\omega_F=o_{\Prb}(1).
    \]
    Symmetrizing the matrix $\widehat C$, setting its diagonal entries to $1$, and dividing by $n$ yields a symmetric estimate $\widehat T$ whose Frobenius error, and hence operator-norm error, is $o_{\Prb}(1)$.
    The layout enumeration takes $n^{O_k(1)}$ time, and applying \cref{pr:net} to $\widehat T$ with $\nu=\mu$ yields the claimed list.

    For the search assertion, tightness of $1/\max_G w_G$ means that for every $\eta>0$ there exists a constant $u>0$ with $\limsup_{n\to\infty}\Prb(\max_G w_G<u)<\eta$.
    Testing every candidate core on the list using residual component enumeration at the specified $O(\log n)$ cutoff (and verifying each returned witness against $F$) succeeds whenever the list contains a largest cluster and its residual satisfies the cutoff, giving limiting failure probability at most $\eta$ for every $\eta>0$ without depending on $u$.
\end{proof}

\paragraph{Scope of the reduction.}
Although the limiting isolation probability $e^{-kx}$ is strictly positive for each fixed $k$, it is doubly exponentially small in $k$.
Moreover, both the $1/(d_0+1)$ spectral-truncation term in \eqref{eq:spectral} (where polynomial grid size restricts $d_0=O(\log n/\log\log n)$) and the fact that the reduction uses only convergence of the operator error to zero in probability without a quantitative rate prevent handling inverse-polynomial cluster masses, which is why the search corollary requires tightness of $1/\max_G w_G$.

\subsection{Equivalence for vanishing error}

\begin{proposition}\label{pr:weak}
    Assume that $F(k,n,\lfloor xn\rfloor)$ is satisfiable with high probability, and suppose that for every fixed $\eps_0>0$,
    \begin{equation}\label{eq:tight}
        \lim_{u\downarrow 0}\limsup_{n\to\infty} \Prb\left(\sum_{G:w_G<u}w_G>\eps_0\right)=0 .
    \end{equation}
    Assume further that there exists a fixed constant $C$ such that, for every fixed $u>0$, all clusters with $w_G\ge u$ satisfy $L_G\le C\log n$ with high probability.
    Given access to the clause schedule, the following two deterministic polynomial-time tasks are equivalent:
    \begin{enumerate}[label=(\roman*)]
        \item Estimate $Z$ to relative error $o_{\Prb}(1)$.
        \item Estimate the normalized uncentered pair matrix $T$ of $\mu$ to operator-norm error $o_{\Prb}(1)$.
    \end{enumerate}
\end{proposition}
\begin{proof}
    To deduce~\textup{(ii)} from~\textup{(i)}, apply the reduction of \cref{th:reverse} and declare a layout good whenever every oracle call has relative error at most $\eps_n$, where $\eps_n\to 0$ is chosen slowly enough that the counter achieves relative error $\eps_n$ with high probability (such a sequence exists by convergence in probability and appears only in the analysis).
    On good layouts, the estimation error is at most a $k$-dependent constant times $\eps_n$, giving operator error $o_{\Prb}(1)$.

    Conversely, given an estimator $\widehat T$ for~\textup{(ii)}, first symmetrize it via $(\widehat T+\widehat T^{\transpose})/2$ (which cannot increase the operator-norm error since $T$ is symmetric), form the candidate core list via \cref{pr:net}, verify each candidate at residual cutoff $C\log n$, deduplicate the canonical cores of all verified clusters, and output the sum of their exact residual counts.
    On the geometric event of \cref{th:core} (which holds with high probability), the satisfying extensions of distinct verified canonical cores form disjoint clusters, so this sum is at most $Z$.
    For every fixed $u>0$, with high probability the geometric event of \cref{th:core} holds, the list contains every cluster of mass at least $u$, and every such cluster passes verification, so the output lies in $\bigl[\bigl(1-\sum_{G:w_G<u}w_G\bigr)Z,\,Z\bigr]$.
    Fixing any $\eps_0>0$, taking $\limsup_{n\to\infty}$ of the probability that the relative error exceeds $\eps_0$, and then letting $u\downarrow 0$ in \eqref{eq:tight} establishes~\textup{(i)}, with an algorithm depending on neither $u$ nor $\eps_0$.
\end{proof}

Notice that tightness of $D_s$ for some fixed $s<1$ implies \eqref{eq:tight} via $\sum_{w_G<u}w_G\le u^{1-s}D_s$, whereas a merely polynomial upper bound on $D_s$ does not.
Finally, \cref{pr:weak} addresses only unspecified vanishing errors and does not prescribe the complexity as a function of an explicit target accuracy $\eps$.

\subsection{Sensitivity of pair correlations and clause increments}\label{mass:se:noise}
Under the assumptions of \cref{sec:mass}, replacing even a single random clause can alter both the normalized pair-correlation matrix and the probability of satisfying a fresh clause by a constant amount in mean square.
To formalize this, define
\[
    T(F)=\frac1n\int\sigma\sigma^{\transpose}\,\satdiff\mu_F,\qquad r_F(a)=\frac{Z(F+a)}{Z(F)}
\]
for a fresh independent uniform clause $a$, setting both quantities to zero whenever $F$ is unsatisfiable.
Let $F^{(l)}$ denote the formula obtained from $F$ by replacing $l$ uniformly chosen distinct clause positions with independent copies.
All comparisons below evaluate the same probe clause $a$ on both formulas.

\begin{lemma}\label{mass:le:frozen}
    With exponentially high probability (failure probability at most $e^{-c_1 pn}$), every Hamming cluster of $F$ shares a common assignment on more than $(1-b)n$ variables, where $b=p^{3/4}$.
    The same assertion holds for $M-o(n)$ clauses.
\end{lemma}
\begin{proof}
    For fixed $0<\delta<\log 2-\frac12$ and sufficiently large $k$, the density $x=x_*+\delta$ lies in the interior of $J=[x_+-2,x_+]$, so both $M/n$ and $(M-o(n))/n$ belong to $J$ for all sufficiently large $n$.
    The claim therefore follows directly from \cref{lem:ball-agreement}\textup{(i)}.
\end{proof}

\begin{theorem}[Sensitivity to clause replacement]\label{mass:th:noise}
    For every $\eta>0$, there exists $v=v(k,\delta,\eta)>0$ such that, for any sequence $l\to\infty$ with $l=o(n)$,
    \begin{equation}\label{mass:eq:noise}
        \limsup_{n\to\infty} \Prb(\|T(F)-T(F^{(l)})\|_{\op}\le v)\le\eta .
    \end{equation}
    Furthermore, there exists a constant $c_*>0$ depending only on $k$ and $\delta$ such that, for all sufficiently large $n$,
    \begin{equation}\label{mass:eq:oneswap}
        \bbE\|T(F)-T(F^{(1)})\|_{\op}^2\ge c_*, \qquad \bbE |r_F(a)-r_{F^{(1)}}(a)|^2\ge p^2 c_* .
    \end{equation}
\end{theorem}
\begin{proof}
    It suffices to consider $0<\eta<1$.
    Let $H$ be the common subformula obtained by removing the $l$ clause positions selected for replacement.
    We first construct a finite list of candidate assignments from $F$ alone, and then expose the $l$ fresh clauses to bound the probability that any solution of $F^{(l)}$ lies close to this list.

    \paragraph{Construction of the list.}
    By \cref{mass:cor:cover,mass:le:pairs}, there exists $u>0$ such that, with limiting failure probability at most $\eta/2$, the refreshed formula $F^{(l)}$ is satisfiable, satisfies the pair bound, and possesses a cluster of mass at least $u$.
    This guarantee depends solely on the marginal distribution of $F^{(l)}$, so exposing the $l$ fresh clauses proceeds without conditioning on this event.

    Set $v=u\theta/1024$, and let $P$ be the orthogonal projection onto the span of the eigenvectors of $T(F)$ with eigenvalues strictly greater than $v$.
    Since $\tr T(F)\le 1$, the rank of $P$ is at most $1/v$.
    Choose a deterministic $(\sqrt\theta/16)$-net of the unit ball in $\operatorname{im}(P)$ of size at most $L=(1+32/\sqrt\theta)^{\lceil 1/v\rceil}$ (for instance, by taking a maximal separated subset and comparing volumes of disjoint balls), and round each net vector to its coordinatewise signs.
    This finite list of assignments is determined entirely by $F$, prior to exposing any replacement clauses.

    Suppose that $\|T(F)-T(F^{(l)})\|_{\op}\le v$ and that $F^{(l)}$ satisfies the high-probability properties above.
    Let $a_G$ denote the mean of $\sigma/\sqrt n$ over a cluster $G$ of $F^{(l)}$ with mass at least $u$.
    Since $T(F^{(l)})\succeq u a_G a_G^{\transpose}$ and $\|(I-P)T(F)(I-P)\|_{\op}\le v$, evaluating the quadratic form on the orthogonal complement of $P$ yields $\|(I-P)a_G\|^2\le 2v/u$.
    For every member $\sigma$ of $G$, the diameter bound gives $\|\sigma/\sqrt n-a_G\|\le 2\sqrt b$.
    Therefore, some net vector lies at Euclidean distance at most $\sqrt{2v/u}+2\sqrt b+\sqrt\theta/16<\sqrt{\theta/8}$ from $\sigma/\sqrt n$.
    Because each erroneous sign contributes at least $1/n$ to the squared Euclidean distance, the rounded list contains a seed within Hamming distance $\theta n/8$ of a solution of $F^{(l)}$.

    \paragraph{Probability that a candidate survives.}
    On the event of \cref{lem:ball-agreement} for $H$ (which applies at $M-o(n)$ clauses since $(M-o(n))/n\in J$ eventually, yielding both the distance split and \cref{mass:le:frozen}), all solutions of $H$ within Hamming distance $\theta n/8$ of a given seed belong to at most one cluster of $H$.
    Conditioning on $F$ and the $l$ replacement positions fixes that cluster, if it exists.
    Each fresh clause falls entirely inside the common frozen variables of that cluster and is falsified there with probability at least $p(1-2b)^k$.
    Consequently, conditional on $F$ and the chosen positions, the probability that any solution of $F^{(l)}$ lies within Hamming distance $\theta n/8$ of the list is at most
    \[
        L\exp(-lp(1-2b)^k).
    \]
    Averaging over $F$ and the replacement positions incurs an additional $o(1)$ error from the failure of the geometric events for $H$, establishing \eqref{mass:eq:noise}.

    \paragraph{A single replacement.}
    Notice that the preceding argument yields the upper bound $\eta/2+L\exp(-lp(1-2b)^k)+o(1)$ on the probability in \eqref{mass:eq:noise} for every \emph{fixed} integer $l$.
    Setting $\eta=1/4$ and fixing $l$ large enough that this bound stays below $1/4$, we conclude that $\bbE\|T(F)-T(F^{(l)})\|_{\op}^2$ is bounded below by a positive constant for all sufficiently large $n$.
    Now telescope across the $l$ replacements in uniformly random order $i_1,\ldots,i_l$, letting $G_0=F,G_1,\ldots,G_l=F^{(l)}$ be the intermediate formulas.
    Conditional on $(i_1,\ldots,i_l)$, each $G_{s-1}$ consists of i.i.d.\ clauses and the replacement clause at position $i_s$ is independent of $G_{s-1}$; averaging over the random positions (or using the clause-permutation invariance of $T$), the pair $(G_{s-1},G_s)$ has the same unconditional joint law as $(F,F^{(1)})$ for every $s=1,\ldots,l$.
    By the triangle inequality and Cauchy--Schwarz, the $l$-step expectation is at most $l^2$ times the one-step expectation:
    \[
        \bbE\|T(G_0)-T(G_l)\|_{\op}^2
        \le l\sum_{s=1}^l\bbE\|T(G_{s-1})-T(G_s)\|_{\op}^2
        =l^2\bbE\|T(F)-T(F^{(1)})\|_{\op}^2.
    \]
    This yields the first bound in \eqref{mass:eq:oneswap}, with room to halve the constant $c_*$.

    It remains to relate clause increments to pair correlations.
    For fixed satisfiable formulas $F$ and $F'$, represent the probe clause $a$ by a uniformly random ordered $k$-tuple of distinct variables together with a uniform forbidden pattern $z\in\{-1,+1\}^k$.
    When the first two variables in the tuple are $i$ and $j$, expanding the clause satisfaction probabilities over all forbidden patterns yields
    \[
        \bbE_z\bigl(z_1z_2(r_F(a)-r_{F'}(a))\bigr) =-pn\, (T(F)-T(F'))_{ij}.
    \]
    Applying Jensen's inequality and averaging over all $n(n-1)$ ordered pairs of distinct labels gives
    \[
        \bbE_a |r_F(a)-r_{F'}(a)|^2 \ge p^2\frac n{n-1}\|T(F)-T(F')\|_{\Frob}^2,
    \]
    since both matrices have identical diagonal entries $1/n$ on satisfiable inputs, causing the diagonal difference to vanish.
    Finally, the event that either $F$ or $F^{(1)}$ is unsatisfiable has probability $o(1)$, and $\|T(F)-T(F^{(1)})\|_{\op}\le 1$ holds on all inputs (since $0\preceq T(F),T(F^{(1)})\preceq I$).
    Combining this with $\|T(F)-T(F^{(1)})\|_{\Frob}\ge\|T(F)-T(F^{(1)})\|_{\op}$ establishes the second bound in \eqref{mass:eq:oneswap}.
\end{proof}

\paragraph{Consequences for predicting a clause increment.}
Any predictor of $r_F(a)$ whose error tends to zero in probability cannot change by $o_{\Prb}(1)$ under a single random clause replacement; otherwise, the triangle inequality would force the bounded ratio $r_F(a)$ itself to exhibit the same stability, contradicting \eqref{mass:eq:oneswap}.
For instance, consider predictors with bounded second moment whose dependence on $F$ is a sum of functions each involving at most $d=o(n)$ clause coordinates (with arbitrary dependence on the probe $a$).
Conditional on $a$, expand the predictor in a tensor product of orthonormal bases on individual clauses, each starting with the constant function.
Because only terms containing at most $d$ nonconstant factors appear, resampling a single uniformly random clause produces a mean squared change of at most $(2d/M)$ times the second moment by orthogonality, which vanishes as $n\to\infty$ and thus excludes all such predictors.
The same obstruction applies to any procedure that inspects $o(n)$ clause positions in expectation from a raw list of independent clauses without other input-dependent information: running the procedure on $F$ and $F^{(1)}$ with shared randomness yields identical transcripts unless the modified position is queried, which occurs with probability at most $o(n)/M=o(1)$.
(Note, however, that this query argument does not apply when the algorithm has access to a precomputed incidence index.)

These obstructions apply specifically to predicting a \emph{relative increment}.
Given relative counters operating at both $M$ and $M+1$ clauses, one can estimate the increment by taking their quotient, and such a predictor can indeed be sensitive to a single clause.
Moreover, a counting guarantee at $\lfloor xn\rfloor$ clauses alone does not automatically extend to $\lfloor xn\rfloor+1$ clauses; the reduction in \cref{th:reverse} preserves the clause density by introducing an isolated variable and summing over signs.
Accordingly, these sensitivity results leave open whether general polynomial-time counting algorithms exist in this regime.

\section{Conditional Reductions, Obstructions, and Open Problems}\label{sec:conditional}
In the first three subsections, we work in the setting of \cref{sec:geometry} with $k$ sufficiently large, on the geometric event of \cref{th:core} and assuming $Z>0$.
We establish conditional reductions from relative approximate counting to estimating probabilities under modified or uniform solution distributions: the first counts one heavy cluster exactly and determines its mass via a weak external field, while the next two recover heavy clusters from joint probabilities under a power tilt or under the uniform solution law itself.
All three reductions depend on additional algorithmic hypotheses; in particular, deterministic polynomial-time procedures for estimating the required probabilities remain open.
Throughout the first three subsections, we adopt the binary integer precision convention of \cref{sec:bits}: the requested accuracy $0<\eps\le 1/2$ is provided as the integer index $j=\lceil\log_2(1/\eps)\rceil\ge 1$, and all internal cutoffs, query promises, and running-time bounds are formulated directly in terms of the dyadic tolerance $e_j=2^{-j}\in(\eps/2,\eps]$.
The remaining subsections summarize what follows directly from our mass bound, establish single-variable and layer-moment obstructions, and state two open problems above condensation.

\subsection{One cluster and its response to a weak field}\label{sec:weakfield}
Suppose a deterministic $\poly(n/e_j)$-time algorithm outputs a list containing the exact signed core $G$ of at least one cluster satisfying $w_G\ge u$ and $L_G\le L$, where known parameters $u\in(0,1]$ (a given or $\poly(n/e_j)$-time computable rational of bit-length $\poly(n/e_j)$ satisfying $u^{-1}\le\poly(n/e_j)$) and an integer $L=O(\log(n/e_j))$ are available.
Apply the verification procedure following \cref{th:core} to each candidate, discarding any trial whose residual has a component larger than $L$ or has zero solutions; for each surviving candidate, record its exact residual count $z_G$ and recompute its canonical signed core from a witness.
For a retained core $G$ with prescribed spins $g_i$, define
\[
    d_G(\sigma)=|G|^{-1}\sum_{i\in G}\ii_{\{\sigma_i\ne g_i\}}, \quad R_G(t)=\bbE_\mu e^{-t d_G},\quad m_G(t)=\frac{\bbE_\mu(d_G e^{-t d_G})}{R_G(t)},
\]
corresponding to a weak external field of strength $t/|G|$ per disagreeing variable.
The distance $d_G(\sigma)$ vanishes identically on cluster $G$, whereas on every other cluster it is at least $(1-q)/2-b\ge 1/3$ by comparison with the witness.
Separating cluster $G$ from all other clusters and differentiating the finite sums (using $0\le d_G\le 1$) gives
\begin{equation}\label{eq:field}
    w_G\le R_G(t)\le w_G+e^{-t/3},\quad -\log R_G(T)=\int_0^T m_G(t)\,\satdiff t,\quad m_G'(t)=-\Var_t(d_G)\in[-1/4,0],
\end{equation}
where $\Var_t$ denotes variance with respect to the tilted measure proportional to $e^{-t d_G(\sigma)}\mu(\sigma)$.

\begin{proposition}\label{pr:field}
    With $j=\lceil\log_2(1/\eps)\rceil\ge 1$ and $e_j=2^{-j}\in(\eps/2,\eps]$, set
    \[
        T=3\left\lceil\log_2\frac{8}{u e_j}\right\rceil,\qquad N_T=\frac{32T}{e_j}=32T\cdot 2^j
    \]
    (or, more generally, let $T\ge 1$ be any integer upper bound computable in $\poly(n/e_j)$ bit operations satisfying $e^{-T/3}\le u e_j/8$ and $T\le\poly(n/e_j)$, with $N_T=32T\cdot 2^j$).
    If $m_G(t)$ can be estimated in deterministic $\poly(n/e_j)$ time for every retained core at the dyadic left endpoints $t_\ell=\ell T/N_T$ ($0\le\ell<N_T$) of the uniform partition of $[0,T]$ into $N_T$ subintervals, each to additive error at most $e_j/(32T)$, then $Z$ admits a deterministic $\poly(n/e_j)$-time relative $\eps$-approximation.
\end{proposition}
\begin{proof}
    Writing $u=p_u/q_u$ for positive integers $p_u,q_u$, the value $T/3=\lceil\log_2(2^{j+3}q_u/p_u)\rceil$ is obtained in $O(\operatorname{bit}(u)+\log(j+1))$ bit operations by a single shifted integer comparison.
    Because $u^{-1}\le\poly(n/e_j)$, we have $T=O(\log(n/e_j))$ and $N_T=\poly(n/e_j)$, with exact dyadic query points $t_\ell=\ell/(32\cdot 2^j)$.
    Moreover, since $\log_2 z\ge\log z$ for all $z\ge 1$, the choice of $T$ satisfies $e^{-T/3}\le u e_j/8$.

    For each retained core $G$, let $J_G$ denote the left Riemann sum computed from the approximate values of $m_G$.
    By \eqref{eq:field}, $m_G$ is nonincreasing and takes values in $[0,1]$, so the exact left and right Riemann sums differ by at most $T/N_T=e_j/32$, while the oracle approximation errors contribute at most $T\cdot e_j/(32T)=e_j/32$ in total.
    Consequently,
    \[
        |J_G+\log R_G(T)|\le e_j/16.
    \]
    Set $U_G=\exp(-J_G+e_j/16)$, so that $R_G(T)\le U_G\le e^{e_j/8}R_G(T)$, and compute a rational upper approximation $\widetilde U_G\in[U_G,(1+e_j/8)U_G]$ in deterministic $\poly(n/e_j)$ time via range-reduced Taylor arithmetic.
    Output the maximum over all retained cores of $z_G/\widetilde U_G$, rounded downward to a rational with relative loss at most $e_j/8$.
    By \eqref{eq:field}, every quotient satisfies $z_G/\widetilde U_G\le z_G/U_G\le z_G/w_G=Z$.
    For the promised core, $e^{-T/3}\le u e_j/8\le w_G e_j/8$, whence
    \[
        \frac{z_G}{\widetilde U_G}\ge\frac{z_G e^{-e_j/8}}{(1+e_j/8)(w_G+e^{-T/3})} \ge \frac{Z e^{-e_j/8}}{(1+e_j/8)^2}.
    \]
    After downward rounding by a factor at least $1-e_j/8$, Bernoulli's inequality yields an output at least $Z(1-e_j/8)^4\ge Z(1-e_j/2)\ge Z(1-\eps)$ (and at most $Z$), requiring no prior estimate of the free-energy density at zero field.
\end{proof}

Whenever $1/\max_G w_G$ is tight, \cref{pr:net} supplies the required candidate list with high probability given $\nu=\mu$ and operator error $o_{\Prb}(1)$: because the largest mass is bounded below by a constant with arbitrarily high probability, setting $u=1/n$ suffices for the numerical integration.
This reduction still requires both the residual size bound $L_G\le L$ for the promised cluster and an instance-specific estimator for the field response at field strengths $t/|G|$.

\subsection{Joint probabilities under a power tilt}
Fix constants $0<s<1$ and $B\ge 0$, retain the dyadic precision target $e_j=2^{-j}\in(\eps/2,\eps]$ ($j=\lceil\log_2(1/\eps)\rceil\ge 1$), and define the power-tilted mixture $\nu_s=\sum_G r_G\mu_G$ with weights $r_G=w_G^s/D_s$.
Assuming $D_s\le n^B$, set
\begin{equation}\label{eq:tau}
    \tau=\left(\frac{(e_j/2)^s}{n^B}\right)^{1/(1-s)} .
\end{equation}
Recovering every cluster with $r_G\ge\tau$ suffices to capture at least $1-e_j/2\ge 1-\eps/2$ of the total solution mass, since
\[
    \sum_{r_G<\tau} w_G =D_s^{1/s}\sum_{r_G<\tau} r_G^{1/s} \le n^{B/s}\tau^{(1-s)/s}\le e_j/2 .
\]
Because $D_s\ge 1$, every required cluster satisfies $w_G\ge\tau^{1/s}$.
Whenever \cref{th:tail} applies, it therefore supplies a uniform residual cutoff $L=O(\log(n/e_j))$ for all such clusters; alternatively, one may assume this cutoff and $D_s\le n^B$ directly.

\begin{theorem}[Counting from tilted joint probabilities]\label{th:survey}
    Under the two bounds $D_s\le n^B$ and $L_G\le L=O(\log(n/e_j))$ for all clusters with $w_G\ge\tau^{1/s}$, for all sufficiently large $n$, a deterministic $\poly(n/e_j)$-time relative $\eps$-counter follows if joint probabilities under $\nu_s$ can be estimated in deterministic $\poly(n/e_j)$ time to additive error $\tau/32$ on the explicit polynomial family of queries constructed below (receiving $(F,j,\text{pins})$ as input).
    Each query pins $O(\log(n/e_j))$ spins, and no estimate of the unnormalized sum $Y_s$ is needed.
\end{theorem}
\begin{proof}
    We construct an explicit family of small variable subsets such that every heavy cluster admits a partial assignment on one of these subsets whose extensions carry almost all of their $\nu_s$-mass inside that cluster.
    Comparing joint probabilities then recovers the core spins of that cluster.

    \paragraph{A family of expander walks.}
    Set $N=\lceil\sqrt n\rceil^2$, padding $[n]$ with dummy labels beyond $n$, and consider the $8$-regular Margulis--Gabber--Galil expander on the discrete square torus \cite[Theorem 8.2]{HLW}.
    Its normalized random-walk transition matrix $Q$ has second largest eigenvalue at most $5\sqrt 2/8$.
    Define $P=((I+Q)/2)^{50}$; then $P$ is a symmetric, positive semidefinite stochastic matrix whose nonconstant eigenvalues are at most $0.1$ and whose branching factor is bounded independently of $n$.
    Starting from the uniform stationary distribution, for any vertex subset of density $a$ on the $N$ labels, the probability that a length-$t$ walk stays entirely inside the subset lies between
    \begin{equation}\label{eq:walk}
        a^t\quad\text{and}\quad a(a+0.1)^{t-1}.
    \end{equation}
    Indeed, for $a>0$, let $J$ be the diagonal projection onto the subset and $v$ the unit vector proportional to its indicator; the stay probability equals $a\langle v,(JPJ)^{t-1}v\rangle$.
    Because $P$ is positive semidefinite and equals $\mathbf u\mathbf u^{\transpose}$ on the constant subspace (where $\mathbf u$ is the normalized constant vector), we have $\langle v,JPJv\rangle=\langle v,Pv\rangle\ge\langle v,\mathbf u\rangle^2=a$.
    Since $JPJ\succeq 0$, applying Jensen's inequality to the spectral measure of $JPJ$ yields the lower bound $a^t$ for $t\ge 2$ (and $t=1$ is immediate).
    For the upper bound, using $\|J\mathbf u\|^2=a$ gives
    \[
        \|JPJ\|_{\op}\le \|J\mathbf u\mathbf u^{\transpose}J\|_{\op} +\|P-\mathbf u\mathbf u^{\transpose}\|_{\op} \le a+0.1,
    \]
    which proves \eqref{eq:walk}.

    \paragraph{The query family.}
    Let $t\ge 2$ be the smallest integer satisfying $0.65^{t-1}\le(\tau/8)\,0.95^t$.
    Enumerate every length-$t$ walk of $P$ avoiding dummy labels (allowing repeated vertices) together with every consistent spin assignment to its visited variables.
    Writing $A$ for each resulting pin event and $W$ for its set of visited variables, query the oracle for
    \[
        \nu_s(A),\qquad \nu_s(A,\sigma_i=+1)\quad(i\in[n]\setminus W),
    \]
    noting that for $i\in W$, $\nu_s(A,\sigma_i=+1)$ equals $\nu_s(A)$ if $A$ pins $\sigma_i=+1$ and $0$ otherwise, requiring no oracle call.
    Because $Q$ is $8$-regular, $(I+Q)/2$ has at most $9\le 16$ possible transitions per step, so $P=((I+Q)/2)^{50}$ has branching factor at most $9^{50}\le 16^{50}$.
    Hence the total number of queries is at most $N(16^{50})^{t-1}2^t(n+1)$, which is polynomial in $n/e_j$ for fixed $s$ and $B$.

    \paragraph{Recovery of a given cluster.}
    Fix a target cluster $G$ with $r_G\ge\tau$.
    Because $|G|/N\ge(1-b)n/\lceil\sqrt n\rceil^2\ge 0.95$ for sufficiently large $k$ and $n$, \eqref{eq:walk} implies that a stationary walk lies wholly in $G$ with probability at least $0.95^t$.
    On the other hand, for any solution in any other cluster $G'\ne G$, the subset of $G$ agreeing with its spins has density at most $(1+q)/2$ among all $N$ labels, so by \eqref{eq:walk} the probability that the walk remains in this agreement set is at most $0.65^{t-1}$ for sufficiently large $k$.
    For each walk $W\subseteq G$, let $A_W$ pin its variables to their core spins in $G$, and put $\ell_W=\sum_{G'\ne G} r_{G'}\mu_{G'}(A_W)$.
    Averaging over all other clusters gives
    \[
        \bbE(\ell_W\mid W\subseteq G)\le \frac{0.65^{t-1}}{0.95^t}\le\tau/8.
    \]
    Consequently, at least one enumerated walk with its core signs yields an event $A$ having outside mass $\ell_W\le\tau/8$.
    For every variable $i\in G$, the quantity $2\nu_s(A,\sigma_i=+1)-\nu_s(A)$ then has the sign of its core spin in $G$ with margin at least $r_G-\tau/8\ge 7\tau/8$, while the oracle errors total at most $3\tau/32$.
    Taking coordinatewise signs of the estimated differences therefore produces an assignment agreeing with $G$ on all of $G$, differing from any member of $G$ on at most $bn<\theta n/8$ variables; \cref{th:core} then recovers $G$ exactly.

    \paragraph{Computing the count.}
    Verify every decoded candidate at residual cutoff $L$, canonicalize the signed cores of all surviving clusters, and sum their exact residual counts once per distinct signed core.
    Every summand is valid, the omitted mass is at most $e_j/2\le\eps/2$, and no independence among the oracle's answers is needed.
\end{proof}

\paragraph{Running time and precision.}
The walk argument is deterministic via exhaustive enumeration of a bounded-branching family, though the implied constants in the polynomial exponent are large.
To obtain a guarantee holding simultaneously over $j$ (and hence over $\eps$), the oracle accuracy must hold on the corresponding common event.
For implementable cutoffs when $s$ or $B$ is irrational, one may fix rational bounds $s'\in(s,1)$ and $B'>\max(B,0)$, define $\tau'=\bigl((e_j/2)^{s'}/n^{B'}\bigr)^{1/(1-s')}\le\tau$, and enumerate all walk lengths $2\le t'\le t_{\max}(\tau')$ (still polynomial in $n/e_j$), running every extra oracle call under the oracle's polynomial-time clock and discarding any timed-out or malformed output: the witnessing length $t$ is included, while any candidate from another length is filtered by deterministic core verification, exact residual counting, canonicalization, and deduplication.
In \cref{th:survey}, the oracle receives $(F,j,\text{pins})$ and guarantees additive error at most $\tau/32$ without a separate tolerance input.
If the oracle also accepts any dyadic tolerance at least $\tau/32$ within the same time bound, we may request $2^{-r}$ with $\tau/32\le 2^{-r}<\tau/16$.
For fixed rational $s,B$, we can find $r$ in polynomial time by clearing the rational exponents in \eqref{eq:tau} and comparing integers.
The resulting error in $2\nu_s(A,\sigma_i=+1)-\nu_s(A)$ is at most $3\cdot 2^{-r}<3\tau/16$, below the sign margin $7\tau/8$.
Letting $s\uparrow 1$ with $n$ would require a separate complexity analysis.

\subsection{Joint probabilities under the uniform solution distribution}
For all sufficiently large $n$, the same expander-walk family also works without a power tilt for any $j=\lceil\log_2(1/\eps)\rceil\ge 1$ ($e_j=2^{-j}\in(\eps/2,\eps]$).
Assume there exists at least one cluster with $w_G\ge u$ and $L_G\le L$, subject to the same polynomial-time and bit-length hypotheses on $(u,L)$ as in \cref{sec:weakfield} (so that $\tau=u e_j$ and the walk length $t$ are directly computable in $\poly(n/e_j)$ time; unlike \cref{th:survey}, extra unpromised queries should not be included in the maximum below, which relies on upper-bounding each denominator).
Set $\tau=u e_j$ in the walk construction and request additive accuracy $\tau/32$ under the uniform solution measure $\mu$ itself, requiring the verified canonical core of each trial to contain all queried pins with their prescribed signs.
For every verified trial $(A,G)$, since every solution in cluster $G$ satisfies the pins,
\[
    U_A=\widehat\mu(A)+\tau/32\ge\mu(A)\ge w_G.
\]
For the walk witnessing the promised cluster, the outside mass is at most $\tau/8$, so coordinatewise signs still decode its core exactly and $U_A\le w_G+\tau/8+\tau/16\le w_G(1+3e_j/16)$.
Consequently,
\[
    \frac{Z}{1+3e_j/16}\le \max_{(A,G)\ \verified}\frac{z_G}{U_A}\le Z,
\]
which leaves ample slack for downward rational rounding to remain in $[(1-e_j)Z,Z]\subseteq[(1-\eps)Z,Z]$.
Thus, the same deterministic enumeration produces a relative $\eps$-approximation from joint probabilities under $\mu$, requiring neither a power-sum bound nor a separate external-field response estimate.

\subsection{The choice of the tilt}\label{sec:discussion}

Whereas the estimates of \cref{sec:mass,sec:cluster-counts} describe the distribution of cluster sizes, the algorithmic reductions above rely on information about the specific clusters of a given formula.
The remainder of this appendix summarizes which hypotheses follow directly from our mass bound, presents two obstructions to relying solely on single-variable information, and records the main open problems above condensation.

In the notation of \cref{sec:spectrum}, the cavity-method prediction for the cluster complexity in~\cite[Eqs.~(78)--(81)]{MRTS} equals $p\bigl(f-g(a)\bigr)$ to leading order under the change of variables $\zeta=\tfrac32\log 2-\delta$ and $\sigma=a$; substituting $a=2^{s-1}$ into their Parisi-parameter equation yields the tangent slope $\sTan$ studied in \cref{sec:tilted-exponents}.
Our first moment estimate establishes the corresponding upper bound and identifies its maximum to leading order, while a matching lower bound at the upper endpoint remains open.
Prior results establishing mass concentration on a bounded number of clusters in random regular NAE-SAT~\cite{NSS1,NSS2} apply to a different predicate and input law; the analogous mass bound for ordinary random $k$-SAT established here is \cref{mass:th:mass}.

\paragraph{Consequences of the mass bound.}
At the fixed density offsets of \cref{sec:spectrum}, \cref{mass:th:mass} implies tightness of $D_s$ for some fixed $s<1$ close to one.
This already supplies the weight hypothesis of \cref{th:survey} as well as the tail condition \eqref{eq:tight}; in particular, via the proof of \cref{th:reverse} (or the forward direction of \cref{pr:weak}), any deterministic polynomial-time relative counter achieving vanishing relative error in probability at this density converts into a polynomial-size list containing the signed core of a maximum-mass cluster with high probability.
By itself, however, the mass bound provides neither a stable normalizer satisfying \eqref{eq:lip}--\eqref{eq:moment} nor a logarithmic bound on the residual component sizes $L_G$.
Meanwhile, the sensitivity theorem in \cref{mass:th:noise} imposes an additional structural requirement on any candidate algorithm for approximating either the pair-correlation matrix or the incremental clause ratio.

\subsection{Single-variable information and joint probabilities}
The identity $Y_s^{1/s}/Z=D_s^{1/s}$ highlights the discrepancy incurred when using a single fractional partition function $Y_s^{1/s}$ as a surrogate for $Z$: even when $D_s$ grows only polynomially, the factor $D_s^{1/s}$ can distort relative approximations.

\paragraph{The mean of a survey.}
Consider a factorized 1RSB message update with entrywise nonnegative unnormalized output vector $B(\eta_1,\ldots,\eta_d)$ that is multilinear in independent input messages, and set $z=\|B\|_1$.
The tilted update outputs $B/z$ reweighted by $z^s$.
At $s=1$, whenever $\bbE z>0$, the mean output equals
\[
    \frac{\bbE B(\eta_1,\ldots,\eta_d)}{\bbE z} =\frac{B(\bbE\eta_1,\ldots,\bbE\eta_d)} {\|B(\bbE\eta_1,\ldots,\bbE\eta_d)\|_1},
\]
with zero normalizers carrying zero weight.
Thus, the survey means satisfy the ordinary BP recursion; note that this is purely a local algebraic identity and carries no claim of convergence to a particular fixed point on a finite graph.

\paragraph{A four-point example.}
For any integer $k\ge 2$, consider the uniform distribution on the four rows of a matrix whose columns consist of all $16$ vectors in $\{-1,+1\}^4$, each repeated the same number of times (at least $k$).
Any two distinct rows are orthogonal.
Select $k$ designated columns all equal to $(+1,+1,-1,-1)^{\transpose}$, and swap one of them with an outside column of opposite sign, namely $(-1,-1,+1,+1)^{\transpose}$.
This swap leaves every one-site survey unchanged and preserves pairwise orthogonality of all four rows (though not all pairwise variable marginals), yet the probability that all $k$ designated variables take value $+1$ drops from $1/2$ to $0$.
Hence even complete knowledge of all one-site surveys together with all pairwise overlaps between atoms does not determine the satisfaction probability of a $k$-clause.
While this example concerns an abstract mixture of four point masses, the next proposition addresses the clusters of a random $k$-SAT formula itself.

\subsection{A lower bound on the layer moments}

\begin{proposition}\label{pr:heavy-layer}
    Suppose that the solution clusters satisfy the diameter and separation bounds of \cref{sec:geometry}.
    For any cluster mixture $\nu=\sum_G r_G\mu_G$ and any fixed even integer $j\ge 0$, let $S$ be a uniformly random $j$-subset of variables.
    Then
    \begin{equation}\label{eq:layer}
        \bbE_S\left(\bbE_\nu\prod_{i\in S}\sigma_i\right)^2 =\bbE_{\nu^{\otimes 2}} R^j+O(j^2/n) \ge (1-2b)^j\sum_G r_G^2-O(j^2/n).
    \end{equation}
\end{proposition}
\begin{proof}
    Replacing the $j$-subset $S$ by $j$ variables sampled with replacement yields $\bbE_{\nu^{\otimes 2}} R^j$ identically, and coupling sampling with and without replacement changes the expectation by at most twice the collision probability, which is $O(j^2/n)$.
    Because $j$ is even, $R^j$ is nonnegative for every pair of solutions, while pairs from the same cluster satisfy $R\ge 1-2b$, yielding \eqref{eq:layer}.
\end{proof}

Consequently, along any sequence of inputs admitting a cluster with $r_G\ge u>0$ uniformly, no upper bound of the form $C\lambda^j+o_n(1)$ with fixed $C$ and $|\lambda|<1-2b$ can hold simultaneously for all fixed even $j$ (choosing $j$ first and then letting $n\to\infty$).

For a mixture containing a cluster $G$ whose weight satisfies $c\le r_G\le 1-c$ for a fixed constant $c\in(0,1/2]$, fix a representative $\tau$ of cluster $G$ and set $V=\Cov_\nu(\sigma)$.
Applying the Frobenius Cauchy--Schwarz inequality and the law of total variance (conditioning on membership in $G$) yields
\[
    \frac{\|V\|_{\Frob}}n\ge \frac{\tau^{\transpose}V\tau}{n^2} =\Var_\nu(R(\sigma,\tau)) \ge r_G(1-r_G)(1-2b-q)^2 \ge c(1-c)(1-2b-q)^2 .
\]
Because the right-hand side is bounded below by a positive constant independent of $n$, independent one-site predictions fail to capture a macroscopic correlation matrix even when they use the exact single-variable means.
Of course, these estimates characterize properties of the specified moments and do not constitute general computational lower bounds.

\subsection{Open problems}

Two principal questions remain open throughout the density interval $x=x_*+\delta$, for fixed $0<\delta<\log 2-1/2$ and sufficiently large $k$.

\begin{question}\label{qu:residual}
    Do there exist an exponent $s\in(0,1)$, constants $A\ge 1$ and $\ell\ge 0$, and a clause-order-invariant positive normalizing function $H_*$ satisfying \eqref{eq:lip} and \eqref{eq:moment}?
\end{question}

By \cref{th:tail}, an affirmative answer would yield an algorithm that, with high probability over $F$, given the signed core of any cluster of mass at least $u$, computes its exact solution count in time polynomial in $n/u$.
Choosing $H_*=Z$ on satisfiable formulas would connect the sum in \eqref{eq:moment} directly to $D_s$, but inserting a single clause can eliminate all solutions of a formula; the central difficulty is to control the capped sum while maintaining the pointwise stability bound \eqref{eq:lip} under clause insertion.
The cluster-spectrum estimates of \cref{pr:spectrum,th:small} and \cref{sec:tilted-exponents} suggest investigating this question for exponents $s$ near $\sTan$.

\begin{question}\label{qu:joint}
    Can the tilted joint probabilities required by \cref{th:survey} be estimated to the stated additive accuracy in deterministic time polynomial in $n/\eps$?
\end{question}

An alternative route is to estimate the pair-correlation matrix of \cref{pr:weak} together with the external-field response of \cref{pr:field}; note that even an $o(1)$ average error per variable at a fixed external field would leave open the required estimation at weak fields of strength $t/|G|$ with $t=O(\log(n/\eps))$.
In either approach, the missing algorithmic ingredient is the ability to determine the relative masses of the clusters of a specific input formula, which an approximation of $\log Z$ up to $o(n)$ alone leaves completely undetermined.

\end{document}